\documentclass[pdflatex,sn-mathphys-num]{sn-jnl}
\usepackage{amsmath,amssymb,mathrsfs,graphicx,booktabs,array}
\usepackage[expansion=false]{microtype}
\usepackage{xcolor,placeins}
\usepackage{aliascnt}
\usepackage[capitalise,nameinlink,noabbrev]{cleveref}
\numberwithin{equation}{section}
\DeclareFontFamily{U}{rsfs}{\skewchar\font127}
\DeclareFontShape{U}{rsfs}{m}{n}{<-6.5>rsfs5<6.5-8.5>rsfs7<8.5->rsfs10}{}
\definecolor{deepblue}{RGB}{20,63,94}
\hypersetup{pdftitle={Universality of the critical two-dimensional KPZ field for asymmetric growth equations},colorlinks=true,linkcolor=deepblue,citecolor=deepblue,urlcolor=deepblue}
\makeatletter
\g@addto@macro\UrlBreaks{\do\/\do\-\do\.\do\_}
\def\ps@kpzpaper{%
  \def\@oddhead{\small\itshape Critical two-dimensional KPZ field for asymmetric growth\hfil\upshape\thepage}%
  \def\@evenhead{\small\thepage\hfil\itshape Critical two-dimensional KPZ field for asymmetric growth}%
  \let\@oddfoot\@empty\let\@evenfoot\@empty}
\def\ps@kpztitle{%
  \let\@oddhead\@empty\let\@evenhead\@empty
  \def\@oddfoot{\hfil\thepage\hfil}\let\@evenfoot\@oddfoot}
\makeatother

\newcounter{resnum}[section]
\renewcommand{\theresnum}{\thesection.\arabic{resnum}}
\newaliascnt{Theorem}{resnum}
\newaliascnt{Proposition}{resnum}
\newaliascnt{Lemma}{resnum}
\newaliascnt{Corollary}{resnum}
\newaliascnt{Example}{resnum}
\newaliascnt{Remark}{resnum}
\crefname{Theorem}{Theorem}{Theorems}
\crefname{Proposition}{Proposition}{Propositions}
\crefname{Lemma}{Lemma}{Lemmas}
\crefname{Corollary}{Corollary}{Corollaries}
\crefname{Example}{Example}{Examples}
\crefname{Remark}{Remark}{Remarks}
\newcommand{\result}[2]{\par\addvspace{6pt}\noindent\refstepcounter{#1}\textbf{#1~\theresnum\ (#2).}\enspace\ignorespaces}
\newcommand{\lead}[1]{\par\addvspace{5pt}\noindent\textbf{#1}\enspace\ignorespaces}
\newcounter{import}
\crefname{import}{Import}{Imports}
\newcommand{\Import}[1]{\par\addvspace{5pt}\noindent\refstepcounter{import}\textbf{Import~\theimport\ (#1).}\enspace\ignorespaces}
\makeatletter
\renewcommand*\l@section[2]{\ifnum\c@tocdepth>\z@\addvspace{2.3pt}\@dottedtocline{1}{0pt}{1.9em}{#1}{#2}\fi}
\makeatother

\begin{document}

\title[Critical two-dimensional KPZ field for asymmetric growth]{Universality of the critical two-dimensional KPZ~field for asymmetric growth equations}
\author[1]{\fnm{My Ha} \sur{Le}}
\author[2]{\fnm{Luong Minh} \sur{Doan}}
\author*[3]{\fnm{Tuan Ngoc} \sur{Do}}\email{tuan.dongoc@phenikaa-uni.edu.vn}
\affil[1]{\orgname{VNU Hanoi University of Science}, \orgaddress{\city{Ha Noi}, \country{Vietnam}}}
\affil[2]{\orgname{B0Labs}, \orgaddress{\city{Ha Noi}, \country{Vietnam}}}
\affil*[3]{\orgname{Phenikaa University}, \orgaddress{\city{Ha Noi}, \country{Vietnam}}}
\abstract{We study the critical window of the planar Kardar--Parisi--Zhang equation with a smooth uniformly convex growth law and a noise covariance that may change sign. Earlier work required an even law whose averaged quartic Hessian is scalar. We remove both symmetry assumptions and resolve the open problem of anisotropic quartic terms. In a frame moving with a deterministic velocity, given by the derivative of a finite-time pressure, the normalized masses and the centered heights converge jointly to the critical stochastic heat flow and its renormalized logarithm, for measurable initial data. The critical parameter is shifted by $4\pi\operatorname{tr}\mathsf B$, where $\mathsf B$ is the quartic Hessian averaged over the free slope covariance. Its trace-free part has no effect, and the cubic term changes the velocity alone, through a martingale cancellation. The velocity depends on the law away from the origin, and the fourth derivative at the origin determines the parameter.}
\maketitle
\pagestyle{kpzpaper}\thispagestyle{kpztitle}\raggedbottom
\tableofcontents

\section{Critical growth in a moving frame}\label{sec:1}

A surface that grows faster on slopes pointing east than on slopes pointing west can carry an initial peak a long distance before its fluctuations become macroscopic. In two dimensions even a velocity tending to zero can move the peak out of the field of view. After following that motion, which features of the growth law remain visible in the fluctuations?

\lead{The problem.} This paper is Part~II of a series on the critical window of the planar Kardar--Parisi--Zhang equation with a general uniformly convex growth law $F$, a noise of strength $\beta$ mollified at scale $\varepsilon$, and a parameter $\vartheta$ that fixes $\beta$ in terms of $\varepsilon$ by~\eqref{eq:T}. Part~I~\cite{PP1} proves that the normalized mass and the centered height converge to the critical stochastic heat flow and to its renormalized logarithm, under two symmetry assumptions. The law is even, so the mean velocity vanishes by reflection. The quartic Hessian averaged over the free slope covariance $\Sigma$ of~\eqref{eq:T}, namely $\tfrac12D^4F(0):\Sigma$, is a scalar matrix $\kappa_*I$, so a scalar change of the exponential rate absorbs the quartic correction, and the critical parameter moves from $\vartheta$ to $\vartheta+8\pi\kappa_*$~\cite[Theorem 1.1]{PP1}. For a general even law
\begin{equation}
\tfrac12D^4F(0):\Sigma=\kappa_*I+A_0,\qquad \operatorname{tr}A_0=0 .
\end{equation}
The trace-free part $A_0$ has size $\beta^2$ at each of the order $\beta^{-2}$ logarithmic scales between $\varepsilon$ and one, so its formal total effect is of order one. Problem~1 of~\cite[Sect.~1.9]{PP1} asks whether the centered flat heights converge when $A_0\ne0$, and whether the limit is the critical height with a parameter $\theta''(\vartheta,\kappa_*,A_0)$.

\lead{The answer.} \cref{res:main} solves Problem~1 and removes the assumption of evenness. For every smooth law with bounded positive curvature, with arbitrary cubic and quartic terms at the origin, the masses and the centered heights converge jointly, for measurable initial data, in a frame moving with a deterministic velocity $v_\varepsilon$. The limiting parameter is
\begin{equation}
\theta'=\vartheta+8\pi\kappa_*=\vartheta+4\pi\operatorname{tr}\mathsf B,\qquad \mathsf B=\tfrac12D^4F(0):\Sigma .
\end{equation}
The trace-free part $A_0$ has no effect in the limit. The cubic term determines the velocity to leading order and leaves the parameter unchanged.

\lead{Three effects of one order.} A velocity error of order $\varepsilon$ translates the limit by a finite amount (\cref{res:pressure}). A relative change of order $\beta^2$ in the noise amplitude moves the critical parameter by a finite amount. After the mean motion is removed, the cubic term leaves a random Hessian correction of order $\beta$, and its square has the order $\beta^2$ of the quartic correction that determines the parameter. The proof separates these three effects, and each separation rests on one new idea.

\par\smallskip\noindent\(\bullet\)\enspace \emph{A frame from a finite-time pressure.} The velocity~\eqref{eq:velocity} is the tilted mean displacement of one flat experiment, equal to the derivative of a finite-time pressure by \cref{res:pressure}. It is defined before any limit is taken and serves all profiles and observation times. \cref{sec:2} constructs a preliminary frame on polynomial intervals, which replaces every use of reflection symmetry in~\cite{PP1}.

\par\smallskip\noindent\(\bullet\)\enspace \emph{A compensated martingale.} The square of the cubic fluctuation enters the likelihood ratio across a time cut only together with its quadratic variation. The compensated square is a stochastic integral of mean zero. Its product with an endpoint test, a test function of the endpoint of the backward path, is $O(\beta^{2+.03})$ by \cref{res:CR4}, and~\eqref{eq:CV3} is the corresponding estimate for a squared displacement. The cubic term therefore contributes nothing to the parameter.

\par\smallskip\noindent\(\bullet\)\enspace \emph{Isotropy of the response energy.} The quartic correction is the contraction of $\mathsf B$ against the energy tensor of the slope difference along the backward path. A trace identity fixes the total energy. Two Gaussian expansions, one for each time ordering, bound the energy from below in every direction, and these bounds exhaust the trace (\cref{res:AN4}). The energy tensor is isotropic in the limit for every noise filter satisfying~\eqref{eq:J1}, and the contraction retains $\operatorname{tr}\mathsf B$ alone.

\par\smallskip\noindent Two further results delimit the theorem. A law that agrees with the quadratic law on a neighborhood of the origin can have a velocity that is negligible to every algebraic order in $\beta$ and large on the observation scale (\cref{res:exterior}). The frame therefore depends on the law away from the origin, and the fourth derivative at the origin determines the shift of the parameter. One bounded Laplace measurement of a flat mass identifies the critical parameter (\cref{res:single}).

Part~I enters through its numbered statements. \cref{tab:imports} lists those used as stated, \cref{tab:parity} lists those that rest on a symmetry together with their replacements, and \cref{sec:imports} states once, as numbered Imports, the versions with modified parameters.

\subsection{Equation, scales and observables}

Let $\xi$ be white noise in time and space on $\mathbb R_+\times\mathbb R^2$. Fix a real filter $\chi\in L^2(\mathbb R^2)$ and let $R=\chi*\check\chi$ with $\check\chi(x)=\chi(-x)$. Assume
\begin{equation}
\int R=1,\qquad \int |R(z)|\log(2+|z|)\,dz<\infty,\qquad
 \int_{\mathbb R^2}(1+|k|^{20})\widehat R(k)\,dk<\infty .
 \label{eq:J1}
\end{equation}

Here the Fourier phase is $-ik\cdot x$. The covariance may change sign. It is continuous, even and positive definite by construction. No normalization of the $L^1$ norm of $\chi$, compact support, pointwise positivity, or radial symmetry is imposed. Continuity of the spectral density and $\widehat R(0)=1$ imply $\Sigma>0$ in~\eqref{eq:T}, since every nonzero directional square is positive on part of a ball about the origin. The joint law of the observables over all profiles driven by a common noise depends on $\chi$ through $R$ alone.

Assume $F(0)=0$ and $D^2F(0)=I$. Let $F_{[j]}(p)=D^jF(0)[p,\ldots,p]/j!$ be the homogeneous Taylor part of degree $j$. With Euler's constant $\gamma$, $\vartheta\in\mathbb R$ and positive $\beta$, set
\begin{equation}
\begin{aligned}
 \Sigma&=\int \frac{k\otimes k}{|k|^2}\widehat R(k)\frac{dk}{(2\pi)^2},\qquad
 \mathsf B_{ij}=\frac12\sum_{k,l=1}^2 \partial_{ijkl}F(0)\Sigma_{kl},\\
 c_\chi&=-2\log 2+2\gamma+2\iint R(x)R(y)\log|x-y|\,dx\,dy ,\\
 L&=\log(1/\varepsilon),\qquad
 \beta^2=\frac{2\pi}{L}+\frac{\pi(\vartheta-\gamma+c_\chi)}{L^2}+o(L^{-2}).
 \end{aligned}\label{eq:T}
\end{equation}

The logarithmic integral is absolutely defined by~\eqref{eq:J1} at large separations and by boundedness of $R$ and local integrability of the logarithm at short separations. We study the initial value problem
\begin{equation}
\partial_t h_\varepsilon
 =\tfrac12\Delta h_\varepsilon+
   \varepsilon^{-2}F(\varepsilon\nabla h_\varepsilon)
    +\beta\chi_\varepsilon*\xi-C_\varepsilon,\qquad
 \chi_\varepsilon(x)=\varepsilon^{-2}\chi(x/\varepsilon),\label{eq:kpz}
\end{equation}
with $h_\varepsilon^g(0,\cdot)=g$ and constant deterministic vertical centering $C_\varepsilon$, which cancels in both observables. Write $P_t$ for convolution with the Gaussian kernel $p_t$ of covariance $tI$. For a deterministic velocity $v_\varepsilon$, set
\begin{equation}
\begin{aligned}
 a^g(t,x)&=h_\varepsilon^g(t,x-tv_\varepsilon/\varepsilon),\\
 U^g(t,x)&=\exp(a^g(t,x))/\mathbb E[\exp(h_\varepsilon^0(t,0))],\\
 \mathsf h^g(t,x)&=a^g(t,x)-\mathbb E[h_\varepsilon^0(t,0)].
 \end{aligned}\label{eq:observables}
\end{equation}

For initial profiles $g_\varepsilon\to g$ as in \cref{res:main}, we seek joint convergence of the observables~\eqref{eq:observables} over any finite family of fixed positive times and profiles driven by the same noise,
\begin{equation}
(U^{g_\varepsilon}(t,x)\,dx,\mathsf h^{g_\varepsilon}(t))
 \Longrightarrow
 (\mathscr Z_t^{\theta'}(e^g,dx),\mathscr H_t^{\theta'}(g))
 \quad\text{in }\mathcal M_{\rm loc}\times H^{-a}_{\rm loc}
 \quad(a>0). \label{eq:C}
\end{equation}

Here $\mathscr Z_t^{\theta'}(f,dx)=\int f(y)\,\mathscr Z^{\theta'}_{0,t}(dy,dx)$ acts on the starting point of the critical stochastic heat flow~\cite{CSZflow}. Its normalization gives heat mean $(P_t f)(x)\,dx$. The parameter $\theta'$ fixes the two-particle denominator $\log z-(\theta'-\gamma)$ in the resolvent convention of \cref{sec:18}. Measures have the vague topology. For the height we use the construction of~\cite[Sects.~6.8 and 7.6]{PP1}. With the same flow at all inputs, set
\begin{equation}
\mathscr H_t^{\theta'}(g)=\lim_{d\downarrow0}\left\{\log P_d\mathscr Z_{t-d}^{\theta'}(e^g)-\mathbb E\big[\log P_d\mathscr Z_{t-d}^{\theta'}(1)\big]\right\}.\label{eq:limitingheight}
\end{equation}
Thus the flow acts on its input before smoothing and taking the logarithm. For individual expectation centering subtract $\mathbb E[\mathscr H_t^{\theta'}(g)]$ in~\eqref{eq:C}. Local Sobolev convergence uses smooth compact cutoffs and Fourier weight $(1+|k|^2)^{-a}$ in the squared norm.

Start $H$ from $g_\varepsilon(\varepsilon\,\cdot)$. By parabolic scaling, $H$ at $(t/\varepsilon^2,x/\varepsilon)$ has the law of the solution of~\eqref{eq:kpz} at $(t,x)$ with $C_\varepsilon=0$ and input $g_\varepsilon$. Its reaction is $F(\nabla H)$ and its noise is $\beta\,dW^\chi$, where $W$ is microscopic space-time white noise and $W^\chi=\chi*W$ has spatial covariance $R$. The free flat slope for unit noise has covariance
\begin{equation}
\Sigma_s=\int (1-e^{-s|k|^2})\frac{k\otimes k}{|k|^2}\widehat R(k)\frac{dk}{(2\pi)^2}
\end{equation}
by integrating $k_i k_j e^{-u|k|^2}$ from $0$ to $s$. Hence $\|\Sigma-\Sigma_s\|\le C/(1+s)$ by bounded spectral density, $\operatorname{tr}\Sigma=R(0)$ and $\mathsf B=\mathbb E[D^2F_{[4]}(X)]$ with $X\sim N(0,\Sigma)$.

\subsection{Joint convergence}

Assume~\eqref{eq:J1}. Let $F$ be smooth with bounded derivatives of orders two and higher and suppose that, for some $0<\mu\le\Lambda<\infty$ and every $p\in\mathbb R^2$,
\begin{equation}
0<\mu I\le D^2F(p)\le\Lambda I.\label{eq:curvature}
\end{equation}

We reduce to $DF(0)=0$ in the proof. The cubic and quartic tensors at the origin are otherwise arbitrary. Let $g_\varepsilon,g$ be deterministic finite Borel heights modulo null sets with $g_\varepsilon\to g$ locally in measure. Assume that for constants $C,D$ independent of $\varepsilon$ and $z\in\mathbb R^2$,
\begin{equation}
J_f=e^{\Lambda f^+}+(f^-)^2,\qquad
 \int_{B(z,1)}J_{g_\varepsilon}\le C(1+|z|)^D,\qquad
 \{J_{g_\varepsilon}\}\text{ locally uniformly integrable}. \label{eq:J2}
\end{equation}

In particular a fixed bounded Borel profile is allowed. The negative tail matters for the height even where its exponential mass is negligible. The fixed-cutoff solution for unbounded data is the approximation solution of~\cite[Sect.~7.4]{PP1}. Its construction uses the global curvature bounds and local boundedness of the spatial noise derivatives with their subpower growth.

\result{Theorem}{Moving frame and critical label}\label{res:main} \emph{Hypotheses.} Let the covariance satisfy~\eqref{eq:J1}. Let $F$ be smooth with $F(0)=0$, $D^2F(0)=I$, bounded derivatives of orders two and higher and the curvature bounds~\eqref{eq:curvature}. Let $\beta$ satisfy~\eqref{eq:T}, and let $g_\varepsilon\to g$ locally in measure with~\eqref{eq:J2}.

\emph{Frame.} Let $H$ be the microscopic solution started from zero, $K_{s,t}$ its backward diffusion kernel with drift $DF(\nabla H)$, $K_{0,t}\mathrm{id}(0)=\int y\,K_{0,t}(0,dy)$ and $N_0=\varepsilon^{-2}$. Define
\begin{equation}
v_\varepsilon=\frac{1}{N_0}
 \frac{\mathbb E[e^{H_{N_0}(0)} K_{0,N_0}\mathrm{id}(0)]}
      {\mathbb E[e^{H_{N_0}(0)}]}.\label{eq:velocity}
\end{equation}

\emph{Conclusion.} With this velocity in~\eqref{eq:observables}, the joint convergence~\eqref{eq:C} holds over every finite family of fixed positive times and of profiles as above. The parameter $\theta'$ of the limiting flow, called the \emph{label}, and the velocity satisfy
\begin{equation}
\begin{aligned}
 \theta'&=\vartheta+4\pi\operatorname{tr}\mathsf B
         =\vartheta+2\pi\Sigma:D^2\Delta F(0),\\
 (v_\varepsilon)_i&=\partial_i F(0)+
 \tfrac12\beta^2\sum_{a,b}\partial_{iab}F(0)\Sigma_{ab}+o(\beta^2).
 \end{aligned}\label{eq:P2}
\end{equation}

For nonzero $DF(0)$ apply the normalized result to $F(p)-DF(0)\cdot p$. Translation by $-tDF(0)$ in microscopic space carries the equation to the normalized law because a deterministic spatial translation of each noise increment preserves its covariance. The original displacement gains $tDF(0)$. For even laws inversion of space makes $v_\varepsilon$ exactly zero.

At each fixed time the measure and distribution in~\eqref{eq:C} use the same realization of the flow. The analogous assertion for $a^{g_\varepsilon}-\mathbb E[a^{g_\varepsilon}]$ holds with the individually centered limiting height. In the even scalar case $\mathsf B=\kappa_*I$ the increment becomes $8\pi\kappa_*$, as in~\cite[Theorem 1.1]{PP1}. The statement of \cref{res:main} leaves out two parts of~\cite{PP1}, namely the comparison~\cite[(1.18)]{PP1} of the height with its spatial averages, uniform in the cutoff, and the endpoint law of~\cite[Theorems 1.3 and 1.4]{PP1}.

The frame requires the velocity to precision $o(\varepsilon)$, which suffices by continuity of translations on the two limit spaces. The expansion in~\eqref{eq:P2} has precision $o(\beta^2)$, and $\beta^2$ exceeds every power of $\varepsilon$. The definition~\eqref{eq:velocity} supplies the required precision from one flat experiment, the same for all profiles and observation times. \cref{res:pressure} states the accuracy needed, and \cref{res:exterior} shows that no expansion at the origin attains it.

\subsection{Two distinct corrections}

For $F_{[4]}(p)=\varkappa_4p_1^4$ we have $\mathsf B=12\varkappa_4\Sigma_{11}e_1 e_1^{\mathsf T}$. No rotation makes this matrix scalar when $\varkappa_4\ne0$. The shift in~\eqref{eq:P2} is $48\pi\varkappa_4\Sigma_{11}$. A cubic $\varkappa_3p_1^3$ changes the first velocity component at leading order by $3\varkappa_3\beta^2\Sigma_{11}$. Its centered Hessian fluctuation is of order $\beta$, and its square has the order $\beta^2$ that moves the label. The absence of such a term in~\eqref{eq:P2} is the cancellation of \cref{res:CR4}. Both examples concern the Taylor polynomial. A smooth cutoff on a sufficiently small ball realizes either perturbation with positive bounded Hessian.

Two growth laws with the same asymmetric germ can require incompatible frames (\cref{res:germ}).

\subsection{Why only the trace}\label{sec:trace}

A short calculation, parallel to~\cite[Sect.~1.2]{PP1}, explains the label in~\eqref{eq:P2} and the absence of a cubic term. Work at the microscopic scale in the moving frame. The normalized mass $U$ solves the linear stochastic heat equation with multiplicative noise of amplitude $\beta$ up to an error. The component of this error along the heat response to the noise changes the amplitude. Let $b_\beta(r)$ denote this component at time lag $r$, defined in~\eqref{eq:CP3}. The linear comparison equation has amplitude
\begin{equation}
\widehat\alpha=\beta(1+\beta^2 I_\beta),\qquad
 I_\beta=\int_0^\infty b_\beta(r)\,dr .
\end{equation}
Replacing $\beta$ by $\widehat\alpha$ changes $\beta^{-2}$ by $-2I_\beta+o(1)$ for bounded $I_\beta$. Inverting~\eqref{eq:T} gives the coefficient $-1/(4\pi)$ of $\vartheta$ in $\beta^{-2}$. Thus the shift is $8\pi\lim I_\beta$.

\begin{figure}[tbp]
\centering
\includegraphics[width=\linewidth]{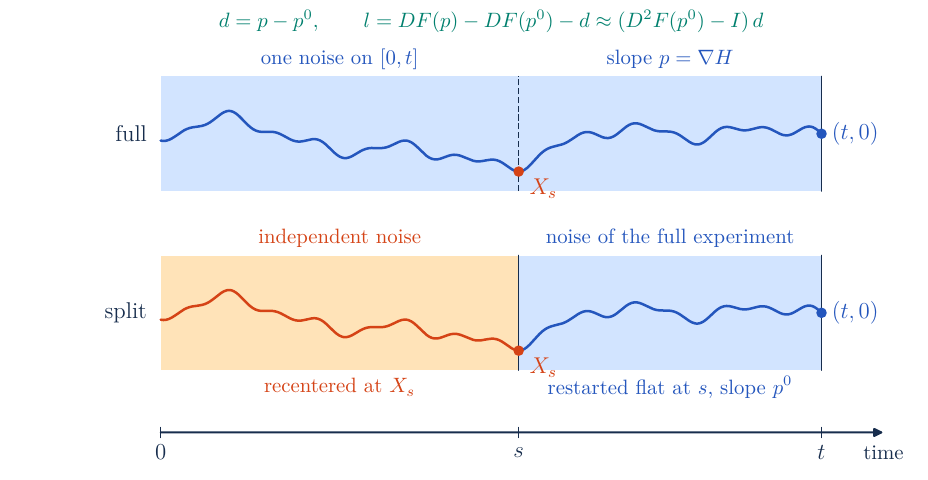}
\caption{The two experiments compared at a time cut $s<t$ (schematic). In the full experiment one noise drives the equation on $[0,t]$, and the backward path from $(t,0)$ is at $X_s$ at the cut. The split experiment keeps the noise after the cut, restarts the later piece from the flat profile at time $s$, and uses an independent noise for the earlier piece, recentered at $X_s$. The slope difference $d$ between the two experiments drives the residual drift $l$. Its mean, $\beta^2\mathsf B d$ to leading order, moves the label, and its fluctuation of order $\beta$ enters only through a compensated martingale.}
\label{fig:split}
\end{figure}

Take a time cut $s<t$ (\cref{fig:split}). The full experiment weights the noise by the terminal exponential $e^{H_t(0)}$ and follows the backward diffusion from $(t,0)$. The split experiment uses independent noises on the two sides of the cut, restarting the later piece from the flat profile at time $s$ and recentering the earlier one at the position of the backward path at time $s$. With $p=\nabla H$, restarted slope $p^0$ and $d=p-p^0$, the residual drift is $l=DF(p)-DF(p^0)-d$. It vanishes for the quadratic law. For small slopes $l$ is close to $(D^2F(p^0)-I)d$. The mean of this matrix is $\beta^2\mathsf B$ to leading order, and its fluctuation, of order $\beta$, comes from the cubic term.

\lead{The quartic term.} The mean part gives, at lag $r$ and up to errors that vanish in the limit,
\begin{equation}
\frac{4\pi r}{\beta^2}\,b_\beta(r)
 =\mathsf B:\Big[\frac{\mathcal A_r-I}{4}+\mathcal B_r\Big].
\end{equation}
Here $\mathcal A_r$ averages the squared Jacobian of the coordinate response along the path and $\mathcal B_r$ is a weighted energy of the slope difference, see~\eqref{eq:AN1}--\eqref{eq:AN3}. At finite $r$ both tensors inherit directions from the filter. By \cref{res:AN4} they are isotropic in the limit. In the logarithmic time $\rho=\beta^2\log r/(4\pi)$ the energy $d\otimes d$ accumulated along the backward path is $\tfrac12I\,dV(\rho)$ with $V(\rho)=-\log(1-\rho)$, for every filter satisfying~\eqref{eq:J1}. Hence $\mathcal A_r\to I$ and $\mathcal B_r\to\tfrac12V(\rho)I$, and the contraction retains the trace alone,
\begin{equation}
\frac{4\pi r}{\beta^2}\,b_\beta(r)\longrightarrow\tfrac12\operatorname{tr}(\mathsf B)\,V(\rho),
 \qquad
 I_\beta\longrightarrow\tfrac12\operatorname{tr}\mathsf B\int_0^1V(\rho)\,d\rho
     =\tfrac12\operatorname{tr}\mathsf B .
\end{equation}
The shift is therefore $4\pi\operatorname{tr}\mathsf B$.

\lead{The cubic term.} The fluctuating part of $l$ enters the likelihood ratio of the two experiments through the martingale $\mathfrak m_v=\int_v^t l\cdot dB$ along the backward path. Its second-order term is
\begin{equation}
\tfrac12\left(\mathfrak m_s^2-\int_s^t |l|^2\,dv\right)=\int_s^t \mathfrak m_v l\cdot dB_v.
\end{equation}
The bracket $\int|l|^2$ has leading term $\beta^2\mathsf C[d,d]$, where $\mathsf C$ is the covariance of the cubic Hessian fluctuation in~\eqref{eq:CU15}. It has the size of the quartic term, and it occurs only inside the compensated square. The stochastic integral on the right has mean zero. Its product with an endpoint test is $O(\beta^{2+.03})$ by \cref{res:CR4}, and~\eqref{eq:CV3} is the corresponding estimate for a squared displacement. The estimates therefore keep the square in its compensated form throughout.

\subsection{Relation to the critical stochastic heat flow}

\lead{Position of the result.} The critical stochastic heat flow was constructed and characterized for linear equations and directed polymers~\cite{CSZflow,Tsaiflow}. The critical height was constructed from lattice polymers as a renormalized logarithm of the flow~\cite{BergerKPZ}. For the quadratic growth law exponentiation gives a linear equation. The universality theorem of~\cite{DHP} covers models with a linear flow property and lists models without it among its open problems. Part~I~\cite{PP1} treats one such class, the even growth laws with scalar averaged quartic Hessian. \cref{res:main} completes the class of smooth laws with bounded positive curvature. It shows that the critical window sees a growth law through two quantities, the scalar $\operatorname{tr}\mathsf B$ and the velocity $v_\varepsilon$. The anisotropy of the quartic term, the cubic term and the shape of the filter beyond $\Sigma$ and $c_\chi$ leave the limit unchanged. Three features are new relative to~\cite{PP1}: a frame that moves, a second-order likelihood expansion in which a term of the critical order cancels, and the identification of the direction of the response energy.

\lead{Which part of the growth law survives?} In the linear surface model of Edwards and Wilkinson~\cite{EW}, heat propagation averages the forcing. The quadratic term of Kardar, Parisi and Zhang~\cite{KPZ} feeds the slope fluctuations back into the height. In one space dimension the construction of the equation and uniqueness of energy solutions~\cite{Hairer13,GPKPZ} give a target for weak universality theorems. Hairer and Quastel and Hairer and Xu~\cite{HQuniversality,HXuniversality} explain how a general microscopic growth rule can yield that quadratic equation. Yang~\cite{Yang} uses the heat kernel of a linearized evolution for nonlinear equations in infinite volume. Here too the response kernel carries information lost by a direct Taylor expansion of the height. The difficulty peculiar to our scaling is that a relative change of order $\beta^2$ in this response can move the system across the entire critical window.

\lead{The planar return.} For heat propagation in the plane the square of the heat kernel has integral $(4\pi t)^{-1}$. Each logarithmic decade of time thus contributes the same amount to the variance. This is the marginal regime of multiplicative noise and disordered systems~\cite{BC,CSZmarginal,Zygreview,CSZicm}, whose discrete form involves joint collision times and renewal laws~\cite{ETmulti,CSZDickman}. In renormalization approaches to singular stochastic equations~\cite{Hairer14,Kup}, one tracks the coefficients left by fluctuations at smaller scales. In the present problem one must also follow the center of propagation throughout these scales. Even a small bias acts over a microscopic time of order $\varepsilon^{-2}$.

Below the planar threshold, tightness and Gaussian fluctuations of the height are proved in~\cite{CDKPZ,GuKPZ,CSZEW}, for general initial conditions in~\cite{NN}, and for the logarithm of a polymer partition function up to criticality in~\cite{CDCLT,CCR}. The nonlinear stochastic heat equations of~\cite{DGnonlinear,DGEW} have a coefficient depending on the solution in the noise term. Our nonlinearity acts on the gradient in the drift. There is also a distinction from anisotropic KPZ and the higher-dimensional stochastic Burgers equation~\cite{CET,CGT}. Here the quadratic form at zero is positive and isotropic. Directional dependence enters through the spatial covariance and the higher derivatives of the growth law.

\lead{The limiting object.} The critical moments of the flow~\cite{CSZthird,GQT} are governed by planar point interactions~\cite{DRdelta,GHdelta}. For the linear comparison we use the approximation of the delta Bose gas for one smooth reference potential~\cite{STdelta} and Tsai's characterization~\cite{Tsaiflow}, including composition by regularization. Exponentiating the present height leaves a gradient-dependent drift, so a comparison across each time cut is needed before the linear theory applies.

The limiting mass is singular and differs from Gaussian multiplicative chaos~\cite{CSZsing,CSZGMC}. Its moments on small balls and the logarithm of its local averages are studied in~\cite{LZ,BTZ,LX,GTlog}. The approximation of the critical height by the spatially mollified quadratic equation is discussed in~\cite[Remark~1.3]{BergerKPZ}. For a general reaction the exponential retains a slope-dependent potential. We compare both the mass and its centered logarithm, uniformly as the final spatial smoothing vanishes.

\lead{Two obstructions to linear comparison.} The quadratic model has a linear transfer operator across a cut. Here the response kernel itself depends on the incoming surface. A centered likelihood expansion tests this dependence against the same endpoint used to sample the incoming surface. The second obstruction is directional. A trace identity alone allows the energy to concentrate along a preferred axis. We construct lower bounds in every direction and prove that they exhaust the available trace. The proof uses Gaussian isoperimetry~\cite{SudTsi,Borell} to control short intervals, conditional stochastic integrals~\cite{Walsh,Clark,Ocone,Nualart} to retain endpoint correlations, Gaussian chaos estimates~\cite{Janson} for the two time orderings and convexity of logarithmic moments~\cite{Chen} for small denominators.

The continuum path measures of Clark and Mian~\cite{CM} and the parameter coupling of Clark and Tsai~\cite{CTGMC} describe how the limiting polymer depends on the critical label. The martingale property in~\cite[Proposition~1.2]{CTGMC} yields convex order. We ask whether the expectation of one bounded observable determines the label. The variance formula~\eqref{eq:ME1} is strictly increasing in the label, and with convex order it makes one Laplace transform of a flat mass strictly monotone. This separates the scalar shift from the observation velocity, to which a flat spatial marginal is insensitive.

\subsection{Structure of the comparison}\label{sec:1.5}

The proof compares the full experiment with the split experiment of \cref{sec:trace} at every cut. In the moment estimates the multiplier is temporarily $\lambda=1+\kappa\beta^2$ and the residual drift is $l=DF(p)-DF(p^0)-\lambda d$. \cref{tab:road} separates the choice of a comparison equation from the identification of its limit. The renewal estimate uses boundedness of the projected coefficient. Its value is determined only after the renewal comparison.

\begin{table}[tbp]
\caption{Structure of the proof, with the main estimates of each block of sections.}
\label{tab:road}
\centering\small
\renewcommand{\arraystretch}{1.16}
\begin{tabular*}{\linewidth}{@{\extracolsep{\fill}}lp{.28\linewidth}p{.46\linewidth}@{}}
\toprule
Location & Estimates & Role in the argument\\
\midrule
\crefrange{sec:2}{sec:4} & \eqref{eq:PF2}, \eqref{eq:CU1}, \eqref{eq:CU15} & Construct coordinates and cancel the first Gaussian term of the Hessian.\\
\crefrange{sec:5}{sec:8} & \eqref{eq:CT7}, \eqref{eq:CV3}, \eqref{eq:CR2} & Test the split likelihood and center the displacement at each lag.\\
\crefrange{sec:9}{sec:10} & \eqref{eq:W1}, \eqref{eq:W8}, \eqref{eq:CR11} & Close the moment bounds and select a single frame.\\
\crefrange{sec:11}{sec:12} & \eqref{eq:CP11}, \eqref{eq:SR2} & Choose an effective scalar coefficient by a mixed covariance estimate.\\
\crefrange{sec:13}{sec:14} & \eqref{eq:AN22}, \eqref{eq:AN24}, \eqref{eq:AN29} & Exhaust the trace by ordered Gaussian tests and integrate in the lag.\\
\crefrange{sec:15}{sec:16} & \eqref{eq:SL9}, \eqref{eq:K12}, \eqref{eq:I1} & Remove spatial smoothing and approximate the initial data.\\
\crefrange{sec:17}{sec:18} & \eqref{eq:frameaccuracy} & Determine the accuracy required of the frame and identify the label from one measurement.\\
\botrule
\end{tabular*}
\end{table}

The linear identification in~\cite[Sect.~6]{PP1} compares the signed two-particle resolvent with a smooth positive reference at weight zero~\cite{STdelta}. The four moment operators and independence are supplemented by mollified composition in~\cite[Sect.~6.4]{PP1} to apply~\cite[Definition 1.2 and Theorem 1.9]{Tsaiflow}. The spectral parameter is $\eta=\theta'-\gamma$ in the convention of~\cite[Remark 1.1]{BergerKPZ}. All limits in~\eqref{eq:C} use this one family of kernels. The fixed-gap calculation in \cref{sec:14} uses the flat comparison before the effective label is known. Passage to the ends of the logarithmic interval uses the separate integrable estimate of \cref{sec:11}.

\lead{Reading guide.} The proof of \cref{res:main} concludes in \cref{sec:16}. \cref{sec:17} proves \cref{res:pressure,res:exterior}, and \cref{sec:18} proves \cref{res:single}.

\lead{Vocabulary and notation.} A \emph{redraw} is the resampling of the noise on a time interval in~\cite{PP1}. A \emph{core} is the tested part of a time block of~\cite[Sect.~4]{PP1}. A \emph{cap} is a provisional bound such as~\eqref{eq:MF5}, and the \emph{label} is the parameter of the critical stochastic heat flow. A \emph{flat} solution starts from $g=0$, a \emph{tilted} law is weighted by a normalized power of the terminal exponential, and a \emph{lag} is a time separation along the backward path. A step \emph{costs} $A$ if it contributes an error $O(A)$, and an event is \emph{negligible} if its probability is $O_j(\beta^j)$ for every fixed $j$.

\emph{Scales.} Times are microscopic in \crefrange{sec:2}{sec:14}, except where macroscopic units are stated, and macroscopic in \crefrange{sec:15}{sec:16}. We write $N_0=\varepsilon^{-2}$ and $N=T_0N_0$ with $T_0>\max(1,T)$, where $T$ bounds the observation times, so that $N$ exceeds every microscopic observation time. The logarithm $B=\log N=4\pi/\beta^2+O(1)$ measures the critical window, and it is $\log N_0$ where this is stated. We put $L_0=1+|\log\beta|$ as in~\cite{PP1}, and $L=\log(1/\varepsilon)$ occurs only in~\eqref{eq:T}. In \cref{sec:14} the subscript in $[\,\cdot\,]_L$ is a clipping level. A polynomial length is a fixed power of $\beta^{-1}$.

\emph{Laws and kernels.} The backward transition is $K_{s,t}$, the tilted path law is $Q_t$, its endpoint distribution is $q_t$ with mean $m_t$, and $v_\varepsilon=m_{N_0}/N_0$ by~\eqref{eq:MF2}. The split product law of~\eqref{eq:AS1} is $P$, the four-piece law of \cref{sec:7} is $P^{(4)}$, and $\mathsf L=dQ_t/dP$ is the likelihood ratio. With a time index, $P_h$ is the heat semigroup with kernel $p_h$. The moment norms are $S_j$. The normalized nonlinear mass is $U$, and from \cref{sec:11} on $Z^g$ is the linear comparison field on the same noise.

\emph{Letters with fixed meaning.} The homogeneous Taylor part of $F$ of degree $j$ is $F_{[j]}$. The sans serif $\mathsf B=\mathbb E[D^2F_{[4]}(X)]$ is the matrix of~\eqref{eq:P2}, a ball is $B_r$ or $B(x,r)$, and $dB_v$ is a Brownian increment on a backward path. The noise covariance is $R=\chi*\check\chi$, and $R_d^g$ in \cref{sec:15,sec:16} is a relative logarithm. A large radius of a cutoff or of a coupling box is $\varrho$. In $\beta^{-P_j}$ the exponent $P_j$ is a fixed large number. The constants $C$ and $c$ change from line to line and depend on the growth law, the filter, the time bound and the indicated exponents. A subscript $*$, as in $C_*$ and $O_*$, indicates dependence on the cap in~\eqref{eq:MF5}. \cref{tab:constants} lists the fixed exponents in their order of choice.

\subsection{Results used from Part~I}\label{sec:imports}

Part~I enters in three ways. \cref{tab:imports} lists the statements used with their numbering and hypotheses, in the frame of \cref{res:transfer}. The Imports below state the versions used at another value of a parameter, each with its reason. \cref{tab:parity} lists the statements of~\cite{PP1} that rest on evenness or on the balance condition $\tfrac12D^4F(0):\Sigma=\kappa_*I$ of~\cite{PP1}, and the statements that take their place here. In this subsection a bare locator such as (4.45) or Lemma~4.8 refers to~\cite{PP1}.

\begin{table}[tbp]
\caption{Statements of~\cite{PP1} used as stated, in the moving frame of \cref{res:transfer}. The last column gives the sections of this paper.}
\label{tab:imports}
\centering\small
\renewcommand{\arraystretch}{1.14}
\begin{tabular*}{\linewidth}{@{\extracolsep{\fill}}p{.37\linewidth}p{.36\linewidth}p{.19\linewidth}@{}}
\toprule
Statement in~\cite{PP1} & Content & Sections \\
\midrule
Lemma 2.2, (2.8), (2.19) & inverse moments, mild remainder & \ref{sec:5}, \ref{sec:8}, \ref{sec:9}, \ref{sec:11}, \ref{sec:14}, \ref{sec:15}\\
Lemmas 3.1--3.3, Corollary 3.4, (3.1)--(3.13) & solutions on the plane, slope tails & \ref{sec:2}, \ref{sec:3}, \ref{sec:5}, \ref{sec:7}, \ref{sec:8}, \ref{sec:11}, \ref{sec:14}, \ref{sec:17}\\
Proposition 3.13, (3.39)--(3.40) & slope, displacement and envelope under a tilt & \ref{sec:3}--\ref{sec:11}, \ref{sec:17}\\
Lemmas 3.14--3.18, (3.42)--(3.59) & resampling, extension of restarts & \ref{sec:3}, \ref{sec:5}, \ref{sec:8}, \ref{sec:11}\\
Lemmas 4.1--4.3, Proposition 4.4, (4.4)--(4.38) & polynomial cylinders & \ref{sec:3}--\ref{sec:7}, \ref{sec:14}\\
Lemma 4.5, (4.41) & delayed resampling & \ref{sec:3}, \ref{sec:4}, \ref{sec:14}\\
(4.53), (4.55), (4.56) & identities for the late derivative & \ref{sec:4}, \ref{sec:5}, \ref{sec:8}, \ref{sec:9}, \ref{sec:14}\\
Lemma 4.8, (4.57)--(4.71) & energy on discarded blocks & \ref{sec:4}, \ref{sec:5}, \ref{sec:9}, \ref{sec:14}\\
Lemma 4.10(i), (4.93)--(4.94) & mass and derivative over the initial layer & \ref{sec:4}, \ref{sec:5}, \ref{sec:6}, \ref{sec:9}, \ref{sec:11}, \ref{sec:14}\\
(4.101)--(4.105), (4.108), (4.112), (4.115) & short-interval inequalities, cell envelope & \ref{sec:5}, \ref{sec:6}, \ref{sec:9}, \ref{sec:11}\\
Lemma 5.1, (5.3) & likelihood at a cut & \ref{sec:3}, \ref{sec:5}, \ref{sec:14}\\
Lemma 5.7, (5.60); Lemma 5.12, (5.81) & second-norm tests, signed stability & \ref{sec:9}, \ref{sec:11}\\
Theorem 6.1, Lemmas 6.2--6.3, Proposition 6.4, (6.1)--(6.64) & linear flow, logarithmic replacement & \ref{sec:11}, \ref{sec:14}, \ref{sec:15}, \ref{sec:18}\\
Proposition 7.1, Lemma 7.2, (7.3), (7.7), (7.22), Sects.~7.4--7.6 & smooth and measurable inputs & \ref{sec:11}, \ref{sec:16}\\
\botrule
\end{tabular*}
\end{table}

\Import{Lemma 3.1 for periodic data}\label{imp:periodic} Lemma~3.1 with growth exponent $\delta=1/8$ applies to the periodic lift of the equation on a torus and to every flat restart. \emph{Reason.} The control representation in its proof uses~\eqref{eq:curvature} alone, and uniqueness gives periodicity for periodic data.

\Import{(3.40) and Lemma 4.10 at threshold $\beta^{1-\omega}$}\label{imp:threshold} Fix $\omega>0$. Define good pairs as before Lemma~4.10, with the threshold $\beta^{1-\omega}$ in place of $\beta^{.95}$ for the two slopes and the earlier height oscillation on the polynomial ball. Then the envelope bound (3.40) and the bad-pair bound of Lemma~4.10(iii) hold. \emph{Reason.} The proof of (3.40) permits a last restart exponent that is large relative to the radius exponent. The fresh slope and the centered height then cost $O_{L_0}(\beta)$, and the gradient error gains every prescribed power.

\Import{(4.45) at power $m$}\label{imp:power} For every fixed $m\ge3$ the gradient bound in (4.45) holds with $\beta^m$ in place of $\beta^3$, after increasing $P_0$. \emph{Reason.} The proof uses the power only in its two oscillation contractions. The height difference in the fresh chart is contracted to small fixed oscillation on a retained length $\beta^{-2m_1}$, and $\log Y$ is then contracted on length $\beta^{-m_1}$ with retained length $\beta^{-2m}$. This requires $m_1>2m+10+3|\log\gamma'|/|\log\rho'|$ and $P_0>2m_1+6+3|\log\gamma|/|\log\rho|$, where $\gamma,\rho$ and $\gamma',\rho'$ are the shortening and oscillation factors of the two contractions in~\cite[Table 3]{PP1}.

\Import{Per-core error in Lemma 4.8}\label{imp:percore} Let the weights and their reciprocals be bounded by $e^{K/\beta^2}$, and let $A'/2>A_1+2K+1$. An event of tilted probability at most $e^{-A'/\beta^2}$ contributes at most $e^{-A_1/\beta^2}m_*$ to the weighted energy of one core, for cores at any position. \emph{Reason.} Step~1 of the proof of Lemma~4.8 uses Cauchy--Schwarz, the second moment of the energy and $m_*\ge e^{-K/\beta^2}$, none of which involves the position of the core.

\Import{The energy bound (5.4)}\label{imp:energy} Under~\eqref{eq:MF5} and $|\log c_{s,v}|\le C_*\beta^{-2}$, the bound (5.4) of Lemma~5.1 holds for every growth law satisfying~\eqref{eq:curvature}. \emph{Reason.} Its proof uses the cap, the tilted displacement and oscillation estimates of \cref{res:transfer}, the inequality $Q_1\ge\mu|d|^2/2$, and the coercive inequality
\begin{equation}
\frac\mu4 E\le |Z_s(X_s)|+|Z_t(0)|+(-M-\mu E/4)_+ ,
 \qquad E=\int_s^t|d|^2\,dv,\quad M=\int_s^t d\cdot dB ,
 \label{eq:coercive}
\end{equation}
from which a common drift cancels.

\Import{(5.7) on discarded cores}\label{imp:discard} The variance comparison for discarded cores in the proof of (5.7) applies with $-Z$ as the compared field and the shifted core parameters of \cref{sec:4.3} in (4.37). \emph{Reason.} The drift operator applied to $Z$ is $-Q_1$, and $Q_1\ge\mu|d|^2/2$ by~\eqref{eq:curvature}.

\Import{(4.93)--(4.94) for general multipliers}\label{imp:layer} The bounds (4.93)--(4.94) hold for every multiplier $\lambda$ strictly between the curvature bounds, with $b=\Lambda/\lambda$ and $\tau_0=\mu_0/\Lambda$ for any reduced positive curvature bound $\mu_0\le\mu$. In particular $W_l^bY_l^{1/\tau_0}\le P(u^b\phi^{1/\tau_0})$. \emph{Reason.} Their proofs use the two global curvature bounds, through the subsolution built from them.

\Import{The expansions behind (5.41)}\label{imp:density} The unit heat expansion and the endpoint current argument in the proof of (5.41) apply when $|F(p)-\lambda|p|^2/2|\le C(|p|^3+\beta^2|p|^2)$. They give $|q_t-p_t|\le C\beta^2p_{2t}$ for $0<t\le1$ in original coordinates, and $\|g_t\|_\infty\le Ct$ for $t>1$, where $g_t$ is the rescaled centered endpoint density of \cref{res:CR5}. \emph{Reason.} The weight and slope differences at fixed moments are $O(\beta^3)$ and the drift difference is $O(\beta^2)$. The terms of order at least eight keep their absolutely summable bound, and a translation leaves the supremum of a density unchanged.

\Import{Proposition 4.11(i) at exponents near one}\label{imp:cut} For small fixed $\delta>0$, the proof of Proposition~4.11(i) applies with $a=1+\delta$ and $q=\ell=1+2\delta$, so that $(q-a)/(q-1)=1/2$. On bad pairs the common cell envelope in the proof of (4.108) applies with these exponents, and also with $(a,q)=(1,1)$. \emph{Reason.} The exponents enter through $a-kq/m'>0$ and $a/k<1$, which permit Hölder's inequality as in Lemma~4.10, and through the power $a/(1-5q/8)<3$ of the envelope $M_z^*$.

\Import{Lemmas 5.6 and 5.8 for centered laws}\label{imp:centered} The three heat estimates of Lemma~5.6 hold for the conditional masses and currents of \cref{sec:9.2}, and Lemma~5.8 holds after subtraction of $m_r$ from every incoming point. \emph{Reason.} The conditional mass on $[s,s+3/4]$ follows by conditioning first through its own time, the current uses (3.39) at tilt $3\lambda$ with moment $\lceil\beta^{-2}\rceil$, and the proof of Lemma~5.8 uses the lag laws through the scaled first, second and sixth norms of their centered densities and the eighth moment of the displacement, here centered at $m_r$ and bounded through~\eqref{eq:MF9}--\eqref{eq:MF10}.

\Import{(7.3) in the frame of the observation}\label{imp:smooth} The local comparison (7.3) between a smooth bounded profile and the flat profile holds in the frame~\eqref{eq:MF20}, with every prescribed power of $\beta$. \emph{Reason.} Up to a fixed polynomial age the initial oscillation on polynomial balls is exponentially small by the two curvature comparisons, (3.13) and (4.103). At greater ages both profiles are compared with a common fresh start on the last polynomial interval, where \cref{imp:power} applies with~\eqref{eq:PF2}.

\Import{(3.7) uniformly over growth laws}\label{imp:uniform} The unit-cell bound (3.7) at order $\lceil\beta^{-2}\rceil$ holds uniformly over a family of growth laws with common curvature bounds, driven by one noise. \emph{Reason.} Its transport proof uses the common curvature bounds and the fixed noise, and its heat estimate uses $|F(p)|\le\Lambda|p|^2/2$.

\begin{table}[tbp]
\caption{Statements of~\cite{PP1} that rest on evenness of the law or on its balance condition $\tfrac12D^4F(0):\Sigma=\kappa_*I$, and their replacements.}
\label{tab:parity}
\centering\small
\renewcommand{\arraystretch}{1.14}
\begin{tabular*}{\linewidth}{@{\extracolsep{\fill}}p{.27\linewidth}p{.36\linewidth}p{.29\linewidth}@{}}
\toprule
Statement in~\cite{PP1} & Where the symmetry enters & Replacement here \\
\midrule
Lemma 3.5, Lemmas 3.7--3.9, Proposition 3.11, Corollary 3.12 & inversion symmetry of the diagrams with one odd vertex & \cref{res:PF2} and~\eqref{eq:PF2}, with the speed $v_*$\\
Lemma 4.6(ii), Lemma 4.7 & the averaged quartic Hessian is scalar, so scalar correctors suffice & \cref{res:CU1}, signed estimate~\eqref{eq:CU11}\\
Proposition 4.9, (4.72)--(4.73), (4.85)--(4.87) & signed response of Lemma 4.7, with the scalar balance & \cref{res:FP}(i) at fixed powers, \cref{res:AU2,res:AU7} near power one\\
Lemma 4.10(ii)--(iii), (4.95)--(4.96) & Proposition 4.9, and $D^2F-I=O(|p|^2)$ for an even law & \cref{res:FP}(ii)--(iii)\\
Proposition 4.12, Lemma 7.3 & displacement moments about the origin & centered bootstrap~\eqref{eq:MF9}--\eqref{eq:MF10}\\
Lemma 5.3, Proposition 5.4 & zero mean displacement and scalar shear & \eqref{eq:CV19},~\eqref{eq:CR1}\\
Proposition 5.5 & endpoint density even about the origin & \eqref{eq:CR5}, with a seminorm of degree three\\
\botrule
\end{tabular*}
\end{table}

\lead{Order of the constants.} \cref{tab:constants} gives the fixed constants in three blocks, in the order of choice. Each entry may depend on the growth law, the filter, $T_0$ and the entries above it. Two large coefficients occur. The constant $K$ fixes the auxiliary multiplier of \cref{sec:9}, and $K_{\rm d}$ fixes the powers of~\eqref{eq:AU2}. The leading constants $2$ and $10$ in~\eqref{eq:MF10} and the constant in~\eqref{eq:UM12} are independent of the caps.

\begin{table}[tbp]
\caption{Fixed constants in the order of choice. All smallness conditions on $\beta$ come last.}
\label{tab:constants}
\centering\small
\renewcommand{\arraystretch}{1.14}
\begin{tabular*}{\linewidth}{@{\extracolsep{\fill}}p{.24\linewidth}p{.44\linewidth}p{.24\linewidth}@{}}
\toprule
Constant & Role and dependence & Used in \\
\midrule
\multicolumn{3}{@{}l}{\emph{Multipliers}}\\
range of $\kappa'$ & target multipliers $\lambda'=1+\kappa'\beta^2$ & \cref{res:W1}\\
$K$, $\kappa=3K/2$ & $K>4(1+\|\mathsf B\|)$, with $\kappa$ above every target $\kappa'$ & \cref{sec:9}\\
$K_{\rm d}$ & $K_{\rm d}>4(|\kappa|+\|\mathsf B\|+1)$, chosen after $\kappa$ & \eqref{eq:AU2}, \cref{sec:6}\\
\midrule
\multicolumn{3}{@{}l}{\emph{Orders, exponents and lengths}}\\
$p_0$, $p_{\max}$, $M$ & $p_0\ge64$, $p_{\max}=p_0e^{50\pi K_{\rm d}}$, then the moment bound $M$ & \cref{sec:6}\\
$a_0$ & distance $\beta^{a_0}$ from the critical endpoint, $a_0<10^{-4}$ & \eqref{eq:CP3}, \cref{sec:11}\\
$\tau$ & loss exponent, $\tau=.002$ in \cref{sec:7} and $\tau<a_0/10$ in \cref{sec:11} & \eqref{eq:CT7}, \eqref{eq:CT12}\\
$m$, $P_0$ & gradient power $m\ge40$, then the exponent of the recent interval $d_0=\beta^{-P_0}$ & \cref{imp:power}, \cref{sec:4.3}\\
$P_*$ & delay exponent covering~\eqref{eq:CU11} & \cref{sec:5,sec:6,sec:7,sec:9}\\
$P_1<P_3$, $P_2<P_3$, $P_4$ & thresholds for~\eqref{eq:CR1},~\eqref{eq:CR2},~\eqref{eq:CR5} and the returns & \cref{sec:8,sec:9}\\
$D$, $D'$ & exponents of the shortest lag and of the restart age, both large & \eqref{eq:CP3}, \cref{sec:11}\\
$P_{\rm cp}$ & radius exponent of the coupling box, after the exponents $D,Q$ of \cref{res:PF2} & \cref{sec:2.8}\\
$\ell_0$ & $\log\ell_0=-1-4\pi(C_{\rm ret}+D_{\rm tun}+3)$, with~\eqref{eq:UM12} uniform in the weight parameter $A_0\ge1$ & \eqref{eq:UM12}\\
\midrule
\multicolumn{3}{@{}l}{\emph{Caps and smallness}}\\
$B_*$, $B_{**}$ & provisional bounds on $S_2$ and $S_3$, removed in \cref{sec:9.7} & \eqref{eq:MF5}, \eqref{eq:SMa}\\
$\beta$ & small, after all of the above & throughout\\
\botrule
\end{tabular*}
\end{table}

\section{The preliminary frame on polynomial intervals}\label{sec:2}

\subsection{What changes when the slope law is asymmetric}

For an even reaction the response to a coordinate function has no preferred direction. Here even a small mean drift accumulates over a long interval. We use the response itself as a coordinate, remove its mean speed and recover the estimates of~\cite[Proposition 3.11 and Corollary 3.12]{PP1} without parity. At this stage the speed depends on the horizon. \cref{sec:10} selects the frame for the critical interval.

Work in microscopic coordinates with $0<\beta<1/2$. Take flat initial height and
\begin{equation}
dH=(\Delta H/2+F(p))\,dt+\beta\,dW^\chi,\qquad p=\nabla H,\qquad b=DF(p).
 \label{eq:PF1}
\end{equation}

Here $W^\chi$ is white in time with spatial covariance $R$ satisfying~\eqref{eq:J1}. The proof uses only $\|R\|_1$ and the spatial smoothness bound in~\eqref{eq:J1}. Let $F$ be smooth, $F(0)=DF(0)=0$, with curvature bounds~\eqref{eq:curvature}. A constant in $F$ adds a deterministic rate and a linear term adds a deterministic translation. There is no restriction on the cubic coefficient.

Write $P_h$ for the heat semigroup of diffusivity $1/2$ at time $h$, $K_{s,t}$ for the evolution of $\Delta/2+b_t\cdot\nabla$ from $s$ to $t$, and
\begin{equation}
\Phi_t=K_{0,t}\mathrm{id},\qquad
 Z^a_t=\int_a^t K_{s,t}p_s\,ds .
\end{equation}

We call $\Phi$ the coordinate response and $Z^a$ the marked response with mark $a$. For a vector $v$ define the translated quantities by
\begin{equation}
\begin{aligned}
 \tilde H_t(x)&=H_t(x-vt), &\tilde p_t(x)&=p_t(x-vt),\\
 \tilde\Phi_t(x)&=\Phi_t(x-vt), &\tilde Z^a_t(x)&=Z^a_t(x-vt),\\
 \tilde K_{a,t}f(x)&=K_{a,t}[f(\cdot+va)](x-vt),&
 d\tilde W_t(x)&=dW_t(x-vt),\\
 \tilde X_t&=\int_0^t \nabla P_{t-s}\,d\tilde W_s^\chi, & \tilde W^\chi&=\chi*\tilde W.
 \end{aligned}
\end{equation}

At each time the translation is unitary on spatial $L^2$ and commutes with convolution by $\chi$. It preserves the joint law of the two noises. The drift for $\tilde K$ is $DF(\tilde p)-v$.

\result{Proposition}{Polynomial intervals}\label{res:PF2} Fix $D,Q>0$ and $1\le T\le\beta^{-D}$. There is a deterministic $v$ of size at most $C\beta L_0^C$ for which the following bounds hold on $[0,T]\times B_{\beta^{-Q}}$, outside a set of probability $O_j(\beta^j)$ for every $j$. Constants are independent of $\beta,T$ and the point. In the two-time bounds write $h=t-a$, $0\le a\le t\le T$.
\begin{equation}
\begin{aligned}
 |\tilde p|&\le C\beta L_0, &
 |\tilde p-\beta\tilde X|&\le C\beta^2 L_0^C,\\
 |\nabla\tilde p|+|\tilde H-\mathbb E[H]|+|\nabla\tilde\Phi-I|
   &\le C\beta L_0^C, &
 |\tilde\Phi_t-\tilde\Phi_a|&\le C\beta L_0^C\sqrt h,\\
 |\tilde K_{a,t}\mathrm{id}-x|+|\tilde Z^a_t|
   &\le C\beta L_0^C\sqrt h, &
 |\nabla\tilde K_{a,t}\mathrm{id}-I|+|\nabla\tilde Z^a_t|
   &\le C\beta L_0^C,\\
 \sqrt{1+h}\,|\tilde p_t-\tilde p^a_t|&\le C\beta L_0^C .
 \end{aligned}
 \label{eq:PF2}
\end{equation}

Here $p^a$ starts flat at $a$ with the same noise and $\tilde p^a_t(x)=p^a_t(x-vt)$. The last bound also holds in the original coordinates by enlarging the polynomial box to cover the deterministic translation. At deterministic arguments each estimate holds in every fixed probability norm with $C_q$ in place of $C$, and $\|p\|_q\le C_q\beta$. If $F$ is even we can take $v=0$.

One speed works for a fixed family of polynomial cylinders by taking a common larger horizon. On the plane $v=T^{-1}\mathbb E[\Phi_T(0)]$ is admissible.

The proof occupies the rest of this section. On a large torus, \cref{res:heatchart} derives heat-semigroup smoothing for $K$ from a deterministic smallness condition on the slope and the coordinate response. \cref{res:tworeal,res:isoper,res:closing} show by Gaussian isoperimetry that the condition holds with probability $1-O_j(\beta^j)$ for every $j$. \cref{res:restart,res:gaussterm} give the restart decay, the speed and the Gaussian leading term, and \cref{sec:2.8} couples the torus to the plane.

\subsection{Geometry and a priori bounds}\label{sec:2.2}

We first work on a torus of side $S=\beta^{-P_{\rm tor}}$ with $P_{\rm tor}>D+2$. We use Euclidean lifts for the diffusion and $\mathrm{id}$. All displacements are periodic. Assume that the stationary noise evaluation vectors $e_x$ in a real Hilbert space $\mathcal H$ have uniformly bounded derivatives through order eight and that the covariance kernel has uniformly bounded absolute integral over one period. For any $g\in\mathcal H$,
\begin{equation}
f_g(x)=\langle e_x,g\rangle,\qquad
 \|f_g\|_{C^1}+\|f_g\|_{L^2(dx)}\le C\|g\|_{\mathcal H}.
 \label{eq:PF3}
\end{equation}

Lebesgue measure is unnormalized. The $L^2$ bound holds because $g\mapsto f_g$ composed with its adjoint is convolution by the covariance. The same holds in the plane. \cref{sec:2.8} constructs an admissible periodic covariance and couples it to $R$.

We first record a priori bounds, valid before restriction to any event. On the plane and on the periodic lift the primitive $\zeta=\beta W^\chi$ has spatial $C^3$ and temporal $C^{1/4}$ norms on unit cells with moments polynomial in $1+T$, by spatial Sobolev embedding and Brownian increments through four spatial derivatives. Weight by $(1+|y-x|)^{-1/8}$ around any fixed $x$ and sum powers of order greater than sixteen over all lifted cells. This bounds the weighted supremum at every fixed moment order, uniformly in $S$. The same bound, doubled, covers the increments $\zeta_t-\zeta_a$ for all restarts.

Apply the pathwise construction of~\cite[Lemma 3.1]{PP1} in the form of \cref{imp:periodic}. For every flat restart, including time zero,
\begin{equation}
|H_t^a(y)|+|p_t^a(y)|\le Y_x(1+|y-x|)^{1/4},\qquad
 \|Y_x\|_q\le C_q(1+T)^C .
\end{equation}

The exponent $C$ is independent of $q$. These are simultaneous deterministic consequences of the primitive bound. The diffusion maximum estimate there gives polynomial moments for displacements and $Z^a$ on each unit cell. For gradients use~\cite[(3.4)]{PP1},
\begin{equation}
\sup_{[a,T]}|\nabla w(t,x)|
 \le C\big((1+\|b\|_\infty)\|w\|_\infty+\|f\|_\infty\big)
 \label{eq:PF4}
\end{equation}
for zero initial value and $(\partial_t-\Delta/2-b\cdot\nabla)w=f$ on $[a,T]\times B(x,1)$. Apply it also to $p_i-\partial_i\zeta$ with source $b\cdot\nabla\partial_i\zeta+\Delta\partial_i\zeta/2$. For $h<1$ the diffusion formula gives the same polynomial bounds after division of the increments in~\eqref{eq:PF2} by $\sqrt h$. For the coordinate increment use $K_{a,t}\Phi_a-\Phi_a$ and integrate the gradient along the displacement. Thus events of probability $O_j(\beta^j)$ for every $j$, called negligible below, can be discarded in every fixed moment.

\subsection{A heat estimate from the coordinate response}\label{sec:2.3}

Along the backward diffusion the coordinate response $\Phi$ is a martingale. If its gradient is close to the identity, the diffusion seen through $\Phi$ is close to Brownian motion, and $K$ smooths and disperses like the heat semigroup for every direction of the drift. The hypothesis is a deterministic condition on one realization. Work on an interval $[0,t_0]$, $t_0\le T$, on the torus where
\begin{equation}
\|p\|_\infty+\|\nabla\Phi-I\|_\infty+\|\nabla Z^0\|_\infty
 \le\delta,\qquad \delta=\sqrt\beta .
 \label{eq:PF5}
\end{equation}

The last term is reserved for the next section.

\result{Lemma}{Heat bounds in the coordinate chart}\label{res:heatchart} Let a realization on the torus satisfy~\eqref{eq:PF5} on $[0,t_0]$. Then on any subinterval of length $h=t-s>0$, for periodic $f$ and for $g\in\mathcal H$,
\begin{equation}
\begin{aligned}
 \|\nabla K_{s,t}f\|_\infty
   &\le C\min(h^{-1/2}\|f\|_\infty,\|\nabla f\|_\infty),\\
 \|K_{s,t} f_g\|_\infty
   &\le C(1+h)^{-1/2}\|g\|_{\mathcal H},&
 \|\nabla K_{s,t} f_g\|_\infty
   &\le C(1+h)^{-1}\|g\|_{\mathcal H}.
 \end{aligned}
 \label{eq:PF6}
\end{equation}

The Lipschitz version of the first estimate also holds on the lift for affine functions plus a periodic function. The constants do not depend on the realization.

\begin{proof}
Each $\Phi_r$ is a global diffeomorphism on the lift, since its displacement from identity has Lipschitz constant at most $\delta<1$. Along the backward diffusion from $x$ at time $t$, the process $\Phi_{t-u}(X_{t-u})$ is a martingale, by the equation for $\Phi$. Its noise coefficient is $\nabla\Phi_{t-u}$ evaluated at the diffusion, hence differs from identity in norm by $\delta$ at most. In particular a coupling with Brownian motion from $\Phi_t(x)$ has mean distance at most $C\delta\sqrt u$ at lag $u$. This holds for each fixed realization of the noise, with the auxiliary Brownian motion that drives the diffusion of $K$.

For the first estimate translate $s$ to zero and write $u_r=K_{s,s+r}f$, $U_r=u_r\circ\Phi_{s+r}^{-1}$. For $a=1/2$ take $\mathfrak n=\|f\|_\infty$, and for $a=0$ take $\mathfrak n=\|\nabla f\|_\infty$. Let $M=\sup_{0<r\le h}r^a\|\nabla u_r\|_\infty$, initially finite by smooth approximation. The coupling gives
\begin{equation}
\|U_r-P_l U_{r-l}\|_\infty
 \le C\delta\sqrt l\,M(r-l)^{-a},\qquad 0<l<r.
 \label{eq:PF7}
\end{equation}

For $a=0$ the same estimate holds at $l=r$. At ages $r\le4$, the original Duhamel formula and $\|b\|_\infty\le C\delta$ give $r^a\|\nabla u_r\|_\infty\le C(\mathfrak n+\delta M)$.

For $r>4$ put $w=r-1$. Compare successively $\nabla P_l U_{w-l}$ starting at $l=1$ and doubling up to $w/2$ for $a=1/2$ or $w$ for $a=0$, shortening the last step as necessary. For consecutive $l,l'$ the difference is $\nabla P_l$ applied to the residual in~\eqref{eq:PF7} of lag $l'-l$ at age $w-l$. It is bounded by $C\delta Mr^{-a}$ because $\sqrt{(l'-l)/l}\le1$. The final expression has bound $C\mathfrak nr^{-a}$ by the maximum principle and heat smoothing for the bounded input, and by the Lipschitz bound on $U_0$ in the other case. There are at most $CL_0$ steps. Applying~\eqref{eq:PF7} once more at lag one gives
\begin{equation}
|u_w(x)-u_w(y)|\le Cr^{-a}(\mathfrak n+\delta L_0 M)(1+|x-y|).
\end{equation}

On the last unit interval use the original gradient Duhamel formula. Integrating the last display against the absolute gradient of unit heat bounds the initial term. The drift term is at most $C\delta Mr^{-a}$. Hence $M\le C\mathfrak n+C\delta L_0 M$, and the last term is absorbed since $\delta L_0$ is small. Approximation gives the claimed first estimate.

The second estimate follows from~\eqref{eq:PF3} for $h\le1$. Let $h>1$. The martingale in the chart has covariance matrix between $a_-I$ and $a_+I$, where $a_\pm=(1\pm\delta)^2$. For any $z_0$ and $\rho>0$ the function
\begin{equation}
V(l,z)=
 \left(\frac{\rho^2}{\rho^2+l}\right)^{a_-/a_+}
 \exp\!\left(-\frac{|z-z_0|^2}{2a_+(\rho^2+l)}\right)
\end{equation}
satisfies $\partial_l V\ge A:D^2V/2$ for every matrix $a_-I\le A\le a_+I$. The trace term uses dimension two, and the quadratic term uses the upper bound on $A$. Itô's formula applied in decreasing $l$ bounds the probability of a lifted square of side $\rho$ centered at $z_0$ by $C V(h,\Phi_t(x))$. Take $\rho=(1+h)^{-1}$. Since $\delta\log(2+T)$ stays bounded, this probability is at most
\begin{equation}
C\rho^2 h^{-1}\exp(-c|\Phi_t(x)-z_0|^2/h).
\end{equation}

Tile the lift by such squares. On each square the absolute value of $f_g\circ\Phi_s^{-1}$ is at most its average absolute value plus $C\rho\|g\|_{\mathcal H}$ by~\eqref{eq:PF3}. The sum of the average terms is bounded by integration against $C h^{-1}\exp(-c'|\Phi_t(x)-z|^2/h)$. Its periodization has second norm at most $C h^{-1/2}$ since $h\le T<S^2$ (square and integrate the Gaussian series). The chart distorts volume by a bounded factor. Cauchy--Schwarz and~\eqref{eq:PF3} give the second estimate. Splitting the evolution at its midpoint proves the third estimate, using the Lipschitz bound for short times.
\end{proof}

\subsection{Gaussian shifts with two good endpoints}\label{sec:2.4}

The next lemma is the deterministic input for Gaussian concentration. On realizations satisfying~\eqref{eq:PF5}, the height, the marked response and the displacement are Lipschitz functions of the noise, with constant of order $\beta$ up to logarithms.

\result{Lemma}{Two good realizations}\label{res:tworeal} Let two realizations on $[0,t_0]$ both obey~\eqref{eq:PF5} and differ by a Cameron--Martin shift $g\in L^2([0,t_0],\mathcal H)$ in the driving white noise, of norm $d\le\beta^{-1/8}$. Write primes for shifted quantities, $w=H'-H$, and $E=\|\nabla w\|_{L^2_tL^\infty_x}$. Then $E\le C\beta L_0d$,
\begin{equation}
\|\nabla w\|_\infty\le C\beta d,\qquad \|w\|_\infty\le C\beta\sqrt{L_0}\,d.
\end{equation}
On each realization obeying~\eqref{eq:PF5}, for every $a\le t$ the left sides of the identities
\begin{equation}
Z^a_t=Z^0_t-K_{a,t} Z^0_a,\qquad
 K_{a,t}\mathrm{id}-x=\Phi_t-x-K_{a,t}(\Phi_a-\mathrm{id})
 \label{eq:PF9}
\end{equation}
have gradients bounded by $C\delta$. Moreover each of the two differences $V=(Z^a_t)'-Z^a_t$ and $V=K'_{a,t}\mathrm{id}-K_{a,t}\mathrm{id}$ satisfies
\begin{equation}
\|\nabla V\|_\infty\le C(\|\nabla w\|_\infty+\sqrt{L_0} E)\le C\beta L_0^2d,
 \qquad \|V_t\|_\infty\le C\sqrt{t-a}\,E .
 \label{eq:PF10}
\end{equation}
The proof uses the bounds at these two realizations only, and no interpolating path is required to satisfy~\eqref{eq:PF5}.

\begin{proof}
The equation for $w$ has drift $b$, zero initial condition and source $\beta f_{g_t}+O(|\nabla w|^2)$. Apply~\eqref{eq:PF6}. In the quadratic source, for lags below one use $\|\nabla w\|_\infty\le2\delta$, and for larger lags take the first power in time of the square. Young's convolution inequality gives
\begin{equation}
E\le C\beta L_0d+C\delta E+C\sqrt{L_0} E^2.
\end{equation}

Indeed the kernel $(1+h)^{-1}$ has first norm $O(L_0)$, and $h^{-1/2}$ has bounded first norm below one and second norm $O(\sqrt{L_0})$ above one. The inequality holds for every shorter horizon, so continuity from zero gives $E\le C\beta L_0d$. A pointwise estimate in time gives
\begin{equation}
\|\nabla w\|_\infty\le C\beta d+C\delta\|\nabla w\|_\infty+C E^2,\qquad
 \|w\|_\infty\le C\beta\sqrt{L_0}\,d+C E^2 .
 \label{eq:PF8}
\end{equation}

In particular the two bounds are $C\beta d$ and $C\beta\sqrt{L_0}\,d$ respectively.

For every $a\le t$ the identities~\eqref{eq:PF9} give gradient bounds $C\delta$ on the two left sides using~\eqref{eq:PF6}. Subtracting the equations for the two noise histories, the resulting sources are $(b'-b)\cdot\nabla K'_{a,t}\mathrm{id}$ and $p'-p+(b'-b)\cdot\nabla (Z^a_t)'$. Each is bounded by $C|\nabla w|$. For either difference $V$ this yields~\eqref{eq:PF10}.
\end{proof}

\subsection{Closing the event}

Denote~\eqref{eq:PF5} by $\mathcal E_{t_0}$. A Lipschitz bound that is available only on an event still gives concentration, provided the event has probability at least one half. \cref{res:isoper} states this, and \cref{res:closing} runs a continuity argument in the horizon. As long as $\mathcal E_t$ has probability at least one half, concentration improves the threshold $\delta$ to $\delta/4$, so no mass can be lost as $t$ increases.

\result{Lemma}{Concentration on a good event}\label{res:isoper} Suppose $\mathbb P[\mathcal E]\ge1/2$ and $G$ is a scalar with second moment at most $C\beta^{-C}$ such that on $\mathcal E$, pairs at Cameron--Martin distance $d\le d_*=\beta^{-1/8}$ have difference at most $Ad$. Let $m$ be a median of $G$ under $\mathbb P[\cdot\mid\mathcal E]$. Then for $r\le d_*$,
\begin{equation}
\mathbb P\big[\mathcal E\cap\{|G-m|>Ar\}\big]\le C e^{-cr^2},
 \label{eq:PF11}
\end{equation}
and $m$ differs from the conditional mean of $G$ by at most $CA+O_j(\beta^j)$ for every $j$.

\begin{proof}
Each of the two median half-sets in $\mathcal E$ has Gaussian probability at least $1/4$. Their Cameron--Martin enlargements by radius $r\le d_*$ have complements of probability at most $C e^{-cr^2}$ by the Gaussian isoperimetric inequality~\cite{SudTsi,Borell}. This gives~\eqref{eq:PF11}. One may realize the Gaussian measure on the separable space of continuous primitives with continuous spatial derivatives through order three, using the image Cameron--Martin norm. A shift in this space is integration in time of $f_{g_t}$ with norm given by the minimum driving norm. Inner compact approximation of the median half-sets suffices. Integrating~\eqref{eq:PF11} up to $d_*$ and using Cauchy--Schwarz beyond it shows that $m$ differs from the conditional mean by at most $CA+O_j(\beta^j)$ for every $j$.
\end{proof}

\result{Lemma}{Closing the event}\label{res:closing} For a horizon $t\le T$ put
\begin{equation}
B_t=\|p\|_{\infty,[0,t]}+\|\nabla\Phi-I\|_{\infty,[0,t]}+
       \|\nabla Z^0\|_{\infty,[0,t]} ,
\end{equation}
so that $\mathcal E_t=\{B_t\le\delta\}$. Then $\mathbb P[B_T\le\delta/4]=1-O_j(\beta^j)$ for every $j$. Write $d(t)=\mathbb E[\Phi_t(x)-x]$, which is independent of $x$. Outside a set of probability $O_j(\beta^j)$ the following hold simultaneously for $0\le a\le t\le T$ and all points of the torus. First, $\|p\|_\infty+\|b\|_\infty\le C\beta L_0$. Second,
\begin{equation}
\begin{aligned}
 |H_t-\mathbb E[H_t]|&\le C\beta L_0^C,\qquad
 |\Phi_t-x-d(t)|\le C\beta L_0^C\sqrt t,\qquad
 |Z^a_t|\le C\beta L_0^C\sqrt{t-a}.
 \end{aligned}
 \label{eq:PF12}
\end{equation}
Third, the gradients of $\Phi_t-x$, $Z^a_t$ and $K_{a,t}\mathrm{id}-x$ are at most $C\beta L_0^C$. The mean of $Z^a_t$ is zero even for asymmetric $F$.

\begin{proof}
Suppose first $\mathbb P[\mathcal E_{t_0}]\ge1/2$. Spatial translation preserves this event. The conditional expectations of $p$, $\nabla\Phi-I$ and $\nabla Z^0$ vanish, since they are expectations of gradients of periodic fields and are spatially constant. By~\eqref{eq:PF8},~\eqref{eq:PF10} and~\eqref{eq:PF11} with $r=L_0$ these quantities have size at most $C\beta L_0$, $C\beta L_0^3$, $C\beta L_0^3$ respectively at any fixed point on the event, off a set of probability smaller than every power of $\beta$.

Here and below simultaneous bounds follow from bounds at the points of a polynomial mesh. A heat convolution with space-time bounded source $f$ has gradient with polynomial Hölder norm of space exponent $1/2$ and time exponent $1/4$, bounded by $C(1+T)^2\|f\|_\infty$. For the spatial increment integrate the minimum of $C l^{-1/2}$ and $C|\Delta x|l^{-1}$ in the lag $l$. For the time increment integrate the minimum of $C l^{-1/2}$ and $C|\Delta t|l^{-3/2}$ and include the new segment of length $|\Delta t|$. Values have the corresponding estimates by the same heat formula. Apply this to the equations for $H-\zeta$, $\Phi-\mathrm{id}$ and $Z^0$ using the bounds in $\mathcal E_{t_0}$ and the primitive estimate in \cref{sec:2.2}. The Hölder constants are bounded by a fixed power of $\beta^{-1}$ except on a set of probability $O_j(\beta^j)$ for every $j$, by the a priori bounds of every order with polynomial exponent independent of the order. A mesh of sufficiently small polynomial spacing therefore suffices. The same reasoning gives the simultaneous estimates below for these fields. For varying $a$, the compositions defining $Z^a$ and $K_{a,t}\mathrm{id}-x$ give a change in value bounded by $C\delta|\Delta a|$ directly from the integrals of $p$ and $b$. The estimates in time and space for their values follow from~\eqref{eq:PF9} and the bounded-source equations. Their gradient bounds follow from~\eqref{eq:PF9}.

Thus whenever $\mathbb P[\mathcal E_{t_0}]\ge1/2$, all three suprema in~\eqref{eq:PF5} have sum at most $\delta/2$ with probability at least $\mathbb P[\mathcal E_{t_0}]-O_j(\beta^j)$. The random variable $B_t$ is increasing and continuous in the horizon $t$. The preceding argument applies with every threshold $\delta'\in[\delta/2,\delta]$ and gives $B_t\le\delta/4$ on its event off negligible exceptions. To exclude a gradual loss of mass through a thin boundary layer, use the deterministic two-realization estimates once more. If $B_t\le\delta/4$ and a second realization is at Cameron--Martin distance $\le d_*$, at its first potential hitting time of $\delta$ before $t$ both satisfy~\eqref{eq:PF5}. Equations~\eqref{eq:PF8} and~\eqref{eq:PF10} then force their $B$ values to differ by at most $C\beta L_0^2d_*<\delta/4$, a contradiction. Hence the $d_*$ enlargement of $\{B_t\le\delta/4\}$ lies in $\mathcal E_t$. If $\mathbb P[\mathcal E_t]\ge1/2$, the smaller set has probability at least $1/3$ for small $\beta$. Isoperimetry gives $\mathbb P[\mathcal E_t]\ge1-Ce^{-c d_*^2}$, and the tightened event $\{B_t\le\delta/4\}$ has probability $1-O_j(\beta^j)$. This property holds at zero, is left closed by continuity of $B_t$, and extends to the right because the tightened bound holds with probability greater than $1/2$. It therefore holds through $T$.

Consequently we may use unconditional means in~\eqref{eq:PF11}, the change being negligible by \cref{sec:2.2}. For $H_t$ and $\Phi_t-x$ the means are independent of $x$ by translation. Write $d(t)=\mathbb E[\Phi_t(x)-x]$. For $Z^a_t$ the mean is zero even for asymmetric $F$. Indeed add a transport term $\lambda\mathbf 1_{s\ge a}\partial_iH_s$ to~\eqref{eq:PF1}. Translation of the noise by a deterministic path, with no change to its law, gives the same expected height at every point. Differentiating at $\lambda=0$ gives $Z^a_{t,i}$. For justification on the torus subtract the equations and divide by $\lambda$, using the averaged gradient drift with source $\mathbf 1_{s\ge a}p_{s,i}$ after including $\lambda e_i$ in the drift. The quotient is bounded by $T\|p\|_\infty$, and the gradient of the unscaled difference tends to zero by~\eqref{eq:PF4} and the pathwise a priori bounds uniform on $|\lambda|\le1$. Thus Duhamel's formula gives convergence to the stated derivative and dominated convergence applies.

Applying~\eqref{eq:PF8},~\eqref{eq:PF10} and~\eqref{eq:PF11} once more yields~\eqref{eq:PF12}. For lags below one use $\|p\|_\infty+\|b\|_\infty\le C\beta L_0$ on the high probability event, the analogous expectation bound, and the integral formulas. For lags at least one the simultaneous estimates follow by the mesh just described. Equation~\eqref{eq:PF9} gives the desired improved gradient estimates for both marked terms.
\end{proof}

\subsection{Restart and velocity}\label{sec:2.6}

A restart from a flat height is forgotten at rate $h^{-1/2}$ in the slope. The mean displacement $d$ is additive in time up to a diffusive error, so a single speed $v=d(T)/T$ centers the displacement on every subinterval of $[0,T]$. The tightened event is $\{B_T\le\delta/4\}$ intersected with the event on which the conclusions of \cref{res:closing} hold.

\result{Lemma}{Restart and velocity}\label{res:restart} On the tightened event, outside a further set of probability $O_j(\beta^j)$, the following hold on the torus for all $0\le a\le t\le T$ with $h=t-a$. Let $H^a$ start flat at $a$ with the same later noise and $p^a=\nabla H^a$. Then $\sqrt{1+h}\,\|p_t-p^a_t\|_\infty\le C\beta L_0^C$ and
\begin{equation}
|K_{a,t}\mathrm{id}-x-d(h)|\le C\beta L_0^C\sqrt h.
 \label{eq:PF13}
\end{equation}
The mean displacement satisfies $|d(h)|\le C\beta L_0h$ and $|d(t)-d(a)-d(t-a)|\le C\beta L_0^C\sqrt t$. With $v=d(T)/T$ one has $|d(t)-vt|\le C\beta L_0^C\sqrt t$ for $0<t\le T$, and the translated quantities satisfy
\begin{equation}
|\tilde K_{a,t}\mathrm{id}-x|+|\tilde\Phi_t-\tilde\Phi_a|\le C\beta L_0^C\sqrt h .
\end{equation}
If $F$ is even then $d=0$.

\begin{proof}
On the tightened event fix any $a$. Put $w=H-H^a-\mathbb E[H_a]$. Its value and gradient at $a$ have size at most $C\beta L_0^C$. Under the drift $b$ its source is bounded by $C|\nabla w|^2$. If $\mathfrak n=\sup_{r\in[a,t]}\sqrt{1+r-a}\,\|\nabla w_r\|_\infty$, then~\eqref{eq:PF6} gives
\begin{equation}
\mathfrak n\le C\beta L_0^C+CL_0\mathfrak n^2.
\end{equation}

For the initial term use the Lipschitz and the bounded versions of~\eqref{eq:PF6}. For the integral split at the midpoint to bound $\int_0^h (h-u)^{-1/2}(1+u)^{-1}du\le CL_0/\sqrt{1+h}$. By continuity in $t$, $\mathfrak n\le C\beta L_0^C$, proving the restart estimate for all $a$ on this one event.

Let $\Phi^{(a)}_t$ be the coordinate response from $a$ for the restarted equation. The difference $\Phi^{(a)}_t-K_{a,t}\mathrm{id}$ has zero initial data and source $(DF(p^a)-b)\cdot\nabla\Phi^{(a)}$ with drift $b$. Since $\int_0^h(h-u)^{-1/2}(1+u)^{-1/2}du\le\pi$,~\eqref{eq:PF6} and~\eqref{eq:PF9} give a bound $C\beta L_0^C(1+\sup|\nabla(\Phi^{(a)}-K_{a,\cdot}\mathrm{id})|)$ for the gradient of this difference. Absorb and then integrate the source in value. We obtain
\begin{equation}
|\Phi^{(a)}_t-K_{a,t}\mathrm{id}|\le C\beta L_0^C\sqrt h .
\end{equation}

At fixed $a,t$ the law of the fresh response is that of $\Phi_h$. Thus~\eqref{eq:PF12} gives~\eqref{eq:PF13}. For a simultaneous statement use the polynomial mesh for $h\ge1$ and the drift bound otherwise. The mean $d$ is Lipschitz with polynomial bound by taking expectations in the equation for $\Phi_r-x$, whose Laplacian has zero spatial integral. Moreover $|d(h)|\le C\beta L_0 h$ by the integral formula for displacement and the simultaneous drift bound in expectation.

The composition $\Phi_t=K_{a,t}\Phi_a$ implies
\begin{equation}
|d(t)-d(a)-d(t-a)|\le C\beta L_0^C\sqrt t.
\end{equation}

This inequality is deterministic, so it suffices that the estimates used at a fixed $(a,t)$ hold together with positive probability. Put $v=d(T)/T$, $e(t)=d(t)-vt$, $A=\sup_{0<t\le T}|e(t)|/\sqrt t$. For $t\le T/2$ doubling gives $|e(t)|/\sqrt t\le A/\sqrt2+C\beta L_0^C$. For $t>T/2$ use $|e(t)|\le |e(T-t)|+C\beta L_0^C\sqrt T$ and the preceding bound. Taking the supremum gives $A\le C\beta L_0^C$. Inserting this in~\eqref{eq:PF13} proves the translated displacement estimate. When $F$ is even, reflection of the spatial variable preserves both the equation and the law of the driving noise because the scalar real covariance is even. Therefore $d(t)=0$ in this case.

For temporal increments, two independent backward diffusions in the same realization starting at the same point at $t$ have expected distance at most $C\sqrt h$ at $a$, by the chart martingales of \cref{sec:2.3} and the Lipschitz inverse of $\Phi_a$. This holds also after the deterministic translation. The translated displacement mean is bounded by $C\beta L_0^C\sqrt h$ by~\eqref{eq:PF13} and the choice of $v$. Jensen's inequality against the second copy gives $\tilde K_{a,t}|\cdot-x|(x)\le C\sqrt h$. Apply $\tilde K_{a,t}$ to $\tilde\Phi_a-\mathrm{id}$, which is $C\beta L_0^C$ Lipschitz, and use $\tilde\Phi_t=\tilde K_{a,t}\tilde\Phi_a$ to obtain the increment in~\eqref{eq:PF2}.
\end{proof}

\subsection{The linear Gaussian term}\label{sec:2.7}

The slope is the Gaussian heat gradient $\beta\tilde X$ up to an error one power of $\beta$ smaller. The error is the heat gradient of the quadratically small reaction, and it concentrates for the same reason as the fields of \cref{res:closing}.

\result{Lemma}{The linear Gaussian term}\label{res:gaussterm} On the torus take $v=d(T)/T$. Outside a set of probability $O_j(\beta^j)$, on $[0,T]$,
\begin{equation}
|\tilde p-\beta\tilde X|\le C\beta^2L_0^C,\qquad
|\tilde X|+|\nabla\tilde X|\le CL_0,\qquad
|\nabla\tilde p|\le C\beta L_0^C .
\end{equation}
Consequently all bounds of~\eqref{eq:PF2} hold on the torus with this $v$. They also hold at deterministic arguments in every fixed probability norm, where in addition $\|p\|_q\le C_q\beta$.

\begin{proof}
After translation,
\begin{equation}
\tilde p-\beta\tilde X
    =\nabla\mathcal P\!\left(F(\tilde p)-v\cdot\tilde p\right),
\end{equation}
where $\mathcal P$ is causal convolution by the heat kernel. Use the tightened event, including $\|p\|_\infty\le C\beta L_0$ on the torus. We take the event translation invariant. For two realizations as in \cref{res:tworeal} the source difference is at most $C\beta L_0^C|\nabla\tilde w|$. Splitting the gradient kernel at lag one as in~\eqref{eq:PF10} bounds the pointwise difference by
\begin{equation}
C\beta L_0^C(\|\nabla w\|_\infty+\sqrt{L_0} E)\le C\beta^2 L_0^C d.
\end{equation}

Conditional means of the gradient vanish. Equation~\eqref{eq:PF11} and the same mesh prove the second estimate in~\eqref{eq:PF2}.

The Gaussian heat gradient $\tilde X$ and its first spatial derivative have uniformly bounded pointwise variance. Each component is a sum over periodic Fourier modes with nonnegative weights from the spectral measure. Its time integral contains the factor $\int_0^t|k|^2e^{-u|k|^2}du\le1$. One further derivative is bounded using the derivative evaluation norms. The primitive bounds of \cref{sec:2.2} give polynomial Hölder norms, hence the two suprema are at most $CL_0$ off negligible events by Gaussian tails on a mesh. For $\nabla\tilde p_i$ apply~\eqref{eq:PF4} to $\tilde p_i-\beta\tilde X_i$ with drift $\tilde b-v$, $\tilde b=DF(\tilde p)$, and source $\beta(\tilde b-v)\cdot\nabla\tilde X_i$. The remaining bounds in~\eqref{eq:PF2} are contained in \cref{res:closing,res:restart}. This completes~\eqref{eq:PF2} on the torus. The a priori moments from \cref{sec:2.2} let us pass to fixed probability norms by Hölder, and the Gaussian first term gives $\|p\|_q\le C_q\beta$.
\end{proof}

\subsection{Coupling the torus to the plane}\label{sec:2.8}

It remains to construct a periodic covariance satisfying the assumptions of \cref{sec:2.2} and to transfer the torus bounds to the plane. Both fields are driven by one noise. On a ball of polynomial radius they differ by an arbitrary power of $\beta$, and a diffusion started well inside the ball reaches its boundary only with negligible probability.

\begin{proof}[Proof of \cref{res:PF2}]
Take $f\in C_c^\infty(B_{1/20})$ real with $\|f\|_2=1$, $c(z)=\int f(u)f(u+z)\,du$, and periodize $R(x)c(x/S)$. Its Fourier coefficients sample a nonnegative transform. Its absolute integral per period is bounded by $\|R\|_1$ and the derivatives of the evaluation vectors through order eight are bounded by~\eqref{eq:J1} at the origin.

On $B_{4\varrho}$, $\varrho=\beta^{-P_{\rm cp}}$, $8\varrho<S/2$, realize the plane and torus by the vectors $e_x\otimes f$ and $e_x\otimes f(\cdot+x/S)$, respectively, with $\langle e_x,e_y\rangle=R(x-y)$. These have the required Gram matrices. Extend the torus isometry by adding orthogonal coordinates and drive both fields by the same isonormal noise. Derivatives through order four differ by $O((1+\varrho)/S)$ in Hilbert norm.

On each unit cell \cref{sec:2.2} bounds the fields, displacements, marked responses and their first spatial derivatives, uniformly in starting time. Taking arbitrarily high moments in a polynomial union bounds them on $B_{4\varrho}$ by $\beta^{-C_0}$ off negligible events, with $C_0$ depending only on $D$. Choose $P_{\rm cp}>D+C_0+Q+5$, then the required comparison accuracy $\beta^A$, then $P_{\rm tor}$ large enough that the primitive difference is at most $\beta^A$ in spatial $C^3$ there off negligible events. This last assertion follows by the same unit-cell argument using the derivative differences, also for the noises translated at each time on the inner ball.

After primitive subtraction the height difference has averaged drift $O(\beta^{-C_0})$ and source $O(\beta^{A-C_0})$. Stop upon exit from $B_{4\varrho}$ starting in $B_{3\varrho}$. Over duration $h\le T$ the exit probability is at most $Ce^{-c\varrho^2/h}$ by the Brownian maximum bound. Thus the height error is at most $C(1+T)\beta^{A-C_0}$ plus a negligible term, and~\eqref{eq:PF4} bounds its gradient with one more polynomial factor on the ball shrunk by one unit. This holds for all flat restarts, with $A$ chosen to absorb $\sqrt{1+T}$. The same comparisons give the bound, valid in either geometry for $C\ge\Lambda$,
\begin{equation}
e^{\pm C(H_t^a-H_t)}\le K_{a,t}e^{\mp C H_a}.
 \label{eq:PF14}
\end{equation}

Indeed Taylor's inequality and the exponential chain rule give this by stopping, with the growth bound of \cref{sec:2.2} absorbed by Gaussian exit tails.

Repeat the stopping and gradient estimates on $B_{2\varrho}$ for displacements and $Z^a$, whose difference sources are bounded by $C|p-p'|(1+|\nabla K'_{a,t}\mathrm{id}|+|\nabla (Z^a_t)'|)$, with primes denoting the other geometry. At short lags the value errors gain $h$ by integration. To obtain the temporal increment in~\eqref{eq:PF2}, repeat \cref{sec:2.6} with the two chart martingales stopped on exiting $B_{2\varrho}$. Their increments have second moments $O(h)$, the inverse Lipschitz bound holds on nonexit by the segment formula, and exit contributions are negligible even after division by $\sqrt h$, by Cauchy--Schwarz, \cref{sec:2.2} and the exit bound.

Zero drift gives the same comparison for the free field, and~\eqref{eq:PF4} gives the slope gradient as in \cref{sec:2.7}. The a priori moments transfer expectations to arbitrary polynomial accuracy. Changing to the plane speed thus perturbs the translated displacement over lag $h$ by at most $h$ times this error. The translated Gaussian evaluation vectors and their derivatives through order four change by at most $CT$ times the speed error, so the primitive argument still applies. This proves~\eqref{eq:PF2}. For even $F$ the mean displacement vanishes in either geometry by the reflection argument of \cref{res:restart}, so $v=0$.
\end{proof}

The speed is one power of $\beta$ smaller than the bound of \cref{res:PF2}.

\result{Lemma}{Size of the speed}\label{res:speed} The speed of \cref{res:PF2} satisfies $|v|\le C\beta^2L_0^C$.

\begin{proof}
On the torus, spatial integration gives $d'(t)=\mathbb E[(\nabla\Phi_t)b_t]$. Use $\mathbb E[p_t]=0$, $|b_t-D^2F(0)p_t|\le C|p_t|^2$ and Cauchy--Schwarz with~\eqref{eq:PF2}, then transfer $d(T)/T$ to the plane.
\end{proof}

\result{Corollary}{Polynomial moments}\label{res:polymoments} For bounded $\lambda$ let $M_t=\mathbb E[e^{\lambda H_t(0)}]$, $U_t=e^{\lambda H_t}/M_t$. If $\sup_{t\le T}\|U_t(0)\|_2\le C\beta^{-C}$, then on the same kind of event
\begin{equation}
|\lambda\tilde H_t(x)-\log M_t|\le C\beta L_0^C .
\end{equation}

\begin{proof}
Cauchy--Schwarz discards a negligible contribution to $\mathbb E[U_t(0)]$ uniformly at every deterministic time. On the remaining event $U_t(0)$ is at most $\exp(\lambda\mathbb E[H_t(0)]-\log M_t+C\beta L_0^C)$. The unit mean and Jensen give the deterministic centering bound uniformly in $t$. The conclusion follows by~\eqref{eq:PF2}.
\end{proof}

\section{Translation, resampling and the likelihood at a cut}\label{sec:3}

Normalize $F(0)=DF(0)=0$ and use $D^2F(0)=I$ from now on. To express~\eqref{eq:velocity} in terms of the endpoint law, write
\begin{equation}
U_t=e^{H_t}/\mathbb E[e^{H_t(0)}],\qquad
 q_t(dy)=\mathbb E[U_t(0)K_{0,t}(0,dy)],\quad
 m_t=\int y q_t(dy),\qquad v_\varepsilon=m_{N_0}/N_0 .
 \label{eq:MF2}
\end{equation}

The \emph{selected path} is the backward path from $(t,0)$ under the tilted law $Q_t$ defined below, and $X_v$ is its position at physical time $v$. With space and time arguments $X$ denotes the Gaussian slope of a specified restart.

Temporarily use $\lambda=1+\kappa\beta^2$ with $\kappa$ fixed. In auxiliary estimates for flat and bounded smooth data we may use the looser curvature bounds $\mu/8$ and $8\Lambda$, denoted locally by the same symbols. This places all multipliers strictly between the curvature bounds for small $\beta$, even if the original upper bound is one. It also leaves $a-q\mu/\lambda>0$ for the powers close to one used in~\eqref{eq:UM3}. We retain the original constants in~\eqref{eq:J2}, in the measurable-data argument and in the exterior example. In the definitions of $U_t,q_t,m_t$ use $e^{\lambda H_t}$ until returning to $\lambda=1$. Let $M_t=\mathbb E[e^{\lambda H_t(0)}]$, $Q_t$ be the joint law of the noise with weight $U_t(0)$ and the backward path starting at $(t,0)$, $p=\nabla H$, $b=DF(p)$. Provisionally assume
\begin{equation}
S_2(n)\le B_*/\beta,\qquad
 S_j(n)=\sup_{t\le n}\|U_t(0)\|_j,\qquad n\le N.
 \label{eq:MF5}
\end{equation}

All constants subscripted by $*$ may depend on this cap. Throughout $T_*=\mathsf B-\kappa I$ is a matrix with $\mathsf B=\frac12 D^4 F(0):\Sigma$. It may have a nonzero trace.

Fix $D$ and let $v_*$ be the speed of \cref{res:PF2} at horizon $\beta^{-D}$. By \cref{res:speed}, $|v_*|\le C\beta^2L_0^C$. Let $\mathcal S_a f(y)=f(y-av_*)$ and let $\mathcal S$ act by $\mathcal S_a$ at noise time $a$, so that the translated kernels are $\widetilde K_{a,t}=\mathcal S_t K_{a,t}\mathcal S_a^{-1}$.

\result{Proposition}{Part~I in the moving frame}\label{res:transfer} Let $F$ satisfy~\eqref{eq:curvature} with $F(0)=DF(0)=0$ and $D^2F(0)=I$. No parity is assumed. After translation of every field, kernel and noise increment by $\mathcal S$, the following hold with constants depending on $D$.

\noindent(a) The plane and slope bounds~\cite[(3.1)--(3.13)]{PP1} hold as stated.

\noindent(b) The selected-point estimates~\cite[(3.39)--(3.59)]{PP1} hold. In particular $\|p_s(X_s)\|_{k,Q_t}\le C_k\beta$ and, in original coordinates, $\|X_a-X_t\|_{k,Q_t}\le C_k(\sqrt{t-a}+\beta(t-a))$. Neither bound uses~\eqref{eq:MF5}.

\noindent(c) The cylinder estimates~\cite[(4.4)--(4.38)]{PP1} hold up to time $n$ under~\eqref{eq:MF5}, with the heat kernels of~\cite[(4.37)]{PP1} centered in the moving coordinates.

\noindent(d) The delayed resampling estimate~\cite[(4.41)]{PP1} and \cref{imp:power} hold for restarts in the moving coordinates.

\begin{proof}
We check three points.

\emph{The translation and the redraw.} The map $\mathcal S$ is unitary on the noise and commutes with restriction to a deterministic time interval $I$. The white noise derivative of the translated height with respect to the translated noise is therefore $\mathcal S D_I H_s(y-sv_*)$ at $y$. A redraw on $I$ commutes with $\mathcal S$ as well. Indeed, for a bounded test $A$ on the noise, $\mathbb E_I[A\circ\mathcal S]=(\mathbb E_I[A])\circ\mathcal S$ by independence on complementary time intervals. Hence the derivative norm in~\cite[(3.46)]{PP1} and the joint density comparison are unchanged when the reference endpoint measure is translated with the path. The translated root densities have the same $L^k$ difference by change of variables in noise and endpoint together. The selected position is evaluated afterwards. This step requires a deterministic translation, since a translation chosen from the redrawn increments fails to commute with the redraw.

\emph{The fresh estimates.} Every use of~\cite[(3.31)--(3.33), (3.37)]{PP1} is replaced by~\eqref{eq:PF2} and the bounds on $Z^a$ in \cref{sec:2}, which are independent of the parity argument of~\cite[Lemma 3.8]{PP1}. A restart at $a$ with mark beginning at $c\ge a$ uses~\eqref{eq:PF2} at age $t-a$ with mark $c-a$. The average of $Kp$ in the extension step~\cite[(3.55)]{PP1} uses the marked response $Z^a$ with its $\sqrt l$ bound.

\emph{The drift.} In the moving frame the drift is $DF(p)-v_*$. The constant cancels in every drift difference, in every Taylor remainder, and in the supporting-plane comparison for $\Lambda |p|^2/2-F(p)$.

Part (a) uses curvature, stationarity and deterministic derivative bounds, all invariant under $\mathcal S$. Part (b) follows from the three points. For (c), apply~\eqref{eq:PF2} in this frame to obtain~\cite[(4.5)]{PP1} up to time $n$, the only range using the normalization bound. Translation preserves the forcing norm~\cite[(4.4)]{PP1}, the single-slice oscillation in~\cite[(4.21)]{PP1} and the two curvature comparisons for~\cite[(4.22)]{PP1}. For (d), restart in the moving coordinates and translate the noise at each increment. The proofs of~\cite[(4.41)]{PP1} and of \cref{imp:power} then use (b), (c) and the first point.
\end{proof}

\lead{Consistency of frames.} Let $v_{T_1}$ and $v_{T_2}$ be the speeds of \cref{res:PF2} at two horizons $T_1\le T_2\le\beta^{-D}$. On $[0,T_1]$ the displacement bound in~\eqref{eq:PF2} holds in both frames, and at lag $T_1$ the two centerings differ by $(v_{T_1}-v_{T_2})T_1$. Hence
\begin{equation}
|v_{T_1}-v_{T_2}|\le C\beta L_0^C\,T_1^{-1/2}.
 \label{eq:frames}
\end{equation}
Over a restart length $l\le T_1$ the two frames differ by at most $C\beta L_0^C\sqrt l$, the accuracy of~\eqref{eq:PF2}. The restart induction of~\cite[(3.55)--(3.56)]{PP1} therefore runs in the one frame $v_*$ at every polynomial length, including lengths for which $|v_*|l$ exceeds $\sqrt l$.

\subsection{Precision of a redraw at a selected point}

A redraw replaces the noise on a recent interval by an independent copy under the unweighted law, called ordinary noise, while keeping the selected point. The selected and the redrawn laws are close in a root-density norm of every order, and the loss is only logarithmic in the length of the interval. This is how fresh fields are estimated under the tilted law.

\result{Lemma}{Precision of a redraw}\label{res:redraw} Consider the interval of polynomial length $l$ ending at the selected time $s$, with $l$ replaced by $l\wedge s$ if $l>s$. Use ordinary noise on this interval, keeping $X_s$ and the noise outside the interval. Let $D$ and $\widetilde D$ denote the two joint densities as in~\cite[(3.46)]{PP1}, and use $\mathbb Q,\widetilde{\mathbb Q}$ for their probability laws. At a deterministic endpoint use a point mass for the spatial reference. Then for each fixed $k\ge2$,
\begin{equation}
\|D^{1/k}-\widetilde D^{1/k}\|_k
 \le C_k\beta\sqrt{\log(2+l)}.
\end{equation}
The total variation distance of $\mathbb Q$ and $\widetilde{\mathbb Q}$ is $O(\beta\sqrt{\log(2+l)})$. At general fixed $k$,
\begin{equation}
\mathbb Q[D>2\widetilde D]
 \le (1-2^{-1/k})^{-k}\|D^{1/k}-\widetilde D^{1/k}\|_k^k ,
\end{equation}
and likewise in the opposite direction under the other measure. If $G$ has bounded second moments under both laws then
\begin{equation}
|\mathbb E_{\mathbb Q}[G]-\mathbb E_{\widetilde{\mathbb Q}}[G]|
 \le \sqrt{2\mathbb E_{\mathbb Q}[|G|^2]+2\mathbb E_{\widetilde{\mathbb Q}}[|G|^2]}\,
       \|D^{1/2}-\widetilde D^{1/2}\|_2 .
\end{equation}

\begin{proof}
Choose the index $i$ in~\cite[(3.56)]{PP1} so that the smoothing length $l_i$ exceeds $l$. The induction on $i$ starts at $l_0=\beta^{-1/3}$ and runs in the frame $v_*$ by \cref{res:transfer} and~\eqref{eq:frames}. Each step~\cite[(3.55)]{PP1} requires only the preceding smoothing scale. By Minkowski in order $k/2$ the square of the right side of~\cite[(3.46)]{PP1} is then at most $C_k\beta^2\int_0^l(1+v)^{-1}\,dv$. Constants may depend on the polynomial degree.

The order-two bound implies total variation $O(\beta\sqrt{\log(2+l)})$ by factoring the difference of the densities as a difference of squares. For the probability bound, $D>2\widetilde D$ forces $D^{1/k}-\widetilde D^{1/k}>(1-2^{-1/k})D^{1/k}$. Raise this to the power $k$ and integrate over the event. The last estimate is Cauchy--Schwarz applied to the same factorization, with $(D^{1/2}+\widetilde D^{1/2})^2\le2D+2\widetilde D$.
\end{proof}

Since $k$ is arbitrary, the exceptional probabilities are smaller than every prescribed power. For a fresh observable with polynomial higher moments under selection its selected fixed-order moments are at most twice the redrawn moments plus an error smaller than every power. For the fresh slopes and responses those polynomial bounds follow from~\cite[(3.43)]{PP1} by first paying the exponential cost in an ordinary stretched-exponential tail. The last estimate of \cref{res:redraw} handles any fixed polynomial of a normalized fresh slope with bounded moments. The improved exponent concerns expectations.

For a split at $s$, put $r=t-s$. Superscript zero means restart flat at $s$ in the same later noise, $V_v=e^{\lambda H^0_v}/M_{v-s}$ and
\begin{equation}
\begin{aligned}
 c_{s,v}&=M_v/(M_sM_{v-s}),\quad c=c_{s,t},\\
 \lambda Z&=\lambda(H-H^0)-\log M_s=\log U-\log V+\log c_{s,v},\\
 d&=\nabla Z,\quad w_1=b-b^0,\quad l=w_1-\lambda d,\quad E=\int_s^t |d|^2\,dv,\\
 Q_0&=F(p)-F(p^0)-b^0\cdot d,\quad Q_1=w_1\cdot d-Q_0,\quad F_*=\lambda Q_0-\lambda^2|d|^2/2.
 \end{aligned}
\end{equation}

Under $P_0$ take the fresh tilt $V_t(0)$ and fresh drift down to $s$, then use the original kernel before $s$. Put $dP=U_s(X_s)\,dP_0$. Denote the laws of $(X_s,X_0-X_s)$ under $Q=Q_t$ and $P$ by $\nu$ and $\pi$. The law $P$ is the split experiment of \cref{sec:trace}. The later piece is restarted flat and the earlier piece is sampled independently. The next lemma expresses the likelihood ratio $dQ/dP$ as an explicit path functional of the residual drift $l$.

\result{Lemma}{Likelihood at a cut}\label{res:AS1} Under $P$, recentering the earlier environment at $X_s$ gives an independent $Q_s$ path, so that $\pi=q_r\otimes q_s$. With all path integrands evaluated at $X_v$ and all path integrals taken over $[s,t]$,
\begin{equation}
J=\log(dQ/dP)+\log c=
 \begin{cases}
 \int l\cdot dB+\int(F_*+|l|^2/2)\,dv &(Q),\\
 \int l\cdot dB^0+\int(\lambda Q_0-|w_1|^2/2)\,dv &(P_0).
 \end{cases}
 \label{eq:AS1}
\end{equation}
Here $B$ and $B^0$ are the Brownian motions driving the backward path under $Q$ and under $P_0$.

\begin{proof}
Stationarity and independence of the noise increments give the product law after recentering. Identity~\eqref{eq:AS1} is~\cite[Lemma~5.1, (5.3)]{PP1}, with $w$ there denoted by $w_1$ here. Its hypotheses for the change of drift hold by~\eqref{eq:curvature} and the nonexplosion bound of~\cite[(3.1)]{PP1}. The identity uses no symmetry of $F$, and a common frame velocity cancels from $w_1$ and both Taylor remainders.
\end{proof}

Later $J$ in a local differential expression denotes a spatial Jacobian. The single letter $l$ denotes the vector in~\eqref{eq:AS1} in path integrals and a duration in heat kernels or a time index. In space integrals use the measure
\begin{equation}
\Gamma^x_{s,t}(dy)=\mathbb E[U_t(x)K_{s,t}(x,dy)\mid\mathcal F_s]
\end{equation}
with $\mathcal F_s$ the noise through $s$. Then $\nu\Psi=\mathbb E[\Gamma^0_{s,t}\phi]$ for $\phi(y)=\int K_{0,s}(y,dw)\Psi(y,w-y)$. At a fresh start with exponential input $u=U_s$, the ratio $W_v^u=\exp(\lambda[H_v^u-H_v^0])$ satisfies $V_r W_r^u=cU_t$ in relative time. Below we also write $W$ for this ratio. At a cut, $(Z,V)=(\lambda^{-1}\log W,\log Y)$ denotes the pair of log fields used in differential estimates, with $Y$ a positive response. The fresh mass in this notation is always indicated by its exponential normalization or by its terminal subscript.

\section{Removing the first Gaussian chaos from signed Hessian tests}\label{sec:4}

\subsection{Local statement}

Expand the uniformly convex reaction, retaining the term $F_{[3]}(p)=D^3F(0)[p,p,p]/6$. Thus $F(p)=|p|^2/2+F_{[3]}(p)+F_{[4]}(p)+O(|p|^5)$. Write
\begin{equation}
\mathsf A[z]_{ij}=\sum_k\partial_{ijk}F(0)z_k,\qquad
 \mathsf B=\mathbb E[D^2F_{[4]}(G)],\qquad G\sim N(0,\Sigma),\qquad
 A(p)=D^2F(p)-I-\beta^2\mathsf B .
\end{equation}

This section treats signed integrals of $A$. Unsigned quadratic variations of integrals involving $A$ require a separate argument.

Work on a good recent slab in the sense of~\cite[(4.45)]{PP1}, with $DF$ in a drift interpreted as $DF-v_*$ in the frame of~\eqref{eq:PF2}. Fix
\begin{equation}
w=\beta^{-8},\qquad T=\beta^{-2.16},\qquad
 a=\beta^{-.32},\qquad a'=\beta^{-.8},\qquad L_0=1+|\log\beta|.
\end{equation}

Let $b$ denote the end time of the tested core $[b-2w,b]$. Use a recent slab long enough to contain $[b-10w,b]$ after its initial smoothing, with a fresh restart $\widehat H$ on the \emph{same} noise from $b-d_0$, $d_0=\beta^{-P_0}$ for a sufficiently large fixed $P_0$. The slope $\widehat p$, free slope $X$ and coordinate chart $\Phi$ satisfy~\eqref{eq:PF2} on polynomial enlargements. Write $J=\nabla\Phi$ with rows the coordinate gradients and $\Psi$ for the inverse chart. Use time-dependent arguments in these maps. In the estimates below $O_{L_0}(\beta^c)$ abbreviates a bound $C\beta^c L_0^C$ with fixed constants. For a shifted block below, $b$ in the present construction is its test time $b\,'$, and the core itself ends $2w$ earlier. The exceptional events of these bounds, called recent exceptions, have probability $O_j(\beta^j)$ for every $j$ at fixed center. They can therefore be included in the redraw of~\cite[(4.41)]{PP1}.

\result{Lemma}{Corrector in the random coordinates}\label{res:CU1} On $[b-6w,b]$ with any fixed polynomial target radius and a sufficiently large polynomial enlargement, the following holds for each of the tensors
\begin{equation}
M=A(\widehat p),\qquad M=J A(\widehat p),\qquad
 M=J A(\widehat p)J^{\mathsf T}.
\end{equation}

The same holds for the transposes. Put $\mathcal L_\Phi=\partial_t-\tfrac12(JJ^{\mathsf T})\circ\Psi:D_z^2$ in chart variables $z$. There is a function $C$, measurable with respect to the noise of the recent slab, such that
\begin{equation}
\begin{aligned}
 |C|&\le O_{L_0}(\beta^{-.16}),&
 |\nabla_z C|&\le O_{L_0}(\beta^{.92}),&
 |D_z^2 C|&\le O_{L_0}(\beta),\\
 |\mathcal L_\Phi C-M\circ\Psi|&\le O_{L_0}(\beta^{2.08}).
 \end{aligned}
 \label{eq:CU1}
\end{equation}

The error can also include a history in place of the fresh slope when its slope differs by $O(\beta^{20})$ on this region. The same applies to perturbing the drift by $O(\beta^{20})$ in the equation for the chart, since the first derivative of $C$ is bounded. Each tensor component is treated separately.

The corrector solves, up to an error of order $\beta^{2.08}$, a heat equation in the chart whose source is the centered Hessian. Applying the product rule to $Cg_ig_j$ along the diffusion then replaces a signed integral of $Mg_ig_j$ by terms containing derivatives of $C$ and of the gradients (\cref{res:CU11}). The gain over a direct bound has two sources. The linear term $\mathsf A[\widehat p]$ is a spatial gradient. The quadratic products containing $J_1$ are centered, because their factors have opposite parities under inversion of space. The quartic term is centered by subtraction of $\mathsf B$. \cref{res:CU3} supplies the Gaussian input, and \cref{res:CU1} is proved in \cref{sec:4.3}.

\subsection{Spatial averages and the short part of the chart}\label{sec:4.2}

Shrink the enlarged chart finitely often by distances at least $\beta^{-5}$. Smooth cutoffs outside these regions have polynomial derivative bounds and, for heat lags through $T+a'+a$, negligible contributions by Gaussian tails. The polynomial bound on $|\Phi_t-\mathrm{id}|$ allows deterministic centers if spatial enlargement is chosen last.

Write $P_s$ for planar heat applied in the displayed coordinates. At a given time $v$, the recent deterministic-time fields
\begin{equation}
J_1(v)=\int_0^a\nabla P_l X(v-l)\,dl,\qquad
 R_1(v)=\int_0^a D^2 P_l\mathsf A[X(v-l)]\,dl
\end{equation}
are linear Gaussian fields.

\result{Lemma}{Gaussian averages and the short part of the chart}\label{res:CU3} The entries of $J_1X$ and $J_1R_1$ have zero means. For any product of two entries, one from $X,R_1$ and the other from $X,R_1,J_1$, the heat averages of the centered product at durations $s=T$ and $s=a'$ are bounded, uniformly on the prescribed polynomial region and outside the allowed recent exceptions, by
\begin{equation}
O\big(\beta^{-.01}a^{1/4}/\sqrt s\big).
 \label{eq:CU3}
\end{equation}
On the same event $X,J_1,R_1$ and the needed derivatives are $O_{L_0}(1)$, $|\nabla J|\le O_{L_0}(\beta)$, and the chart equation gives
\begin{equation}
J(v)-I=B_{\rm old}(v)+\beta J_1(v)+O_{L_0}(\beta^{1.84}),\qquad
 B_{\rm old}(v)=P_a(J(v-a)-I).
 \label{eq:CU4}
\end{equation}

\begin{proof}
For $X$ the spectral density is bounded by $C\widehat R(k)$. For $J_1$ and $R_1$ the corresponding bounds are
\begin{equation}
C\widehat R(k)\min(a^2|k|^2,|k|^{-2}),\qquad
 C\widehat R(k).
 \label{eq:CU2}
\end{equation}

Indeed at each frequency use Minkowski in probability before the lag integral and integrate $|k|^j e^{-l|k|^2/2}$ for $j=1,2$. The same envelopes with the geometric mean of the two bounds apply to cross-covariances. All fixed derivative norms needed through order two have variances $O(L_0)$, since $\int_{|k|\le1}\min(a^2|k|^2,|k|^{-2})dk=O(\log(2+a))$. The spatial second norms of the covariance entries for $X,R_1$ are $O(1)$ and those for $J_1$ are $O(\sqrt a)$ by Plancherel. Cross entries are bounded by $O(a^{1/4})$ in second norm by Cauchy--Schwarz in frequency. The entries of $J_1 X$ and $J_1 R_1$ have zero means, since under inversion of space the Gaussian history has the same law with $X$ changing sign, $J_1$ unchanged and $R_1$ changing sign, all at the reflected point.

For any product of two entries, one from $X,R_1$ and the other from $X,R_1,J_1$, the centered product has spatial covariance of absolute first norm $O(\sqrt a)$ by the two cross-pairings and Cauchy--Schwarz. Its heat average at duration $s\ge1$ therefore has second probability norm at most $C a^{1/4}/\sqrt s$. Hypercontractivity gives the same estimate in every fixed norm. In particular for $s=T,a'$ the centered averages obey~\eqref{eq:CU3} at each fixed point outside the allowed recent exceptions. To pass to the supremum use a polynomial mesh, with fixed-order moments increased after fixing its size. Time increments of $X$ and its first four derivatives have fixed norms $O_k(|\Delta v|^{1/2})$ by the heat isometry and~\cite[(1.8)]{PP1}. The $J_1,R_1$ increments thus have polynomial Hölder bounds as well by differentiating the heat inputs. These and the spatial derivatives give interpolation between mesh points by standard dyadic summation. The same mesh with Gaussian tails bounds $X,J_1,R_1$ and the needed derivatives by $O_{L_0}(1)$.

For~\eqref{eq:CU4} use $\partial_t\Phi=\Delta\Phi/2+J(DF(\widehat p)-v_*)$ in column convention. The source differs from $\beta X$ by $O_{L_0}(\beta^2)$ by~\eqref{eq:PF2}. After taking a heat gradient and integrating to $a$, the error is $O_{L_0}(\beta^2\sqrt a)$. The term $B_{\rm old}$ has size $O_{L_0}(\beta)$ and gradient $O_{L_0}(\beta/\sqrt a)$. When localizing this last heat formula one can extend the displacement, multiplied by a smooth cutoff, on the large box. The cutoff terms have polynomial norms by~\eqref{eq:PF2} and remain beyond the Gaussian tail distance. To prove $|\nabla J|\le O_{L_0}(\beta)$, differentiate the equation for $\Phi$ once for each component of $J-I$. In its own drift the resulting source is bounded by $C|\nabla\widehat p||J|=O_{L_0}(\beta)$, and the local linear gradient estimate on the last unit gives the assertion.
\end{proof}

\subsection{Construction of the Hessian corrector}\label{sec:4.3}

The corrector is a sum $C_1+C_2$. The first term integrates the heat flow of the source over lags up to $T$. The second removes the defect produced by the difference between the principal coefficient of $\mathcal L_\Phi$ and the identity.

\begin{proof}[Proof of \cref{res:CU1}]
First put $m=M\circ\Psi$ and $C_1(v)=\int_0^T P_l m(v-l)\,dl$ in the chart, using the spatial cutoffs of \cref{sec:4.2}. For $l\ge1$ and $j=0,1,2$,
\begin{equation}
|D_z^j P_l m(u)(z)|
       \le C L_0^C\big(\beta l^{-(j+1)/2}+\beta^2 l^{-j/2}\big).
 \label{eq:CU5}
\end{equation}

Change variables $y=\Phi_u(x)$ inside the heat integral. The integrand apart from the heat derivative is
\begin{equation}
M(u,x)\det J(u,x)=\mathsf A[\widehat p(u,x)]+O_{L_0}(\beta^2).
\end{equation}

Write $\widehat p=\nabla(\widehat H-\mathbb E[\widehat H])$ and integrate by parts in the leading term. By the Jacobian bounds the additional derivative multiplies the absolute spatial integral of the heat kernel by at most $C l^{-1/2}$, and the height residual is $O_{L_0}(\beta)$. This proves~\eqref{eq:CU5}. For $l<1$ use $\|m\|_{C^1}\le O_{L_0}(\beta)$ so the second derivative is $O_{L_0}(\beta l^{-1/2})$. Integrating these bounds proves the first three claims of~\eqref{eq:CU1} for $C_1$.

We need a sharper estimate at $l=T$ for $j=0$. In the preceding change of variables retain all terms through degree two in $\widehat p$ and $J-I$. In addition to $\mathsf A[\widehat p]$ they are linear combinations of
\begin{equation}
\beta^2(D^2F_{[4]}(X)-\mathsf B),\quad
 \beta^2 J_1\otimes X,\quad B_{\rm old}\otimes \widehat p ,
\end{equation}
with $O_{L_0}(\beta^{2.84})$ errors by~\eqref{eq:CU4} and~\eqref{eq:PF2}. Products here denote entrywise linear combinations with fixed tensor coefficients. In the first two expressions replace the heat weight $p_T(z-\Phi_u(x))$ by $p_T(\Psi_u(z)-x)$ at an absolute integral error $O_{L_0}(\beta)$ in the weight, using $|\nabla\Phi-I|\le O_{L_0}(\beta)$ and integration of the Gaussian derivative along the interpolating segment. The Gaussian estimates~\eqref{eq:CU3} apply uniformly in the center, and the mean error for $D^2F_{[4]}(X)$ is $O(d_0^{-1})$ by its covariance integral. For the last product integrate the physical gradient by parts as above. The derivative on $B_{\rm old}$ contributes $O_{L_0}(\beta/\sqrt a)$ and the derivative on the heat kernel contributes a factor $O(T^{-1/2})$. Hence
\begin{equation}
|P_T m(v-T)|\le O_{L_0}(\beta/\sqrt T+\beta^2/\sqrt a)=O_{L_0}(\beta^{2.08}).
 \label{eq:CU6}
\end{equation}

At $z=\Phi_v(x)$ the approximation
\begin{equation}
D_z^2 C_1(v,z)=\beta R_1(v,x)+O_{L_0}(\beta^{1.16})
 \label{eq:CU7}
\end{equation}
holds uniformly. For $l>a$ use~\eqref{eq:CU5}, obtaining $O_{L_0}(\beta/\sqrt a+\beta^2L_0)$. For $l<\beta^4$ the integrable small-time derivative contributes $O_{L_0}(\beta^3)$ to both expressions. In between, the integrands apart from the heat derivative differ by $O_{L_0}(\beta^2)$ after the change of variables by $\Phi_{v-l}$. Replacing $D^2 p_l(\Phi_v(x)-\Phi_{v-l}(y))$ by $D^2 p_l(x-y)$ costs $O_{L_0}(\beta l^{-1})$ in absolute first norm. Indeed the argument changes by $O_{L_0}(\beta(|x-y|+\sqrt l))$ using~\eqref{eq:PF2} and, for $l<1$, the integral formula for coordinate increments with one further spatial derivative. Here $\partial_v(\Phi_v-\mathrm{id})=\Delta\Phi_v/2+J_v(DF(\widehat p)-v_*)$ is $O_{L_0}(\beta)$ by the bound on $\nabla J$. Integrate the third heat derivative along the segment. These errors are at most $O_{L_0}(\beta^2)$ after integration in $l$, proving~\eqref{eq:CU7}.

Set
\begin{equation}
D=\tfrac12\big((JJ^{\mathsf T})\circ\Psi-I\big):D_z^2 C_1 .
\end{equation}

The contraction here acts separately on the two spatial derivative indices of each matrix entry. Thus $|D|\le O_{L_0}(\beta^2)$ and
\begin{equation}
D(v,\Phi_v(x))
   =\tfrac12(B_{\rm old}+B_{\rm old}^{\mathsf T}):\beta R_1
    +\tfrac12\beta^2(J_1+J_1^{\mathsf T}):R_1+O_{L_0}(\beta^{2.16}).
\end{equation}

In $P_{a'}D(v-a')$ one can replace the heat weight and Jacobian by the physical heat weight and unit Jacobian at cost $O_{L_0}(\beta^3)$ as above. The second product is centered and obeys~\eqref{eq:CU3}. For the first integrate by parts, since $R_1$ is a spatial derivative of $\int_0^a\nabla P_l\mathsf A[X(v-l)]\,dl$, of size $O_{L_0}(1)$ by the $J_1$ estimate. Thus
\begin{equation}
|P_{a'}D(v-a')|\le O_{L_0}(\beta^{2.16}).
\end{equation}

Let $C_2(v)=\int_0^{a'}P_l D(v-l)\,dl$. Its value and gradient are bounded by $O_{L_0}(\beta^{1.2})$ and $O_{L_0}(\beta^{1.6})$, respectively, and $|D_z^2 C_2|\le O_{L_0}(\beta^2)$. For this last bound integrate the $C/l$ kernel above a sufficiently small polynomial lag and use a spatial Hölder bound on $D$ below it. The latter grows at most polynomially. Indeed $m$ has bounded first derivative there and $D_z^2 C_1$ has a spatial $1/2$-Hölder bound by integrating the minimum of $C l^{-1/2}$ and $C|\Delta z|l^{-1}$ against the first derivative of $m$ on $l<1$. On longer lags a polynomial bound is immediate. We conclude that
\begin{equation}
\mathcal L_\Phi(C_1+C_2)
   =m-P_Tm(v-T)-P_{a'}D(v-a')
      -\tfrac12\big((JJ^{\mathsf T})\circ\Psi-I\big):D_z^2 C_2 .
\end{equation}

This proves~\eqref{eq:CU1}. The time derivatives of both heat integrals follow by shifting the integration limits and applying the Laplacian to the kernel. The short-lag bounds above give the required integrability, so no time derivative of the noise enters the product rules. The order-two contribution of the chart covariance is too large in absolute value. The opposite spatial parities in~\eqref{eq:CU7} and~\eqref{eq:CU4} remove it.
\end{proof}

This parity calculation uses $d\widetilde W_s^\chi(y)=dW_s^\chi(y-v_*s)$ at each increment. Its equal-time covariance is unchanged. The translation acts on each noise increment before the heat evolution.

The heat comparison~\cite[(4.37)]{PP1} at $h=w$ covers durations $w/2$ to $3w$. For $(3w,5w]$ compose equal halves with half the loss exponent. The variances add and errors stay $O(e^{-c\beta^{-3}})$ even after multiplication by $e^{C/\beta^2}$. Thus the lower comparison in~\eqref{eq:CU8} has variance $4.95w$. For the upper bounds below the largest combined variances in units of $w$ are
\begin{equation}
1.08\cdot3+.6\cdot2=4.44,\qquad
 1.16\cdot3+.6\cdot2=4.68.
\end{equation}

Both are strictly below $4.8$. The margins allow a fixed small movement of the scaled boxes and a finite number of heat comparisons with smaller losses chosen first.

\begin{figure}[tbp]
\centering
\includegraphics[width=\linewidth]{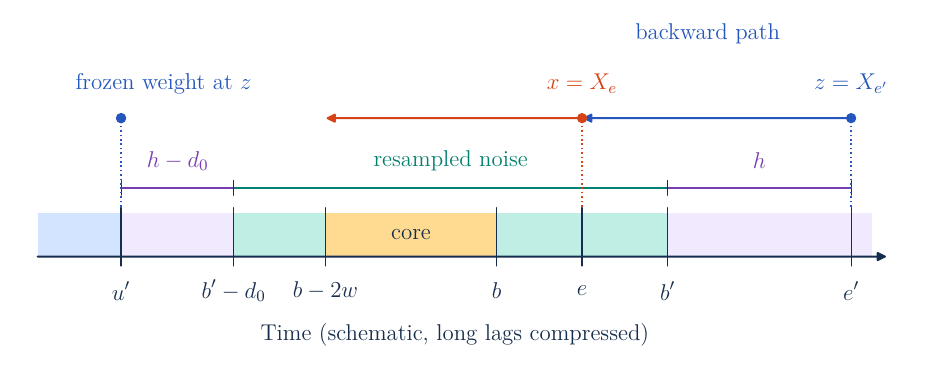}
\caption{Time line of the delayed redraw for a full core $[b-2w,b]$ (gold), with $b'=b+2w$, $e=b+w$, $e'=b'+h$ and $u'=b'-h$. The backward path runs from right to left. It is at $z=X_{e'}$ when the center of the test is fixed and reaches $x=X_e$ afterwards. The noise on the recent interval $[b'-d_0,b']$ (green) is resampled. The weight and the variance are frozen at $(u',z)$ and use only the noise through $u'$ (blue). The lags $h-d_0$ and $h$ (violet) separate the frozen data and the center from the resampled interval. The position $x$ localizes a stochastic integral and cannot be held fixed in the redraw.}
\label{fig:redraw}
\end{figure}

\lead{Two conditioning times.} \cref{fig:redraw} separates the local martingale estimate from the redraw. For a core $[b-2w,b]$ with $b+3w\le t$ take
\begin{equation}
b'=b+2w,\qquad e=b+w,\qquad e'=\min(t,b'+h),\qquad
 z=X_{e'},\quad x=X_e .
\end{equation}

End the recent test at $b'$ and restart at $b'-d_0$. Choose $h=\beta^{-P_0-20}$, so $u'=b'-h<b'-d_0$. At the anchor $e$ the backward filtration reveals the environment and the path from $t$ down to $e$. In particular the test at $z$ and $|x-z|\le h^2/4$ are known. For a successful environment and an interior center, the failure probability of the displacement restriction is bounded by $Ce^{-ch^3}$ conditional at $e'$, before $x$ is revealed. Conditional at $e$, the exit probability on $[b-4w,e]$ from the inner ball of radius $w^2$ about $x$ is at most $Ce^{-cw^3}$. Smooth cutoffs are used there, so that no indicator of future survival enters a stochastic integral.

For $e'=b'+h$, freeze the multiplier and variance at $u'$ as in~\cite[Lemma 4.8, (4.58)--(4.64)]{PP1}. At fixed $z$ they use only noise through $u'$. Write $F^-=\mathcal W(u',z)$ for the frozen value of the positive weight $\mathcal W$ and $g=P_{1.8h}|Z_{u'}-P_{1.8h}Z_{u'}(z)|^2(z)$ for the frozen variance. Under the clipped bounds, $0\le F^-g\le H_\beta=C_D\beta^{-4}e^{K/\beta^2}$. With any independent earlier data fixed, let $\mathbb Q_b$ denote the marginal on the noise and $z$ under the fresh tilt. Let $\mathcal E_b$ be failure of the recent test at $z$ and $\eta_\beta$ the recent failure probability at a fixed center. Write $I_b$ for the weighted core energy and $I_b^+$ for its analogue on $[u',e']$.

A core whose recent test fails is discarded, and its energy must be shown to be negligible. The failure event and the energy both depend on the selected path. The energy is therefore first bounded by a quantity frozen at the earlier time $u'$. The failure is then removed by a redraw of exponential accuracy. Finally the frozen quantity is converted back into an energy on a longer interval.

\result{Lemma}{Delayed redraw and discarded cores}\label{res:cores} For a full core, $e'=b'+h$, and each fixed $A$,
\begin{equation}
\mathbb E_{\mathbb Q_b}[\mathbf1_{\mathcal E_b} F^-g]
 \le 2\eta_\beta \mathbb E_{\mathbb Q_b}[F^-g]+H_\beta e^{-A/\beta^2}.
\end{equation}
On simultaneous success, up to the exit errors,
\begin{equation}
 \mathbb E^{0}_{e',z}[I_b]\le C\beta^{-C}F^-g,\qquad
 F^-g\le C\beta^{-C}\mathbb E^{0}_{e',z}[I_b^+] .
\end{equation}
Let $m_*$ be the initial weighted mass, $D_*$ the weighted energy, and $N\le e^{C_0/\beta^2}$. For fixed $C_0>4\pi$ and $A_1>C_0+1$ the discarded sum over cores is bounded by
\begin{equation}
C\beta^{-C}(1+h/w)\eta_\beta(m_*+D_*)+
 Ce^{(C_0-A_1)/\beta^2}m_* .
\end{equation}

\begin{proof}
The first inequality is~\cite[(4.41)]{PP1}, in the frame of \cref{res:transfer}(d), applied to $F^-g/H_\beta$ with the recent interval $[b'-d_0,b']$ and $e'=b'+h$. Its error $e^{-A/\beta^2}$ is needed here because $H_\beta$ is exponentially large. The fixed-order estimate of \cref{res:redraw} has insufficient accuracy for this weight.

Positivity permits dropping simultaneous success before the redraw. Neither $x$ nor a path event occurs in the test. Conditionally on the environment and $z$, the path below $e'$ has the fixed transition law. For the two-sided comparison,~\cite[(4.38)]{PP1} compares the moving and frozen weights on the stopped cylinder. For the first inequality use the core bound in~\cite[(4.64)]{PP1}, and for the second use the variance bound there with $Z_{e'}(z)$ as competitor. The second inequality is used after the redraw and restoration of simultaneous success. This converts a sum of conditional variances into a sum of overlapping pieces of one energy. The two heat distances from the core are $h+O(w)$, so the strict variance margins in~\cite[(4.64)]{PP1} persist.

For the sum over cores, the per-core additive error is at most $e^{-A_1/\beta^2}m_*$. Take the redraw exponent above $A_1+2K+1$ for weights and reciprocals bounded by $e^{K/\beta^2}$, and then the simultaneous accuracy as in \cref{imp:percore}. Only the additive error is multiplied by the number of cores. The relative term uses overlap $O(1+h/w)$, absorbed by $\eta_\beta=O_j(\beta^j)$ for every $j$.
\end{proof}

\lead{Terminal cores.} If $e'=t<b'+h$, read $b'$ as $\min(b',t)$, so that $h\le t-u'\le2h$ for $u'=b'-h$. Freeze the normalized flat mass, the weight $F^-$ and the variance $g$, with $(t-u')/2$ in place of $h$ in $g$, at $(u',X_t)$. They are independent of the recent failure at the deterministic center, which therefore costs a factor $\eta_\beta$. Restore the tilt on simultaneous success by~\cite[(4.38), (4.20)]{PP1} and the conditional probability at least $1/2$ of remaining in the ball. As in \cref{res:cores}, now at the center $X_t$ and by~\cite[(4.38), (4.64)]{PP1}, the core energy is at most $C\beta^{-C}F^-g$, and $F^-g$ is at most $C\beta^{-C}$ times the weighted energy on $[u',t]$, up to the exit errors. Thus no bound on the growth of the mean weight along the path is needed. The part of $[u',t]$ before the initial time has length at most $h$. The first comparison at the initial point, where the frozen variance is at most polynomial and~\cite[(4.38)]{PP1} compares the weights, bounds its energy by $C\beta^{-C}m_*$. Hence the discarded energy of a terminal core is at most $C\beta^{-C}\eta_\beta(m_*+D_*)+Ce^{-A_1/\beta^2}m_*$. Complementary terms are absorbed using~\eqref{eq:MF5} and the truncation of the logarithms. There are only $O(1+h/w)$ terminal cores.

\subsection{Energy of gradients in the chart}\label{sec:4.4}

The factor $\beta^{-.16}$ in~\eqref{eq:CU1} makes control of second derivatives in the chart essential.

Fix the gradient power $m\ge40$ and use~\cite[(4.45)]{PP1} in the form of \cref{imp:power}, with $P_0$ chosen after $m$. The construction ending at $b+2w$ covers the enlarged core through $e=b+w$.

Write $\mathcal L=\partial_v-\Delta/2-b^0\cdot\nabla$ for the physical drift being tested, $K$ its transition. Throughout the good slab this drift and the representative drift differ by at most $C\beta^m$, their first derivatives differ by $C\beta^m$, and both have first derivatives $O_{L_0}(\beta)$. The derivative difference follows from the unit gradient estimate on the slope difference with source equal to the drift difference times the spatial derivative of the representative slope. For the differentiated energy calculation consider the following scalar fields $U$.

\par\smallskip\noindent\(\bullet\)\enspace A homogeneous response $K_{r,v}f$ with $|f|\le1$ and a cut before the delay.
\par\smallskip\noindent\(\bullet\)\enspace The difference $Z$ of two histories and $V=\log Y$ from~\cite[(4.53)]{PP1}, with drift $b^0$ from either of the histories. Use $Z$ alone when needed.

Write $\mathbf U$ for one response or the indicated collection, $\mathbf g=\nabla_z(\mathbf U\circ\Psi)$ and $E_I=\int_I K_{v,e}|\nabla_x\mathbf U_v|^2(x)\,dv$. Here $e=b+w$, $u=b-4w$, $I=[u,e]$, and the tested core is $I_c=[b-2w,b]$. All assertions are local to a ball of radius $w^2$ about $x$, enlarged by a fixed factor. The fields in the applications are bounded by $e^{C/\beta^2}$ there, and $|\nabla_x\mathbf U|\le C\beta^m$. For unbounded data use bounded truncations as in~\cite[(4.98)]{PP1} and the path energy comparison of~\cite[(5.7)]{PP1}. Lateral errors of size $e^{-c\beta^{-3}}$ below may use a new $c>0$ at each occurrence. Spatial cutoffs are implicit on the local side of an estimate.

The next lemma is a parabolic Caccioppoli estimate along the tilted diffusion. Second derivatives on a core of length $2w$ cost the first-order energy on the enlarged interval divided by $w$, with a loss smaller than any power.

\result{Lemma}{Energy of second derivatives in the chart}\label{res:CU8} In this setting, for any fixed small $\xi>0$,
\begin{equation}
\int_{I_c} K_{v,e}|(\nabla_z\mathbf g)\circ\Phi_v|^2(x)\,dv
      \le C_\xi\beta^{-\xi}w^{-1} E_I+O(e^{-c\beta^{-3}}) .
 \label{eq:CU8}
\end{equation}
On the same core the pulled-back gradient $\mathbf g$ satisfies
\begin{equation}
|\mathcal L(\mathbf g\circ\Phi)|
       \le O_{L_0}(\beta)|(\nabla_z\mathbf g)\circ\Phi|+C\beta^m|\mathbf g\circ\Phi| .
 \label{eq:CU10}
\end{equation}

\begin{proof}
Put $c_j=U_{j,e}(x)$ and
\begin{equation}
V_* =P_{4.8w}|\mathbf U_u-c|^2(x).
\end{equation}

When necessary truncate the test to the enlarged ball. We have $V_*\le C_\xi\beta^{-\xi/4}E_I+O(e^{-c\beta^{-3}})$. Indeed each equation has source $b_j'\cdot\nabla U_j$ with $|b_j'|\le C\beta^m$ there. For $Z$ use Taylor's integral and for $\log Y$ use the drift difference and $\nabla\log Y/2$. Itô up to exit gives the terminal square difference bounded in expectation by $C(1+w\beta^{2m})E_I$, and the lower estimate~\cite[(4.37)]{PP1} with variance $4.95w$ gives the desired bound. Exit contributions are negligible by the bounded drift and the radius $w^2$.

At $v\in[b-2.1w,b]$, from $y$ in the inner ball, Girsanov for the additional drift gives
\begin{equation}
|U_{j,v}(y)-c_j|^2\le
    C\big(K_{u,v}|U_{j,u}-c_j|^{1.02}(y)\big)^{2/1.02}
            +O(e^{-c\beta^{-3}}).
\end{equation}

Truncate at the outer ball before applying~\cite[(4.37)]{PP1}. The conjugate moment of the stopped likelihood is bounded by $\exp(Cw\beta^{2m})$. By the upper Gaussian with variance $1.01(v-u)$, followed by spatial Hölder, the right side is at most
\begin{equation}
C_\xi\beta^{-\xi/4}
       P_{.6(v-u)}|\mathbf U_u-c|^2(y)+O(e^{-c\beta^{-3}}).
 \label{eq:CU9}
\end{equation}

Indeed $1.01(1.02)/2<.6$ is the condition needed for the Gaussian ratio integral.

Partition the core in intervals of length $.01w$. For each such interval ending at $v_0$ apply the interior heat $W^{2,1}_2$ estimate in the chart with space scale $\sqrt w$ and time scale $w$ to a cover by overlapping unit boxes in the scaled space. The outer boxes use times $[v_0-.08w,v_0]$. The principal coefficient differs from identity by $O_{L_0}(\beta)$, and the scaled drifts are bounded by $C\sqrt w\,\beta^m$. Thus the small perturbation is absorbed by the localized estimate by the nested-cylinder proof following~\cite[(4.45)]{PP1} with exponent two, using the estimate before the embedding step. In original units the integral of the squared second derivative over the inner box is bounded by $C w^{-2}$ times the integral of $|\mathbf U-c|^2$ on the outer box. These boxes have bounded overlap and distortions of volume are bounded.

Use~\cite[(4.37)]{PP1} from $(e,x)$ in the inner integral. On a given box its upper heat bound is dominated at every point of the outer box by $C_\xi\beta^{-\xi/4}p_{1.08(e-v_0)}(\cdot-x)$ since the coordinate movement is $O(\sqrt w)$ and $e-v_0\ge w$. The additive errors are negligible because on the enlarged region the physical second derivatives are bounded by a polynomial from the local unit gradient estimate on the differentiated equations. For the $\log Y$ equation this uses that the gradient of the slope difference is bounded there. Summing the boxes and using~\eqref{eq:CU9}, the Gaussian variance after composition does not exceed
\begin{equation}
1.08(e-v_0)+.6(v_0-u)\le4.44w<4.8w .
\end{equation}

Integrating the last time interval gives a factor $Cw$. This proves~\eqref{eq:CU8}.

For~\eqref{eq:CU10}, in the case of a homogeneous response differentiate the chart equation, using $|\nabla J|=O_{L_0}(\beta)$ and the small drift difference and its derivative. For $Z,V$ also differentiate the source. The derivative of the Taylor remainder is bounded by $C(|d||\nabla d|+|d|^2|\nabla p^0|)$, using $d=\nabla Z$. The derivative of the other source is bounded by $C(|r||\nabla d|+(|r|+|d|)|\nabla r|+|r||d||\nabla p^0|)$ for $r=\nabla V$. Substitute $\nabla_x U_j=J^{\mathsf T}g_j$ and the pointwise smallness. This gives~\eqref{eq:CU10}.
\end{proof}

\subsection{Signed estimates}\label{sec:4.5}

Use a smooth nonnegative time partition on cores of length $2w$ and spacing $w$ with derivative bounded by $C/w$, and spatial cutoffs at radius $w^2$ around $x=X_e$. Suppress composition with $\Phi$ on chart fields in this section. Let $g_i,g_j$ be components of chart gradients in \cref{sec:4.4}. Let $D_*$ be the constant one or any positive weight of the form $e^{c_1 Z+c_2 V}$ with fixed bounded coefficients. In the weighted case include $Z,V$ among the components of $\mathbf U$ when they occur. On a good core
\begin{equation}
|\nabla D_*|\le C\beta^m D_*,\qquad
 |\mathcal L D_*|\le C\beta^{2m}D_* .
\end{equation}

Moreover the weight is comparable to its value at $(e,x)$ on the whole enlarged cylinder of radii comparable to $w^2$ and duration $5w$. Indeed spatial oscillations of $Z,V$ are at most $C\beta^m w^2$ there. For the time oscillation use the unit drift formula with their small bounded sources, or stop on the larger ball and use their spatial Lipschitz constants and the Brownian maximum estimate. The bounded logarithms pay for the side exits. Therefore~\eqref{eq:CU8} holds with this same weight on both sides.

\result{Lemma}{Signed estimate on a core}\label{res:CU11} Let $\theta$ denote a time bump, $M$ a component of a tensor from~\eqref{eq:CU1} and $C$ its corrector. On a good core, in the setting of \cref{sec:4.4} with the weight $D_*$ above and the spatial cutoff understood,
\begin{equation}
\begin{split}
 \left|\int_{I_c}K_{v,e}\big(\theta D_* M g_i g_j\big)(x)\,dv\right|
 &\le C\beta^{2+.06}\int_I K_{v,e}\big(D_*|\nabla_x\mathbf U|^2\big)(x)\,dv
     +O(e^{-c\beta^{-3}}).
 \end{split}
 \label{eq:CU11}
\end{equation}

If an integral starts or stops inside a core, there is an additional endpoint term bounded by $O_{L_0}(\beta^{2m-.16})$ times the expected weight at that endpoint. For a single factor $g_i$ in place of $g_ig_j$ and unit weight, the left side is at most $C\beta^{2+.06}\sqrt{w E_I}$, plus the side errors and $O_{L_0}(\beta^{m-.16})$ per endpoint.

\begin{proof}
Apply the product rule to $\theta D_* C g_i g_j$ against $K_{v,e}$. The main error is $O_{L_0}(\beta^{2.08})$ by~\eqref{eq:CU1}. The time derivative contributes $O_{L_0}(\beta^{-.16}/w)$. The terms from~\eqref{eq:CU10}, from two derivatives falling on the two factors of the product, and from the derivative on $C$ contribute respectively at most
\begin{equation}
C_\xi L_0^C\beta^{-\xi}
 \left[\beta^{-.16}(\beta/\sqrt w+\beta^m)+
       \beta^{-.16}/w+\beta^{.92}/\sqrt w\right]
\end{equation}
times the energy, by~\eqref{eq:CU8} and Cauchy--Schwarz. With $w^{-1/2}=\beta^4$ and $\xi=.01$, the smallest displayed exponent is $4.83$. The limiting loss thus comes from the residual in~\eqref{eq:CU1}, where $.02$ absorbs the logarithms. The weight derivatives have an extra small factor and the side terms are absorbed by the exit errors. The bump vanishes at the two ends. If an integral starts or stops inside a core, the boundary value of the product gives the stated endpoint term, by the bound on $C$ in~\eqref{eq:CU1} and $|g|\le C\beta^m$. There are only boundedly many such contributions for a fixed interval. For a single factor $g_i$ and unit weight the same computation with Cauchy--Schwarz gives the last assertion.
\end{proof}

For the mixed weight $H=WY$ in~\cite[(4.72)]{PP1}, take $G=W^aY^q$ and $J_*=W^{(q-a)/(q-1)}$ at fixed $1<a<q<2$. Use~\eqref{eq:CU8} separately for the $Z$ gradient against $G,J_*$, and for $(Z,V)$ against $G$. The analogue of~\eqref{eq:CU11} for $H$ times a $Z$ gradient and a $Z$ or $V$ gradient is then bounded by $C\beta^{2+.06} E_G^{1/q}E_{J_*}^{1-1/q}$ after summing. Here $E_G$ denotes the supremum of averaged $G$ plus its weighted gradient energy and $E_{J_*}$ the same for $J_*$ with the $Z$ gradient alone. For example if $D_i$ denotes the order $i$ derivative of the chart gradient of $Z$ and $R_j$ that of $V$, use
\begin{equation}
H|D_i||R_j|=(G R_j^2)^{1/2}
       (G D_i^2)^{(2-q)/(2q)}(J_* D_i^2)^{1-1/q}
\end{equation}
for $i,j\in\{0,1\}$. In~\eqref{eq:CU10} for $Z$ alone only its own derivatives occur. For $V$ either type occurs, always multiplied by a $Z$ gradient in the mixed test. Thus the product estimates apply term by term.

To sum~\eqref{eq:CU11}, condition first at $e$ with the indicators of \cref{sec:4.3}. Compose the kernels from the observation and use bounded overlap of $I$. Outside the inner ball the exit estimate $Ce^{-cw^3}$ absorbs the clipped weights $e^{C/\beta^2}$ and polynomial derivative losses. Near the lower cut, handle the first $6w$ by pointwise gradients times the supremum of weight averages. Thus the remaining enlarged energies stay inside the energy interval, while the discarded-core comparison retains its longer interval. Choose $m$ after the desired endpoint power and before the delays, independently of the final clips.

\subsection{Pathwise use of the energy bound in moments}\label{sec:4.6}

Under the true law the likelihood needs moments of the integrated squared derivatives. The conditional bound~\eqref{eq:CU8} holds core by core. A telescoping argument in the backward filtration turns it into a moment bound for the sum over all cores, with no factor proportional to their number.

\result{Lemma}{Path moments of the second-derivative energy}\label{res:CU12} Let $\Theta$ sum the retained bumps times their spatial cutoffs, $M_k=1+\|\int |d|^2\|_{k,Q}$, $k\ge1$. For every fixed $k$ and small $\xi>0$,
\begin{equation}
\left\|\int \Theta |\nabla_z g|^2\right\|_{k,Q}
       \le C_{k,\xi}\beta^{-\xi} w^{-1} M_k .
 \label{eq:CU12}
\end{equation}
In the backward Itô product for $C g_i g_j$ the additional martingale has terminal norm in $L^k(Q)$, $k\ge2$, bounded up to side errors by
\begin{equation}
 C_{k,\xi}L_0^C\beta^m(\beta^{.92}+\beta^{-.16-\xi/2}w^{-1/2})\sqrt{M_k}.
\end{equation}
For $k=1$ the bound follows from the second moment isometry and the mean energy. For the single-factor product $Cg_i$ the corresponding bound lacks $\beta^{2m}$. All drift product estimates of \cref{sec:4.5} apply in $L^k(Q)$ to integrals along the path.

\begin{proof}
On each core let $A_i$ integrate $|\nabla_z g|^2$ with its bump, cutoff and anchor-measurable indicator. Differentiating the slope difference on a unit cylinder gives $|\nabla_z g|\le C\beta^m$ by the small drift difference and bounded derivative of the restarted slope. Hence $A_i\le Cw\beta^{2m}$ pathwise. In the backward filtration~\eqref{eq:CU8} gives
\begin{equation}
\mathbb E[A_i\mid\mathcal F_{e_i}]\le
 C_\xi\beta^{-\xi}w^{-1}\mathbb E[B_i\mid\mathcal F_{e_i}]+O(e^{-c\beta^{-3}})
\end{equation}
where $\mathcal F_{e_i}$ is the backward filtration with all noise revealed, and $B_i=\int_{I_i}|d|^2$. At terminal cores use the pointwise bound alone.

Split the intervals into a fixed number of disjoint classes and order each in backward time. Let $S_i=\sum_{j\le i}A_j$ in one class and $b_*=Cw\beta^{2m}$. Telescoping gives
\begin{equation}
\mathbb E[S_{\rm last}^k]
 \le k\sum_i\mathbb E\big[A_i(S_{i-1}+b_*)^{k-1}\big].
\end{equation}

Since $S_{i-1}$ is known at $e_i$, the right side is at most
\begin{equation}
C_{k,\xi}\mathbb E\left[
      \big(\beta^{-\xi}w^{-1}\sum_i B_i+O(e^{-c'\beta^{-3}})\big)
      (S_{\rm last}+b_*)^{k-1}\right].
\end{equation}

Hölder and summing the classes prove~\eqref{eq:CU12}. The same argument applies at the other fixed moments. This gives the last assertion. In the backward Itô product for $C g_i g_j$ the additional martingale has bracket bounded by
\begin{equation}
C L_0^C\beta^{2m}\int\Theta
     \big(\beta^{1.84}|g|^2+\beta^{-.32}|\nabla_z g|^2\big)
\end{equation}
up to negligible side costs, by bounded overlap and the pointwise bound on $g$. Indeed summing the stochastic integrands first costs only bounded overlap in the bracket. By the martingale inequality and~\eqref{eq:CU12} at $k\ge2$ its terminal norm obeys the stated bound, up to side errors. For $k=1$ use the second moment isometry and the mean energy. Hence no factor proportional to the number of cores enters this estimate. For the single-factor product $Cg_i$ the corresponding bound lacks $\beta^{2m}$.
\end{proof}

On a shell $I=[s+\ell/2,s+\ell]$ at distance $\ell$ beyond a sufficiently large polynomial delay, divide the norm by $\sqrt\ell$ and use $\ell\ge\beta^{-8}$ with a larger polynomial power if necessary. The only moment then needed is the mean energy on an enlarged shell.

The quantity $M_k$ on the right of~\eqref{eq:CU12} must be bounded before the likelihood is estimated. A bound of order $\beta^{-2}$ suffices, and it comes from the coercivity of the energy in the Itô identity for $Z$.

\result{Lemma}{Energy before the likelihood improvement}\label{res:prelimenergy} Under the standing assumption~\eqref{eq:MF5}, at every fixed order $k$,
\begin{equation}
1+\left\|\int_s^t |d_v(X_v)|^2\,dv\right\|_{k,Q_t}
 \le C_{*,k}\beta^{-2} .
\end{equation}

This preliminary bound serves~\eqref{eq:CU12}--\eqref{eq:CU15}. It precedes~\eqref{eq:CT7} and~\eqref{eq:CT9}.

\begin{proof}
First,~\cite[(4.22)]{PP1} gives a polynomial two-sided bound for $c_{s,v}$ when $v-s$ is polynomial. At arbitrary durations its lower bound still holds by the same concave power comparison and interpolation with~\eqref{eq:MF5}. Its upper bound is $C(1+v-s)^4$ by the envelope~\cite[(3.40)]{PP1}, independence and the displacement bound in~\cite[(3.39)]{PP1}. Thus $|\log c_{s,v}|\le C_*\beta^{-2}$.

This is the normalizer bound required by \cref{imp:energy}, which gives the assertion. Among its inputs, the local estimate for a flat normalized logarithm $g$ at a deterministic time, $j=\lceil\beta^{-2}\rceil$ and any unit square $\square$ is
\begin{equation}
\left\|\sup_{\square} |g|\right\|_{j}\le C_*j.
\end{equation}
The common drift cancels from~\eqref{eq:coercive} as in \cref{res:AS1}.
\end{proof}

After the delayed variance comparison has bounded the discarded mean energy by every power of $\beta$, interpolation with the preliminary higher moments gives that conclusion at every fixed order. This step uses the preliminary moments alone.

\lead{Terminal strips.} For $b+3w>t$ use a recent test ending at $t$ and centered at $X_t$. Its last $6w$ cover the truncated bumps. The cap~\eqref{eq:MF5} transfers the negligible failure, and for clipped weights the terminal argument of \cref{sec:4.3} freezes at $t-h$. On success a product of small gradients is at most $Cw\beta^{2m}$ times the supremum of weight averages. With one small gradient, Cauchy--Schwarz gives $C\sqrt w\beta^m$ times the second factor's energy to the half power. At deterministic internal boundaries use the ordinary anchored tests with the same pointwise bounds, so that no energy outside the interval enters.

\subsection{Consequences beyond the polynomial delay}

Beyond a polynomial delay, \cref{res:CU15} replaces the drift and bracket integrands of the likelihood~\eqref{eq:AS1} by quadratic forms in $d$ with constant coefficients. The signed integrand $F_*$ loses its first Gaussian chaos. The bracket keeps the nonnegative matrix
\begin{equation}
\mathsf C=\mathbb E[\mathsf A[G]^{\mathsf T}\mathsf A[G]] .
\end{equation}

\result{Proposition}{Likelihood integrands beyond the delay}\label{res:CU15} On any deterministic subinterval $I$ after the delay and at every fixed order $k$,
\begin{equation}
\left\|\int_I\big(F_*-\tfrac\lambda2\beta^2 T_*[d,d]\big)\right\|_{k,Q}
       \le C_k\beta^{2+.06}M_k ,
 \label{eq:CU13}
\end{equation}
\begin{equation}
\left\|\int_I(|l|^2-\beta^2\mathsf C[d,d])\right\|_{k,Q}
       \le C_k\beta^{2+.06}M_k .
 \label{eq:CU15}
\end{equation}
For a shell $I=[s+\ell/2,s+\ell]$ as in \cref{sec:4.6}, with $I^+=[s+\ell/4,s+\ell]$,
\begin{equation}
\left\|\int_I(l-\beta^2 T_*d)\right\|_{2,Q}
 \le C\sqrt\ell\left(\beta^{2+.06}
       \sqrt{\mathbb E_Q[\int_{I^+}|d|^2]}+O(\beta^{10})\right).
 \label{eq:CU14}
\end{equation}

\begin{proof}
For the likelihood variables of~\eqref{eq:AS1} the Taylor expansions are
\begin{equation}
F_*=\tfrac\lambda2 (A(p^0)+\beta^2T_*)[d,d]+O(|d|^3),\qquad
 l=(A(p^0)+\beta^2T_*)d+O(|d|^2)
\end{equation}
with remainders controlled on retained cores by $|d|\le C\beta^m$. Since $d=J^{\mathsf T}g$,~\eqref{eq:CU1} applies to the required tensors. On discarded cores use \cref{imp:discard}. It bounds the discarded energy by $O_j(\beta^j)$ in each fixed probability norm by the same polynomial overlap and interpolation. On retained cores apply \cref{res:CU11} in $L^k(Q)$ as permitted by \cref{res:CU12}. This gives~\eqref{eq:CU13}.

For a shell take the bump construction with right endpoints shortened at the end of $I$ if necessary. The last $6w$ use $|d|\le C\beta^m$, as at the lower end. Enlarge only to the left for the other terms. We obtain~\eqref{eq:CU14}. Indeed the drift integral errors in the single-factor product are estimated by Cauchy--Schwarz in time from~\eqref{eq:CU12} at order one on these shells, retaining the sum of the actual $B_i$ expectations in its proof. Only boundedly many time endpoints occur. The numerical residual order ten suffices and can be increased by choosing $m$ larger.

The quadratic variation has its own, larger, leading term $\beta^2\mathsf C[d,d]$. For~\eqref{eq:CU15} use the chart corrector with lag $a'$ for $\beta^2 J(\mathsf A[X]^{\mathsf T}\mathsf A[X]-\mathsf C)J^{\mathsf T}$. As for $C_2$, its value and first two derivatives are $O_{L_0}(\beta^{1.2}), O_{L_0}(\beta^{1.6}), O_{L_0}(\beta^2)$. The residual heat average is $O_{L_0}(\beta^{2.3})$ by~\eqref{eq:CU3} and~\eqref{eq:CU6}. The covariance defect and the Taylor replacement cost $O_{L_0}(\beta^3)$ by~\eqref{eq:PF2} and the closeness to the common fresh slope. Apply the product estimate as in~\eqref{eq:CU13}. The bracket retains $\mathsf C$ until it is paired with the martingale square.
\end{proof}

The matrix $T_*$ contributes at order $\beta^2$, so the estimates of~\cite[Sect.~4]{PP1} for the fresh mass and its derivative hold here with power two after the delay. Over the initial layer the power is $2-2\omega$. The notation is that of~\cite[Proposition 4.9, Lemma 4.10]{PP1}. The earlier mass is $u$, the test $\phi\ge0$ is bounded and measurable in the past, $W_v=e^{\lambda(H^u_v-H^0_v)}$, $Y_v=K^u_{0,v}\phi$, $V_r$ is the normalized fresh exponential, $l=\min(r,\beta^{-P_*})$ and $\rho f=\mathbb E_{\rm new}[V_rK^0_{l,r}f]$. The good pairs at threshold $\beta^{1-\omega}$, the ball $C_z$, the envelope $M_z^*$ and the weight $D_z$ are those of \cref{imp:threshold}, and $P=K^0_{0,l}(z,\cdot)$.

\result{Lemma}{Estimates at fixed powers}\label{res:FP} Let $1<a<q<2$, $\ell,m>1$, $D,J>0$ and $\omega\in(0,1/2)$ be fixed.

\noindent(i) If $|\log u|+|\log\phi|\le D\beta^{-2}$, then
\begin{equation}
\mathbb E_{\rm new}\big[V_r|W_rY_r-K^0_{l,r}(W_lY_l)|\big]
 \le C_*\beta^2(\rho[W_l^aY_l^q])^{1/q}(\rho[W_l^\ell])^{(1-a/q)/\ell}.
 \label{eq:FP1}
\end{equation}
\noindent(ii) Without this restriction the same bound holds after adding $e^{-J/\beta^2}M_x^*\|\phi\|_\infty$ to the right side.

\noindent(iii) On good pairs at threshold $\beta^{1-\omega}$,
\begin{equation}
|W_lY_l-P(u\phi)|\le C\beta^{2-2\omega}u(z)(P[\phi^m\mathbf 1_{C_z}])^{1/m}
   +Ce^{-\beta^{-3}}M_z^*D_z\|\phi\|_\infty .
 \label{eq:FP3}
\end{equation}
For signed $\phi$ the right sides are taken at $|\phi|$, with an extra factor two in (i) and (ii).

\begin{proof}
For (i) let $G$, $J_*$, $E_G$ and $E_{J_*}$ be as after \cref{res:CU11}. By~\cite[(4.56)]{PP1} the left side is the integral of $D^2F(p^0)-\lambda I$ against products of a $Z$ gradient and a $Z$ or $V$ gradient with weight $WY$, where $V=\log Y$, up to cubic Taylor remainders. The latter are smaller by the gradient bound on retained cores. There the centered Hessian costs $C\beta^{2+.06}E_G^{1/q}E_{J_*}^{1-1/q}$ by~\eqref{eq:CU11} and the factorization of mixed weights after \cref{res:CU11}. The remaining matrix $\beta^2T_*$ costs $C\beta^2E_G^{1/q}E_{J_*}^{1-1/q}$ by the same factorization. In~\cite[(4.53)]{PP1} the generator divided by $G$ is, to leading order, minus one half of the quadratic form with matrix
\begin{equation}
\begin{pmatrix}a(a-1)&q(a-1)\\q(a-1)&q(q-1)\end{pmatrix}
 \label{eq:FPm}
\end{equation}
in the two gradients. Its determinant $q(a-1)(q-a)$ is positive, so the form is negative definite on retained cores. On discarded cores use~\cite[(4.55), (4.57)]{PP1}. The absorption in~\cite[(4.85)--(4.87)]{PP1} then gives $E_G\le C\rho[W_l^aY_l^q]$ and $E_{J_*}\le C(\rho[W_l^\ell])^{p/\ell}$ with $p=(q-a)/(q-1)$. Since $p(1-1/q)=1-a/q$, this proves~\eqref{eq:FP1}. Part (ii) follows by clipping the inputs and removing the clip through~\cite[(4.93)--(4.94)]{PP1} at both ends. Part (iii) is proved at the start of \cref{sec:5.2}.
\end{proof}

When the powers approach one at rate $\beta^2$, the form~\eqref{eq:FPm} degenerates to order $\beta^2$. The one-sided estimates of \cref{res:AU2,res:AU7} serve that regime.

\section{Restart, weighted powers and likelihood}\label{sec:5}

\subsection{A sharper restart estimate}

The restart bound in~\eqref{eq:PF2} carries a power of $L_0$. At a deterministic point this loss can be removed, which is useful for the initial martingale term. The gain comes from comparing the gradient of $K$ with that of the heat semigroup and applying a Gaussian Poincaré inequality to $\nabla P_hH_a$.

\result{Lemma}{Restart without logarithmic loss}\label{res:CT1} At a deterministic point on each fixed polynomial interval, for $k\ge2$ fixed,
\begin{equation}
\sqrt{1+t-a}\,\|p_t(x)-p^a_t(x)\|_k\le C_k\beta .
 \label{eq:CT1}
\end{equation}
Let $s$ be a cut and $p^0$ the restart there. Uniformly for $v-s$ up to any given polynomial duration, in the true tilted path law $Q_t$,
\begin{equation}
\|p_v(X_v)\|_k+\|p^0_v(X_v)\|_k\le C_k\beta,\qquad
 \|(p_v-p^0_v)(X_v)\|_k\le C_k\beta/\sqrt{1+v-s}.
 \label{eq:CT4}
\end{equation}

\begin{proof}
Work on the polynomial torus of the proof of~\eqref{eq:PF2} in its translated frame and omit the tildes. The statements on its good event hold with error parameter $\delta=C\beta L_0^C$ in place of $\sqrt\beta$. In particular the chart $R_s=K_{a,a+s}\mathrm{id}$ starts at identity with $|R_s-\mathrm{id}|\le\delta\sqrt s$ and $|\nabla R_s-I|\le\delta$. Its backward martingale gives the coupling estimate~\eqref{eq:PF7}. On this event, for $h\ge1$ and bounded smooth $f$,
\begin{equation}
\|\nabla(K_{a,a+h}-P_h)f\|_\infty\le C\delta L_0 h^{-1/2}\|f\|_\infty .
 \label{eq:CT2}
\end{equation}

For $1\le h\le4$ the gradient Duhamel estimate against the drift of size $C\delta$ gives the result directly, using~\eqref{eq:PF6}. For $h>4$ set $U_s=(K_{a,a+s}f)\circ R_s^{-1}$. By~\eqref{eq:PF7} and~\eqref{eq:PF6},
\begin{equation}
\|U_s-P_l U_{s-l}\|_\infty
      \le C\delta\sqrt{l/(s-l)}\,\|f\|_\infty .
\end{equation}

At age $v=h-1$, start with $\nabla P_1 U_{v-1}$ and double the heat lag to $v/2$, shortening the last step. The gradient errors as in~\eqref{eq:PF7} sum to $C\delta L_0 h^{-1/2}\|f\|_\infty$. For the rest, apply the displayed estimate at consecutive half-ages $v/2,v/4,\dots$ with half lags and pull the gradient onto the remaining heat convolution of lag at least $v/2$. Stop at age in $[1/2,1]$. At that age $\|U_s-P_s f\|_\infty\le C\delta\|f\|_\infty$ by Duhamel with bounded drift and the short displacement of the chart. Thus
\begin{equation}
\|\nabla(P_1 U_{v-1}-P_v f)\|_\infty
          \le C\delta L_0 h^{-1/2}\|f\|_\infty .
\end{equation}

The residual $U_v-P_1U_{v-1}$ is bounded by $C\delta h^{-1/2}\|f\|_\infty$. Composing with $R_v$ changes the gradient of $P_v f$ by at most $C\delta h^{-1/2}\|f\|_\infty$ by its Hessian bound and the marked displacement. Consequently the oscillation between $x,y$ of $K_{a,a+v}f-P_v f$ is bounded by $C\delta L_0 h^{-1/2}\|f\|_\infty(1+|x-y|)$. The last unit of the original Duhamel formula gives~\eqref{eq:CT2}.

At fixed arguments $h\ge1$, Gaussian Poincaré at fixed order gives
\begin{equation}
\|\nabla P_h H_a(x)\|_k\le C_k\beta/\sqrt h .
 \label{eq:CT3}
\end{equation}

Its expectation vanishes by stationarity, and its derivative with respect to the noise at time $a-r$ in direction $g$ is $\beta\nabla P_h K_{a-r,a}f_g(x)$ in the notation of~\eqref{eq:PF3}. On the good event this is bounded for unit $g$ by $C\beta/(1+r)$ when $r\ge h$, by~\eqref{eq:PF6}. When $r<h$ use the $L^2$ bound on $K$ and the $L^2$ to supremum bound $C/h$ on $\nabla P_h$. The former is uniform by the representative chart Gaussian upper bound~\cite[(4.7)]{PP1}, since the coordinate maps distort volume by a bounded factor. For $r<2$ use the bounded drift heat expansion. At every realization the derivative also has the deterministic bound $C\beta/\sqrt h$ since $|f_g|\le C$. Minkowski and the negligible failure probability thus give a derivative norm in $L^k(\Omega;L^2(dr;\mathcal H))$ at most $C_k\beta/\sqrt h$ by integrating the squared bounds. The Gaussian inequality follows from interpolation on a rotation of two independent realizations and the conditional Gaussian velocity. Differentiation is justified on the torus by the bounded derivative in each direction and finite projection, as in~\cite[(3.46)]{PP1}.

Linearize $H-H^a$ in the full drift from $a$, subtracting the constant mean of $H_a$. Its source is bounded by $C|p-p^a|^2$, so~\eqref{eq:PF2} and the gradient estimate in~\eqref{eq:PF6} give a contribution $O_{L_0}(\beta^2)/\sqrt h$ to the gradient at age $h$. In the linear term apply~\eqref{eq:CT2} with $f=H_a-\mathbb E[H_a]$, of size $O_{L_0}(\beta)$ there. Apply~\eqref{eq:CT3} to the remaining term. The a priori bounds on the failure event give~\eqref{eq:CT1} by Hölder. For $h\le1$ use the pointwise bound in~\eqref{eq:PF2}. Passage to the plane follows by the same coupling and comparison on a larger polynomial chart as in \cref{sec:2.8}.

For~\eqref{eq:CT4}, at a selected point, replace the actual slope by the restart of age $a_j=4\beta^{-2(r_{j-1}-1/3)}$ clipped at time zero, with $r_i=1/2+i/25$. Take $j$ large enough that $a_j\ge v-s$ and the error $O_k(\beta^{r_j})$ in~\cite[(3.55)]{PP1} is negligible on this interval. Redraw the recent interval as in \cref{sec:3} at a smoothing scale exceeding $a_j$. This transfers~\eqref{eq:CT1} to the selected point at cost two before taking roots, plus a negligible error by the polynomial higher moments in~\cite[(3.43)]{PP1}.
\end{proof}

\subsection{The initial interval, rough tests and nearly constant tests}\label{sec:5.2}

Fix small $\tau>0$. Use threshold $\delta=\beta^{1-\omega}$ for the two slopes and earlier height oscillation on a polynomial ball, with $2\omega<\tau/4$, as \cref{imp:threshold} permits. The weighted Sobolev estimate transfers negligible failure by using threshold $\beta^{1-\omega/2}$ first.

Let $u=U_s$, $l=\min(r,\beta^{-P_*})$, $z$ the selected point at fresh time $l$, $P=K^0_{0,l}(z,dy)$ and $W_l=e^{\lambda(H^u_l-H^0_l)}$. Write $\rho$ for averaging over fresh noise and $z$ with weight $V_r K^0_{l,r}(x,dz)$, so $Q=q_r^x=\rho P$. On good pairs clip $\log(u/u(z))$ outside the polynomial ball $C_z$ with exit margin as in the proof of~\cite[Lemma 4.10]{PP1}. Comparison and the unit gradient estimate bound the clipped difference and its interior gradient $d$ by $C\delta$. The square test gives conditional energy moments $k!(C\delta^2)^k$. In the exponent $I$ of~\cite[(4.101)]{PP1} the stochastic integrand costs $C\delta|d|$, the drift $C\delta|d|^2$ before exit, since $D^2F-I=O(|p|)$. Bounded Hessian globally, the exponential martingale inequality and Hölder on exits give $\|e^I-1\|_k\le C_k\delta^2$ at every fixed order. Hölder's inequality in~\cite[(4.101)]{PP1} with exponents $m$ and $m/(m-1)$ and the exit bound give~\eqref{eq:FP3}, which proves \cref{res:FP}(iii).

For a constant test a stronger statement holds since no change of path law is needed.

\result{Lemma}{The initial interval}\label{res:CT5} On good pairs, with the clip above and the polynomial envelope of~\eqref{eq:FP3},
\begin{equation}
|W_l-Pu|\le C\delta^3 u(z)
                +Ce^{-\beta^{-3}} M_z^* D_z .
 \label{eq:CT5}
\end{equation}
For a bounded past-measurable test $\phi$,
\begin{equation}
\begin{split}
 |W_l K^u_{0,l}\phi(z)-P(u\phi)|
 &\le C u(z)\big(\delta^3|\phi(z)|
                   +\delta^2\operatorname{osc}_{C_z}\phi\big)\\
 &\quad+C e^{-\beta^{-3}}M_z^*D_z\|\phi\|_\infty .
 \end{split}
 \label{eq:CT6}
\end{equation}
The same inequality holds with the local oscillation replaced by the local $L^{m'}(P)$ norm of $\phi-\phi(z)$ at any fixed exponent $m'>1$, with a larger fixed constant.

\begin{proof}
The identity
\begin{equation}
(\partial_v-\Delta/2-DF(p^0)\cdot\nabla)W_v
   =W_v\big(\lambda Q_0-\lambda^2|d|^2/2\big)
\end{equation}
in the fresh drift and the same energy bound give~\eqref{eq:CT5}. Up to exit use $|\lambda Q_0-\lambda^2|d|^2/2|\le C\delta |d|^2$. For the omitted part use the second moment of the energy and the exit estimate. The removal of the clip uses~\cite[(4.93)--(4.94)]{PP1} in the form of \cref{imp:layer}. For a bounded past-measurable test $\phi$, applying~\eqref{eq:FP3} to $\phi-\phi(z)$ and using~\eqref{eq:CT5} therefore gives~\eqref{eq:CT6}. For the last assertion use Hölder's inequality and the bound on $\|e^I-1\|_k$ at the conjugate order in place of the oscillation.
\end{proof}

The next proposition compares the true and the split experiment at fixed powers. A test of the two displacements has the same expectation under $\nu$ and under the product law $\pi$, up to a relative error $\beta^{2-\tau}$ measured in a norm only slightly stronger than $L^1(\pi)$.

\result{Proposition}{Fixed powers}\label{res:CT7} For arbitrary fixed $\tau,\zeta,J>0$ the two displacement laws satisfy
\begin{equation}
|(\nu-\pi)\Psi|\le C_{*,\tau,\zeta,J}\beta^{2-\tau}\|\Psi\|_{1+\zeta,\pi}
       +C_{*,J}e^{-J/\beta^2}\|\Psi\|_\infty .
 \label{eq:CT7}
\end{equation}
Moreover $|c-1|\le \mathbb E_{\rm old,new}[V_r|W_r-K^0_{0,r}u|]\le C_{*,\tau}\beta^{2-\tau/2}$. The estimate~\eqref{eq:CT7} has a version for a bounded past test depending on the earlier noise at the endpoint, with the supremum of the test in place of both norms.

\begin{proof}
Take $a=1+u_0$, $q=\ell=1+2u_0$, $k=1+3u_0$, $m=1+6u_0$ with fixed $u_0>0$ small enough that $a-kq/m>0$, $a/k<1$, $m/(2-m)<1+\zeta$ and the powers of $S_2$ below are less than $\tau/4$. These powers are fixed, so \cref{res:FP}(ii) bounds the late term with power two, with the absolute value inside the fresh average.

For the constant test $\Psi=1$ integrate first in the earlier noise. On good pairs $W_l\le C u(z)$ up to the superexponential error of~\eqref{eq:CT5}. For $1\le i\le\ell=q$ this gives $\mathbb E[\rho W_l^i]\le C S_2^{2(i-1)}$ up to negligible errors by interpolation and independence. The complementary pairs have the same negligible errors by~\cite[(3.40)]{PP1} and the fresh displacement moments applied to $(M_z^*D_z)^i$, using $i<2$. For the initial term~\eqref{eq:CT5} costs $C\delta^3$ in mean and $\mathbb E[\rho Pu]=1$. Hence, choosing the fixed $q-1$ sufficiently small,
\begin{equation}
|c-1|\le \mathbb E_{\rm old,new}[V_r|W_r-K^0_{0,r}u|]
 \le C_{*,\tau}\beta^{2-\tau/2}.
\end{equation}

The argument is free of any hypothesis on $c$. It also gives the estimate on the fresh log in~\eqref{eq:CT11} after truncation.

For the two-displacement test normalize $\|\Psi\|_\infty\le1$, put $\phi(y)=\int K_{0,s}(y,dw)\Psi(y-x,w-y)$ and use $|\phi|$ in the positive majorants. On simultaneous success~\cite[(4.112)]{PP1} follows at fixed $a,q$ by the short-interval differential inequality of~\cite[Sect.~4.5]{PP1}. Outside the bounded set of exceptional times the small slopes give coercivity by the matrix~\eqref{eq:FPm}. During the exceptional times complete the square, incurring a bounded integrating factor. The side bounds for $\log W$ follow from~\cite[(4.22)]{PP1} for the polynomial lag,~\cite[(3.13)]{PP1} and the identity with $U$ and $V$. In particular no varying-power estimate is used there. For $1\le i<2$, $j\ge1$,
\begin{equation}
\mathbb E[Q[u^i|\phi|^j]]\le S_2^{2(i-1)}
               \|\Psi\|_{j/(2-i),\pi}^j
\end{equation}
by writing $u^i=(u^2)^{i-1}u^{2-i}$ and using Jensen for the conditional path. For the late estimate use $(i,j)=(a,q)$ and the pure $\ell$ power. For the initial error on good pairs use~\eqref{eq:FP3} at exponent $m'=1+6u_0$. It gives $C\delta^2 u(z)(P[|\phi|^{m'}\mathbf 1_{C_z}])^{1/m'}$. On that ball $u(z)\le C u(y)$, so Hölder in the past and $\rho$ bounds the mean by $C\delta^2(\mathbb E[Q[u^{m'}|\phi|^{m'}]])^{1/m'}$. Take $m'/(2-m')<1+\zeta$ as well. For the bad pairs write
\begin{equation}
W_l|Y|=(W_l^a|Y|^q)^{1/q}(W_l^p)^{1-1/q},\qquad p=(q-a)/(q-1).
\end{equation}

The first factor uses~\cite[(4.112)]{PP1}. The restricted integral of the second power costs every power of $\beta$ because $p<1$ is fixed and the bad mass is negligible. The same split applies to $u|\phi|$ under $\rho P$. The simultaneous failures are bounded by the prescribed exponential rate times the second norm of $M_z^*D_z$. Taking $u_0,\omega$ sufficiently small in terms of $\zeta,\tau$ and dividing by $c$ proves~\eqref{eq:CT7}. For a bounded past test depending on the earlier noise at the endpoint the same argument uses its supremum throughout.
\end{proof}

\lead{Powers approaching one.} A displacement induction based on~\eqref{eq:CT7} requires moments above its top power. We therefore let the powers approach one. Fix $\kappa$, take $K_{\rm d}>4(|\kappa|+\|\mathsf B\|+1)$ and set
\begin{equation}
\eta=K_{\rm d}\beta^2,\qquad q=1+\eta,\qquad a=1+\eta/2,
 \qquad G=W^aY^q .
\end{equation}

The powers now differ from one by a multiple of $\beta^2$, so that a Hölder step loses only a bounded factor over the whole critical window. The price is that the comparison becomes one-sided.

\result{Lemma}{Powers approaching one}\label{res:AU2} With these exponents, clipped inputs and $\langle G\rangle_v=\mathbb E_{\rm new}[V_r K^0_{v,r} G_v]$,
\begin{equation}
\langle G\rangle_r\le (1+C\beta^{2+.06})\langle G\rangle_l .
\end{equation}
Without clipping, with $Y=K^u_{0,l}\phi$ for bounded positive $\phi$ and each fixed $J'>0$,
\begin{equation}
c\Gamma\phi\le(1+C\beta^{2+.06})
 (\rho W_l^aY^q+e^{-J'/\beta^2}(M_x^*)^a\|\phi\|_\infty^q)^{1/q}
 (c\Gamma 1)^{(1-1/q)/2},\label{eq:AU2}
\end{equation}
and after averaging in the past,
\begin{equation}
c\,\mathbb E[\Gamma\phi]
 \le (1+C\beta^{2+.06})
 (\mathbb E[\rho W_l^aY^q] + e^{-J'/\beta^2}\mathbb E[(M_x^*)^a\|\phi\|_\infty^q])^{1/q}
 c^{(1-1/q)/2}.\label{eq:AU3}
\end{equation}

\begin{proof}
In~\cite[(4.53)]{PP1} put $w=\nabla\log Y$ locally. On averaging the centered Hessian term by~\eqref{eq:CU11}, the degree-two form on the right is, with $\mathsf J_0=(\kappa+K_{\rm d}/2)I-\mathsf B$,
\begin{equation}
-\frac{\beta^2}{2}\{\mathsf J_0[d+w,d+w]+(K_{\rm d} I-\mathsf J_0)[w,w]\}.
\end{equation}

Write $\mathsf J_0[v,v]=v^\mathsf T \mathsf J_0v$. Terms of order $\beta^4$ in the coefficients cost $O(\beta^4)$ times the energy. All eigenvalues of $\mathsf J_0$ lie between $K_{\rm d}/4$ and $3K_{\rm d}/4$. Formula~\eqref{eq:CU11} bounds the remaining error by $O(\beta^{2+.06})$ times the energy plus initial weighted mass. The estimate~\cite[(4.57)]{PP1} costs arbitrary polynomial powers, absorbing the factors $O(\beta^{-2})$ of~\cite[(4.55)]{PP1}. This proves the first inequality. Here the delay exponent $P_*$ covers~\eqref{eq:CU11}. Hölder conditionally on the past gives~\eqref{eq:AU2}. Indeed $W_r K^u_{0,r}\phi$ is $G_r^{1/q}$ times $W_r^{1-a/q}$. In the remaining factor the power of $W_r$ is $(q-a)/(q-1)=1/2$, so Jensen produces $(c\Gamma1)^{(1-1/q)/2}$. The inequality is first proved with clipping. To avoid any small power on an additive error, apply the bound on $\langle G\rangle_r$ directly, undoing the clips at both ends for $G$ before taking Hölder. This is justified by~\cite[(4.94)]{PP1} and the derivative estimate immediately following it, uniform in $1\le a\le q\le3/2$ near one. Normalizing by $M_x^*$ and restoring scale gives an error at most $e^{-J'/\beta^2}(M_x^*)^a\|\phi\|_\infty^q$ in $\langle G\rangle_r$. Averaging in the past gives~\eqref{eq:AU3}.
\end{proof}

\subsection{Likelihood and entropy}\label{sec:5.3}

At fixed cutoff, finiteness of every energy moment follows first by~\cite[(3.1)]{PP1} and spatially weighted diffusion moments. This legitimates absorption in the next estimates.

Use the true law $Q_t$ and split law $P$ of~\eqref{eq:AS1}, so $\mathsf L=dQ_t/dP$, $J=\log\mathsf L+\log c$. In this subsection $P$ denotes this product law. Set $E(I)=\int_I |d|^2$ and $M_k=1+\|E([s,t])\|_{k,Q_t}$. Let $\mathcal H_j=\mathbb E[U_j\log U_j]$ and $H_*(j)=\sup_{v\le j}\mathcal H_v$.

The log-likelihood $J$ of a split is of order $\beta$ up to logarithms because of its martingale part. Its mean is of order $\beta^2$, and the normalizer $c$ is determined to that order by the drift integrand $F_*$ alone. The energy of the slope difference is in turn controlled by increments of the entropy $\mathcal H$ of the tilt. The proposition collects these facts in the order in which they are proved.

\result{Proposition}{Likelihood, normalizer and entropy}\label{res:CT9} Assume~\eqref{eq:MF5}. The following hold at every fixed order $k$ and for every fixed $\tau>0$.

\noindent(i) On the initial polynomial delay,
\begin{equation}
\|E_{\rm init}\|_{k,Q_t}\le C_k\beta^2 L_0,\qquad
 \left\|\int_{\rm init}|l|^2\right\|_{k,Q_t}\le C_k\beta^4 L_0,\qquad
 \left\|\int_{\rm init}|F_*|\right\|_{k,Q_t}\le C_k\beta^3 L_0 .
 \label{eq:CT8}
\end{equation}
(ii) The energy and the log-likelihood satisfy
\begin{equation}
M_k\le C_{*,k}(1+\log S_2(t)),\qquad
 \|J\|_{k,Q_t}\le C_{*,k}\beta\sqrt{1+\log S_2(t)}.
 \label{eq:CT9}
\end{equation}
(iii) For any fixed number of consecutive cuts and groupings of them there is a common set $\mathcal G$ whose complement is negligible under every grouping, on which $1/1.1\le dQ_t/dP\le1.1$ for each elementary split and the ratios minus one cost $O_k(\beta\sqrt{L_0})$ in any fixed norm under any grouping.

\noindent(iv) The normalizer satisfies
\begin{equation}
\log c=\mathbb E_{Q_t}[\int_s^t F_*\,dv]+O_*(\beta^3 L_0^2),
 \label{eq:CT10}
\end{equation}
and in particular $|\log c|\le C_*\beta^2(1+\log S_2(t))$.

\noindent(v) With $V$ started at $s$,
\begin{equation}
\begin{aligned}
 \left|\mathbb E_{Q_t}[f(X_s)]-\mathbb E_P[f(X_s)]\right|
      &\le C_{*,\tau}\beta^{2-\tau},
       &&f=\log U_s\ \text{or the logarithm of a flat restart through }s,\\
 \left|\mathbb E_{Q_t}[\log V_t(0)]-\mathbb E_P[\log V_t(0)]\right|
      &\le C_{*,\tau}\beta^{2-\tau}.
 \end{aligned}
 \label{eq:CT11}
\end{equation}
(vi) The entropy controls the energy,
\begin{equation}
\begin{aligned}
 \lambda\mathbb E_{Q_t}[Z_v(X_v)]
   &=\mathcal H_v-\mathcal H_{v-s}+O_{*,\tau}(\beta^{2-\tau}),\\
 0\le H_*(v)-\mathcal H_v&\le C_{*,\tau}\beta^{2-\tau},\\
 \mathbb E_{Q_t}[E([s+a,s+b])]&\le C[H_*(b)-H_*(a)]
                                  +C_{*,\tau}\beta^{2-\tau}.
 \end{aligned}
 \label{eq:CT12}
\end{equation}

\begin{proof}
At the initial polynomial delay~\eqref{eq:CT4}, Minkowski in time and $|l|\le C(\beta^2+|p|+|p^0|)|d|$ give~\eqref{eq:CT8}. Together with~\eqref{eq:CU13},~\eqref{eq:CU15} and the backward Itô formula~\cite[(5.3)]{PP1} this gives
\begin{equation}
\|J\|_{k,Q_t}\le C_k(\beta\sqrt{M_k}+\beta^2 M_k).
\end{equation}

Tail transfer gives~\eqref{eq:CT9}. Indeed, under the split law $|\log U_s(X_s)|$ has tail at most $C S_2(t)^2 e^{-u}$ at level $u$ by the mass tilt. For $A_u=\{|\log U_s(X_s)|>u\}$ use the already proved rough estimate on $c$ following~\eqref{eq:CT7}. Thus $1/2\le c\le2$ and
\begin{equation}
 Q_t[A_u]\le 2e^{u/2}P[A_u]+Q_t[|J|>u/2].
\end{equation}
Cap the first term at one before integration. Splitting at $u=2\log(C S_2(t)^2)$ gives an $L^k$ bound $C_k(1+\log S_2(t))+2\|J\|_{k,Q_t}$. This step uses no expansion of $e^{-J}$. The other two endpoint logs in the increment of $Z$ are at deterministic positions and use the log-convexity inequality~\cite[(2.8)]{PP1} with the second moment. The positive lower curvature bound under $Q_t$ implies $E\le C(|Z_s(X_s)|+|Z_t(0)|+\mathfrak t)$ with $\mathfrak t$ of exponential tails by the stochastic exponential of $-\int d\cdot dB$. Integrating the tails gives $M_k\le C_{*,k}(1+\log S_2(t)+\beta\sqrt{M_k}+\beta^2 M_k)$ and absorption proves~\eqref{eq:CT9}.

By~\eqref{eq:CT9}, $Q_t[|\log\mathsf L|>c_0]$ is negligible for every fixed $c_0>0$. For the converse,~\eqref{eq:AS1} under $P_0$ and the exponential martingale applied to $Z_t-Z_s$ give $\|E\|_{k,P_0}\le C_kL_0$. Indeed $X_s$ is independent of the earlier noise and the endpoint logarithms cost $O_k(L_0)$ by~\cite[(2.8)]{PP1},~\eqref{eq:MF5} and the bound on $c$. During the initial delay either slope exceeding $\beta^{1/4}$ at a selected point has negligible probability by~\cite[(3.39)]{PP1} for the restart, and by redrawing $[s,v]$ at $X_v$ and using~\cite[(3.7)]{PP1} for the full slope. Integrate over polynomial time with bounded slopes on simultaneous success. On failure use higher energy moments.

After the delay apply the variance comparison in \cref{sec:4.3} under $P_0$ with weight one. Since $\mathcal L^0 Z=Q_0$, use $Z$ for the lower deviation and its exponential supersolution for the upper. By~\cite[(4.20), (3.13)]{PP1}, the clipped variance costs $C\beta^{-4}$. The enlarged intervals have polynomial overlap, so their expected energies sum to at most a polynomial times $\mathbb E_{P_0}[E]$. Terminal cores use the fixed-center estimate and Cauchy--Schwarz. Interpolation with higher energy moments makes the discarded energy negligible at each fixed order.

On the rest $|l|\le C\beta^{1/4}|d|$ and $|\lambda Q_0-|w_1|^2/2|\le C\beta^{1/4}|d|^2$, by Taylor's theorem. Their global analogues without the small powers hold by bounded Hessian. The martingale inequality and~\eqref{eq:AS1} yield $\|J\|_{k,P_0}\le C_k\beta^{1/4} L_0$. The density $dP/dP_0=U_s(X_s)$ has second norm at most $B_*/\beta$. With $c_0>0$ fixed and $k$ arbitrarily large,
\begin{equation} P[|\log\mathsf L|>c_0]\le (B_*/\beta)P_0[|J|>c_0/2]^{1/2}\le C_{*,k,c_0}\beta^{k/8-1}L_0^{k/2}. \end{equation}

Hölder likewise gives polynomial moments under $P$. For any fixed number of consecutive cuts and groupings of them, intersect the sets of good ratios for every elementary split. Along a chain of elementary splits, the first exceptional event costs at most its own probability under its starting law times the product of the preceding bounded ratios. Using both directions, the common set $\mathcal G$ has negligible complement under every grouping and all ratios are bounded there. Its thresholds are chosen so that $1/1.1\le dQ_t/dP\le1.1$. On it the ratios minus one cost $O_k(\beta\sqrt{L_0})$ in any fixed norm under any grouping by~\eqref{eq:CT9}, the scalar estimate and a finite telescope.

To normalize use $dP=c e^{-J}dQ_t$ on the good set. The expansion of the exponential through its square gives~\eqref{eq:CT10}. Write $J=M+A_{\rm fv}$, $M=\int l\,dB$ and $A_{\rm fv}=\int(F_*+|l|^2/2)$, with $\|A_{\rm fv}\|_{k,Q_t}\le C_{*,k}\beta^2L_0$ by~\eqref{eq:CU13},~\eqref{eq:CU15},~\eqref{eq:CT8}. On $\mathcal G$ the exponential remainder is bounded by $C|J|^3$. Thus
\begin{equation}
 c^{-1}P[\mathcal G]=1-\mathbb E_{Q_t}[A_{\rm fv}]+\tfrac12\mathbb E_{Q_t}[M^2]+O_*(\beta^3L_0^2).
\end{equation}
The martingale isometry cancels the bracket in $A_{\rm fv}$ before the logarithm is taken. Contributions outside the good set use the two negligible probabilities for the normalization and the true higher moments for polynomial terms. In particular $|\log c|\le C_*\beta^2(1+\log S_2(t))$.

The comparison~\eqref{eq:CT11} on the endpoint logs improves on direct Cauchy--Schwarz with~\eqref{eq:CT9}. Truncate both tests at $\beta^{-\tau/4}$. The omitted parts cost every power by taking sufficiently high fixed moments, since under $P$ either log has fixed norms $O_k(L_0)$ by Cauchy--Schwarz on its tails with~\cite[(2.8)]{PP1} and~\eqref{eq:MF5}. The tail transfer in~\eqref{eq:CT9} gives the same under $Q_t$. For the first line apply the bounded past-test version of~\eqref{eq:CT7} with loss $\tau/2$. For the second multiply the absolute difference bounding $|c-1|$ in \cref{res:CT7} by the bounded test. At fixed fresh history $\mathbb E_{\rm old}[K^0_{s,t}u(0)]=1$, and $V_t W_t=cU_t$, proving~\eqref{eq:CT11}.

For~\eqref{eq:CT12} apply the first line of~\eqref{eq:CT11} at $v$ and the second on the segment ending there at the cut $s$, and use~\eqref{eq:CT10}. The first equality includes $\log c_{s,v}$, absorbed by~\eqref{eq:CT10}. Nonnegativity of relative entropy of the full tilt against any shorter restart, followed by the second line of~\eqref{eq:CT11}, gives the middle bound. Subtract the first identity at $s+b$ from that at $s+a$. The entropy terms are $\mathcal H_{s+a}-\mathcal H_{s+b}+\mathcal H_b-\mathcal H_a$. Almost monotonicity and $Q_1\ge\mu|d|^2/2$ in the actual-drift increment yield the last inequality with coefficient $2/(\lambda\mu)$ independent of the cap.
\end{proof}

\section{Controlling displacements about their own means}\label{sec:6}

\subsection{A simultaneous bootstrap for the centered displacement}

Define
\begin{equation}
D_t=\operatorname{Cov}_{Q_t}[X_0]/t,\quad
 \mathcal M_j(t)=\mathbb E_{Q_t}[|e\cdot(X_0-m_t)/\sqrt t|^j]
\end{equation}
for each of the unit vectors $e=e_1,e_2,(e_1+e_2)/\sqrt2$. The moment order decreases with physical time. Put $p(t)=p_0(\max(1,N)/\max(1,t))^{10K_{\rm d}\beta^2}$ with $p_0\ge64$ fixed and arbitrarily large. Its maximum is at most $p_{\max}=p_0e^{50\pi K_{\rm d}}$ for small $\beta$, where $K_{\rm d}$ is the constant of~\eqref{eq:AU2}. Impose temporarily the bounds $\mathcal M_{p(t)}(t)\le M$ and $e^{\mathsf T}D_t e\le 2$. On any polynomial starting interval these hold with a suitable fixed $M$. Indeed use the preliminary frame on that interval and a sufficiently large spatial box. The path in the chart of~\eqref{eq:PF2} differs from a Brownian displacement by $O_{L^j}(\beta L_0^C\sqrt t)$ from its martingale coefficient and the terminal displacement of the chart. The good event transfers by~\eqref{eq:MF5}. On failure use the polynomial displacement moments of~\cite[(3.39)]{PP1}, and stop before the chart boundary, whose crossing before $t$ is negligible by the bounded drift inside and Brownian tails. Thus the centered covariance starts at $I+o(1)$ and the initial centered moments have a fixed bound.

The mean displacement is additive up to an error $\beta^{2-\tau}\sqrt t$, far below the diffusive scale. The centered moments of order $p(t)$ reproduce themselves when the time is doubled, with a small factor $2^{-p_0/2}$ coming from the normalization by $\sqrt2$. The slowly decreasing order $p(t)$ pays for the Hölder step~\eqref{eq:AU3} at each doubling.

\result{Proposition}{Bootstrap for the centered displacement}\label{res:MF9} Assume the two bootstrap bounds. Then for every fixed $\tau>0$,
\begin{equation}
|m_{r+s}-m_r-m_s|
 \le C_{*,M,\tau}\beta^{2-\tau}\sqrt{r+s}.
 \label{eq:MF9}
\end{equation}
Let $t=2s$ exceed a fixed large polynomial threshold, let $p=p(t)$ and
\begin{equation}
X'=\frac{e\cdot(X_s-m_s)}{\sqrt s},\qquad
 Y'=\frac{e\cdot(X_0-X_s-m_s)}{\sqrt s}.
\end{equation}
With $a=1+K_{\rm d}\beta^2/2$, $q=1+K_{\rm d}\beta^2$, $d'=q/(2-a)$ and $\ell=\beta^{-P_*}$, the two pure powers satisfy
\begin{equation}
\begin{aligned}
 \mathbb E_\nu[|X'|^p]&\le2\max(1,\mathcal M_{pq}(s))+o_M(1),\\
 \mathbb E_\nu[|Y'|^p]&\le10\max(1,\mathcal M_{pd'}(s+\ell))
                    +o_M(1)+o(1)\mathcal M_p(s).
 \end{aligned}
 \label{eq:MF10}
\end{equation}
The constants two and ten are absolute, with the threshold for $\beta$ depending on $p_{\max}$ and $M$. Consequently
\begin{equation}
\mathcal M_p(t)\le (12+o(1))2^{-p_0/2}M
            +C_{p_{\max}}M^{1-1/(p_{\max}-2)}+o_M(1),
\end{equation}
which improves the higher-moment condition strictly for a sufficiently large fixed $M$.

\begin{proof}
For~\eqref{eq:MF9}, apply~\eqref{eq:CT7} to the displacement divided by $\sqrt{r+s}$ after subtracting $(m_r+m_s)/\sqrt{r+s}$. Its $1+\zeta$ norm under $\pi$ is uniformly bounded. Truncate at $e^{A/\beta^2}$ so the cost is exponentially small by the crude high moments on both sides, then take $J$ in~\eqref{eq:CT7} larger than $A$. The product-law expectation vanishes before truncation. The resulting estimate is valid with arbitrarily small fixed $\tau>0$.

Write $l=\beta^{-P_*}$, increasing $P_*>4$ if necessary. For this argument $r=s=t/2$ and $t$ exceeds a large polynomial threshold, so $l\le s/10$. In particular $\rho$ is the selected law of the position $z$ at fresh time $l$ under the fresh tilt $V_r$. Denote by $\widetilde\rho$ the law retaining the position and the noise after $l$ but independently redrawing all fresh noise through $l$. Both laws leave the earlier noise through physical time $s$ independent. There is a set $E$ depending only on $z$ and the fresh history such that
\begin{equation}
\rho(E^c)=O_j(\beta^j)\quad\text{for every fixed }j,\qquad
 \mathbf 1_E d\rho\le 2d\widetilde\rho,\qquad
 V_l(z)\ge1/2\quad\text{on }E .\label{eq:AU5}
\end{equation}

The ratio failure is negligible by \cref{sec:3}. Under redraw $V_l(z)$ has the ordinary flat law. Its lower failure is negligible by~\eqref{eq:PF2} and~\eqref{eq:MF5}, and the density comparison transfers this bound.

For the higher moments, $X'$ and $Y'$ are independent centered copies under $P$. Truncate the powers at $e^{A/\beta^2}$ with $A$ large relative to $p_{\max}$. The tail is exponentially small by~\cite[(3.39)]{PP1} at order $2p_{\max}$ or higher. Choose clipping and failure exponents in~\eqref{eq:AU3} and~\cite[(4.112)]{PP1} afterwards. The bound $W_l\le M_z^*D_z$ from~\cite[(4.93)]{PP1} has polynomial second norm by~\cite[(3.40)]{PP1}, so Hölder with $a<3/2$ absorbs simultaneous failures even after raising the truncation level to $q$. On success use $W_l\le\sup_{C_z}u+O(e^{-c\beta^{-3}})$ as in~\cite[(4.115)]{PP1}.

For the later displacement take $\phi(y)$ to be the truncated projected power at $(y-x-m_s)/\sqrt s$. By Jensen, $Y^q\le K^u_{0,l}\phi^q$. On the simultaneous event the first polynomial interval stays inside $C_z$ up to a superexponential error. Thus one can replace the test by $(|e\cdot(z-x-m_s)|/\sqrt s+\varrho_0/\sqrt s)^{p q}$ for an upper bound, where $\varrho_0$ is the radius of $C_z$. Drop the simultaneous restrictions in that positive bound. The earlier expectation of $\sup_{C_z}u$ is $1+O(\beta^{.95})$ by~\cite[(3.40)]{PP1}, and its second norm is polynomial. Interpolation gives $\mathbb E[(\sup_{C_z}u)^a]\le1+o(1)$. The $p q$ norm at $z$ under $\rho$ is at most $\mathcal M_{p q}(s)^{1/(p q)}+o(1)$ by~\cite[(3.39)]{PP1} on the first length $l$ and the identity $\rho K^0_{0,l}=q_r^x$. Here the polynomial threshold for $t$ is taken large enough that $\varrho_0/\sqrt s$ and the selected normalized short displacement are polynomially small. Uniformly for $j$ in a fixed bounded interval above one, $(u+o(1))^j\le (1+o(1))\max(1,u^j)$ for $u\ge0$. Then~\eqref{eq:AU3} and $c=1+o(1)$ yield the first inequality.

For the earlier displacement let $\phi(y)$ be the conditional expectation under the earlier transition from $y$ of the truncated power of $e\cdot(X_0-y-m_s)/\sqrt s$. This is a test depending on the earlier noise. On $E$ use~\eqref{eq:AU5} and the exact identity
\begin{equation}
W_l(z)=c_{s,s+l}\,U_{s+l}(z)/V_l(z),\qquad
 c_{s,s+l}=M_{s+l}/(M_sM_l)=1+o(1).
\end{equation}

After bounding $V_l(z)^{-1}$ by two, drop $E$ and all other restrictions in the positive redrawn integral. The concatenated actual history through $s+l$ under $\widetilde\rho$ is independent of $z$ and has its ordinary law. Jensen inside the two path transitions, followed by Hölder with exponents $1/(a-1)$ and $1/(2-a)$, gives
\begin{equation}
\begin{aligned}
 \mathbb E[\rho[\mathbf 1_E W_l^aY^q]]
 &\le 2(2c_{s,s+l})^a\,\mathbb E\left[
 U_{s+l}(z)^a\,\mathbf E_z\big[
 |e\cdot(X_0-X_s-m_s)/\sqrt s|^{p q}\big]\right]\\
 &\le 2(2c_{s,s+l})^a S_2^{2(a-1)}
 \left(\mathbb E_{Q_{s+l}}[|e\cdot(X_0-X_s-m_s)/\sqrt s|^{p d'}]\right)^{2-a}.
 \end{aligned}
\end{equation}

In the first line $z$ can be any deterministic point by stationarity, and $\mathbf E_z$ samples the full backward path from $(s+l,z)$. For the second line write $U^a=(U^2)^{a-1}U^{2-a}$. The last moment to power $1/(p d')$ is at most
\begin{equation}
\sqrt{1+l/s}\,\mathcal M_{p d'}(s+l)^{1/(p d')}
 +\big(C_{p_{\max}}(\sqrt l+\beta l)+|m_{s+l}-m_s|\big)/\sqrt s
\end{equation}
by~\cite[(3.39)]{PP1}. The last term is $o(1)$ by~\eqref{eq:MF9} and $|m_l|\le C\beta l$. The first prefactor in the preceding expectation bound tends to four.

On $E^c$ intersected with the simultaneous event, $W_l^{a-1}\le C$ by the exponential logarithm cap, while $Y^q\le e^{AK_{\rm d}}Y$. Apply~\cite[(4.37), (4.21)]{PP1} as in~\cite[(4.115)]{PP1} to get
\begin{equation}
W_l K^u_{0,l}\phi(z)
 \le C\beta^{-.02} P_{(1+\delta)l}(u\phi)(z)
      +O(e^{-c\beta^{-3}}).
\end{equation}

Remove the simultaneous restrictions inside the positive term. Since $E^c$ is measurable in the fresh variables alone, the past expectation in this last bound is at most $\mathcal M_p(s)$ by stationarity. Its coefficient $C\beta^{-.02}\rho(E^c)$ is negligible. The exceptional earlier environments are thus integrated with their own weight, at no exponential loss. Formula~\eqref{eq:AU3} gives the second bound of~\eqref{eq:MF10}.

The mixed powers are bounded by~\eqref{eq:CT7} and interpolation. Take $(p_{\max}-1)(1+\zeta)<p_{\max}$. In
\begin{equation}
|x+y|^p\le|x|^p+|y|^p+C_{p_{\max}}(|x|^{p-1}|y|+|x||y|^{p-1})
\end{equation}
the mixed expectations under $P$ have size $O(M^{(p-3)/(p-2)})$ by the second moment and independence. The error under the true law is $o_M(1)$ after truncation and~\eqref{eq:CT7}. Also $p(s)\ge pq$, $p(s+\ell)\ge pd'$. Replacing $(X'+Y')/\sqrt2$ by the true centered displacement costs $o_M(1)$ in its $p$th moment by~\eqref{eq:MF9}, Minkowski and the bounds just obtained. This gives the last display of the proposition.
\end{proof}

The covariance bound of the bootstrap is improved in \cref{res:CR1}.

A constant transport term is removed by translating the noise. Hence the slope integrated along the tilted path is centered, and it has Gaussian exponential moments on the scale $\sqrt t$.

\result{Lemma}{Control of the integrated slope}\label{res:slope} For every $t$ one has $\mathbb E_{Q_t}[\int_0^t p_v(X_v)\,dv]=0$. After decreasing $\mu$ so that $\mu/2<\lambda$, for every unit vector $e$ and real $a$,
\begin{equation}
\mathbb E_{Q_t}[\exp\!\left(\frac{\mu a}2\int_0^t e\cdot p_v(X_v)\,dv\right)]
 \le e^{a^2t/2} .
\end{equation}
In particular the integrated slope divided by $\sqrt t$ has bounded moments of every fixed order. Also $|m_t|\le C\beta^2 t$.

\begin{proof}
Add to~\eqref{eq:PF1} a constant transport $a e\cdot \nabla H$. Its terminal expected exponential is unchanged by the isometry of deterministic translations of the white noise at its own times. Differentiate this identity at zero as in~\cite[Sect.~5.3]{PP1} to get $\mathbb E_{Q_t}[\int_0^t p_v(X_v)\,dv]=0$. If $D^a$ is the increment of the height, then
\begin{equation}
(\partial_v-\Delta/2-b\cdot\nabla)D^a
 \ge a e\cdot p-a^2/\mu+(\mu/4)|\nabla D^a|^2 .
\end{equation}

Apply the backward path formula to $e^{\mu D^a/2}$ with the compensating potential from this inequality. The stopped side term is nonnegative, so Fatou gives the exponential bound, by Hölder and invariance of the tilted normalization. The moment bound follows. Finally $|m_t|\le C\beta^2 t$ by the centering just proved, $|b-p|\le C|p|^2$ and~\cite[(3.39)]{PP1}.
\end{proof}

\section{The second-order likelihood and the centered source}\label{sec:7}

\subsection{The martingale test}\label{sec:7.1}

A bound on the difference of two likelihoods, followed by insertion of the test, loses the sign of a second stochastic integral. For a squared displacement we evolve its conditional first and second moments together, and their gradients give the coefficient paired with the martingale. The constant part of the second moment has no gradient, whatever its size.

Take $\tau=.002$ in~\eqref{eq:CT7},~\eqref{eq:CT12} and $t=2s$. Assume the displacement bootstrap of \cref{sec:6} through order $64$. Write
\begin{equation}
f_0(v,y)=e\cdot\big(DF(p_v(y))-(I+\beta^2\mathsf B)p_v(y)\big),\qquad
 \mathsf D_t=t^{-1/2}\left(\int_0^t f_0(v,X_v)dv-e\cdot m_t\right)
\end{equation}
in the three polarization directions. Use the original source and $m_t$ even in translated coordinates. By \cref{sec:6} the integrated slope is centered with sub-Gaussian tails on scale $\sqrt t$. The displacement identity then gives $\mathbb E_{Q_t}[\mathsf D_t]=0$ and a bounded moment of order $32$.

At the equal cut write
\begin{equation}
\Upsilon=t^{-1/2}\left(\int_0^t f_0\,dv-2e\cdot m_s\right),\quad
 Y=(\mathsf D_s^-+\mathsf D_s^+)/\sqrt2,\quad
 \Upsilon-Y=t^{-1/2}\int_s^t e\cdot(l-\beta^2 T_*d)\,dv ,
 \label{eq:CV1}
\end{equation}
with $T_*=\mathsf B-\kappa I$. The random variable $Y$ uses the restarted later history. Write $Q$ for the true law and $P$ for the product. Set
\begin{equation}
\Delta_j(s)=H_*(2^{-j}s)-H_*(2^{-j-2}s)+C_*\beta^{2-\tau},
 \qquad
 \mathcal D_s=\sum_{j\ge0}2^{-j/2}\sqrt{\Delta_j(s)}.
\end{equation}

Take $C_*$ sufficiently large in terms of~\eqref{eq:CT12}. Suppose a deterministic $B_s\ge\beta^{1+.02}$ satisfies
\begin{equation}
\|\Upsilon\|_{8,Q}\le C B_s,\qquad
 \sup_{u\le s}\|\mathsf D_u\|_{8,Q_u}\le C B_s .
 \label{eq:CV2}
\end{equation}

This is used in an induction, where the first bound is established before the second-norm recursion.

\result{Lemma}{Compensated martingale test}\label{res:CV3} Under the true backward law put $\mathfrak m_v=\int_v^t l\cdot dB$ on $s\le v\le t$. Then
\begin{equation}
\left|\mathbb E_Q\left[\Upsilon^2 \int_s^t (1-\mathfrak m_v)l\cdot dB_v\right]\right|
 \le C_*\big[\beta^2\sqrt{L_0}\, B_s^2
         +\beta^{2.45}\mathcal D_s B_s\big]+O_*(\beta^8).
 \label{eq:CV3}
\end{equation}

The integral runs in decreasing physical time. Its multiplier $1-\mathfrak m_v$ keeps the quadratic variation paired with the martingale square.

The rest of this subsection treats the initial delay, introduces the conditional moment fields of $\Upsilon$ and reduces~\eqref{eq:CV3} to a centered Hessian term. \cref{res:CV8} in \cref{sec:7.2} provides interior estimates for these fields. \cref{sec:7.3} then applies the corrector of \cref{res:CU1}.

\begin{proof}[Proof of \cref{res:CV3}: reduction]\renewcommand{\qedsymbol}{}
First consider the part through an arbitrary fixed polynomial delay after $s$. By~\eqref{eq:CT8} the norm of its martingale increment at order four is $O(\beta^2\sqrt{L_0})$. The same bound holds for the product integral since $\|\sup|\mathfrak m|\|_k\le C_{*,k}\beta\sqrt{L_0}$ at all fixed orders by~\eqref{eq:CU15},~\eqref{eq:CT8}--\eqref{eq:CT9} and the martingale inequality. Cauchy--Schwarz with~\eqref{eq:CV2} proves~\eqref{eq:CV3} for this part. In particular for $s$ below any required fixed polynomial threshold the whole bound follows. All polynomial thresholds below can be taken before this cutoff.

For the later portion write $f=f_0/\sqrt t$. Given the environment, introduce the value of the part traversed in backward time
\begin{equation}
a_v=t^{-1/2}(-2e\cdot m_s)+\int_v^t f(w,X_w)\,dw .
\end{equation}

Define conditional moment fields
\begin{equation}
S(v,y,a)=\mathbf E_{v,y}\left[a+\int_0^v f\right],\qquad
 \Theta(v,y,a)=\mathbf E_{v,y}\left[\left(a+\int_0^v f\right)^2\right]
\end{equation}
in the actual drift. Both $S(v,X_v,a_v)$ and $\Theta(v,X_v,a_v)$ are backward martingales ending at $\Upsilon,\Upsilon^2$ respectively. With $\mathcal L=\partial_v-\Delta/2-b\cdot\nabla$ acting at fixed $a$,
\begin{equation}
\partial_a \Theta=2S,\qquad \partial_a S=1,\qquad
 \mathcal L S=f,\qquad \mathcal L \Theta=2f S .
 \label{eq:CV4}
\end{equation}

Their martingale integrands are the physical gradients at fixed $a$, denoted on the path by $h_S,h_\Theta$. In particular
\begin{equation}
\left\|\left(\int |h_S|^2\right)^{1/2}\right\|_{8,Q}\le C B_s,
 \qquad
 \left\|\left(\int |h_\Theta|^2\right)^{1/2}\right\|_{4,Q}\le C B_s^2 .
 \label{eq:CV5}
\end{equation}

The supremum norms in probability of the two martingales have the corresponding bounds as well. The joint law of the noise is tilted before the auxiliary path begins. Hence all these conditional identities are valid with that tilt.

Clip the argument of $f_0$ smoothly at radius $\beta^{-2}$, unchanged within half that radius. By~\cite[(3.39)]{PP1} and Minkowski the error in $\Upsilon$ costs $C_k\sqrt t\,e^{-c_k\beta^{-4}}$ in every fixed norm. The clipped fields at accumulated values are bounded by $e^{C/\beta^2}$. On simultaneous success the clip is inactive on the local slab. Away from the initial face the local gradient estimate on~\eqref{eq:CV4}, differentiated once more on retained cores, bounds the required derivatives by $e^{C'/\beta^2}$. For stopping use the growing balls of~\cite[(3.13)]{PP1}. If $\Upsilon_c$ denotes the clipped terminal variable, the martingale inequality applied to the difference bounds the fourth norm of the square root of the bracket for the martingale with terminal value $\Upsilon_c^2-\Upsilon^2$ by $C\|\Upsilon_c-\Upsilon\|_{8,Q}\|\Upsilon_c+\Upsilon\|_{8,Q}$. Thus clipping changes the tested pairing by less than every power of $\beta$.

By conditional covariation it remains to bound the true expectation of
\begin{equation}
\int_s^t (1-\mathfrak m_v)\, l\cdot h_\Theta\,dv.
 \label{eq:CV6}
\end{equation}

Truncate $\mathfrak m_v$ by a smooth function equal to the identity up to absolute value $\beta^{.95}$, bounded by $2\beta^{.95}$, with first derivative bounded by a fixed constant and second derivative by $C\beta^{-.95}$. The cost is negligible by the maximal bounds at arbitrarily large fixed orders together with~\eqref{eq:CV5} and the bracket of $\mathfrak m$. Denote the truncated process by $\widetilde{\mathfrak m}$. Its martingale coefficient is bounded by $C|l|$ and its drift by $C\beta^{-.95}|l|^2$. Next discard the same cores as in the proof of~\eqref{eq:CU13}, with negligible contribution by the discarded $d$ energy and~\eqref{eq:CV5}. On the remaining cores use $l=A(\widehat p)d+\beta^2 T_* d+O(\beta^m|d|)$. The errors from the last term and from a fixed number of partial terminal cores of size $O(w)$ are negligible at the required order by~\eqref{eq:CV5} and~\cite[(4.45)]{PP1} with $m\ge40$. The constant tensor term is at most $C\beta^2\sqrt{L_0}\, B_s^2$ in expectation by~\eqref{eq:CT9} and~\eqref{eq:CV5}. We are left with the centered Hessian term, which is treated in \cref{sec:7.3}.
\end{proof}

\subsection{Interior estimates for the moment fields}\label{sec:7.2}

Use the notation of~\eqref{eq:CU8} with anchor $e_0=b_0+w$, bottom $u=b_0-4w$, center $x=X_{e_0}$, core $[b_0-2w,b_0]$. Freeze $a$ at $a_{e_0}$, known at the anchor. Write $U=S(\cdot,\cdot,a_{e_0})$, $V=\Theta(\cdot,\cdot,a_{e_0})$ on the local slab. The source bound is
\begin{equation}
|f|+|\nabla f|\le F_0=C\beta^{1.97}/\sqrt t
 \label{eq:CV7}
\end{equation}
by the good core and the small-slope expansion of $z\mapsto DF(z)-z$. Estimate~\cite[(4.45)]{PP1} is imposed on the full enlarged slab. For the chart gradient $g_\Theta=\nabla_z(\Theta\circ\Psi)$ with parameter $a_v$ define $\nabla_z g_\Theta$ at fixed parameter.

The moment fields solve the same parabolic equation as the responses of \cref{sec:4.4}, now with the small source $f$. The energy estimate~\eqref{eq:CU8} therefore extends to them with an inhomogeneous term. The lemma also records a weighted bound for the frozen first moment and a gradient bound for the transition density, which are needed for one integration by parts in \cref{sec:7.3}.

\result{Lemma}{Interior estimates for the moment fields}\label{res:CV8} Use the notation of the reduction step in \cref{sec:7.1}, through~\eqref{eq:CV5}. Let $\xi>0$ be fixed and small, and write $\epsilon_*=O(e^{-c\beta^{-3}})$.

\noindent(i) The second derivatives of the second-moment field satisfy
\begin{equation}
\begin{split}
 &\mathbb E_Q[\int_{\rm core}\mathbf 1_{\rm retained}|\nabla_z g_\Theta|^2\,dv]\\
 &\qquad\le C_\xi\beta^{-\xi}\left[
   w^{-1}\mathbb E_Q[\int_{u}^{e_0}|h_\Theta|^2\,dv]
   +w F_0^2 (B_s^2+w^2 F_0^2)\right]+O(e^{-c\beta^{-3}}).
 \end{split}
 \label{eq:CV8}
\end{equation}
Here the retention indicator includes the spatial cutoffs as in \cref{sec:4.6}. The corresponding bound for $g_S$ uses $h_S$ and $w F_0^2$ in the second term.

\noindent(ii) Take a deterministic weight $p_{1.12(e_0-v)}(y-x)$ in place of the anchoring kernel, integrate over $y$ and then average over the anchor and its good event. At the displayed spatial arguments use the frozen $U$. With the local restrictions understood,
\begin{equation}
\begin{aligned}
 \mathbb E_Q[\int_{\rm core}\int p_{1.12(e_0-v)}(y-x)|U_v(y)|^2\,dy\,dv]
   &\le C_\xi\beta^{-\xi} w(B_s^2+w^2 F_0^2)+\epsilon_*,\\
 \mathbb E_Q[\int_{\rm core}\int p_{1.12(e_0-v)}(y-x)|d_v(y)|^2\,dy\,dv]
   &\le C_\xi\beta^{-\xi}\mathbb E_Q[\int_u^{e_0}|d|^2\,dv]+\epsilon_* .
 \end{aligned}
 \label{eq:CV9}
\end{equation}
(iii) Let $k_v(y)$ be the density of $K_{v,e_0}(x,dy)$ at the intermediate variable. On the inner ball and throughout the core,
\begin{equation}
|k_v(y)|+\beta^{-.9}|\nabla_y k_v(y)|
   \le C_\xi\beta^{-\xi}p_{1.12(e_0-v)}(y-x)+O(e^{-c\beta^{-3}}).
 \label{eq:CV10}
\end{equation}

\begin{proof}
To prove~\eqref{eq:CV8}, condition at the anchor on its good event. Let $S_*=S(e_0,x,a_{e_0})$, $\Theta_*=\Theta(e_0,x,a_{e_0})$ and put
\begin{equation}
V_S=P_{4.8w}|U_u-S_*|^2(x),\qquad
 V_\Theta=P_{4.8w}|V_u-\Theta_*|^2(x).
\end{equation}

All tests can be restricted to the enlarged local ball. On the path staying there, $|a_v-a_{e_0}|\le5w F_0$. Thus the lower heat comparison as in~\eqref{eq:CU8}, the martingale square identities and the two polynomial identities in~\eqref{eq:CV4} give
\begin{equation}
\begin{aligned}
 V_S&\le C_\xi\beta^{-\xi/4}
     \Big(\mathbf E_{e_0,x}\Big[\int_u^{e_0}|h_S|^2\,dv\Big]+w^2 F_0^2\Big)+\epsilon_*,\\
 V_\Theta&\le C_\xi\beta^{-\xi/4}
     \Big(\mathbf E_{e_0,x}\Big[\int_u^{e_0}|h_\Theta|^2\,dv\Big]+
      w^2 F_0^2(\mathbf E_{e_0,x}[|S(u,X_u,a_u)|^2]+w^2 F_0^2)\Big)+\epsilon_* ,
 \end{aligned}
\end{equation}
where $\epsilon_*=O(e^{-c\beta^{-3}})$. The side errors use the clipped fields. For $v\in[b_0-2.1w,b_0]$ and interior $y$, propagating the bottom fields at the frozen parameter gives
\begin{equation}
\begin{aligned}
 |U_v(y)-S_*|&\le K_{u,v}|U_u-S_*|(y)+5w F_0+\epsilon_*,\\
 |V_v(y)-\Theta_*|&\le K_{u,v}|V_u-\Theta_*|(y)
              +10w F_0 K_{u,v}|U_u|(y)+25w^2 F_0^2+\epsilon_* .
 \end{aligned}
\end{equation}

This is the conditional expansion of the first and second powers including the integral of $f$ from $u$ to $v$. Using~\cite[(4.37)]{PP1} and Gaussian Cauchy--Schwarz gives the analogue of~\eqref{eq:CU9} with the extra bottom terms shown.

Apply the chart $W^{2,1}_2$ estimate from~\eqref{eq:CU8} with right sides $f,2fU$ respectively. In addition to the $w^{-2}$ times the squared oscillation integral this costs the integral of the square of the source, with no additional scale factor. Weighting by the upper heat bound and composing as in~\eqref{eq:CU9} gives
\begin{equation}
C_\xi\beta^{-\xi/2}\left[
 w^{-1} V_\Theta+w F_0^2(V_S+|S_*|^2+w^2 F_0^2)\right]+\epsilon_*
\end{equation}
for the conditional derivative integral for $V$, and $C_\xi\beta^{-\xi/2}(w^{-1}V_S+w F_0^2)+\epsilon_*$ for $U$. The change back to the actual parameter in the second derivative of $\Theta$ uses $D_z^2(\Theta\circ\Psi)(a_v)-D_z^2(V\circ\Psi)=2(a_v-a_{e_0})D_z^2(U\circ\Psi)$. After expectation,~\eqref{eq:CV5} bounds every additional term as in~\eqref{eq:CV8}, proving that estimate.

The same argument gives~\eqref{eq:CV9}. In the first line use the propagated bound for $U$ directly. For the second use the interior first derivative estimate on the squared oscillation in~\eqref{eq:CU9} for the height difference, with factor $w^{-1}$ in squared norm. In moving the testing weight to the outer boxes one can use variance $1.16(e_0-v_0)$ since the time bin length is $.01w$. The largest sum with the bottom variance is $1.16(3w)+.6(2w)=4.68w<4.8w$. As before use the bound of the bottom variance by the corresponding martingale energy.

For~\eqref{eq:CV10} use the full density so that paths which leave the patch and return are included. In elapsed time $q=e_0-v$, write $k(q,y)=k_v(y)$. The following interior estimate uses only $|b|\le C$ in the indicated box,
\begin{equation}
k(q,y)\le C\int_{q-2}^q\int_{B_2(y)} k(a,z)\,dz\,da .
\end{equation}

Indeed apply a smooth space-time cutoff $\eta$ vanishing at the sides and bottom to the forward equation. The source for $\eta k$ relative to the heat equation is
\begin{equation}
-\nabla\cdot[(\eta b+\nabla\eta)k]
 +(\partial_q\eta+\tfrac12\Delta\eta+b\cdot\nabla\eta)k .
\end{equation}

The heat kernel and its gradient on elapsed lags $(0,2)$ are in space-time $L^{5/4}$. For the gradient the integral near zero is bounded by $C\int_0^2 a^{-7/8}\,da$. Young's inequality on five nested boxes, each cutoff equal to one on the next box, raises the space-time integrability from $1$ through $5/4,5/3,5/2,5$ to $\infty$. This proves the bound. Apply~\cite[(4.37)]{PP1} to the ball at each of the indicated times. Its fixed radius and the two units of lag variation are absorbed by the variance margin in $p_{1.03q}$. The variance margin covers the preceding $\tau_0+2$ units for $\tau_0=\beta^{-1.8}\ll w$.

In elapsed time the density satisfies the forward equation with drift term $-\nabla\cdot(b k)$, with $\|b\|_\infty+\|\nabla b\|_\infty=O_{L_0}(\beta)$ on this patch. On a spatial enlargement by $\beta^{-2}$ about $y$ over the preceding $\tau_0$ units the density supremum is bounded by $B_y=C_\xi\beta^{-\xi}p_{1.12(e_0-v)}(y-x)+O(e^{-c\beta^{-3}})$ since $\beta^{-2}\ll\sqrt w$. The interior unit gradient estimate applied in nondivergence form with source $-(\nabla\cdot b)k$ gives a gradient bound $C B_y$ on a unit shrinkage, allowing one extra time unit at the start. Multiply the equation by a spatial cutoff in this enlargement, equal to one in the inner half. At the center its gradient Duhamel formula from lag $\tau_0$ has initial cost $C\tau_0^{-1/2}B_y$. For the divergence source at lags $1\le l\le\tau_0$ use $\|D^2 p_l\|_1\le C/l$, and below one transfer the second derivative to $bk$ using the unit gradient bound. The cost is $O_{L_0}(\beta) B_y$. The cutoff terms are bounded by the same unit estimate times the heat tail at distance $\beta^{-2}/2$, which is smaller than every power. This proves~\eqref{eq:CV10}. Only the tested density on the interior is differentiated, so no derivative of the exit probability is required.
\end{proof}

\subsection{Proof of the martingale test}\label{sec:7.3}

The remaining term is the expectation of~\eqref{eq:CV6} with $l$ replaced by $A(\widehat p)d$ on retained cores. The product rule with the corrector produces only derivatives of the two gradient factors, except for one source term. In that term the factor $S$ is frozen at the anchor, and a spatial integration by parts moves the derivative from $f$ to the transition density.

\begin{proof}[Proof of \cref{res:CV3}: conclusion]
Take $s$ above a polynomial threshold so that $w^2F_0\le\beta^{20}$. Use whole bumps inside the later region. At its lower end absorb overlapping bumps into~\eqref{eq:CT8} with deterministic residual weight. At the upper end combine $|d|\le C\beta^m$ on success with~\eqref{eq:CV5} over $O(w)$ time, avoiding pointwise moment estimates on $h_\Theta$.

On the retained path write $g=\nabla_z Z_{\rm ht}$ for the chart gradient of the height difference $Z_{\rm ht}$ and $G=g_\Theta$ for the chart gradient of the second moment. Thus $d=J_{\rm ch}^{\mathsf T}g$, $h_\Theta=J_{\rm ch}^{\mathsf T}G$ with $J_{\rm ch}=\nabla\Phi$. A product of the tensor $J_{\rm ch} A(\widehat p) J_{\rm ch}^{\mathsf T}$ with $g,G$ is the leading term in~\eqref{eq:CV6}. Use the corrector~\eqref{eq:CU1} and apply the backward product rule to
\begin{equation}
\theta(v)\, C_{ij}\, g_i G_j\, (1-\widetilde{\mathfrak m}_v)
\end{equation}
with the spatial cutoff on the local patch, conditional on the environment and anchor. Summation over $i,j$ is understood. The additional drift of the chart is $O(\beta^m)$ with derivative $O(\beta^m)$. For $g$ one has~\eqref{eq:CU10}. For $G$,~\eqref{eq:CV4} and variation of $a_v$ cancel the term $2f\nabla_z S$ exactly. Apart from sign of time orientation its drift therefore has the form
\begin{equation}
O_{L_0}(\beta)|\nabla_zG|+O(\beta^m)|G|
            +2S(v,X_v,a_v)\,\nabla_z f .
 \label{eq:CV11}
\end{equation}

Here the first two terms indicate bounds componentwise. Its martingale coefficient is bounded by $C|\nabla_z G|$. All formulas apply after the indicated localization, with integrable martingales from the local bounds on derivatives.

To see the cancellation set $\alpha=a_v$, $m'=\mathfrak m_v$, $a^{ij}=(J_{\rm ch}J_{\rm ch}^{\mathsf T})_{ij}$, $b_{\rm ch}=J_{\rm ch}(b-\widehat b)$ and $l_{\rm ch}=J_{\rm ch}l$. Pull coefficients and fields back by $\Psi$. The negative drift operator in elapsed time is
\begin{equation}
\mathscr D=\partial_v-\tfrac12 a^{ij}\partial_{ij}-b_{{\rm ch},i}\partial_i
      -f\partial_\alpha-l_{{\rm ch},i}\partial_{i m'}
      -\tfrac12|l|^2\partial_{m'm'} .
\end{equation}

The mixed derivative has coefficient $-l_{\rm ch}$ because the same Brownian motion drives the chart and $\mathfrak m$. The moment equation is $\mathscr D \Theta=0$. Differentiation at fixed $\alpha$ gives the exact identity
\begin{equation}
\mathscr D G_j=\tfrac12(\partial_j a^{ik})\partial_i G_k
           +(\partial_j b_{{\rm ch},i})G_i+2S\partial_j f .
\end{equation}

In particular no term $2f\partial_jS$ occurs. If $D$ is the product of the time bump, spatial cutoff, corrector and the two gradient factors, and $\varphi$ is the smooth truncation of the martingale variable, then
\begin{equation}
\mathscr D[D(1-\varphi(m'))]-(1-\varphi(m'))\mathscr D D
 =\varphi'(m')l_{\rm ch}\cdot\nabla_z D+
   \tfrac12\varphi''(m')|l|^2D .
\end{equation}

Condition at $e_0$ on the environment and the traversed path, including $\mathfrak m_{e_0}$ and $a_{e_0}$. Retention is then fixed. First stop the local stochastic integrals at bracket level $N_{\rm loc}$. On the compact patch the clipped derivative bounds and bounded derivatives of $\varphi$ give square integrability for fixed $\beta$, so let $N_{\rm loc}\to\infty$ before summing. No restriction on future increments of $\mathfrak m$ enters the product rule. On retained patches the first term gains $C\beta^m$ and the second gains $C\beta^{2m-.95}$ before the gradient estimates in~\eqref{eq:CV12}.

Group the cores by their distance from the cut into dyadic shells of length comparable to $\ell=2^{-j}s$. Enlarge the shell by a fixed number of neighboring shells so it contains all the $[u,e_0]$ for these cores. The shells below a sufficiently large polynomial threshold were treated by~\eqref{eq:CT8}. Write $\widetilde\Delta_j$ for the sum of the finitely many neighboring $\Delta_i(s)$. By~\eqref{eq:CT12} the expectation of the enlarged energy is bounded by $C\widetilde\Delta_j$ and $\sum_j2^{-j/2}\sqrt{\widetilde\Delta_j}\le C\mathcal D_s$. Use $L^2$ in the joint measure of path and physical time on the group of retained cores, with multiplicity bounded independently of the group. From~\eqref{eq:CU8},~\eqref{eq:CV5},~\eqref{eq:CV8},~\eqref{eq:CT12} we have for any fixed small $\xi$,
\begin{equation}
\begin{array}{ll}
 \|g\|_2\le C\sqrt{\widetilde\Delta_j},&
 \|\nabla_z g\|_2\le C_\xi\beta^{-\xi} w^{-1/2}
                                  \sqrt{\widetilde\Delta_j}+\epsilon_*,\\
 \|G\|_2\le C B_s^2,&
 \|\nabla_z G\|_2\le C_\xi\beta^{-\xi}
    \big(w^{-1/2} B_s^2+\sqrt\ell F_0 B_s\big)+\epsilon_* .
 \end{array}
 \label{eq:CV12}
\end{equation}

For terms without the explicit source in~\eqref{eq:CV12}, use the corresponding full interval bounds directly with $C\sqrt{L_0}$ in the first line, so the energy term in the second line is charged only once. If a product uses $\|\nabla_z G\|_2$, retain $w^{-1/2}(\mathbb E_Q[\int_{\rm enlarged}|h_\Theta|^2])^{1/2}$ in place of $w^{-1/2}B_s^2$ and sum these terms by Cauchy--Schwarz and bounded overlap. For instance let $E_j$ and $\Theta_j$ be the expected integrals of $|d|^2$ and $|h_\Theta|^2$ on the enlarged shell. Then
\begin{equation}
\sum_j\sqrt{E_j \Theta_j}
 \le \left(\sum_j E_j\right)^{1/2}\left(\sum_j \Theta_j\right)^{1/2}
 \le C_*\sqrt{L_0}\,B_s^2 .
\end{equation}

For the inhomogeneous part of~\eqref{eq:CV8} the number of cores is $O(\ell/w)$, so the corresponding square root costs $C_\xi\beta^{-\xi}\sqrt\ell F_0 B_s$. This is where the decay $2^{-j/2}$ enters.

The error of~\eqref{eq:CU1} costs $O_{L_0}(\beta^{2.08})\sqrt{L_0} B_s^2$. The time derivative and all other products except the last term of~\eqref{eq:CV11} cost at most
\begin{equation}
\begin{split}
 C_\xi L_0^C\beta^{-2\xi}\big[
 &(\beta^{-.16}/w+\beta^{.84}/\sqrt w)\sqrt{L_0}\, B_s^2\\
 &+\beta^{.84}\sum_j \sqrt{\widetilde\Delta_j}\sqrt\ell\,F_0 B_s\big]
       +O(\beta^8).
 \end{split}
\end{equation}

Indeed one derivative on $C$ costs $O_{L_0}(\beta^{.92})$ and one chart coefficient derivative times $C$ costs $O_{L_0}(\beta^{.84})$. The product of two gradient derivatives costs $O_{L_0}(\beta^{-.16})$ with the two factors from~\eqref{eq:CV12}. The bracket terms from the multiplier use $\sup|l|\le C\beta^m$ on the retained patches and~\eqref{eq:CV12}, and its drift is smaller still. All of these are covered by~\eqref{eq:CV3}, using $\xi=.01$ and $\sqrt\ell\,F_0=C\beta^{1.97}2^{-j/2}$.

It remains to estimate the source integral involving $C g S\nabla_z f$. Its part with the factor $\widetilde{\mathfrak m}$ costs
\begin{equation}
C L_0^C\beta^{-.16+.95}\sum_j\sqrt{\widetilde\Delta_j}
                                      \sqrt\ell F_0 B_s
\end{equation}
by the bound on the multiplier and the supremum moment of $S$. In the rest replace $S(v,X_v,a_v)$ by the frozen field $U_v(X_v)$ on each core. The additive error in this factor is at most $5w F_0$ up to leaving the local region since $\partial_a S=1$. The preceding display without $\beta^{.95}$ and with $5w F_0$ in place of $B_s$ thus bounds this error, which is negligible at the required order. On exits use the clipped field bounds and the Gaussian exit probability.

The last integral depends on the path at one intermediate point, with all other factors fixed at the anchor. Integrate by parts in that point, using $\nabla_z f=J_{\rm ch}^{-\mathsf T}\nabla_x f$ and the conditional density in~\eqref{eq:CV10}. The cutoff derivative cost is negligible. The derivative on $C$ or the inverse Jacobian costs at most $O_{L_0}(\beta^{.84})$ including the remaining factors of this pair. With $|f|\le F_0$ these terms are bounded by
\begin{equation}
C_\xi L_0^C\beta^{.84-\xi}
       \sum_j\sqrt{\widetilde\Delta_j}\sqrt\ell F_0 B_s ,
\end{equation}
by Cauchy--Schwarz, the bound on the frozen $U$ and~\eqref{eq:CV12}. When the derivative falls on $g$,~\eqref{eq:CV12} replaces the prefactor by $C_\xi L_0^C\beta^{-.16-2\xi}w^{-1/2}$. For a derivative on $U$ use $\nabla U=h_S$ on the path and~\eqref{eq:CV5}, giving $C L_0^C\beta^{-.16} F_0\sqrt{L_0} B_s$. Finally for the density derivative use~\eqref{eq:CV10} and the two bounds~\eqref{eq:CV9} with Cauchy--Schwarz in the Gaussian weight and the anchor law. The result is bounded by
\begin{equation}
C_\xi L_0^C\beta^{-.16+.9-2\xi}
    \sum_j\sqrt{\widetilde\Delta_j}\sqrt\ell F_0 B_s+O(\beta^8).
\end{equation}

At $\xi=.01$ the density derivative leaves power $1.97-.16+.9-2\xi=2.69$. The term with $\nabla U$ is absorbed by $\beta^2\sqrt{L_0} B_s^2$ since $w^2F_0\le\beta^{20}$ and $B_s\ge\beta^{1.02}$. Finally the additive errors $e^{-c\beta^{-3}}$ remain negligible over $O(e^{C/\beta^2})$ cores. This proves~\eqref{eq:CV3} with the energy charged to each shell separately.
\end{proof}

\subsection{The finite-variation term and the four-piece product}

We next compare the second moment of $\Upsilon$ in~\eqref{eq:CV1} under the two laws. Use the common ratio set $\mathcal G$ constructed after~\eqref{eq:CT9} for all groupings of the four pieces with cuts
\begin{equation}
(1-\theta)s,\ s,\ (1+\theta)s,\qquad
   \theta=2^{-m_\theta},\qquad m_\theta=\lceil4\log_2(2+L_0)\rceil .
\end{equation}

Each of these laws gives the complement negligible probability by~\eqref{eq:CT9} and the comparison under $P_0$ proved there. Ratios on the common set are bounded and their differences from one cost $O_{*,k}(\beta\sqrt{L_0})$ in every fixed norm. Write $\mathcal H_s'=H_*(2s)-H_*(\theta s)+C_*\beta^{2-\tau}$ and
\begin{equation}
h_s=\beta^2 L_0^{7/8}(1+\mathcal H_s').
\end{equation}

The drift part of the likelihood is not a martingale and has no sign. Its covariance with $\Upsilon^2$ is small for a different reason. Up to an energy counted by $\mathcal H_s'$, the drift integral depends only on a short window around the cut, while $\Upsilon$ is a sum of four nearly independent pieces of which only the two central ones see that window.

\result{Lemma}{The finite-variation term}\label{res:CV13} Under~\eqref{eq:CV2},
\begin{equation}
\left|\operatorname{Cov}_{Q}\left[\int_s^t F_*\,dv,\Upsilon^2\right]\right|
                    \le C_* h_s B_s^2+O_*(\beta^8).
 \label{eq:CV13}
\end{equation}
Let $Y_4$ be the normalized sum of the four independent centered corrections under the four-piece law $P^{(4)}$, with weights given by square roots of relative durations. Then
\begin{equation}
\|\mathbf 1_{\mathcal G}(\Upsilon-Y_4)\|_{4,Q}\le C_*\beta^{1+.1}.
 \label{eq:CV14}
\end{equation}

\begin{proof}
In view of~\eqref{eq:CU13},~\eqref{eq:CT8} and~\eqref{eq:CT9}, replace the integral by $\lambda\beta^2/2$ times $\int_s^t T_*[d,d]\,dv$ at cost $O_{L_0}(\beta^{2+.06})B_s^2$. Retain only the central pair, replacing this last integral by
\begin{equation}
D_c=\int_s^{(1+\theta)s}T_*[p^{(1-\theta)s}_v-p^s_v,
                           p^{(1-\theta)s}_v-p^s_v](X_v)\,dv ,
\end{equation}
where superscripts denote flat starts. By~\eqref{eq:CT12} at the two cuts the discarded energy and the energy of the slope replacement each have first norm $O(\mathcal H'_s)$ and by~\eqref{eq:CT9} third norm $O_*(L_0)$. Interpolation bounds their second norms by $C_*L_0^{3/4}(\mathcal H'_s)^{1/4}$. The cross term costs the square root of this bound times $C_*\sqrt{L_0}$, giving total error $C_*L_0^{7/8}(1+\mathcal H'_s)$.

We next prove~\eqref{eq:CV14}. For a split into unequal intervals of lengths $a,b$ in chronological order, write $u=a+b$. Under the true law for this interval put
\begin{equation}
\Xi=u^{-1/2}\int_a^u e\cdot(l-\beta^2 T_*d)\,dv.
\end{equation}

The initial delay contributes $O_*(\beta^2\sqrt{L_0})$ in second norm by~\eqref{eq:CT8}. For the remaining dyadic shells of lengths comparable to $b2^{-j}$,~\eqref{eq:CU14} and~\eqref{eq:CT9} give the summable bound
\begin{equation}
C_*\sum_{j\ge0}(b2^{-j}/u)^{1/2}
       \big(\beta^{2+.06}\sqrt{L_0}+\beta^{10}\big).
\end{equation}

This sum is uniform in $b/u$. Apply Cauchy--Schwarz in time and use~\eqref{eq:CU15} and~\eqref{eq:CT8}--\eqref{eq:CT9} to get $\|\Xi\|_{32}\le C_*\beta\sqrt{L_0}$. Interpolation gives $\|\Xi\|_8\le C_*\beta^{6/5}\sqrt{L_0}$ since $1/8=(1/5)/2+(4/5)/32$. Split first at $s$ and then within each half. Each split contributes $\sqrt{u/t}\,\Xi$ to the difference, with centering adjustments of order $O_*(\beta^{2-\tau})$ by~\eqref{eq:MF9}. Transfer these estimates from the corresponding laws before splitting on $\mathcal G$ by bounded ratios. This proves~\eqref{eq:CV14} even at order eight.

The variable $D_c$ has every fixed norm $O_*(L_0)$ under $Q$ by the two full-history energy bounds. Indeed the difference on the central interval is the difference of the two deviations from the same true slope. Under $P^{(4)}$ it has this bound first on the common set and then globally by negligible probabilities and polynomial higher moments under the central split law. The latter follow by the opposite increment estimate under the unweighted earlier law and the second moment bound on its density factor, as after~\eqref{eq:CT9}. Thus the covariance with $D_c$ can be changed to the covariance with $Y_4^2$ under $P^{(4)}$ at total error
\begin{equation}
C_*\big(L_0\beta^{1+.1} B_s+\beta L_0^{3/2} B_s^2\big)+O_j(\beta^j)
\end{equation}
before the factor $\beta^2$. Indeed on $\mathcal G$ apply Hölder with orders $2,4,4$ to $D_c,\Upsilon-Y_4,\Upsilon+Y_4$, then with orders $4,4,2$ to $dP^{(4)}/dQ-1,D_c,Y_4^2$. The same estimates without $D_c$ apply to the products of means. On $\mathcal G^c$ use $\Upsilon$ only under $Q$, and $Y_4$ only under $P^{(4)}$, with their eighth moments. The omitted contributions are negligible since $D_c$ has polynomial fourth moments under either law. After division by $L_0^{7/8}B_s^2$ the two errors are bounded by $C_*(L_0^{1/8}\beta^{.08}+\beta L_0^{5/8})$ since $B_s\ge\beta^{1+.02}$.

Under $P^{(4)}$ recenter each piece at the preceding endpoint in backward order. These recentered pairs of path and noise are independent by stationarity. The common translation from the last physical piece cancels in both central restarts and their evaluation positions in $D_c$. Thus $D_c$ has the central split law, justifying the moment transfer above. Write $Y_4=C_{\rm in}+C_{\rm out}$ for the central and outer sums. The outer variable is centered and independent of $(C_{\rm in},D_c)$ only after dropping the ratio restriction. Hence
\begin{equation}
\begin{aligned}
\left|\operatorname{Cov}_{P^{(4)}}[D_c,Y_4^2]\right|
 &=\left|\operatorname{Cov}_{P^{(4)}}[D_c,C_{\rm in}^2]\right|\\
 &\le \|D_c\|_{2,P^{(4)}}\|C_{\rm in}\|_{4,P^{(4)}}^2
 \le C_*L_0\theta B_s^2 .
\end{aligned}
\end{equation}

Each central summand has coefficient $\sqrt{\theta/2}$. This proves~\eqref{eq:CV13}.
\end{proof}

\subsection{The second-moment recursion}

To second order the density of the split law contributes three terms to a tested difference: the compensated martingale of \cref{res:CV3}, the centered drift integral of \cref{res:CV13} and a remainder of order $\beta^3$.

\result{Lemma}{Second-order expansion of the likelihood}\label{res:CV15} Write $\mathfrak m_{\rm tot}=\int_s^t l\,dB$ for $\mathfrak m_s$. On $\mathcal G$,
\begin{equation}
1-c e^{-J}
  =\mathfrak m_{\rm tot}+\int_s^t F_*\,dv-\mathbb E_Q[\int_s^t F_*\,dv]
       -\tfrac12\left(\mathfrak m_{\rm tot}^2-\int_s^t|l|^2\,dv\right)
       +\mathcal R,\quad
 \|\mathbf 1_{\mathcal G}\mathcal R\|_{2,Q}\le C_*\beta^3 L_0^2 .
 \label{eq:CV15}
\end{equation}
Consequently, for an endpoint test $f$ with conditional martingale integrand $h_f$ and bounded fourth moment under both laws,
\begin{equation}
\mathbb E_Q[f]-\mathbb E_P[f]
 =\mathbb E_Q[\int (1-\mathfrak m_v)l\cdot h_f\,dv]+\operatorname{Cov}_Q\left[\int F_*\,dv,f\right]+O_*(\beta^3L_0^2).
 \label{eq:CA1}
\end{equation}

\begin{proof}
Expand $1-\mathsf L^{-1}$ on $\mathcal G$, using $dP/dQ=c e^{-J}$ and~\eqref{eq:CT10}. Put $A=\int_s^t F_*\,dv$, $V=\int_s^t |l|^2\,dv$, $D=A+V/2-\log c$. Then $J-\log c=\mathfrak m_{\rm tot}+D$ and $\|D\|_{4,Q}=O_*(\beta^2L_0)$ by~\eqref{eq:CT8}--\eqref{eq:CT10} and~\eqref{eq:CU13}--\eqref{eq:CU15}. Only on $\mathcal G$ do we expand the exponential. Since $|J-\log c|$ is bounded there, Taylor and Hölder give
\begin{equation}
\begin{aligned}
\|\mathbf 1_{\mathcal G}\mathcal R\|_{2,Q}
 &\le C\left(\|J-\log c\|_{6,Q}^3+\|\mathfrak m_{\rm tot}\|_{4,Q}\|D\|_{4,Q}
             +\|D\|_{4,Q}^2\right)\\
 &\quad+|\log c-\mathbb E_Q[A]| .
\end{aligned}
\end{equation}

The final difference is small by~\eqref{eq:CT10}, where $\mathbb E_Q[\mathfrak m_{\rm tot}^2]=\mathbb E_Q[V]$ is used on the whole probability space. The stochastic square identity gives
\begin{equation}
\mathfrak m_{\rm tot}-\tfrac12\left(\mathfrak m_{\rm tot}^2-\int_s^t|l|^2\,dv\right)
     =\int_s^t(1-\mathfrak m_v)l\cdot dB_v .
\end{equation}

Thus~\eqref{eq:CA1} follows by covariation, removing ratio restrictions on the polynomial terms by Hölder. The martingale starts after revelation of the environment. A random initial conditional mean of the test has zero pairing with the martingale.
\end{proof}

The variance of the normalized centered source $\mathsf D_t$ is propagated through doublings of the time. Under the split law the variances of the two halves add exactly. The error of the comparison has a multiplicative part $h_s$ and an additive part governed by entropy increments. Both remain controlled over the $O(\beta^{-2})$ doublings because they are charged to dyadic shells of the entropy. The total multiplicative loss is subpolynomial.

\result{Proposition}{Second-moment recursion}\label{res:CV19} Assume the displacement bootstrap of \cref{sec:6} through order $64$ and the cap~\eqref{eq:MF5}. Then~\eqref{eq:CV2} holds at every $s$ within the provisional horizon with a deterministic $B_s\le C'\beta^{1+.015}$, and
\begin{equation}
\sup_{0<t\le n}\|\mathsf D_t\|_{2,Q_t}\le C_*\beta^{1+.015}.
 \label{eq:CV19}
\end{equation}

\begin{proof}
For the square of the \emph{full} source, only the restricted comparison under $P$ is needed. In that case~\eqref{eq:CV3} controls the exact combination in~\eqref{eq:CV15}. Applying~\eqref{eq:CV15} to $\Upsilon^2$ and removing $\mathcal G$ under $Q$ in the polynomial terms by~\eqref{eq:CV2},~\eqref{eq:CT9} gives
\begin{equation}
\mathbb E_Q[\Upsilon^2]\le
 \mathbb E_P[\mathbf 1_{\mathcal G} \Upsilon^2]+C_*\big(
 h_s B_s^2+\beta^{2.45}\mathcal D_s B_s\big)+O_*(\beta^8).
 \label{eq:CV16}
\end{equation}

The excluded error in the initial comparison is $\mathbb E_Q[\mathbf 1_{\mathcal G^c} \Upsilon^2]\le C B_s^2 Q[\mathcal G^c]^{3/4}$. For the polynomial terms, Hölder with exponents $4,2,4$ on $\Upsilon^2$, the polynomial and the exceptional indicator gives the same arbitrary power saving. The restricted remainder costs $C_*\beta^3L_0^2B_s^2$. This avoids any assumption on the full source under $P$ off $\mathcal G$ and eliminates a separate contribution from $\mathsf C$ in~\eqref{eq:CU15}.

Let $u_s=\|\mathsf D_s\|_{2,Q_s}$ and $a_s=\|\Upsilon-Y\|_{2,Q}$. Independence and centering give $\mathbb E_P[Y^2]=u_s^2$, so $\|\mathbf 1_{\mathcal G}\Upsilon\|_{2,P}\le u_s+C a_s$ by bounded ratios. The variance $u_{2s}^2$ is at most $\mathbb E_Q[\Upsilon^2]$ since a variance minimizes the squared norm over all deterministic subtractions. Hence
\begin{equation}
u_{2s}^2\le(u_s+C a_s)^2+
          C_*\big(h_s B_s^2+\beta^{2.45}\mathcal D_s B_s+\beta^8\big).
 \label{eq:CV17}
\end{equation}

Thus each doubling uses the variance centered at its own mean.

For a fixed sufficiently large polynomial delay $s_*=\beta^{-P_*}$, the bounds~\eqref{eq:CU14} and~\eqref{eq:CT8} give
\begin{equation}
a_s\le C_*\left[
 \beta^2\sqrt{L_0}\min(1,\sqrt{s_*/s})+\beta^{2+.06}\mathcal D_s+\beta^{10}\right].
 \label{eq:CV18}
\end{equation}

Indeed on lags below the delay use time Cauchy--Schwarz on the short length, with the second estimate of~\eqref{eq:CT8} and its energy estimate. On the other shells use~\eqref{eq:CU14} with~\eqref{eq:CT12}, summing the square roots of the relative lengths. The same inequalities give $\|\Upsilon-Y\|_{8,Q}\le C_*\beta^{1+.1}$ by interpolation with order $32$ as in~\eqref{eq:CV14}. No product-law norm of $\Upsilon-Y$ outside the good set is required.

Suppose $u_j\le B_s$, $\|\mathsf D_j\|_{8,Q_j}\le A B_s$ for $j\le s$ with large fixed $A$. First estimate the eighth norm of $\Upsilon$ on $\mathcal G$ using $Y$ under $P$ with ratio at most $1.1$. On the complement the centered displacement bootstrap and the Brownian and transport bounds give a negligible eighth norm, including the deterministic centering difference. The pure eighth powers of $Y$ under $P$ contribute at most $A^8 B_s^8/8$. The terms linear in either copy vanish by centering. For $2\le j\le 6$, interpolation gives $\mathbb E_{Q_s}[|\mathsf D_s|^j]\le A^{4(j-2)/3} B_s^j$. Multiplying these bounds at orders $j$ and $8-j$ costs $A^{16/3}B_s^8$. Thus
\begin{equation}
\|\Upsilon\|_{8,Q}\le
  [1.1(A^8/8+C A^{16/3})]^{1/8} B_s+C_*\beta^{1+.1}.
\end{equation}

The centering difference between $\Upsilon$ and $\mathsf D_{2s}$ costs $O_*(\beta^{2-\tau})$ by~\eqref{eq:CT7}. Taking $A$ large gives both~\eqref{eq:CV2} and $\|\mathsf D_{2s}\|_{8,Q}\le A B_s$ before the second-moment step.

We iterate~\eqref{eq:CV17}--\eqref{eq:CV18} with this eighth-moment bound. The entropy envelope $H_*$ is nondecreasing with $0\le H_*\le2\log S_2(n)\le C_* L_0$ by Jensen under the tilt. Extend $H_*$ by constancy after the provisional horizon and take $\bar k=\lceil\log_2(2+n)\rceil=O(\beta^{-2})$. For $0\le k\le\bar k$ let the superscript $[k]$ indicate a supremum over $2^{k-1}\le s\le 2^k$ within the relevant horizon. The shell increments satisfy
\begin{equation}
\Delta_j^{[k]}
 \le H_*(2^{k-j})-H_*(2^{k-j-3})+C_*\beta^{2-\tau}.
\end{equation}

Telescope in $k$ and apply Cauchy--Schwarz for each $j$. The geometric weights following~\eqref{eq:CV1} give
\begin{equation}
\sum_{k=0}^{\bar k}\mathcal D^{[k]}
 \le C_*\sqrt{\bar k+1}\,\big(L_0+(\bar k+1)\beta^{2-\tau}\big)^{1/2}
 \le C\beta^{-1-\tau/2}\sqrt{L_0} .
 \label{eq:CA2}
\end{equation}

Likewise, with $m_\theta$ defined before~\eqref{eq:CV13},
\begin{equation}
\sum_{k=0}^{\bar k} h^{[k]}
 \le C\beta^2 L_0^{7/8}
   \big(\bar k+1+(m_\theta+2)L_0+(\bar k+1)\beta^{2-\tau}\big)=O(L_0^{7/8}) .
 \label{eq:CA3}
\end{equation}

This uses $H_*(2^{k+1})-H_*(2^{k-1-m_\theta})$ to majorize the entropy difference in each supremum. The delay weight in~\eqref{eq:CV18} has sum $O(L_0)$ since $s_*$ is a fixed polynomial.

Start with $B_0=C\beta^{1+.02}$ on ages through one by~\cite[(3.39)]{PP1}. Propagate $u_v\le B_k$ and $\|\mathsf D_v\|_8\le A B_k$ through $v\le2^k$, applying the preceding eighth-moment estimate before~\eqref{eq:CV17} in each new interval.

Use $u_s\le B_k$ on the right of~\eqref{eq:CV17}, then take the square root. The inequality $\sqrt{x^2+y}\le x+y/(2x)$ with $x=B_k+C a_s$ pays for the two terms containing $B_k$, and $\sqrt{z}\le C_*\beta^4$ for $z=C_*^2\beta^8$ pays for the last term. Thus it suffices to set
\begin{equation}
B_{k+1}=(1+C_* h^{[k]})B_k+
      C_*\big(a^{[k]}+\beta^{2.45}\mathcal D^{[k]}+\beta^4\big).
\end{equation}

By~\eqref{eq:CV18},~\eqref{eq:CA2} and~\eqref{eq:CA3},
\begin{equation}
\max_{k\le\bar k+1} B_k
 \le C_*\left(\beta^{1+.02}+\beta^2L_0^{3/2}
              +\beta^{1+.06-\tau/2}\sqrt{L_0}+\beta^2\right)
      e^{C_* L_0^{7/8}}
 \le C'\beta^{1+.015}.
\end{equation}

Here $\tau=.002$. The calculation only requires~\eqref{eq:CV17} at ages covered by the provisional moment bounds. A fixed shell cost charged at every doubling is too large for this recursion.

In particular~\eqref{eq:CV19} holds. The initial power $1.02$ leaves a margin $.005$ for the factor $C_*e^{C_*L_0^{7/8}}$, since $L_0^{7/8}=o(L_0)$.
\end{proof}

\section{Shear, endpoint tests and the centered density}\label{sec:8}

\subsection{Shear}

For a fixed unit direction $e$ put
\begin{equation}
\begin{aligned}
 Y_v&=K_{0,v}(e\cdot\mathrm{id}),&
 S_v&=\int_0^v K_{u,v}(e\cdot(b_u-\lambda p_u))\,du,\\
 T_t^c&=t^{-1/2}\left(\int_0^t e\cdot(b-\lambda p)(v,X_v)\,dv-e\cdot m_t\right),
 &\langle f\rangle&=\mathbb E_{Q_t}[\int_0^t f(v,X_v)\,dv] .
 \end{aligned}
\end{equation}

In this calculation $A_{\rm sh}=D^2F-\lambda I$. Tilting the initial plane and shearing the reaction are related by a translation of the noise, which leaves the exponential mean unchanged. Differentiating this invariance twice expresses the covariance of the endpoint through the integrated source $S$.

\result{Lemma}{Shear identities}\label{res:MF16} A shear gives the following exact identities.
\begin{equation}
\begin{aligned}
 t(e^{\mathsf T}D_t e-1)
 &=\mathbb E[U_t(S_t-e\cdot m_t)^2]
   +\lambda^{-1}\langle D^2F(p)[\nabla S,\nabla S]\rangle\\
 &\quad+\lambda^{-1}\langle A_{\rm sh}[e,e]+2A_{\rm sh}[e,\nabla S]-A_{\rm sh}[\nabla Y,\nabla Y]\rangle,\\
 t\mathbb E_{Q_t}[(T_t^c)^2]
 &=\mathbb E[U_t(S_t-e\cdot m_t)^2]+\langle|\nabla S|^2\rangle .
 \end{aligned}
 \label{eq:MF16}
\end{equation}

\begin{proof}
Compare the exponential mean of the solution with initial plane $\theta e\cdot y$ at the origin and the one with zero input and reaction $F(p+\theta e)-\lambda\theta e\cdot p$. Subtract the initial affine function, then translate by $-\lambda\theta ve$ at physical time $v$, including the noise increments. The means agree at every real $\theta$. The derivatives through order two at $\theta=0$ are justified by the curvature, spatial moment and localization argument of~\cite[Sect.~5.4]{PP1}. The two first variations are $Y,S$ with common tilted mean $e\cdot m_t$. The two second variations have zero initial data and sources $D^2F[\nabla Y,\nabla Y]$ and $D^2F[e,e]+2 A_{\rm sh}[e,\nabla S]+D^2F[\nabla S,\nabla S]$. Use the first variation squared plus $1/\lambda$ times the second variation for each normalized exponential derivative divided by $\lambda^2$. By conditional martingale isometry the variance of $e\cdot X_0$ is the variance of $Y_t(0)$ in the tilt plus $\langle|\nabla Y|^2\rangle$. The integral in $T_t^c$ has the corresponding decomposition with $S$, which proves both formulas.
\end{proof}

Write $J_v=\nabla K_{0,v}\mathrm{id}$ with rows the coordinate gradients and
\begin{equation}
\mathcal T_t(D)=\frac{1}{t}\mathbb E_{Q_t}[\int_0^t J_v(X_v) D J_v(X_v)^{\mathsf T}\,dv].
\end{equation}

The first identity in~\eqref{eq:MF16} determines the endpoint covariance to order $\beta^2$. The square of the source is negligible by~\eqref{eq:CV19}, the constant test is evaluated by a redraw, and the Jacobian term by the signed estimates of \cref{sec:4}.

\result{Proposition}{Centered covariance}\label{res:CR1} Assume~\eqref{eq:MF5} and the two bootstrap bounds of \cref{sec:6}. With $D_t=\operatorname{Cov}_{Q_t}[X_0]/t$ there is a fixed $P_1$ such that
\begin{equation}
\begin{aligned}
 D_t-I&=O_{L_0}(\beta^2),&& 0<t<\beta^{-P_1},\\
 D_t-I&=\frac{\beta^2}{\lambda}\big(T_*-\mathcal T_t(T_*)\big)
           +O_*(\beta^{2+.01}),&&\beta^{-P_1}\le t\le n.
 \end{aligned}
 \label{eq:CR1}
\end{equation}
In the second line the leading tensor is bounded independently of the cap. Both bounds improve the covariance bootstrap of \cref{sec:6} strictly, so the bootstrap closes. Consequently all fixed centered displacement moment bounds hold under the second-moment cap~\eqref{eq:MF5} alone.

\begin{proof}
For each unit vector $e$ we have $|e^\mathsf T\mathcal T_t(D)e|\le\|D\|e^\mathsf T D_t e$ by the conditional martingale isometry used for~\eqref{eq:MF16}. The transport estimate bounds $T_t^c-\mathsf D_t$ by $O(\beta^2)$ in second norm, since the two slope coefficients differ by $\beta^2 T_*$. Consequently the squared norm of $T_t^c$ is $O_*(\beta^{2+.03})$. In the mixed term of~\eqref{eq:MF16}, the second norm of the selected Hessian discrepancy is $O(\beta)$ by~\cite[(3.39)]{PP1}. Its product with the root-mean-square size of $\nabla S$ is $O_*(\beta^{2+.015})$.

For the constant test in the remaining difference, use the identity
\begin{equation}
\mathbb E_{Q_t}[\int_0^t \mathsf A[p_v(X_v)]\,dv]=0.
\end{equation}

Indeed $\mathsf A$ is linear and the integrated slope has mean zero. The cubic Taylor remainder of the Hessian has mean $O(\beta^3)$. Beyond a polynomial delay use~\cite[(3.55)]{PP1} at high order and \cref{sec:3} to redraw a recent restart. The normalized quadratic polynomial has bounded second moment under both laws, so its expectation changes by $O_{L_0}(\beta)$ by the square-root density estimate. Equation~\eqref{eq:PF2} and the free covariance give $\mathsf B$ with error $O_{L_0}(\beta)$ plus inverse restart age. Choose age at least $\beta^{-1}$ and $t$ larger by a polynomial factor to absorb the initial strip where the normalized quadratic expectation is only bounded.

For the Jacobian term in the long-time regime apply~\eqref{eq:CU11} integrated as in~\cite[(4.48)]{PP1} only to $A_{\rm sh}-\beta^2 T_*$. The marked initial direction is
\begin{equation}
f(y)=\varrho_t^{-1}\operatorname{clip}(e\cdot(y-m_t),[-\varrho_t,\varrho_t]),\qquad \varrho_t=\beta^{-3}\sqrt t .
\end{equation}

Its tilted second moment is at most $2t/\varrho_t^2$. After restoring the factor $\varrho_t^2$, the main error is $C_*\beta^{2+.06}t$ and an additive error of order nine becomes $O(\beta^3 t)$. By the martingale square identity the omitted gradient energy is bounded by $\mathbb E_{Q_t}[|e\cdot(X_0-m_t)|^4]/\varrho_t^2\le C_*\beta^6 t$. Cauchy--Schwarz with the original energy $O(t)$ then gives $O_*(\beta^3 t)$ for the cross error. The initial polynomial delay $h_0$ costs $C(h_0+\beta^2 h_0^2)$ in energy by using $e\cdot X_{h_0}$ as a trial conditional mean and~\cite[(3.39)]{PP1}. Take the long-time threshold larger by a fixed polynomial factor than all these requirements. At shorter, polynomial times,~\eqref{eq:PF2} under redraw gives $\|\nabla Y-e\|_{4,Q_t}\le C\beta L_0^C$ since $Y$ is the fresh coordinate from zero. The difference of the two Hessian tests then costs $O_{L_0}(\beta^2)$ by Hölder. This gives~\eqref{eq:CR1} for a suitable fixed $P_1$. In the second line the leading tensor is bounded independently of the cap by the centered variance identity as before. Both bounds improve the covariance bootstrap strictly. With~\eqref{eq:CT7} and the varying moment argument of~\eqref{eq:MF10} this proves all fixed centered displacement moment bounds under the second-moment cap. Fixed-cutoff moments are continuous on compact intervals away from zero by the solution and diffusion formulas of~\cite[Sect.~3.1]{PP1} and domination with a higher moment. Thus the strict improvements in~\eqref{eq:CR1} and the inequality after~\eqref{eq:MF10} exclude a first crossing. No symmetry of either Taylor polynomial is used.
\end{proof}

In the remaining estimates $P_i$ in a time threshold denotes a sufficiently large positive constant.

\subsection{Testing the endpoint}

For the density comparison the test is a Borel function of the displacement. For the scalar projection it is a function of the split position multiplied by a field in the earlier environment. The argument below keeps the conditional value of this field along the backward path, and with it the covariance of the two factors.

For a split at $s$ write $Q=Q_t$, $P$ for the split law, $r=t-s$. The test $f$ can be a deterministic function of $X_0$, or a bounded function of $X_s$ and the environment through $s$. Let $Y_v(y)$ be its conditional value starting from $y$ at $v$, with the whole environment fixed, for $s\le v\le t$. Thus $Y=K_{0,v}f$ in the first case and $Y=K_{s,v} f$ in the second. Write $d=p-p^0$ as in~\eqref{eq:CT8}. Allow a fixed deterministic translation at each time, with speed $O(\beta^2)$ when using polynomial displacements.

\result{Proposition}{Tested effect of a split}\label{res:CR2} There is a sufficiently large fixed $P_2$ such that for $s,r\ge\beta^{-P_2}$ and each of the following tests,
\begin{equation}
\begin{aligned}
 \mathbb E_Q[f]-\mathbb E_P[f]
   &=\beta^2\mathbb E_Q[\int_s^t T_*[d,\nabla Y_v](X_v)\,dv]\\
   &\quad+\frac{\lambda\beta^2}2\operatorname{Cov}_Q
       \left[\int_s^t T_*[d,d](X_v)\,dv,f\right]
       +O_*(\beta^{2+.03}).
 \end{aligned}\label{eq:CR2}
\end{equation}

\par\smallskip\noindent\(\bullet\)\enspace At an equal split use any Borel function of $y=(X_0-2m_s)/\sqrt t$ bounded by $1+|y|^4$, with $m_s$ in the same coordinates.
\par\smallskip\noindent\(\bullet\)\enspace At a general split take $f=(R*(h_r w_M))(X_s)$, $h_r(y)=r p_r(y)$, $w_M(y)=\min(M,U_s(y))$, $1\le M<\infty$ fixed. The remainder constant can depend on $M$.

Here and below $p_r(y)$ with a spatial argument in a heat test denotes heat density. We use $p_v=\nabla H_v$ for the slope inside the diffusion coefficients and in $d$.

\begin{proof}
First clip the first test at $\beta^{-.005}$. By~\eqref{eq:CR1}, the high centered displacement bounds and~\eqref{eq:CT7} applied at first degree, the omitted part is negligible to every fixed power under both laws. The change of the gradient integral in~\eqref{eq:CR2} is negligible by Cauchy--Schwarz and the martingale square identity for the conditional value of the omitted part. The second test is bounded by $C M$. Expand~\eqref{eq:CV15}, removing the good-set restriction using~\eqref{eq:CT9} under $Q$ and the reverse exceptional-probability estimate following~\eqref{eq:CT9} under $P$, with the polynomial terms integrated under $Q$. The remainder is $O_*(\beta^3L_0^2)$ in the tested expectation. Equations~\eqref{eq:CU13},~\eqref{eq:CT8} and~\eqref{eq:CT9} give the covariance in~\eqref{eq:CR2} up to $O_*(\beta^{2+.06}L_0)$. The martingale in~\eqref{eq:CV15} pairs exactly to
\begin{equation}
\mathbb E_Q[\int_s^t (1-\mathfrak m_v)l\cdot\nabla Y_v(X_v)\,dv],\qquad
 \mathfrak m_v=\int_v^t l\cdot dB .
 \label{eq:CR3}
\end{equation}

The conditional value of the test is a backward martingale. For every fixed $k\ge2$ the square root of the integral of $|\nabla Y|^2$ has $k$th norm bounded by $C_k\|f\|_{k,Q}$. In particular these estimates hold uniformly in the clipping level. Smooth approximation at positive times gives the same identities for bounded Borel tests, by the martingale isometry.

Choose the deterministic polynomial initial interval in~\eqref{eq:CT8} first. Its contribution to~\eqref{eq:CR3} is bounded by
\begin{equation}
C_*\beta^2\sqrt{L_0}\left(\mathbb E_Q\Big[
           \int_{\rm init}|\nabla Y_v|^2\,dv\Big]\right)^{1/2}
\end{equation}
by~\eqref{eq:CT8}, Hölder and the maximal estimate on $\mathfrak m_v$. For the first test apply~\cite[(4.45)]{PP1} to the response divided by its uniform bound. Take the retained cylinder radius $\beta^{-m'}$ with $m'$ larger than the desired power plus the initial length exponent. A longer restart makes the slope discrepancy $o(\beta^{m'})$, so the interior gradient costs $C\beta^{m'}$. Choose $P_2$ to cover this restart. Use~\cite[(3.13)]{PP1} and transfer recent failures by \cref{sec:3} on a polynomial grid of units with spatial enlargement for the path displacements in~\cite[(3.39)]{PP1}. On the complement use higher moments of the entire bracket. Restoring $\beta^{-.005}$ leaves any fixed prescribed gain.

For the second test, conditional variance minimization bounds the root by $\|f(X_s)-f(X_{s+l})\|_{2,Q}$, with $l$ the initial length. Under $P_0$ condition on $(X_s,X_{s+l})$, which depends only on the later experiment. For each fixed convolution offset $z$ apply the earlier estimate at $X_s-z$ before multiplying by $U_s(X_s)$. At that offset the oscillation failure in~\cite[(3.40)]{PP1} is negligible since $M_z^*\ge U_s(z)$ and~\cite[(2.8)]{PP1} supplies a polynomial inverse second moment. Transfer to the tilt at $X_s$ by Cauchy--Schwarz. On success the clipped mass varies by $CM\beta^{.95}$ and $|\nabla h_r|\le C/\sqrt r$. By~\cite[(3.39)]{PP1} the displacement lies in a ball of polynomial radius except with negligible probability. Choose $P_2$ large enough that the radius divided by $\sqrt r$ is at most $\beta$. Minkowski against $|R|$ gives $CM\beta^{.95}$ under $P$. Bounded ratios on $\mathcal G$ and boundedness of the test elsewhere transfer this estimate to $Q$. In both cases the initial constant tensor term costs $O_*(\beta^3\sqrt{L_0})$ by~\eqref{eq:CT8}.

On the remaining interval use~\eqref{eq:CU11} for $g=\nabla_z Z_{\rm ht}$ and $G=\nabla_z(Y\circ\Psi)$. Apply the product rule of \cref{sec:7.3} with multiplier $1-\widetilde{\mathfrak m}_v$, using the maximal estimate to justify truncation. Now~\eqref{eq:CV11} has zero source. Each new term gains $|l|$ or $\beta^{-.95}|l|^2$, negligible by $|l|\le C\beta^m$ on retained patches. Apply~\eqref{eq:CU8} to the normalized response. By~\eqref{eq:CT9} and the square identity the errors of~\eqref{eq:CU11} total $O_*(\beta^{2+.06}L_0^C)$, allowing a further loss $\beta^{-.01}$ from the clip. Overlapping end bumps use the preceding initial estimate or the small terminal gradient. On discarded cores use Cauchy--Schwarz with the negligible $d$ energy and the bracket of $Y$. Removing $\widetilde{\mathfrak m}_v$ from the remaining term $\beta^2(1-\widetilde{\mathfrak m}_v) T_*[d,\nabla Y]$ costs $O_*(\beta^3 L_0)$. This gives~\eqref{eq:CR2}.
\end{proof}

The cancellation for correlated endpoint tests can be isolated from this calculation. It is the reason why the bracket matrix $\mathsf C$ of~\eqref{eq:CU15} contributes no further coefficient to~\eqref{eq:CR2}.

\result{Corollary}{Compensated square and equal splits}\label{res:CR4} Let $V_l=\int_s^t|l|^2\,dv$ and $\mathfrak m_v=\int_v^t l\cdot dB$ as in~\eqref{eq:CR3}. For the two classes of tests and the cuts in \cref{res:CR2},
\begin{equation}
\mathbb E_Q[(\mathfrak m_s^2-V_l)f]=O_*(\beta^{2+.03}) .
\end{equation}
At an equal split with $s\ge\beta^{-P_2}$, for every test in the first class,
\begin{equation}
\left|\mathbb E_Q[f]-\mathbb E_P[f]\right|
 \le C_*\beta^2(1+\log S_2(t)) .
 \label{eq:CR4}
\end{equation}
Linear tests give the same bound for $|m_{2s}-2m_s|/\sqrt{2s}$. The test may also be centered at the true mean in place of $2m_s$.

\begin{proof}
The square rule gives
\begin{equation}
\tfrac12\mathbb E_Q[(\mathfrak m_s^2-V_l)f]
     =\mathbb E_Q[\int_s^t \mathfrak m_v l\cdot\nabla Y_v\,dv] .
\end{equation}

Apply the product calculation in the proof of \cref{res:CR2} with multiplier $\widetilde{\mathfrak m}_v$ alone. Its derivatives have the same bounds, while the centered Hessian term has the gain of~\eqref{eq:CU11}. The constant matrix part costs $O_*(\beta^3 L_0)$ by the maximal bound on $\mathfrak m$ and the two energy bounds. On the initial interval the two martingale factors cost $O_*(\beta^3L_0)$ by~\eqref{eq:CT8} and the maximal bound. This proves the first assertion. The bound~\eqref{eq:CR4} follows from~\eqref{eq:CR2} and~\eqref{eq:CT9}. Testing at the true center in place of $2m_s$ is permitted by~\eqref{eq:CT7} at first degree.
\end{proof}

The separate expectations of $\mathfrak m_s^2 f$ and $V_l f$ need not have the improvement in the first display of \cref{res:CR4}. Thus even a nonzero $\mathsf C$ in~\eqref{eq:CU15} contributes no further coefficient to~\eqref{eq:CR2}. The different test $\Upsilon^2$ in the variance recursion requires the source estimate~\eqref{eq:CV3}. The identification of the critical label requires the return calculation below.

\subsection{Density estimates}

Let $g_t$ be the density of $(X_0-m_t)/\sqrt t$ and $G_t$ the Gaussian of covariance $D_t$ centered at zero. Under the split law the density at time $2s$ is a rescaled convolution of two copies of the density at time $s$. Convolution contracts the deviation from the Gaussian in a seminorm dual to third derivatives, so the errors of the comparison do not accumulate over the doublings.

\result{Proposition}{Centered density}\label{res:CR5} For every fixed sufficiently small $\tau>0$ and some fixed $P_3>P_2$,
\begin{equation}
\begin{aligned}
 \|g_t-p_1\|_j&\le C_{*,\tau}\beta^{2-\tau},\qquad 1\le j\le6,\quad 0<t\le n,\\
 \|g_t-p_1\|_1&\le C_*\beta^2(1+\log S_2(t)),\qquad
                    \beta^{-P_3}\le t\le n .
 \end{aligned}\label{eq:CR5}
\end{equation}
At $0<t\le1$ the first line holds at power two, including first norm weighted by $1+|y|^4$.

\begin{proof}
Here $|F(p)-\lambda |p|^2/2|\le C(|p|^3+\beta^2|p|^2)$, so \cref{imp:density} applies. Its finite telescope, including the absolute first drift insertion, gives $|q_t-p_t|\le C\beta^2p_{2t}$ in original coordinates. The rescaled mean is $O(\beta^2\sqrt t)$ by the integrated slope identity and~\cite[(3.39)]{PP1}.

For $t=2s>1$ let $\mathcal S$ scale by $1/\sqrt2$, $\tau_d$ translate a measure by $d$, and define
\begin{equation}
d_t=(2m_s-m_t)/\sqrt t,\qquad
 w_t=\tau_{d_t}\mathcal S(g_s*g_s),\qquad h_t=g_t-w_t .
\end{equation}

On the split after centering at $m_t$, apply~\eqref{eq:CT7} to every test bounded by $1+|y|^4$, truncating as for~\eqref{eq:MF9}. Thus $h_t$ has weighted variation $O_{*,\tau}(\beta^{2-\tau})$, and so do the errors $d_t$ and $D_t-D_s$ in Euclidean norm. \cref{imp:density} and~\cite[(3.39)]{PP1} give $\|g_t\|_\infty\le Ct$. If $\|g_s\|_2\le2$ then $\|w_t\|_\infty\le8$. Test~\eqref{eq:CT7} by $\operatorname{sgn}(h_t)|h_t|^5$ of the centered sum, taking $5(1+\zeta)<6$. The comparison norm is bounded by $C\|h_t\|_6^5$ by Hölder under the probability $w_t$. Taking $J$ large in~\eqref{eq:CT7} after the a priori bound $Ct+8$ gives $\|h_t\|_6\le C_{*,\tau}\beta^{2-\tau}$.

To close the induction write $E_t=g_t-G_t$. It annihilates polynomials through degree two. For the dual seminorm $\mathcal D_3$ against $\|D^3 f\|_\infty\le1$, subtract the quadratic Taylor polynomial at zero. Then $|f(y)|\le C|y|^3$. Applying the weighted bound to $h_t$ and comparing the two Gaussians using~\eqref{eq:MF9} and the covariance estimate gives
\begin{equation}
\mathcal D_3(E_t)\le2^{-1/2}\mathcal D_3(E_s)+C_{*,\tau}\beta^{2-\tau}.
\end{equation}

Indeed $E_t-w_t+\tau_{d_t}G_s$ annihilates quadratics as well. In the remaining difference expand $g_s*g_s-G_s*G_s=E_s*g_s+G_s*E_s$. Translation and convolution by a probability preserve the derivative bound, and the scale contraction is $2^{-3/2}$ on each term. Geometric iteration and monotonicity give the same order for the seminorm. With the expansion $2E_s*G_s+E_s*E_s$, smooth bounded tests by $G_s$ to get
\begin{equation}
\|E_t\|_1\le C_{*,\tau}\beta^{2-\tau}+\|E_s\|_1^2 .
\end{equation}

This preserves twice the source bound since $\beta^2 L_0=o(1)$. Young's inequality in the first expansion bounds the second norm of $w_t-\tau_{d_t}G_s$ by $\sqrt2\|E_s\|_1(\|g_s\|_2+\|G_s\|_2)$. This closes the cap $\|g_t\|_2\le2$ and gives the second-norm error. Using that error at $s$ gives the corresponding supremum error for the convolution by Cauchy--Schwarz. Interpolation and~\eqref{eq:CR1} give the first line of~\eqref{eq:CR5}.

For the better variation bound use~\eqref{eq:CR4} on doublings above $2\beta^{-P_2}$. The Gaussian covariance and translation changes are bounded by~\eqref{eq:CR4} at degrees one and two, so
\begin{equation}
\mathcal D_3(g_t-G_t)\le
  2^{-1/2}\mathcal D_3(g_{t/2}-G_{t/2})+C_*\beta^2(1+\log S_2(t)).
\end{equation}

The rough seminorm at the threshold costs at most $C_*\beta^{2-.01}$. After any fixed sufficiently large additional polynomial factor in duration the geometric remainder is smaller than $\beta^3$. The variation estimate uses the seminorm at $t/2$ and the square of the rough variation there. Increase $P_3$ to cover this factor and to exceed $P_1$. Equation~\eqref{eq:CR1} gives the Gaussian comparison at the required order, proving~\eqref{eq:CR5}.
\end{proof}

\section{Critical moments before identification of the shift}\label{sec:9}

The return integral has logarithmic length of order $\beta^{-2}$. A relative error of order $\beta^{2-\tau}$ in its kernel is therefore too large to determine the leading coefficient to bounded additive accuracy. We first prove a one-sided estimate with a larger exponential multiplier, chosen to dominate both eigenvalues of $\mathsf B$. We then transfer the resulting moments to the observation multiplier by concavity. Both steps hold for every value of the angular correction.

\subsection{Moment bounds and conditional measures}

\result{Proposition}{Flat moments}\label{res:W1} For $j=2,3$ put $p_j=\binom j2$. For every fixed bounded range of $\kappa'$ the flat normalized exponential with multiplier $\lambda'=1+\kappa'\beta^2$ satisfies
\begin{equation}
\sup_{0\le t\le N,\,x\in\mathbb R^2}\mathbb E[U_t(x)^j]
    \le C_j B^{p_j},\qquad B=\log N,
 \label{eq:W1}
\end{equation}
and for $0\le h\le t\le N$,
\begin{equation}
\mathbb E\!\left[((P_h U_{t-h})(x))^j\right]
 \le C_j\left(1+\log_+\frac{N}{1+h}\right)^{p_j}.
 \label{eq:W7}
\end{equation}

Write $\sigma(t)=4\pi-\beta^2\log(2+t)$, $d_n=\min(1,\sigma(n))$. Our bounds below the critical horizon are
\begin{equation}
S_2(n)^2\le C/d_n,\qquad S_3(n)\le C/d_n
 \qquad(0\le n\le N,\ d_n>0).
 \label{eq:W8}
\end{equation}

The bounds are uniform on increasing $T_0$ to any larger fixed constant, and include flat linear Itô mass of amplitude $\beta(1+O(\beta^2))$. Throughout the proof $S_j$ refers to the multiplier in use.

The proof occupies the rest of this section. The moments satisfy the exact return formula~\eqref{eq:UM2}, which contains the conditional measures of a cut. This subsection fixes the multiplier and the provisional bounds~\eqref{eq:SMa}. \cref{res:SMc,res:SMg} compare the conditional measures with their product form and bound the errors and the spatial increments. \cref{res:UM6} makes the errors of the normalization and of the return density integrable in logarithmic time. \cref{res:AU7,res:CR8,res:UM11} give a sharp one-sided bound for one return. \cref{sec:9.7,sec:9.8} sum the returns, remove the assumption~\eqref{eq:SMa} and pass to the target multiplier.

Choose a fixed $K>4(1+\|\mathsf B\|)$ so large that $\kappa=3K/2$ exceeds all target values of $\kappa'$. Until the final power transfer use
\begin{equation}
\lambda=1+\kappa\beta^2,\qquad \alpha=\lambda\beta.
\end{equation}

The constant $K_{\rm d}$ of~\eqref{eq:AU2} in the displacement argument is chosen separately, after this $\kappa$. On a deterministic interval $[0,n]$, $n\le N$, assume temporarily
\begin{equation}
S_2(n)\le B_*/\beta,\qquad S_3(n)\le B_{**}/\beta^2 .
 \label{eq:SMa}
\end{equation}

Constants $C$ are independent of both provisional bounds and the discount fraction below. Constants $C_*$ and the convergence in $o_*(1)$ may depend on those three choices. Estimates are uniform over positions, times and horizons through $n$. At fixed cutoff a Cameron--Martin shift changes the height at a point by at most $\beta\sqrt{tR(0)}$ times the shift norm. Gaussian concentration and~\cite[Sect.~3.1]{PP1} thus give finite continuous moments on compact time intervals.

At $0<r\le t$, $s=t-r$, put $u=U_s$, $Q_i=q_r^{x_i}$, $f_i=dQ_i/dy$, $B_i=uQ_i$, $b_i=Q_i u$, $\Gamma_i=\Gamma^{x_i}_{s,t}$ and $M_i=\Gamma_i1$. Thus $M_i$ at this cut is $\mathbb E[U_t(x_i)\mid\mathcal F_s]$. In the ratio $c=M_t/(M_sM_r)$ the time subscripts denote the deterministic flat normalizers of \cref{sec:3}. Write $T\nu=\check\chi*\nu$ and
\begin{equation}
[\nu,\nu']_R=\iint R(y-z)\nu(dy)\nu'(dz)=\langle T\nu,T\nu'\rangle_2 .
\end{equation}

For $X=(x_1,\dots,x_j)$,
\begin{equation}
F_t(X):=\mathbb E\left[\prod_i U_t(x_i)\right]
 =1+\alpha^2\sum_{i<k}\int_0^t
 \mathbb E\!\left[[\Gamma_i,\Gamma_k]_R\prod_{a\ne i,k}M_a\right]dr .
 \label{eq:UM2}
\end{equation}

The spatial variation is the backward transition in drift $DF(\nabla H)$. As in~\cite[(2.19)]{PP1} the martingale integrand is $\alpha T\Gamma_i$, of norm at most $\alpha\sqrt{R(0)}M_i$. The product rule gives~\eqref{eq:UM2} with the signed kernel.

The estimates through \cref{sec:8} give all fixed moments of $(X_0-m_r)/\sqrt r$ in the selected law at time $r$, bounded by constants independent of the caps for small enough $\beta$. The leading constants in the higher-moment inequality following~\eqref{eq:MF10} are fixed before the caps, and the covariance improvement is strict. For $p_i(y)=p_r(y-x_i-m_r)$ we have
\begin{equation}
r^{1-1/v}\|f_i-p_i\|_v\le C_*\beta^{1.99},\quad v=1,2,6,\qquad
 |\log c|\le C_*\beta^{1.99}
 \label{eq:SMb}
\end{equation}
by~\eqref{eq:CR5} and \cref{sec:5}. The common $m_r$ may depend on the multiplier. It cancels from all relative positions.

\subsection{Rough estimates with arbitrary spatial tests}\label{sec:9.2}

The conditional measure $\Gamma_i$ of a cut is compared with the product $B_i=uQ_i$ of the earlier mass and the selected density. The comparison must hold for all past-measurable spatial tests at once, because in~\eqref{eq:UM2} one conditional measure tests another.

\result{Lemma}{Rough comparison with arbitrary spatial tests}\label{res:SMc} Assume~\eqref{eq:SMa}. Fix $\theta=10^{-4}$, $\rho_r=(1+r)^{-1/2}$ and a large arbitrary $A$. There are nonnegative $T_i$, with $\|T_i\|_{L^3(\Omega)}\le C_* S_3(n)$, such that
\begin{equation}
\begin{aligned}
 |(\Gamma_i-B_i)\phi|
 &\le C_*\beta^{1.99}(B_i|\phi|)^{1-\theta}(J_\phi T_i)^\theta
     +C_{*,A}\beta^A J_\phi T_i,\\
 M_i+b_i+\mathbf 1_{r\ge1}\rho_r^{-1}
                 (\|\Gamma_i\|_2+\|B_i\|_2)&\le C_*T_i .
 \end{aligned}\label{eq:SMc}
\end{equation}

Here $J_\phi=\rho_r\|\phi\|_2$ for $r\ge1$, $J_\phi=\|\phi\|_\infty$ for $r<1$, and $J_1=1$ separately. Spatial norms of measures refer to their densities. The bound holds simultaneously for all past-measurable tests. Moreover, with $\Delta_z f(y)=f(y+z)-f(y)$,
\begin{equation}
\left\|\|\Delta_z\Gamma_i\|_2+\|\Delta_z B_i\|_2\right\|_3
 \le C_*\beta^{-3}\rho_r |z|^{1/2}S_3,\qquad |z|\le1,\quad r\ge1 .
 \label{eq:UM4}
\end{equation}
The proof also gives the comparison~\eqref{eq:UM3} prior to interpolation, which is quoted in \cref{sec:9.8,sec:11}.

\begin{proof}
For $k=1+4\delta$, $m'=1+10\delta$ with $\delta>0$ sufficiently small, put
\begin{equation}
A_i(\phi)=(Q_i u^k)^{1/k-1/m'}(Q_i[u^k|\phi|^{m'}])^{1/m'} .
\end{equation}

The comparison prior to interpolation is
\begin{equation}
|(c\Gamma_i-B_i)\phi|
 \le C_{*,\tau}\beta^{2-\tau}A_i(\phi)+J_\phi\mathcal R_i,
 \qquad \|\mathcal R_i\|_3\le C_{*,A}\beta^A S_3(n).
 \label{eq:UM3}
\end{equation}

To verify~\eqref{eq:UM3}, start with $J_\phi$ above unit lag replaced by $\rho_r(\sum_{z\in\mathbb Z^2}\sup_{z+[0,1)^2}|\phi|^2)^{1/2}$. Use~\cite[Proposition 4.11(i)]{PP1} in the form of \cref{imp:cut}, with $a=1+\delta$, $q=\ell=1+2\delta$ and $(q-a)/(q-1)=1/2$. \cref{res:FP}(ii) bounds the late term at power two, and \cref{res:FP}(iii) at exponent $m'$, with $2\omega<\tau$, bounds the initial term on good pairs at power $2-2\omega$. The short comparison tests the actual incoming mass, so translation by the common displacement preserves $\rho P=Q_i$ and every spatial norm used here. The short transition $P$ from the fresh selected center $z$ has $P[C_z]\ge1/2$ on good pairs and $\rho P=Q_i$ for the selected average $\rho$. The two good powers before roots cost $C D_k^{a-kq/m'} N_\phi^q$ and $C D_k^\ell$, where $D_k=(Q_i u^k)^{1/k}$ and $N_\phi=(Q_i[u^k|\phi|^{m'}])^{1/m'}$. Indeed $a-kq/m'>0$, $a/k<1$ permit Hölder as in~\cite[Lemma 4.10]{PP1}. After roots these bounds give $D_k^{1-k/m'}N_\phi=A_i(\phi)$.

For bad pairs use the common cell envelope of \cref{imp:cut}. Its $L^{8/5}(Q_i)$ norm for unit cell tests is $O(\rho_r)$ by~\eqref{eq:SMb} at exponent five, interpolating between two and six. Hölder leaves the power $a/(1-5q/8)<3$ of the earlier envelope $M_z^*=\sup_y u(y)/(1+|y-z|)^4$, also for $(a,q)=(1,1)$. In detail, put $d_q=1-5q/8$. The exceptional cost for a unit cell test above unit lag is bounded independently of that test by
\begin{equation}
C\rho_r^q\left(\rho P\left[\mathbf1_{\rm bad}(M_z^*D_z)^{a/d_q}
 (1+|y-z|)^{4q/d_q}\right]\right)^{d_q},
\end{equation}
where $D_z$ is the polynomial transition moment of~\cite[Lemma 4.10]{PP1}. In the $L^{3/a}$ norm of the earlier noise Minkowski applies with $3d_q/a>1$. At fixed $z$ use~\cite[(3.40)]{PP1} on earlier failures and integrate the past first on fresh failures, paying polynomial moments of the short transition by~\cite[(3.39)]{PP1}. Each exceptional power has arbitrary polynomial gain, preserved after the fixed roots since their degrees $a/q$ and $1-a/q$ sum to one. The clipping cost absorbs $\rho_r^{-1}$ since $\log N=O(\beta^{-2})$.

Duality gives the cell-mass estimate $C_*\rho_r S_3$ in third norm. The three heat estimates of~\cite[Lemma 5.6]{PP1} apply by \cref{imp:centered}. For $q_r$ the initial unit interval uses bounded moments by concentration. This gives~\eqref{eq:UM4}. In particular $Q_i$ has the same increment bound with $S_3$ replaced by one. Mollification of a unit spatial test at radius $e=\beta^D$ costs $Ce^{-1}$ in cell norm and $C_*\beta^{-3} e^{1/2}\rho_r S_3$ on the left by~\eqref{eq:UM4}. For $d'=2/(2-m')$, $kd'<3$, interpolation of the density increment in second norm with the sixth norm, and $\|\nabla u^k\|_{3/k}\le C S_3^k$ from the terminal tilt, yield
\begin{equation}
\big\|\|\Delta_z(f_i u^k)\|_{d'}\big\|_{3/k}
 \le C_*\beta^{-3}|z|^{1/4}\rho_r^{m'} S_3^k .
\end{equation}

Moving the mollifier onto $f_i u^k$ by Jensen thus costs $C_*(\beta^{-3}e^{1/4})^{1/m'}\rho_r S_3$ in third norm after the root and the first factor in $A_i$. Choose $D$ large, then the cell remainder power larger than $A+D$. This proves~\eqref{eq:UM3}. For~\eqref{eq:SMc} apply the interpolation of~\cite[Lemma 5.7(i)]{PP1} with $\delta=10^{-8}$. Indeed for $d_\theta=1-m'(1-\theta)$, $p=m'\theta/d_\theta$ and $b=(k-m'(1-\theta))/d_\theta$ one has $p<8/5$, $b/(1-5p/8)<3$, and $1-k/m'+bd_\theta/m'=\theta$. Thus $A_i(\phi)\le C(B_i|\phi|)^{1-\theta}(J_\phi (Q_i u^3)^{1/3})^\theta$. Take $\tau<.01$, divide by $c$ using~\eqref{eq:SMb}, and take $T_i$ proportional to $(Q_i u^3)^{1/3}+\beta^{-A}\mathcal R_i$. Duality gives the density assertion. Simultaneity follows from countable dense tests above unit lag and bounded approximation from a countable generating algebra under $\Gamma_i+B_i+u^kQ_i$ below it.
\end{proof}

\subsection{The spatial weight and the square increment}\label{sec:9.3}

In this part use either a discount $e^{-t/L_*}$ with $L_*=\ell_0 N$ for a fixed $0<\ell_0<1$, or no discount with $L_*\ge\max(2,n)$ and $\log L_*\le B+1$. Denote the two choices by $e^{-\gamma_0 t/L_*}$ with $\gamma_0=1$ or $0$. We may work on any shorter capped interval. Let $m=p_j-1$ and let $A_0\ge1$ be arbitrary. For $j=3$, define $D(X)$ as one plus the second smallest of the pair distances, counting multiplicities. Put
\begin{equation}
\begin{aligned}
 x&=\log_+(L_*/D(X)^2),\qquad W(X)=(1+x/A_0)^m,\\
 l_r&=1+A_0^{-1}\log_+(L_* /(1+r)),\\
 H_j&=\sup_{t\le n,X} e^{-\gamma_0 t/L_*}F_t(X)/W(X),\\
 \mathfrak H&=H_j e^{\gamma_0 s/L_*}W(X).
 \end{aligned}
\end{equation}

For $j=2$ set $D(X)=+\infty$, $x=0$, $W=1$ with the only pair treated as nearest at every lag. In both cases $H_j\ge1$ since the positions at time zero can be arbitrarily far apart.

The weight $W$ records how close the observation points are on the logarithmic scale. A return at a lag below the squared separation involves one pair and nearly preserves the weight. A return at a longer lag sees all points together. The lemma bounds one term of the return formula~\eqref{eq:UM2} in this geometry. It also shows that the square increment between two positions at distance $|z|$ costs only $\beta^2\log(2+|z|)$.

\result{Lemma}{Weighted returns and the square increment}\label{res:SMg} Assume~\eqref{eq:SMa}. Then
\begin{equation}
S_3(n)^3\le C_{\ell_0} B^2 H_3,\qquad
 S_3(n)^j\le C_*\beta^{-4}H_j,\quad j=2,3 .
 \label{eq:SMd}
\end{equation}
An undifferenced integrand of~\eqref{eq:UM2} at lag $r$ has absolute expectation at most $C\rho_r^2\mathfrak H$, also with $l_r^m$ in place of $W(X)$. Differencing two distinct observation labels by $z$ at $r\ge1\vee |z|^2$ bounds the absolute expectation by
\begin{equation}
C\rho_r^2\mathfrak H
       \left[(|z|/\sqrt r)^{3/2}+C_*\beta^3\right].
 \label{eq:SMf}
\end{equation}
Let $X_y$ denote the configuration with both differenced labels at $y$. Then
\begin{equation}
\mathbb E\!\left[(U_t(y+z)-U_t(y))^2\prod_{a\ne i,k}U_t(x_a)\right]
 \le C\beta^2\log(2+|z|) e^{\gamma_0 t/L_*} H_j
                          (W(X_y)+W(X_{y+z})).
 \label{eq:SMg}
\end{equation}
No assumption on the sign of $R$ is used. The proof also gives the interpolation bound~\eqref{eq:SMe} for products containing errors, and the collision geometry at a constrained pair. Both are quoted in \crefrange{sec:9.4}{sec:9.8}.

\begin{proof}
The bounds~\eqref{eq:SMd} follow by coincidence and Hölder, using the third cap in the second assertion for $j=2$. Without discount the coincidence bound has an absolute constant. All geometric constants below are uniform in $A_0$.

At $r\ge1$ constrain a pair of incoming points to $y_i=y$, $y_k=y+h$, integrating $dy$ against their two densities and leaving every other point independent with its own density. At any fixed $h$, the total integral of $W(Y)$ with respect to this positive measure is bounded both by $CW(X)/r$ and by $Cl_r^m/r$. These estimates hold also with a constrained argument moved by a vector of length at most $\sqrt r$ in the weight. Each of one or two absolute density differences with common translation $z$, $|z|\le\sqrt r$, gains an additional factor
\begin{equation}
b^{.99},\qquad b=|z|/\sqrt r+C_*\beta^{1.99}.
\end{equation}

Each difference from the corresponding Gaussian gains $(C_*\beta^{1.99})^{.99}$. Undifferenced factors may be translated by at most $\sqrt r$.

Apply~\cite[Lemma 5.8]{PP1} in the form of \cref{imp:centered}, after subtracting $m_r$ from every incoming point. The extension to two differences keeps a factor $Cb$ per difference in the scaled first, second and sixth norms by~\eqref{eq:SMb}. The constrained pair costs $C/r$ by Cauchy--Schwarz. For $j=3$, the event $D(Y)<\sqrt{1+r}\,e^{-w/2}$, $w>0$, requires the free point to lie in one of two balls, gaining $Ce^{-5w/6}$ by its sixth norm. Thus $W(Y)^k$ costs $Cl_r^{km}/r$ for $k=1,2$, with all difference gains.

For $v=\sqrt{1+r}/D(X)$ small, restrict displacements about $x_i+m_r$ to $\sqrt v D(X)$, giving $W(Y)\le(1+C\sqrt v)W(X)$. Off this set the eighth moment saves $v^4$ in mass, hence $v^{8/5}$ in a constrained second norm by interpolation with the sixth norm. Cauchy--Schwarz with the squared weight retains $v^{4/5}$. Keeping $.99$ of each difference exponent by interpolation leaves $v^{.008}$ to absorb $l_r^m/W(X)\le C(1+\log_+(1/v))^m$. For $v$ bounded below this ratio is bounded. All bounds hold uniformly for $A_0\ge1$, since the logarithmic increments are divided by $A_0$. At $r<1$ use~\cite[Lemma 5.8(iii)]{PP1} with the same centered unit-scale tails and the kernel supremum. At order two Cauchy--Schwarz alone suffices.

Here is the interpolation needed inside~\eqref{eq:UM2}. Expand each $\Gamma_i=B_i+E_i$, $E_i=\Gamma_i-B_i$, and each $M_i=b_i+E_i1$. A differenced error is split into the two errors at their respective centers. In a term with $q_0\ge1$ errors, let $V_0$ be the corresponding positive bare product obtained by replacing errors by the bare measures or masses at the same centers, using $|R|$ and absolute values for bare differences. Put $V_*=C_*\rho_r^2\prod T_i$ with the variables enlarged by their translates when needed. All individual bare scalar and pair factors admit their corresponding crude bounds from $V_*$, by~\eqref{eq:SMc} and Young for $r\ge1$, or by boundedness of $R$ for shorter lags. The term, in absolute value after the spatial integrations, costs at most
\begin{equation}
C_*\beta^{1.99(1-\theta)q_0} V_0^{1-2\theta}V_*^{2\theta}
                 +C_{*,A}\beta^{A(1-\theta)}V_* .
 \label{eq:SMe}
\end{equation}

For a scalar error apply~\eqref{eq:SMc} at one. For one paired error test it against the convolution of the other measure, using Young above unit lag and the kernel supremum below. For two paired errors first bound $B_i|R*E_k|$ by inserting $\operatorname{sgn}(R*E_k)$ in the integral against $B_i$ and transferring this test to $E_k$. Its positive majorant is $|R|*B_i$. Then apply~\eqref{eq:SMc} to $E_i$ tested against $R*E_k$. With $V_{ik}=[B_i,B_k]_{|R|}$ and $V_{ik}^*=C_*\rho_r^2 T_iT_k$ this gives
\begin{equation}
|[E_i,E_k]_R|
 \le C_*\beta^{1.99(2-\theta)}
       V_{ik}^{(1-\theta)^2}(V_{ik}^*)^{1-(1-\theta)^2}
       +C_{*,A}\beta^{A(1-\theta)}V_{ik}^* .
\end{equation}

The same one-error proof admits $u|\Delta_z f_i|$ in place of $B_i$. Increase all interpolation losses to $2\theta$ by the individual crude bounds. This proves~\eqref{eq:SMe}, also for the diagonal pairing at $r\ge1$ with the identity in place of convolution.

Taking expectation, the geometric estimate gives $\mathbb E[V_0]\le C\rho_r^2\mathfrak H b^{.99 n'}$ for $n'$ bare differences. By~\eqref{eq:SMd}, $\mathbb E[V_*]\le C_*\beta^{-4}\rho_r^2 H_j$. Hölder in~\eqref{eq:SMe} therefore costs only $\beta^{-8\theta}$ in the first term. Remainders may use an arbitrarily large $A$. Thus an undifferenced integrand of~\eqref{eq:UM2} has absolute expectation at most $C\rho_r^2\mathfrak H$. This bound holds also with $l_r^m$ in place of $W(X)$. Differencing two distinct observation labels by $z$ at $r\ge1\vee |z|^2$ gives~\eqref{eq:SMf}. Indeed two bare shifts retain power $1.98$ before any interpolation. One error with one bare shift costs at most $C_*\beta^{1.97} b^{.98}$, which has the displayed bound by Young's inequality. Two errors already gain more than three powers. The constant on the spatial term can be chosen independent of the caps. The estimates also apply if the differenced coordinates appear in separate factors.

For~\eqref{eq:SMg} note that in~\eqref{eq:UM2} the initial constant cancels. Below lag $1\vee |z|^2$ take the four undifferenced estimates. The mixed triple weight is at most the sum of the diagonal weights, since the second smallest distance is at least the smaller distance of the third point from the two marked positions. Above that lag integrate~\eqref{eq:SMf}, for which the spatial part has bounded logarithmic integral and $C_*\beta^3 B=o_*(1)$. The prefactor is $\alpha^2$. This proves~\eqref{eq:SMg}.
\end{proof}

\subsection{Integrable errors in the normalization and return density}\label{sec:9.4}

The next lemma bounds the errors of the normalization and of the return density by a function $a(r)$ with bounded integral against $dr/r$, as required over a window of logarithmic length $\beta^{-2}$. This uses the entropy bound of \cref{res:CT9} and a first improvement of the second moment below the critical horizon.

\result{Lemma}{Integrable errors}\label{res:UM6} Assume~\eqref{eq:SMa}.

\noindent(i) For every $n'\le n$ with $\sigma(n')\ge\beta$ one has $S_2(n')^2\le8\pi/\sigma(n')$.

\noindent(ii) For each multiplier of \cref{sec:3} satisfying~\eqref{eq:MF5}, the scalar normalization obeys the following bound with $S_2$ taken at that multiplier,
\begin{equation}
|\log c|\le C\beta^2(1+H_*(r))+C_*\beta^{2+.04},
 \qquad H_*(r)\le2\log S_2(r).
 \label{eq:CR6}
\end{equation}
(iii) There is a deterministic $a(r)\ge0$ such that
\begin{equation}
|\log c|+(4\pi r\|f_i\|_2^2-1)_+\le a(r),\qquad
 \sup_{1\le r\le n}a(r)=o_*(1),\qquad
 \int_1^n a(r)\,\frac{dr}r\le C+o_*(1).
 \label{eq:UM6}
\end{equation}

\begin{proof}
We first improve the second cap on shorter horizons without any sharp test. Fix $n'\le n$ with $\sigma(n')\ge\beta$, take $j=2$ without discount through $n'$ and write $Z=H_2=S_2(n')^2$ by stationarity and Cauchy--Schwarz. At coincidence in~\eqref{eq:UM2} the bare pair at displacement $h$ has incoming expectation
\begin{equation}
\mathbb E[u(y)u(y+h)]
       =\mathbb E[u(0)^2]-\tfrac12\mathbb E[(u(y)-u(y+h))^2] .
\end{equation}

The increment costs $C\beta^2 Z\log(2+|h|)$ by~\eqref{eq:SMg}. For the first term use $\int R=1$ and
\begin{equation}
\left|\int f_i(y)f_i(y+h)\,dy-\frac{1}{4\pi r}\right|
 \le C r^{-1}\left(\min(1,|h|/\sqrt r)+C_*\beta^{1.99}\right),
 \qquad r\ge1 .
\end{equation}

This is~\eqref{eq:SMb} in second norm and the heat translation bound. The minimum integrates against $dr/r$ at cost $C\log(2+|h|)$. The error products in~\eqref{eq:SMe} cost $O_*(\beta^{1.97})Z$ after integration and multiplication by $\alpha^2$, since $\beta^2 B$ stays bounded. The short-lag cost is $O(\beta^2)Z$. Together
\begin{equation}
Z\le 1+\left(\frac{\beta^2\log(2+n')}{4\pi}
                           +C_*\beta^{1.95}\right)Z .
\end{equation}

Thus $S_2(n')^2\le8\pi/\sigma(n')$ uniformly on these horizons. No improved bound on the third moment entered this calculation.

For~\eqref{eq:CR6} note that~\eqref{eq:CT10},~\eqref{eq:CU13},~\eqref{eq:CT8} and~\eqref{eq:CT9} replace $\log c$ by $\lambda\beta^2/2$ times the expected $T_*$-energy, up to $O_*(\beta^{2+.06}L_0^2)$. Use~\eqref{eq:CT12} at $a=0,b=r$ with its cap-independent coefficient and Jensen under each mass tilt.

For the leading constant in~\eqref{eq:CR5}, start with $\|J\|_{k,Q_t}=O_*(\beta\sqrt{L_0})$ from~\eqref{eq:CT9}, $S=S_2(t)$. At deterministic positions the logarithms through $t$ have two-sided tails $CS^2 e^{-u}$ by mean one and~\cite[(2.8)]{PP1}. Under $Q_t$ use Cauchy--Schwarz, giving $CS^2 e^{-u/2}$. At the random endpoint, the split tail of $\log U_s(X_s)$ is at most $CS^2 e^{-u}$. On $|J|\le u/2$ switching costs at most $2e^{u/2}$ by~\eqref{eq:SMb}. The complementary tail contributes $O_*(\beta\sqrt{L_0})$ to each fixed norm by~\eqref{eq:CT9}. Integrate with the trivial bound one at small levels and use the exponential martingale from~\eqref{eq:CT9} to find
\begin{equation}
\|E([s,t])\|_{2,Q_t}\le C(1+\log S)+o_*(1).
\end{equation}

By \cref{sec:6} and the isometry, the first class of tests in~\eqref{eq:CR2} and their bracket square roots have bounded second norms independently of the caps. Thus~\eqref{eq:CR4} costs $C\beta^2(1+\log S)+o_*(\beta^2)$. The covariance in~\eqref{eq:CR1} has an absolute leading constant. In \cref{sec:8} the contraction $2^{-1/2}$ retains these constants, since the initial rough error decays to $o_*(\beta^2)$ above a larger polynomial threshold and its square is already negligible.

Expanding the square of the rescaled density around $p_1$ gives, above a fixed polynomial threshold,
\begin{equation}
r\|f_i\|_2^2\le (4\pi)^{-1}
           +C\beta^2(1+\log S_2(r))+o_*(\beta^2)
\end{equation}
by the first-norm bound in the linear term and~\eqref{eq:SMb} in the square. Consequently~\eqref{eq:UM6} holds for a suitable deterministic $a(r)\ge0$. Indeed for $\sigma(r)\ge\beta$ use the just proved $8\pi/\sigma(r)$ bound. Integrability follows by changing variable to $\sigma$ and integrating $1+\log_+(1/\sigma)$. The remainder of the horizon has logarithmic length $O(1/\beta)$, so~\eqref{eq:SMb} suffices there. It also suffices below the polynomial threshold, whose logarithmic length is $O(L_0)$. This proves~\eqref{eq:UM6} before either full cap is removed.
\end{proof}

\subsection{One-sided propagation and the mixed moment}\label{sec:9.5}

Only this part uses the large auxiliary multiplier. Write $\eta=K\beta^2$, $a=1-\eta$, $q=1+\eta$ and
\begin{equation}
C_0=(\kappa-K)I-\mathsf B,\qquad KI/4\le C_0\le3KI/4 .
\end{equation}

With this choice the generator of a mixed power of the fresh mass and a propagated test is negative at order $\beta^2$ in every direction. Mixed powers can therefore be propagated forward from the polynomial delay with a multiplicative error $1+O_*(\beta^{2+.06})$, as an inequality in one direction.

\result{Lemma}{One-sided propagation}\label{res:AU7} Assume~\eqref{eq:SMa}. Let $G=(W^u)^a Y^q$ with $Y_v=K^u_{0,v}\phi$, $\phi\ge0$. Here $W^u$ is the fresh exponential ratio of \cref{sec:3}, $l=\min(r,\beta^{-P_*})$ is the initial polynomial delay and $\rho$ averages the fresh history and a location $z$ at age $l$ with weight $V_r K^0_{l,r}(x_i,dz)$. Thus with the short path law $P=K^0_{0,l}(z,\cdot)$ one has $\rho P=Q_i$. Then
\begin{equation}
\mathbb E_{\rm new}[V_r (W_r^u)^a Y_r^q]
 \le (1+C_*\beta^{2+.06})\rho[(W_l^u)^aY_l^q]
              +e^{-J_*/\beta^2}(M_{x_i}^*)^a\|\phi\|_\infty^q ,
 \label{eq:AU7}
\end{equation}
for any prescribed fixed $J_*$. Products on the left are at $x_i$. The choice of polynomial delay can be made before prescribing the logarithmic clip. Moreover, for the pure powers $d_0=1,2$,
\begin{equation}
\mathbb E_{\rm new}[V_r (W_r^u)^{d_0}]
 \le (1+C_*\beta^{2+.06})Q_i u^{d_0}+\mathcal R_{i,d_0},\qquad
 \mathcal R_{i,d_0}\ge0,\quad
 \|\mathcal R_{i,d_0}\|_{j/d_0}\le C_{*,A}\beta^A S_j(n)^{d_0}.
 \label{eq:W2}
\end{equation}
For $d_0=1$ the left side is $cM_i$.

\begin{proof}
For positive clipped data apply~\cite[(4.53)]{PP1}. With $w=\nabla\log Y$, the generator divided by $G$ equals
\begin{equation}
a\lambda(Q_0-a\lambda |d|^2/2)
   +q(w_1-a\lambda d)\cdot w-q(q-1)|w|^2/2
\end{equation}
in the fresh drift. Since $a\lambda=1+(\kappa-K)\beta^2+O(\beta^4)$, the form after the centered Hessian subtraction of~\eqref{eq:CU11} is, up to $O(\beta^4)$ times the energy,
\begin{equation}
-\frac{\beta^2}{2}
 \left(C_0[d+w,d+w]+(KI-C_0)[w,w]\right).
\end{equation}

The expression in parentheses is at least $K(|d|^2+|w|^2)/12$, since $|d|^2+|w|^2\le 3(|d+w|^2+|w|^2)$. The surplus has order $\beta^2$ even in the direction $w=-d$. This is the reason for increasing the multiplier before the moment estimate. The retained Taylor errors cost $O(\beta^{m_H})$ times the energy, where $m_H>3$ denotes the large gradient exponent of \cref{sec:4}. Write $\langle\cdot\rangle_v=\mathbb E_{\rm new}[V_r K^0_{v,r}(\cdot)]$, $m_G=\langle G\rangle_l$ and $D_G=\int_l^r\langle G(|d|^2+|w|^2)\rangle_v\,dv$. The global absolute generator bound by $C G(|d|^2+|w|^2)$ gives $\sup_v\langle G\rangle_v\le m_G+C D_G$ on this interval. The weighted error in~\eqref{eq:CU11} thus costs $C_*\beta^{2+.06}(m_G+D_G)$. On the discarded part use~\cite[(4.55)]{PP1}, retaining the negative $-q(q-1)G|w|^2/4$, and~\cite[(4.57)]{PP1} for the $G|d|^2$ integral. These formulas hold here since the completion of the square uses only $q>1$ and bounded $a$, and the weighted exception argument uses bounded coefficients in $\log G$ and an upper bound $m_G+C\beta^{-2}\int_l^r\langle G|d|^2\rangle_v\,dv$. Neither requires $a>1$. The loss $O(\beta^{-2})$ is absorbed by choosing a sufficiently high fixed failure exponent. Summation with the endpoint convention of \cref{sec:4} gives
\begin{equation}
\langle G\rangle_r+c_0\beta^2D_G
 \le m_G+C_*\beta^{2+.06}(m_G+D_G)
\end{equation}
for $c_0>0$. Absorb $D_G$. If $l=r$ there is nothing to propagate.

For clipping use~\cite[(4.94)]{PP1} on $(w_0,h_0)=(W,WY/\|\phi\|_\infty)$ with $0\le h_0\le w_0$. The function $w_0^{a-q}h_0^q$, extended by zero at the origin, is uniformly $a$-Hölder. For this use homogeneity if the distance exceeds half the larger first coordinate and the derivative bound $Cw_0^{a-1}$ otherwise. Since $a>1/2$, this retains a fixed fraction of the exponential gain in~\cite[Lemma 4.10]{PP1} at both ends. Choose the logarithmic clip after $J_*$, using~\cite[(3.39)]{PP1} and $\rho P=Q_i$ there. Regularization of a nonnegative unit test costs its level times $C W^a$, integrable by~\cite[(4.93)]{PP1}. Bounded approximation against the transition densities and rescaling prove~\eqref{eq:AU7}.

For the pure powers in~\eqref{eq:W2}, the generator divided by its weight is $d_0\lambda(Q_0-d_0\lambda|d|^2/2)$. Its good-core coefficient at power two is strictly negative. At power one the averaged discrepancy is $\beta^2(\mathsf B-\kappa I)$, again negative. Apply~\eqref{eq:CU11}, the same discarded-energy argument and~\cite[(4.94)]{PP1}. On the short interval~\eqref{eq:CT5} and Jensen give $(1+C_*\beta^{2.85})Pu^{d_0}$ on good pairs up to negligible exit errors, since $u(z)\le CPu$. On bad pairs use $C(M_z^*D_z)^{d_0}$ from~\cite[(4.93)]{PP1}, with $D_z$ the polynomial transition moment of~\cite[Lemma 4.10]{PP1}. The envelope bound~\cite[(3.40)]{PP1} at order $j$ and Hölder in fresh variables give~\eqref{eq:W2} as in \cref{sec:9.2}.
\end{proof}

Choose a nearest pair $i,k$ if $1\le r\le D(X)^2$, breaking ties arbitrarily, or any pair if $r>D(X)^2$. At order two always choose its sole pair. For either endpoint $i$ of this pair put
\begin{equation}
D_*=\prod_{a\ne i,k} b_a,\qquad w(y)=\mathbb E[D_*u(y)^2].
\end{equation}

The function $w$ is the second moment of the earlier mass at the duplicated endpoint, weighted by the passive masses. The next lemma compares the mixed moment of the conditional measure $\Gamma_i$ with its bare value $L_i$. The leading constant must be one, and the error constant at order $\beta^2$ must be independent of the caps. This is achieved by an interpolation which keeps the total degree in the old input equal to two.

\result{Lemma}{Sharp mixed moment}\label{res:CR8} Assume~\eqref{eq:SMa}.

\noindent(i) For the chosen pair and either of its endpoints $i$,
\begin{equation}
\begin{aligned}
 \int f_i w&\le C\mathfrak H,\\
 \int f_i^2 w&\le H_j e^{\gamma_0 s/L_*}\|f_i\|_2^2
 \begin{cases}
  (1+C v^{c_1})W(X),& r\le D(X)^2,\\
  l_r^2+C l_r/A_0,& r>D(X)^2,\quad j=3 ,
 \end{cases}\\
 \int |f_i-p_i|^2 w&\le C_*\beta^{3.8}\mathfrak H/r ,
 \end{aligned}\label{eq:CR7}
\end{equation}
where $v=\sqrt{1+r}/D(X)$ and $c_1>0$ is fixed. At order two the case factor is one.

\noindent(ii) Let $r\ge\beta^{-P_4}$ with $P_4$ sufficiently large and fixed. Put
\begin{equation}
d\mu_i=D_*\,d\mathbb P_{\rm old},\qquad
 L_i=\int B_i(u h)\,d\mu_i=\int f_i h w\le C\mathfrak H,
 \qquad \phi=u h,
\end{equation}
where $h$ is deterministic, $0\le h\le1$, $\|\nabla h\|_\infty\le C/\sqrt r$ and $\|(1+|\cdot-x_i|)^4h\|_\infty\le e^{C_h/\beta^2}$. Then
\begin{equation}
c\int\Gamma_i(uh)\,d\mu_i\le
 L_i+\big(C\beta^2+C_*\beta^{2+.06}\big)\mathfrak H .              \label{eq:CR8}
\end{equation}
The Gaussian direction $h=r p_i$ is admissible.

\begin{proof}
The geometry in the proof of \cref{res:SMg}, applied at the duplicated endpoint, gives~\eqref{eq:CR7}. In the first two lines use densities $f_i$ or $f_i^2/\|f_i\|_2^2$ for the duplicated point. Both have polynomial displacement tails by \cref{sec:9.3} and $\|f_i\|_2^2\ge c/r$ by~\eqref{eq:SMb}. Up to $D(X)^2$ the third point starts at distance at least $D(X)-1$, so the tail argument gives $c_1=1/4$. Above $D(X)^2$ the first two moments of $\log_+((1+r)/D(Y)^2)$ are bounded by the free-point ball estimate. Expanding the square gives leading coefficient one since both laws are probabilities. The last line uses the two difference gains $3.98\cdot.99>3.8$.

For part (ii), the bound $L_i\le C\mathfrak H$ is the first line of~\eqref{eq:CR7}, and the Gaussian direction $h=r p_i$ satisfies the hypotheses by~\cite[(3.39)]{PP1}. Let $Y_b=K^u_{0,b}\phi$, $W_b=W_b^u$, and $\eta=K\beta^2<1/2$.

\lead{An interpolation that keeps the total degree equal to two.} For $w_0,y_0\ge0$,
\begin{equation}
\begin{aligned}
 w_0y_0&\le w_0^{1-\eta}y_0^{1+\eta}
                      +\frac{\eta}{e}w_0^2,\\
 w_0^{1-\eta}y_0^{1+\eta}
    &\le (1-2\eta)w_0y_0+2\eta w_0^{1/2}y_0^{3/2}.
 \end{aligned}
 \label{eq:QD1}
\end{equation}

For $w_0>0$ divide by $w_0^2$ and put $x=y_0/w_0$. The first bound is $x-x^{1+\eta}\le-\eta x\log x\le\eta/e$. The second is convexity of $s\mapsto x^s$ between $1$ and $3/2$. The boundary cases follow by continuity. In particular the admissible cost $O(\beta^2)$ can be paid by a fixed mixed moment on the short interval. No derivative of a negative power of a small mass will occur.

For $a_0+q_0=2$ and $q_0=1$ or $3/2$, we first bound $W_l^{a_0}Y_l^{q_0}$. As usual $\rho$ samples the fresh noise and selected position $z$ at $l$, and $P$ is its short transition with $\rho P=Q_i$. Take $b=\Lambda/\lambda$, $\tau_0=\mu_0/\Lambda$ with a fixed reduced positive curvature bound $\mu_0$ such that $b\tau_0<1/3$. Put $d=b+1/\tau_0>2$. \cref{imp:layer} gives $W_l^b Y_l^{1/\tau_0}\le P(u^b\phi^{1/\tau_0})$. Hence
\begin{equation}
W_l^{a_0}Y_l^{q_0}
 \le (P u^b)^{a_0/b-\tau_0 q_0}
      (P[u^b\phi^{1/\tau_0}])^{\tau_0 q_0}
 \le (P u^d)^{2/d}.                                             \label{eq:QD2}
\end{equation}

Here the first exponent is nonnegative, $\phi\le u$ and $b(a_0/b-\tau_0 q_0)+d\tau_0 q_0=2$. The high power $d$ remains inside the path average, so the bound has degree two in the old random input.

Take $\delta_0=\beta^{.95}$ with the good pairs and the ball $C_z$ of~\cite[Lemma 4.10]{PP1}. Increase the polynomial threshold on $r$ after choosing the radius so that $\operatorname{osc}_{C_z} h\le C\delta_0$. There $u/u(z)=1+O(\delta_0)$ and $P[C_z]\ge1/2$. For the complement use the exit probability and Cauchy--Schwarz inside $P$. With $M_z^*=\sup_y u(y)/(1+|y-z|)^4$, $D_z=1+P(1+|y-z|)^{8d}$, this gives
\begin{equation}
(P u^d)^{2/d}\le C P u^2+e^{-c/\beta^3}(M_z^*)^2 D_z^2.
\end{equation}

On any history the same quantity is bounded by $(M_z^*)^2 D_z^2$. The integral of this bound on bad histories is $O_{*,A}(\beta^A)\mathfrak H$ for every fixed $A$. Indeed at fixed $z$,
\begin{equation}
\int(M_z^*)^2\,d\mu_i\le C S_j^j,\qquad
 \int\mathbf 1_{\rm old\ failure}(M_z^*)^2\,d\mu_i
       \le C_A \beta^A S_j^j .
\end{equation}

For $j=2$ use~\cite[(3.40)]{PP1} directly. For $j=3$ apply Hölder with exponents $3$ and $3/2$ to the passive mass and squared envelope, using $\|Q_a u\|_3\le S_3$ for the passive index $a$. Integrate fresh failures after the old average by Cauchy--Schwarz, since $\rho D_z^4$ has only polynomial cost by~\cite[(3.39)]{PP1}. The provisional caps are polynomial and $\mathfrak H\ge1$. In particular the first estimate of~\eqref{eq:CR7} and $\rho P=Q_i$ give
\begin{equation}
\int\rho(W_l^{1/2}Y_l^{3/2})\,d\mu_i\le C\mathfrak H,
\end{equation}
where the leading constant is independent of the discount and caps.

For the short linear term use~\eqref{eq:CT6} with $\operatorname{osc}_{C_z}\phi\le C\delta_0 u(z)$. On good histories this gives
\begin{equation}
W_lY_l\le P(u\phi)+C_*\delta_0^3 u(z)^2+
                C e^{-c/\beta^3}M_z^*D_z'\|\phi\|_\infty,
\end{equation}
with $D_z'$ of the same type as $D_z$ at a larger fixed power. Since $u(z)^2\le C P u^2$ on these histories, the good error integrates at cost $C_*\beta^{2.85}\mathfrak H$. The exponential remainder is harmless because $\|\phi\|_\infty\le e^{C_h/\beta^2}M_{x_i}^*$, and $M_z^*M_{x_i}^*$ is bounded by the half-sum of the two envelope squares. On bad histories use~\eqref{eq:QD2} with $q_0=1$. Consequently
\begin{equation}
\int\rho(W_lY_l)\,d\mu_i\le L_i+C_*\beta^{2.85}\mathfrak H .\label{eq:CR9}
\end{equation}

Use $c\Gamma_i(\phi)=\mathbb E_{\rm new}[V_r W_r^uY_r]$. Apply the first line of~\eqref{eq:QD1} at $r$, then~\eqref{eq:AU7}, and the second line of~\eqref{eq:QD1} at $l$. The pure square cost at $r$ is bounded by $C\mathfrak H$ by~\eqref{eq:W2} with $d_0=2$ and~\eqref{eq:CR7}, paying its remainder by the preceding Hölder exponents. The clip remainder of~\eqref{eq:AU7} costs at most $C e^{-(J_*-(1+\eta)C_h)/\beta^2}S_j^j$ since the envelope powers sum to two. Choose $J_*>2C_h+1$. The last two estimates and $L_i\le C\mathfrak H$ give~\eqref{eq:CR8}.
\end{proof}

Neither the mixed moment at the short end nor the pure square at the late end is multiplied by a cap-dependent constant at leading order. This matters when integrating against $dr/r$ through an interval of length $O(\beta^{-2})$ in log time.

\subsection{The signed covariance and the sharp return coefficient}

Keep the pair and the passive measure $\mu_i$ of \cref{sec:9.5}. The covariance $R$ may change sign, so the return of a pair is not bounded by the diagonal directly. The identity $\|Tg\|_2^2=\|g\|_2^2-\frac12\int R(z)\|\Delta_z g\|_2^2\,dz$ reduces it to the diagonal and to spatial increments. The diagonal is controlled by \cref{res:CR8} and the increments by \cref{res:SMg}.

\result{Lemma}{Signed covariance of one return}\label{res:UM11} Assume~\eqref{eq:SMa}. For $r\ge1$,
\begin{equation}
\int\|\Gamma_i\|_2^2\,d\mu_i
 \le\int f_i^2w+\frac{\mathfrak H}{r}
 \begin{cases}
 C_*\beta^{3/2},&1\le r<\beta^{-P_4},\\
 C(\beta^2+|\log c|)+C_*\beta^{2+.06},&r\ge\beta^{-P_4},
 \end{cases}
 \label{eq:CR10}
\end{equation}
and for every $z$,
\begin{equation}
\int\|\Delta_z\Gamma_i\|_2^2 d\mu_i
 \le C\frac{\mathfrak H}{r}
 \left[(|z|/\sqrt r)^{3/2}+\beta^2\log(2+|z|)+C_*\beta^3\right].
 \label{eq:SMj}
\end{equation}
Consequently there is a deterministic $e_*(r)\ge0$ with
\begin{equation}
\int\|T\Gamma_i\|_2^2d\mu_i
 \le\int f_i^2 w+\frac{\mathfrak H}{r}e_*(r),\qquad
 \int_1^n e_*(r)\frac{dr}r\le C+o_*(1).
 \label{eq:UM11}
\end{equation}

\begin{proof}
Apply~\eqref{eq:SMc} to $E_i=\Gamma_i-B_i$ itself by duality. Use $B_i|E_i|\le\|B_i\|_2\|E_i\|_2$ and cancel $\|E_i\|_2$ when positive. Squaring and applying Hölder with respect to $\mu_i$ gives
\begin{equation}
\begin{aligned}
 \int\|E_i\|_2^2\,d\mu_i
 &\le C_*\beta^{3.98}
     \left(\int\|B_i\|_2^2\,d\mu_i\right)^{1-\theta}
     \left(\rho_r^2\int T_i^2\,d\mu_i\right)^\theta
       +C_{*,A}\beta^{2A}\rho_r^2\int T_i^2\,d\mu_i\\
 &\le C_*\beta^{3.98-4\theta}\mathfrak H/r .
 \end{aligned}\label{eq:SMi}
\end{equation}

Indeed $\int\|B_i\|_2^2\,d\mu_i=\int f_i^2 w\le C\mathfrak H/r$ by~\eqref{eq:CR7}. The second integral without $\rho_r^2$ costs $C_* S_3^j\le C_*\beta^{-4}\mathfrak H$ by Hölder,~\eqref{eq:SMc},~\eqref{eq:SMd}. We may take $A=10$ here.

Expand $\int\|\Gamma_i\|_2^2d\mu_i$ around $B_i$. The squared error costs at most $C_*\beta^3\mathfrak H/r$. In the mixed term replace $B_i$ by $u p_i$ at cost $C_*\beta^{3.4}\mathfrak H/r$ by Cauchy--Schwarz, using~\eqref{eq:SMi} and the last line of~\eqref{eq:CR7}. The remaining mixed term before its factor two is $r^{-1}\int E_i(u h)\,d\mu_i$ with $h=r p_i$. For $r\ge\beta^{-P_4}$ apply~\eqref{eq:CR8} and $|c^{-1}-1|\le2|\log c|$. Below that threshold use Cauchy--Schwarz in the original mixed term with~\eqref{eq:SMi} alone. This gives~\eqref{eq:CR10}.

For $|z|\le\sqrt r$ decompose
\begin{equation}
\Delta_z B_i(y)=(\Delta_z f_i)(y)u(y+z)+f_i(y)\Delta_z u(y).
\end{equation}

The first square has the two density gains of \cref{sec:9.3} applied at the duplicated point, with the shift of the weight by $z$. For the second, integrate~\eqref{eq:SMg} at the earlier time against $f_i^2$ and the free probability if there is one. Both weights, including the one translated by $z$, have the bound from~\eqref{eq:CR7} up to an absolute factor. For small $v$ the displacement restriction changes each distance by at most $C\sqrt v D(X)$. For the remaining range the free-point small-ball bound is uniform at every translated center. Adding the discrepancy in~\eqref{eq:SMi} by the triangle inequality gives~\eqref{eq:SMj}. Here $(a+b)^{1.98}\le C(a^{3/2}+b^{1.98})$ for $0\le a\le1$, with $b=C_*\beta^{1.99}$. At larger shifts use $4\|\Gamma_i\|_2^2$ and~\eqref{eq:CR10}.

For any real spatial density $g\in L^1\cap L^2$ we have the exact identity
\begin{equation}
\|Tg\|_2^2=\|g\|_2^2-\frac12\int R(z)\|\Delta_z g\|_2^2\,dz .
\end{equation}

Expand the square and use $\int R=1$. The integrals are finite by Young. Combining~\eqref{eq:SMj},~\eqref{eq:CR10} and~\eqref{eq:UM6} gives~\eqref{eq:UM11}. Indeed one may take
\begin{equation}
e_*(r)=C\left(\beta^2+a(r)
     +\int |R(z)|\min(1,(|z|/\sqrt r)^{3/2})\,dz\right)
   +C_*\left(\beta^{2+.06}+\beta^{3/2}\mathbf 1_{r<\beta^{-P_4}}\right).
\end{equation}

The minimum has integral in $dr/r$ over $[1,\infty)$ bounded by $C\log(2+|z|)$. The initial polynomial range costs $O_*(\beta^{3/2}L_0)$, and $\beta^2 B$ is bounded. This is the only logarithmic moment of the covariance required in this step.
\end{proof}

\subsection{Summing the returns and discharging the provisional bounds}\label{sec:9.7}

\begin{proof}[Proof of \cref{res:W1}: summation of the returns]\renewcommand{\qedsymbol}{}
We bound the integrand of~\eqref{eq:UM2} lag by lag and compare the coefficient of $H_j$ on the right with one. At lags below one use the undifferenced bound of \cref{sec:9.3}. At $1\le r\le D(X)^2$ and a pair other than the chosen nearest, the positive bare collision has the additional factor
\begin{equation}
C\left(v^{c_2}+\int_{|z|>D(X)/4}|R(z)|\,dz\right),\qquad c_2>0 .
\end{equation}

Indeed for small $v$ and $|z|\le D(X)/4$ the pair constraint forces a displacement of size at least $cD(X)$ since the original separation was at least $D(X)-1$. The tail proof in \cref{sec:9.3} gives a power of $v$ including the weight loss. For $v$ bounded below the ordinary estimate suffices. The integral of this extra factor in $dr/r$ is bounded, since the range has logarithmic length at most $C\log(2+D(X))$ and the covariance has one logarithmic moment. In~\eqref{eq:SMe} the factor raised to $1-2\theta$ costs at most $C(1+B)^{2\theta}$ by Hölder, absorbed by the positive power $\beta^{1.97}$ after~\eqref{eq:SMd}. Arbitrary-power remainders cost $o_*(1)$ before multiplication by $\alpha^2$.

For the remaining pairs use spatial Cauchy--Schwarz for $\langle T\Gamma_i,T\Gamma_k\rangle$ and then probability Cauchy--Schwarz with nonnegative passive mass $\prod_{a\ne i,k} M_a$. At order three, in each square replace this mass by $b_a$ using the upper bound~\eqref{eq:W2} at power one. The leading factor is at most $c^{-1}(1+C_*\beta^{2+.06})$. A remainder multiplied by the squared spatial norm costs $C_{*,A}\beta^A\rho_r^2 S_3^3$ by~\eqref{eq:SMc} and Hölder, using $\|T\|_{2\to2}\le\sqrt{\|R\|_1}$. Use the half-sum of the two squares. Apply~\eqref{eq:UM11} and~\eqref{eq:CR7}. The excess over the leading density coefficient $1/(4\pi r)$ from all normalization and error factors has bounded integral with a cap-independent leading constant by~\eqref{eq:UM6} and~\eqref{eq:UM11}. For $j=3$ in the large-lag range $l_r^2\le W(X)$, so these errors remain bounded after division by $W(X)$.

At order two the one pair through $L_*$ has coefficient at most $\log L_* /(4\pi)+C+o_*(1)$ after division by $H_2$ and application of the time discount. At order three the chosen pair through $\min(D(X)^2,L_*)$ similarly costs at most $(\log L_*-x)/(4\pi)+C+o_*(1)$ after division by $H_3W(X)$ since $v^{c_1}$ integrates at bounded cost. For $D(X)^2<r\le L_*$ all three pairs together have leading contribution bounded by
\begin{equation}
\begin{aligned}
 &\frac{3}{4\pi(1+x/A_0)^2}
       \int_0^x\left[(1+y/A_0)^2+C(1+y/A_0)/A_0\right]dy\\
 &\hspace{15mm}\le
 \frac{x+A_0(1-(1+x/A_0)^{-2})}{4\pi}+C .
 \end{aligned}
\end{equation}

Here $y=\log(L_*/r)$, and the exact coefficient three before the integral counts every pair once. Above $L_*$ the discounted tail integrates at bounded cost by $\int_1^\infty e^{-y}\,dy/y<\infty$. In the undiscounted version there is no such range. Combining with~\eqref{eq:UM2} gives the common estimate
\begin{equation}
H_j\le 1+\alpha^2\left(
 \frac{\log L_*+\mathbf 1_{j=3}A_0}{4\pi}+C+o_*(1)\right)H_j .
 \label{eq:UM12}
\end{equation}

Take $A_0=1$, $L_*=\ell_0 N$ with discount. Let $C_{\rm ret}$ bound the constant in~\eqref{eq:UM12} and $D_{\rm tun}$ bound $\beta^{-2}|\alpha^2B/(4\pi)-1|$. Fix $\log\ell_0=-1-4\pi(C_{\rm ret}+D_{\rm tun}+3)$. Then the coefficient is at most $1-2\beta^2$ for small $\beta$ at fixed caps. Coincidence and $H_j\le\beta^{-2}$ yield
\begin{equation}
S_2(n)\le e^{1/(2\ell_0)}\beta^{-1},\qquad
 S_3(n)\le e^{1/(3\ell_0)}(4\pi+2)^{2/3}\beta^{-2}.
\end{equation}

Choose the two caps in~\eqref{eq:SMa} larger than twice these constants and only then decrease $\beta$. Continuity excludes a first crossing, proving~\eqref{eq:W1} through $N$.

For $n'\le N$ with $d_{n'}\ge C_1\beta^2$, take $L_*=\max(2,n')$, $A_0=d_{n'}/(8\beta^2)$ without discount. Since $\beta^2\log L_*\le4\pi-d_{n'}$, the coefficient in~\eqref{eq:UM12} is bounded by $1-7d_{n'}/(32\pi)+C'\beta^2$ with $C'$ independent of $C_1$ and $A_0$. Indeed $1\le A_0$ and $\alpha^2-\beta^2=O(\beta^4)$ multiplies at most $O(\beta^{-2})$ uniformly in $n'$. Choose $C_1>8$ with $C'/C_1\le7/(64\pi)$. Then $H_j\le C/d_{n'}$, while at coincidence $1+\log L_*/A_0\le 1+32\pi/d_{n'}$. Hence $S_3(n')^3\le C d_{n'}^{-3}$. For $0<d_{n'}<C_1\beta^2$ use $B\le C\beta^{-2}\le CC_1/d_{n'}$ in~\eqref{eq:W1}. This proves~\eqref{eq:W8}.
\end{proof}

\subsection{Heat averages and transfer to the target multiplier}\label{sec:9.8}

\begin{proof}[Proof of \cref{res:W1}: conclusion]
It remains to prove~\eqref{eq:W7} at the auxiliary multiplier and to pass to the target multipliers. Use $A_0=1$ with discount, so $\alpha^2e^{s/L_*}H_j\le C_{\ell_0}$. Put $\mathfrak l_h=1+\log_+(N/(1+h))$ and average~\eqref{eq:UM2} at $t-h$ over independent terminal positions of law $p_h$ about $x$. Write $a=\max(h,r)$. The bare densities $p_h*q_r$ have second and sixth norms $O(a^{-1/2})$ and $O(a^{-5/6})$ for $a\ge1$ by Young. Thus \cref{sec:9.3} at scale $\sqrt{1+a}$ bounds the averaged bare product with $|R|$ by $Ce^{s/L_*}H_j \mathfrak l_a^m/(1+a)$, using boundedness of $R$ when $a<1$. Apply Hölder in~\eqref{eq:SMe} after averaging. By~\eqref{eq:SMd} the relative cost is bounded by
\begin{equation}
C_*\beta^{1.99(1-\theta)-8\theta}\left(\frac{1+a}{1+r}\right)^{2\theta}
\end{equation}
apart from additive remainders of integrated order $O_*(\beta^{10(1-\theta)-4}(1+B))$. On $r<h$ the ratio to power $2\theta$ integrates against $dr/(1+h)$ to at most $1/(1-2\theta)$. For $r\ge h$ use $\int_h^N \mathfrak l_r^m\,dr/(1+r)\le C \mathfrak l_h^{m+1}$. This proves~\eqref{eq:W7}.

For any desired multiplier $\lambda'\le\lambda$ set $d=\lambda'/\lambda=1-O(\beta^2)>0$. The normalized mass is exactly $U_t^d/\mathbb E[U_t^d]$. Jensen under the $U_t$ tilt gives
\begin{equation}
1\ge \mathbb E[U_t^d]=\mathbb E_{U_t}[U_t^{d-1}]
      \ge(\mathbb E[U_t^2])^{-(1-d)}
      \ge(C B)^{-(1-d)}=1-o(1).
\end{equation}

Concavity gives $P_h(U_t^d)\le(P_h U_t)^d$ and $\mathbb E[X^{jd}]\le (\mathbb E[X^j])^d$ for $X\ge0$. This transfers~\eqref{eq:W1},~\eqref{eq:W7} and~\eqref{eq:W8} to every target multiplier, including one. Estimates through \cref{sec:8} and~\eqref{eq:UM3} consequently hold at these multipliers, with their own normalizations and centers. The proof of~\eqref{eq:CR6} used no sign condition on $T_*$.

For the linear equation take the reaction $|p|^2/2$, amplitude $\widehat\beta=\beta(1+O(\beta^2))$ and multiplier one. The flat normalization gives the Itô equation exactly, and $\widehat\beta^2 B=4\pi+O(\widehat\beta^2)$ uniformly. The gap changes by $O(\beta^2)$ through $N$. Above twice this cost the gaps are comparable, and below it~\eqref{eq:W1} implies~\eqref{eq:W8}.
\end{proof}

\section{The observation speed at every lag}\label{sec:10}

Return to the ordinary multiplier and define $v_\varepsilon$ by~\eqref{eq:MF2}. In original coordinates transport and~\cite[(3.39)]{PP1} give
\begin{equation}
m_t=\mathbb E_{Q_t}\left[\int_0^t (DF(p_v)-p_v)(X_v)\,dv\right],\qquad
 |m_t|\le C\beta^2 t .\label{eq:transport}
\end{equation}

The mean displacement is approximately additive under splits, so it is linear in time up to an error on the diffusive scale. The slope is the observation speed. In the frame moving with this speed the lag law is close to the heat kernel, with an error which is integrable in logarithmic time below the critical horizon.

\result{Proposition}{Observation speed and lag law}\label{res:CR11} (i) For every fixed small $\tau>0$,
\begin{equation}
\sup_{0<t\le N}|m_t-v_\varepsilon t|/\sqrt t\le C_\tau\beta^{2-\tau}.
 \label{eq:CR11}
\end{equation}
(ii) The speed satisfies
\begin{equation}
(v_\varepsilon)_i=\frac{\beta^2}{2}
         \sum_{j,k}\partial_{ijk}F(0)\Sigma_{jk}+o(\beta^2).
 \label{eq:CR12}
\end{equation}
(iii) In the frame defined by~\eqref{eq:MF20} below, denote the translated lag law by $\bar q_r$ and its mean by $\bar m_r$. Write $\sigma(r)=4\pi-\beta^2\log(2+r)$. For $0<r\le N$ and a sufficiently small fixed $0<a_0<1$,
\begin{equation}
\begin{aligned}
 \|\bar q_r-p_r\|_j&\le C_\tau\beta^{2-\tau}r^{-1+1/j},\qquad 1\le j\le6,\\
 |\bar m_r|/\sqrt r+\|\bar q_r-p_r\|_1
   &\le C\beta^2(1+\log_+(1/\sigma(r))),\quad
       r\ge\beta^{-P_3},\quad \sigma(r)\ge\beta^{a_0}.
 \end{aligned}\label{eq:CR13}
\end{equation}

\begin{proof}
For (i) put $e(t)=m_t-tm_N/N$ and $A_N=\sup_{0<t\le N}|e(t)|/\sqrt t$, finite by~\eqref{eq:transport}. For $t\le N/2$ apply~\eqref{eq:MF9} to the two halves of $2t$. This gives $|e(t)|/\sqrt t\le A_N/\sqrt2+C_\tau\beta^{2-\tau}$. For $t>N/2$ use $e(N)=0$ and~\eqref{eq:MF9} at the split $(t,N-t)$. The previous bound at $N-t$ gives the same inequality with a larger constant. Taking the supremum yields $A_N\le C_\tau\beta^{2-\tau}$. Replacing $m_N/N$ by $v_\varepsilon=m_{N_0}/N_0$ adds at most $\sqrt{N/N_0}\,A_N$ to this bound.

For (ii) take $t=\beta^{-1}$. By~\eqref{eq:CR11} the difference $v_\varepsilon-m_t/t$ is $O_\tau(\beta^{5/2-\tau})$, which is $o(\beta^2)$ for $\tau<1/2$. After redraw the scaled slope at age $v$ differs from the linear Gaussian gradient by $O_{L_0}(\beta)$ in each fixed norm by~\eqref{eq:PF2}. \cref{sec:3} transfers the error and changes the quadratic expectations by $o(1)$ uniformly. Replacing $\Sigma_v$ by $\Sigma$ in the time average costs $O(t^{-1}\log(1+t))$. Inserting $DF(p)-p=DF_{[3]}(p)+O(|p|^3)$ into~\eqref{eq:transport} gives~\eqref{eq:CR12}. The velocity in the observation is still~\eqref{eq:MF2}, since at macroscopic time $T$ a speed error $a$ translates the observation by $Ta/\varepsilon$.

For (iii), rescale~\eqref{eq:CR5} and use $\|p_1(\cdot-z)-p_1\|_j\le |z|\|\nabla p_1\|_j$ with $z=\bar m_r/\sqrt r$. This gives the first line by~\eqref{eq:CR11}. For the sharper mean bound take $k=\lfloor\sigma(r)/(2\beta^2\log2)\rfloor$. Each $2^i r$, $0\le i\le k$, has gap at least $\sigma(r)/2$ and lies below $N$ since $\sigma(N)=O(\beta^2)$. Apply~\eqref{eq:CR4} at each doubling and bound the second moments by~\eqref{eq:W8}. Telescoping the speeds and using~\eqref{eq:CR11} at the last scale gives
\begin{equation}
\frac{|\bar m_r|}{\sqrt r}\le C\beta^2\big(1+\log_+(1/\sigma(r))\big)\sum_{i=0}^{k-1}2^{-i/2}+C_\tau 2^{-k/2}\beta^{2-\tau}.
\end{equation}
The last term is $o(\beta^2)$ for $\sigma(r)\ge\beta^{a_0}$. The second line of~\eqref{eq:CR5}, together with~\eqref{eq:W8} and the same translation bound, gives the asserted first norm. For $r\le1$ the first line has power two by the unit calculation and $|v_\varepsilon|\le C\beta^2$.
\end{proof}

Passing to the moving frame is an exact symmetry of the martingale representation and preserves the estimates of \cref{sec:2}.

\result{Lemma}{The moving frame}\label{res:MF20} Translation of the microscopic white noise at each time is an isometry preserving its filtration. The quantities in the martingale representation are exactly
\begin{equation}
\bar U_t(x)=U_t(x-v_\varepsilon t),\quad
 d\bar W_t(x)=dW_t(x-v_\varepsilon t),\quad
 \bar\Gamma^x_{s,t}=\tau_{v_\varepsilon s}\Gamma^{x-v_\varepsilon t}_{s,t}.
 \label{eq:MF20}
\end{equation}

Here $\tau_y$ adds $y$ to a position. The bare measure becomes $\bar U_s\,\bar q_{t-s}^x$, and every signed pairing with $R$ is preserved. On a long polynomial horizon $T=\beta^{-A}$ one has $|v_\varepsilon-v_*|\le C\beta L_0^C/\sqrt T$, and the preliminary polynomial estimates of \cref{res:PF2} persist in this frame.

\begin{proof}
If the old endpoint is $x-v_\varepsilon t$ and the old position at the cut is $y$, then
\begin{equation}
 (y+v_\varepsilon s)-x=(y-(x-v_\varepsilon t))-v_\varepsilon(t-s).
\end{equation}

Thus the bare measure becomes $\bar U_s\,\bar q_{t-s}^x$. A restart at $s$ sees exactly the lag displacement on the right. In a product of kernels each intermediate translation cancels with the next change of variable. The same translation on the two factors of a covariance preserves $R(y-z)$ and hence every signed pairing. All observation points and profiles use one translated noise.

On a long polynomial horizon $T=\beta^{-A}$,~\eqref{eq:PF2} and~\eqref{eq:MF5} give $|m_T-v_*T|\le C\beta L_0^C\sqrt T$ by the coordinate response and negligible tails. Hence $|v_\varepsilon-v_*|\le C\beta L_0^C/\sqrt T$ by~\eqref{eq:CR11}. For the preliminary polynomial estimates, the extra translation at lag $u$ is $(v_\varepsilon-v_*)u$, changing the Gaussian gradient at matching observation points by at most $C|v_\varepsilon-v_*|\sqrt{\log(2+T)}$ in second norm. Integrate $u^2(1+u)^{-3}$ using the squared second heat derivative bound from~\eqref{eq:J1}, then use the mesh of \cref{sec:2.7}.
\end{proof}

Restore $DF(0)$ by adding it to $v_\varepsilon$. Even laws give $m_t=0$ by reflection.

\section{Projection onto the heat response at one lag}\label{sec:11}

At lag $r$ the heat response has squared spatial norm of order $1/r$. Its cross term with the error therefore accumulates across all logarithmic scales. We measure this component on a flat restart of age $m\gg r$. To see why one coefficient can serve every initial profile, imagine replacing the earlier mass near the test point by a random constant times the restarted field. Homogeneity extracts this constant from the conditional derivative. The work below is to justify the replacement at the precision required after integration. We work at $\lambda=1$ in~\eqref{eq:MF20} and suppress bars. Define
\begin{equation}
\begin{aligned}
 m&=r\beta^{-D'},\qquad d_m=\min(1,4\pi-\beta^2\log(2+2m)),\\
 \mathcal I_\beta&=\{r\ge\beta^{-D}: d_m\ge\beta^{a_0}\},\\
 E_{s,r}^x&=\check\chi*(\Gamma^x_{s,s+r}-U_s p_r^x),\qquad
 C_{s,r}^x(X)=\check\chi*(X_s p_r^x),\\
 z_m&=\mathbb E[U_m(0)^2],\qquad
 b_\beta(r)=z_m^{-1}\mathbb E[\langle E_{m,r}^0,C_{m,r}^0(U)\rangle] .
 \end{aligned}
 \label{eq:CP3}
\end{equation}

From here on $d_m$ denotes the quantity of~\eqref{eq:W8} at horizon $2m$. The coefficient vanishes off the lag set. Take the moment estimates through $2N$ as necessary. Take $D,D'$ large fixed, with $D$ larger than all the polynomial thresholds needed in~\eqref{eq:CR2},~\eqref{eq:CR13} and in the earlier oscillation bounds below. Choose $a_0<10^{-4}$ sufficiently small for the shrinking-gap estimates of the signed moment proof. In applying rough bounds choose $\tau<a_0/10$, decreasing the auxiliary exponent losses if necessary.

The first lemma restates the rough comparison of \cref{res:SMc} in the norm in which the martingale integrand is measured, after the filter $\check\chi$. Below the critical horizon it gives the error of the heat approximation at one cut and the distance to the linear solution.

\result{Lemma}{Filtered cut estimates}\label{res:CP4} For every small $\zeta,\tau>0$ and every fixed $J>0$, with $Q=q_r^x$ and $s+r\le n\le N$,
\begin{equation}
\sqrt{1+r}\,\|\check\chi*(c\Gamma^x_{s,s+r}-U_s Q)\|_{L^2(\Omega\times dy)}
 \le C_{\zeta,\tau}\beta^{2-\tau}\|U_s(0)\|_{2+\zeta}
           +C_{J,\zeta,\tau}\beta^J S_3(n).
 \label{eq:CP4}
\end{equation}
For the test one the same bound holds with the convolution and the factor $\sqrt{1+r}$ dropped. For flat data and a linear solution $Z$ driven in the same frame at amplitude $\beta(1+O(\beta^2))$,
\begin{equation}
\begin{aligned}
 \sqrt{1+r}\,\|E_{s,r}^x\|_{L^2(\Omega\times dy)}
    &\le C_\tau\beta^{1-\tau},&&s+r\le N,\\
 \sqrt{1+r}\,\|E_{s,r}^x\|_{L^2(\Omega\times dy)}
    &\le C_\tau\beta^{2-\tau}d_m^{-2},&&s+r\le2m,\\
 \sup_{j\le2m}\|U_j(0)-Z_j(0)\|_2
    &\le C_\tau\beta^{2-\tau}d_m^{-3}.
 \end{aligned}\label{eq:CP5}
\end{equation}
In the last two lines $m\le N$ is any time with $d_m\ge\beta^{a_0}$, chosen independently of the lag, and $r$ is any lag with $0\le r\le2m-s$.

\begin{proof}
For convolution mollify a dual evaluation $\chi*g$, $\|g\|_2\le1$, at radius $\beta^{K_{\rm m}}$ and use~\eqref{eq:UM3} before division by $c$. Its cell norm is at most $C\beta^{-K_{\rm m}}$, its second norm at most $\sqrt{\|R\|_1}$ by Plancherel and its supremum at most $\sqrt{R(0)}$. As in~\cite[(5.60)]{PP1}, Hölder costs the probability exponent $2k/(2-m')<2+\zeta$ for $k,m'$ sufficiently close to one. Jensen and stationarity give~\eqref{eq:CP4}. For smooth bounded profiles replace the right side by a spatial supremum. The uniform mollification loss for the dual unit ball, in units $(1+r)^{-1/2}$ above unit lag, is $C\beta^{-3+K_{\rm m}/2}S_3(n)$ by~\eqref{eq:UM4} and $C_{A_0}\beta^{-5+K_{\rm m}/2}$ for the smooth profiles of \cref{sec:11.1} by~\cite[Sect.~7.2]{PP1}. Take $K_{\rm m}>2(J+6)$ and the cell remainder exponent larger than $J+K_{\rm m}+6$. Below unit lag use bounded tests directly.

For the first line of~\eqref{eq:CP5} interpolate between the second and third moments with arbitrarily small loss. For the last two fix any $m\le N$ with $d_m\ge\beta^{a_0}$, allowing $0\le r\le2m-s$ independently of $m$. Then~\eqref{eq:W8} bounds both moments in norm by $C/d_m$. In~\eqref{eq:CP4} restore $c$ by~\eqref{eq:CR6} and replace $q_r$ by $p_r$ using~\eqref{eq:CR13}, with the second norm convolution bound above unit lag and the total variation bound below it. For the last line use the isometry applied to~\cite[(2.19)]{PP1}, $\beta^2\log(1+2m)\le C$ and the second line. Changing amplitude by $O(\beta^3)$ costs $C\beta^2 S_2(2m)$ by the same argument for heat. Apply~\cite[(5.81)]{PP1} at zero initial difference, $B=\log N_0$, $k=c_1 B d_m$ for small fixed $c_1>0$, since $2m/N_0\le e^{-k/2}$. The supremum error $M$ and inhomogeneous norm $D$ obey $(M-D)_+^2\le(1-ck/B)M^2+CD^2$, yielding $M\le CD/d_m$.
\end{proof}

The rough bound~\eqref{eq:CP5} gives only $r|b_\beta(r)|\le C_\tau\beta^{2-\tau}$ at fixed gap, which is not integrable against $dr/r$ over a logarithmic length $\beta^{-2}$. The next lemma removes the loss $\tau$. At a fixed gap it also expresses the coefficient through the tested effect of a split, to which \cref{res:CR2} applies.

\result{Lemma}{The heat coefficient at one lag}\label{res:CP6} Let $r\in\mathcal I_\beta$, $s=m$, $v=U_m$ and $x=0$. Define $h_r(y)=r p_r(y)$ and $\Phi_g=R*(h_r g)$. For $M\ge1$ fixed,
\begin{equation}
\begin{aligned}
 r |b_\beta(r)|&\le C_\eta\beta^2 d_m^{-\eta},
                                 &&0<\eta<1,\\
 z_m r b_\beta(r)&=(q_r-p_r)\big[\mathbb E[v(\cdot)\Phi_{v\wedge M}(\cdot)]\big]
                  \\
 &\quad+(\mathbb E_Q-\mathbb E_P)[\Phi_{v\wedge M}(X_m)]
                   +\beta^2 O_d(M^{-1/3})+o_{d,M}(\beta^2),
                                 &&d_m\ge d>0.
 \end{aligned}\label{eq:CP6}
\end{equation}

In the second line $Q=Q_{m+r}$ and $P$ is the split at $m$. In particular $\int |b_\beta(r)|\,dr\le C$. With $u=\beta^2\log(2+2m)$, the contributions of $u<\delta$ and of $u>4\pi-\delta$ to this integral are $O_\eta(\delta)$ and $O_\eta(\delta^{1-\eta})$, respectively.

\begin{proof}
For derivatives at this cut write $\Gamma=\Gamma^0_{m,m+r}$ and $c=c(m,r)$. The exact pairing at a given $g$ is
\begin{equation}
\mathbb E[(\Gamma-v p_r)\Phi_g]
  =c^{-1}\mathbb E[(c\Gamma-v q_r)\Phi_g]
       +(c^{-1}q_r-p_r)[\mathbb E[v(\cdot)\Phi_g(\cdot)]] .
 \label{eq:CP7}
\end{equation}

Its value at $g=v$ is the left side in~\eqref{eq:CP6} before clipping. Use~\eqref{eq:CR6},~\eqref{eq:CR13} and $S_2(2m)^2\le C/d_m$ for
\begin{equation}
|c-1|+\|q_r-p_r\|_1\le C\beta^2(1+|\log d_m|).
 \label{eq:CP8}
\end{equation}

Thus the second term of~\eqref{eq:CP7} costs at most $C\beta^2(1+|\log d_m|)z_m$ when $|g|\le v$, by spatial stationarity, Cauchy--Schwarz and $\int|R|<\infty$. At fixed gap with $|g|\le v\,\mathbf 1_{v>M}$ it costs at most $C_d\beta^2 M^{-1/2}$ by the third moment.

For the first term put $M_*=\beta^{-1/50}$. The excess above $M_*$ in the heat factor costs, even for the whole pairing, at most
\begin{equation}
C_\tau\beta^{2-\tau}d_m^{-2}\cdot d_m^{-3/2}M_*^{-1/2}
\end{equation}
by the second line of~\eqref{eq:CP5}, the third moment and the spatial second norm convolution bound applied to $\check\chi*(h_r(v-v\wedge M_*))$, using the convolution norms above. This is $o(\beta^2)$ uniformly on the lag set. It remains to treat either $g=v\wedge M_*$ or $g=(v\wedge M_*)-(v\wedge M)$ for fixed $M\le M_*$.

For these choices $\|\Phi_g\|_\infty\le C M_*$ and its oscillation on a polynomial ball $C_z$ as in~\eqref{eq:CT6} is at most $C M_*\beta^{.95}$ off an event of probability smaller than every power, uniformly at any deterministic $z$. Indeed the normalized clips are Lipschitz in the earlier logarithm. Use~\cite[(3.40)]{PP1} and~\cite[(2.8)]{PP1} on translated balls at $z-y$ and integrate the indicator of failure against $|R(y)|$. Its expectation is negligible and Markov gives the claim, by Fubini. The deterministic heat factor varies by at most $C\operatorname{diam}(C_z)/\sqrt r$. The short contribution to $\mathbb E[|(c\Gamma-vq_r)\Phi_g|]$ in the comparison at the cut is therefore bounded by
\begin{equation}
C M_*\big(\beta^{2.85}+\beta^{1.9+.95}\big)+O_j(\beta^j)
     =o(\beta^2).
\end{equation}

Use~\eqref{eq:CT6} at threshold $\beta^{.95}$, the unit mean of $v(z)$ at the independent fresh center, and the unrestricted moment bound of the bad-pair envelope multiplied by the clipping level. Hölder pays every prescribed remaining power by the indicated failures.

For the late portion use \cref{res:FP}(ii), which has power two, and the two averaged good powers~\cite[(4.105)]{PP1} there. Their bounds require only the short comparison without a small power for $W_l K^u_{0,l}|\Phi_g|$. With $1<k<m'$ arbitrarily close to one the expected late cost is at most
\begin{equation}
C\beta^2\,\mathbb E\left[
      (q_r v^k)^{1/k-1/m'}(q_r[v^k|\Phi_g|^{m'}])^{1/m'}\right]+O_j(\beta^j).
\end{equation}

The errors on the clipped tests use the same polynomial upper bound and the bad-pair estimates. For $p>2$ arbitrarily close to two choose $k+m'\le p$. Hölder at powers $m'/(m'-1),m'$ bounds the expectation by
\begin{equation}
\|v(0)\|_k^{1-k/m'}\,
 \|v(0)\|_p^{k/m'}\,\sup_y\|\Phi_g(y)\|_p
 \le C\|v(0)\|_p\,\|g(0)\|_p .
\end{equation}

The first factor uses $(m'-k)/(k(m'-1))\le1$. For the full clipped test interpolate between $\sqrt{z_m}$ and $C/d_m$ by~\eqref{eq:W8}, giving at most $C_\eta z_m d_m^{-\eta}$ by choice of $p$. At a fixed gap for the difference of clips, take $p<9/4$ to obtain $C_d M^{-(3-p)/p}\le C_d M^{-1/3}$. These prove both bounds in~\eqref{eq:CP6}, using~\eqref{eq:CP7} and the exact identity $\mathbb E[(\Gamma-vq_r)\Phi_{v\wedge M}]=(\mathbb E_Q-\mathbb E_P)[\Phi_{v\wedge M}(X_m)]$. For the last assertion set $u=\beta^2\log(2+2m)$, so $\beta^2dr/r=(1+1/m)du$ and $d_m=1\wedge(4\pi-u)$. The first line of~\eqref{eq:CP6} gives $\int |b_\beta(r)|\,dr\le C$, with contributions $O_\eta(\delta)$ and $O_\eta(\delta^{1-\eta})$ for $u<\delta$ and $u>4\pi-\delta$, respectively.
\end{proof}

\subsection{Initial data and localization of the cut estimate}\label{sec:11.1}

Take smooth $g$ with $\|g\|_\infty+\|\nabla g\|_\infty+\|\nabla^2g\|_\infty\le A_0$ and $f_0(y)=e^{g(\varepsilon y)}$. Use $U=U^g$ with flat normalizer and $Z=Z^g$ with input $f_0$, amplitude $\alpha_0=\beta+O(\beta^3)$ and the same translated noise. The estimates include translates and exterior cutoffs $g_\varrho(y)=\pm A_1\psi(y/\varrho)$ for $\varrho\ge1$ and fixed smooth bounded $\psi$ with bounded first and second derivatives.

By order,
\begin{equation}
e^{-A_0}U^0\le U^g\le e^{A_0}U^0,\qquad
 e^{-A_0}Z^0\le Z^g\le e^{A_0}Z^0.
\end{equation}

In~\eqref{eq:CP3} take $\Gamma^x_{s,t}=\mathbb E[U_t^g(x)K^g_{s,t}(x,dy)\mid\mathcal F_s]$ with the actual derivative transition, so its mass is the conditional mean. The fresh flat kernel remains $q_r^x$, $r=t-s$. For each deterministic $0\le v\le t$,~\cite[(2.19)]{PP1} gives
\begin{equation}
U_t(x)=\Gamma^x_{v,t}1+\beta\int_v^t
     \langle\check\chi*\Gamma^x_{s,t},dW_s\rangle.
 \label{eq:PJ0}
\end{equation}

The integral uses the translated white noise. The deterministic filter estimates used below are
\begin{equation}
\|\check\chi*f\|_{L^2(dy)}\le\sqrt{\|R\|_1}\,\|f\|_{L^2(dy)},\qquad
 \|\check\chi*\nu\|_{L^2(dy)}\le\sqrt{R(0)}\,\|\nu\|_{\rm TV}.
 \label{eq:PJ2}
\end{equation}

These follow from Plancherel and integration of translates.

The cut estimate is needed for these data, and in a form restricted to an event of the past on which the earlier mass is small near the observation point. It then controls the defect of the nonlinear mass in the linear equation.

\result{Lemma}{Smooth data and localization of the cut estimate}\label{res:SL3a} For the data above~\eqref{eq:CP4} holds with constants depending also on $A_0$, and the first line of~\eqref{eq:CP5} holds for $g$. Moreover:

\noindent(i) The mean satisfies
\begin{equation}
\sup_{t\le N,x}|\mathbb E[U_t(x)]-P_t f_0(x)|
 \le C_{\tau,A_0}\beta^{2-\tau}.
 \label{eq:D7}
\end{equation}
(ii) Put $\rho=(1+r)^{-1/2}$, $\Gamma=\Gamma^x_{s,t}$ and $\Pi_x=U_s p_r^x$. If $A\in\mathcal F_s$, $0<b_0\le1$, $H\ge1$, and $\|\mathbf 1_A U_s(y)\|_2\le C\beta^{-1} b_0$ for $|y-x|\le H/\rho$, then for $0<\tau<1/4$ and any $J$,
\begin{equation}
\begin{aligned}
 &\|\mathbf 1_A(\Gamma-\Pi_x)1\|_2+
 \rho^{-1}\|\mathbf 1_A[\check\chi*(\Gamma-\Pi_x)]\|_{L^2(\Omega\times dy)}\\
 &\hspace{14mm}\le C_\tau\beta^{1-\tau}(b_0^{1-\tau}+H^{-c_\tau})+C_J\beta^J .
 \end{aligned}
 \label{eq:SL3a}
\end{equation}
Here the indicator multiplies the convolution.

\noindent(iii) Put
\begin{equation}
D^v_t=U_t-P_{t-v}U_v-
   \alpha_0\int_v^t P_{t-s}(U_s\,dW_s^\chi).
\end{equation}
Then
\begin{equation}
\sup_{v\le t\le N,x}\|D^v_t(x)\|_2\le C_\tau\beta^{1-\tau},
 \label{eq:Q4}
\end{equation}
and for $X=U,Z$ and every finite signed measure $\nu$,
\begin{equation}
\|\langle X_t-P_t f_0,\nu\rangle\|_2
 \le C\left(\int_0^t\|P_s\nu\|_{L^2(dy)}^2ds\right)^{1/2}
        + C_\tau\beta^{1-\tau}\|\nu\|_{\rm TV}. \label{eq:Q5}
\end{equation}
A random test independent of the driving noise is allowed after conditioning. The same bounds hold in macroscopic units with the corresponding times and tests.

\begin{proof}
For the profile difference use~\cite[(7.3)]{PP1} in the form of \cref{imp:smooth}. After adjustment by a constant the differences from the common fresh start are bounded by $C\beta^{-2}$ on polynomial enlargements by~\cite[(3.13)]{PP1}, and \cref{imp:power} gives any prescribed power for oscillation and gradient on the smaller ball. The extra failure thus costs every power at a fixed center. The envelope is at most $e^{A_0}$ times the flat one, so Hölder leaves the gap $10/29-1/3$ at moment $29/10$. Both exponents $1/(1-5/8)$ and $a/(1-5q/8)$ in \cref{sec:9.2} are strictly below $29/10$ for $1<a<q$ near one. Conditional averaging uses independence of the fresh center, and~\cite[(7.7)]{PP1} supplies the nonstationary current bound. This gives the claimed uniformity in~\eqref{eq:CP4}.

At time zero $c(0,t)=1$ and $f_0$ is bounded. The test-one version of~\eqref{eq:CP4} and the first norm bound in~\eqref{eq:CR13} give~\eqref{eq:D7}. The first line of~\eqref{eq:CP5} holds also for $g$ by the two flat moment bounds and comparison. The subcritical comparison in the last line of~\eqref{eq:CP5} will only be used for flat restarts.

For part (ii), the first term in~\eqref{eq:SL3a} is the conditional mean error because the derivative transition has mass one. To prove~\eqref{eq:SL3a}, return to~\eqref{eq:CP4} before Jensen in the past. For arbitrarily small fixed $\xi,\zeta>0$ the sum of both unweighted errors there is bounded pathwise by
\begin{equation}
C_\xi\beta^{2-\xi}(\widetilde Q |U_s|^{2+\zeta})^{1/(2+\zeta)}+\mathcal R,\qquad
 \|\mathcal R\|_2\le C_J\beta^J ,
\end{equation}
where $\widetilde Q$ is deterministic with polynomial tails on scale $1/\rho$ about $x$. Indeed for $r\ge1$ write $q_r^x=l(y)\,dy$. The good term of~\cite[(5.60)]{PP1} takes $\widetilde Q$ proportional to $q_r^x+r^{d-1}l^d\,dy$ for $d=2/(2-m')$, with $k,m'$ fixed near one and $kd\le2+\zeta$. This follows by Hölder on the spatial test at exponent $2/m'$. The rescaled sixth norm in~\eqref{eq:CR13} and the eighth displacement moment give $r^{d-1}\int_D l^d\le C q_r^x(D)^{(6-d)/5}$. For $r<1$ use $q_r^x$ directly with bounded tests. The same estimates control the cost of dividing by $c$ by~\eqref{eq:CR6}.

For the difference $a=q_r^x-p_r^x$ add fixed small shares of $|a|/\beta^{2-\xi}$ at all lags and $r|a|^2dy/\beta^{4-2\xi}$ above unit lag to the probability, filling unused mass at $x$. Indeed by~\eqref{eq:CR13} their numerators have total masses bounded by $C_\xi\beta^{2-\xi/2}$ and $C_\xi\beta^{4-\xi}$. Outside $|y-x|\le H/\rho$ the eighth moment and the sixth density norm give bounds $CH^{-8}$ and $CH^{-32/5}$ respectively. Geometric interpolation with tail weight $\xi/(4-\xi)$ retains polynomial tails after division. Apply~\eqref{eq:PJ2} before any spatial truncation of the convolved test. At zero lag both errors vanish.

Multiplying by $\mathbf 1_A$, taking second norms and using the third moment gives
\begin{equation}
\left(\widetilde Q\,\|\mathbf 1_A U_s(\cdot)\|_{2+\zeta}^{2+\zeta}\right)^{1/(2+\zeta)}
 \le C\beta^{-1-\theta}(b_0^{1-\theta}+H^{-c_\tau}),
 \qquad\frac1{2+\zeta}=\frac{1-\theta}2+\frac\theta3.
\end{equation}

This upper bounds the second norm of the random power mean by Jensen. Choose $\theta+\xi<\tau$ to prove~\eqref{eq:SL3a}.

By~\eqref{eq:PJ0} the field $D^v_t$ is the initial conditional mean error plus a stochastic integral with integrand $\beta E^x_{s,r}+(\beta-\alpha_0) C^x_{s,r}(U)$. With $A=\Omega$,~\eqref{eq:SL3a},~\eqref{eq:PJ2} and the second moment imply~\eqref{eq:Q4}. Indeed $\sqrt{1+r}\,\|C^x_{s,r}(U)\|_{L^2(\Omega\times dy)}\le C/\beta$ and $\beta^2\log(1+N)\le C$. Testing the representation at $v=0$ against a finite signed measure $\nu$ gives~\eqref{eq:Q5}. For the stochastic term apply~\eqref{eq:PJ2} after testing, then the second moment bound. The residual for $Z$ vanishes. Independent random tests can be conditioned upon. The same bounds hold in macroscopic units with the corresponding times and tests, since the heat energy is invariant under parabolic scaling of a spatial measure in dimension two.
\end{proof}

\subsection{Propagation across a short interval}\label{sec:11.2}

Let $b=\alpha_0^2$. Write $Q_w=e^{w(\Delta+bR)}$ for the semigroup of the separation of two weighted paths, with kernel $q^b_w(z,z')$, and $\mathscr S_w$ for the pair semigroup with generator $(\Delta_1+\Delta_2)/2+bR(z-z')$. Define
\begin{equation}
d(H)=\min\{1,\max\{\beta^2,4\pi-\beta^2\log(2+H)\}\}.
\end{equation}

The linear equation is explicit at the level of two paths. Below the critical horizon the pair semigroup is bounded in terms of the gap $d(H)$ only, and this bound is inherited by every stochastic convolution equation driven at the same amplitude.

\result{Lemma}{The pair semigroup below the critical horizon}\label{res:SF1} For $0<w\le H\le2N$ and $g_*=d(H)$ we have
\begin{equation}
\begin{aligned}
 0\le Q_w1(z)&\le C/g_*,\\
 0\le q^b_w(z,z')&\le C/(g_*^2 w),\\
 \sup_{t\le H,x}\|Y_t(x)\|_2
 &\le (C/g_*)\sup_{t\le H,x}\|D_t(x)\|_2
 \qquad\text{if }Y=D+\mathcal K Y .
 \end{aligned}\label{eq:SF1}
\end{equation}

The last line concerns predictable fields of bounded pointwise second norms for the stochastic convolution $\mathcal K$ at amplitude $\alpha_0$, with independent prior information allowed. Moreover
\begin{equation}
\sup_z Q_w1(z)\le C/d(w),\qquad
 \sup_z Q_w|R|(z)\le C[(1+w)d(w)^2]^{-1},
 \label{eq:SR3}
\end{equation}
and for flat linear masses coupled over nested intervals ending at the same time and place,
\begin{equation}
\|Z_{[-t,0]}(0)-Z_{[-s,0]}(0)\|_2^2
 =Q_t1(0)-Q_s1(0)
 \le C\frac{\beta^2}{d(t)^2}\log\!\frac{1+t}{1+s},
 \qquad 0\le s\le t\le 2N .
 \label{eq:SR4}
\end{equation}
In particular the squared increment from $m$ to $m+r$ in this coupling is bounded by $C\beta^2d_m^{-2}r/m$ on the lag set.

\begin{proof}
Rescale by $\varepsilon$ and put $B=\log(\varepsilon^{-2})$. For large $g_*B$ choose $k=c_1g_*B$ with $c_1$ small so $\varepsilon^2 H\le e^{-k/2}$ and $k_0\le k\le B$, with $k_0$ the fixed threshold of~\cite[Lemma 6.2]{PP1}. Otherwise take $k=1$ at bounded horizon. Thus $B/k\le C/g_*$ and~\cite[(6.24), (6.32)]{PP1} give the first and last lines. Bounded corrections $b=\beta^2+O(\beta^4)$ are uniform by taking subsequences with convergent second tuning coefficient.

For the middle bound put $w'=\varepsilon^2w$, $A=\Delta+bR_\varepsilon$, $\lambda=2/w'$ in the short case and $\lambda=2/w'+2z_*$ otherwise, with $z_*\ge e$ the fixed spectral threshold in the proof of~\cite[Lemma 6.2]{PP1}. By~\cite[(6.25)]{PP1} and the delta estimate following it,
\begin{equation}
\sup\operatorname{spec}A\le\lambda/2,\qquad
 \sup_z\|(\lambda-A)^{-1}\delta_z\|_2\le C\lambda^{-1/2}B/k .
\end{equation}

Use $\sup_{u\le\lambda/2}(\lambda-u)^2e^{w'u}\le C\lambda^2$ between two resolvent vectors, first for heat approximations of the deltas. Kernel continuity, $\lambda w'\le C$ and rescaling give the bound. Positivity follows from Feynman--Kac.

For~\eqref{eq:SR3} take $H=w$. For $w\ge1$ integrate the kernel against $|R|$. For $w<1$ use boundedness of the potential. For flat linear masses coupled over nested intervals ending at the same time and place, the shorter mass is the conditional expectation of the longer given the shorter noise interval, by the independent earlier heat mean. The second moment at length $w$ is $Q_w1(0)$, with derivative $bQ_wR(0)$. Integrating the second bound of~\eqref{eq:SR3} from $s$ to $t$ gives~\eqref{eq:SR4}.
\end{proof}

The next lemma is the mechanism behind the factorization. An earlier field whose heat averages are nearly constant, with at most logarithmic deviations, is carried by the linear evolution to its average times the flat linear restart, up to an error controlled by the gap.

\result{Lemma}{Propagation of a centered input}\label{res:SF5} Take $0<a\le2N$, $g_a=d(a)$ and $K_R=\|R\|_1$. In this lemma $F$ denotes an earlier random field independent of the new noise, with bounded pointwise second norms. Put $A_x=P_aF(x)$ and assume for every $0<h\le a$, $z\in\mathbb R^2$,
\begin{equation}
\|P_hF(z)-A_x\|_2^2\le C D^2
 \left[1+\log(a/h)+\log(1+|z-x|^2/a)\right].
 \label{eq:SF4}
\end{equation}

Then, writing $\mathcal Z_{0,a}$ for the random linear evolution over the new interval, for $|x-y|\le\sqrt a$ we have
\begin{equation}
\|\mathcal Z_{0,a}(F-A_x)(y)\|_2\le C D/g_a .
 \label{eq:SF5}
\end{equation}

\begin{proof}
Let $C_h(z,z')=\mathbb E[(P_hF(z)-A_x)(P_hF(z')-A_x)]$. The two-particle formula with the last interaction in reverse order gives the exact square
\begin{equation}
C_a(y,y)+b\int_0^a
  \mathscr S_w\left[R(z-z') C_{a-w}(z,z')\right](y,y)\,dw .
 \label{eq:SF6}
\end{equation}

Apply $\mathscr S_a=P_a^{\otimes2}+b\int_0^a\mathscr S_w R P_{a-w}^{\otimes2}dw$ to the earlier covariance, using independence and truncation in the bounded second norms. Only the displayed last interaction is estimated in absolute value.

The first term is at most $CD^2$. For $a\ge1$, condition on the gap $\xi=z-z'$. The center $(z+z')/2$ has law $N(y,wI/2)$ independently of the gap under the weighted kernel. By Cauchy--Schwarz,~\eqref{eq:SF4} and $w\le a$, the mean in this center variable of $|C_{a-w}(z,z')|$ is bounded by
\begin{equation}
C D^2\left[1+\log(a/(a-w))+\log(2+|\xi|)\right].
\end{equation}

Indeed $|x-y|\le\sqrt a$ and $\log(1+|\xi|^2/a)\le2\log(2+|\xi|)$. Up to $w=1$, $q_w^b(0,\xi)\le e^{bR(0)}p_{2w}(\xi)$ and $\log(a/(a-w))\le-\log(1-w)$ give cost $O(bD^2)$. Beyond one,~\eqref{eq:SF1} and~\eqref{eq:J1} bound the cost divided by $D^2$ by
\begin{equation}
C b g_a^{-2}\int_1^a
  \left[1+\log(a/(a-w))\right]\frac{dw}{w}
 \le C b g_a^{-2}(1+\log a)\le C g_a^{-2}.
\end{equation}

Here $-\log(1-u)/u$ is integrable on $(0,1)$. For $a<1$ use the same free heat bound throughout. Both spatial logarithms have bounded mean and the time logarithm integrates to $a$. This proves~\eqref{eq:SF5}.
\end{proof}

We record the heat calculation supplying~\eqref{eq:SF4}. For the signed measure $\nu=p_h(z-\cdot)-p_a(x-\cdot)$,
\begin{equation}
\int_0^\infty\|P_u\nu\|_{L^2(dx)}^2du
 \le C\left[1+\log(a/h)+\log(1+|z-x|^2/a)\right].
 \label{eq:SF7}
\end{equation}

Split at the intermediate density $p_a(z-\cdot)$. For the width difference integrate the two squared norms up to $u=a$, and use $\|\partial_v p_v\|_2\le C v^{-3/2}$ beyond it. For the translation at width $a+u$, the squared norm is bounded by $C\min((a+u)^{-1},|z-x|^2(a+u)^{-2})$. Integration gives the last logarithm in~\eqref{eq:SF7}.

The last lemma of this subsection is the replacement described at the beginning of the section. Near the observation point the earlier mass is a random constant times the flat restart of age $m$.

\result{Lemma}{Factorization on a flat restart}\label{res:C1} Return to the lag set with $a=m$, $s\ge m$, $s+r\le N$. Write $v$ for the nonlinear flat restart over $[s-m,s]$ and $X=U,Z$, with smooth initial input as above. Put $u=U_s$, $A=P_m U_{s-m}(x)$ and $A'=P_m X_{s-m}(x)$. The pair $(A,A')$ is independent of the spatial field $v$. Then
\begin{equation}
\sup_{|y-x|\le\sqrt m}
 \left(\|u(y)-Av(y)\|_2+\|X_s(y)-A'v(y)\|_2\right)
 \le C d_m^{-2}\le C\beta^{-1+1/2}.
 \label{eq:C1}
\end{equation}
In addition $A$ has polynomial third norm.

\begin{proof}
The cost of replacing $U_s$ by the linear continuation of $U_{s-m}$ is $C_\tau\beta^{1-\tau}/d_m$ by~\eqref{eq:Q4} and~\eqref{eq:SF1}. The fields $U_{s-m}$ and $Z_{s-m}$ satisfy~\eqref{eq:SF4} with $D=O(1)$ by~\eqref{eq:Q5},~\eqref{eq:SF7}, the total variation bound two and the bounded free heat terms. Thus~\eqref{eq:SF5} gives the desired factorization with the linear flat restart at cost $C/d_m$. By~\eqref{eq:CP5}, changing that restart to $v$ costs at most $C_\tau\beta^{1-\tau}d_m^{-3}$ by independence and the earlier second norm $O(\beta^{-1})$. Since $d_m\ge\beta^{a_0}$, this proves~\eqref{eq:C1}. The third norm of $A$ is polynomial by Jensen.
\end{proof}

For $A'$ we will only use a second norm.

\subsection{Replacing the earlier field in the derivative}\label{sec:11.3}

The earlier input occurs inside the nonlinear response itself. The following interpolation recovers the small factor from~\eqref{eq:C1} while keeping the test bounded.

For a positive input $w$ in exponential coordinates let
\begin{equation}
\mathcal F_r(w)=\mathbb E_{\rm new}[V_r(x) W_r^w(x)],\qquad
 \mathcal D_r(w)=\mathcal F_r(w)-q_r^x w.
\end{equation}

Here $V_r$ is the normalized restart in $[s,s+r]$, $W_r^w$ is the exponential of the height difference from the flat restart in the same noise with initial height $\log w$, and $q_r^x$ is the mean flat endpoint kernel. Both functionals are homogeneous of degree one. Write $\mathcal D'_r(w)[wf]$ for the derivative in the linear direction $wf$. For $w=u$,
\begin{equation}
\mathcal F_r(u)=c(s,r)\Gamma^x_{s,s+r}1,\qquad
 \mathcal F'_r(u)[uf]=c(s,r)\Gamma^x_{s,s+r}f.
\end{equation}

For $w=v$ the corresponding normalizer is $c(m,r)$. The positive mixtures below have logarithms and logarithmic gradients of subpolynomial growth by~\cite[(3.1)]{PP1} and convex combination of logarithmic gradients. Hence~\cite[(4.94)]{PP1} and the absolute comparison derived after~\eqref{eq:CT7} apply by clipping, mollification and bounded approximation of tests.

\result{Lemma}{Interpolation between the two backgrounds}\label{res:C5} Let $f$ be nonnegative, smooth and measurable in the earlier noise at $s$ with $\|f\|_\infty+\|\nabla f\|_\infty\le1$. Require on a ball of radius $4\beta^{-D_R}$ about any fixed center, with $D_R$ the radius exponent of the good pairs before~\cite[Lemma 4.10]{PP1}, that $\operatorname{osc} f+\sup|\nabla f|\le C\beta^{.95}$ outside an event of probability smaller than every power, uniformly in the center. The signed test in \cref{sec:11.5} will be reduced to this case by linearity. We allow the constant test. Put $w_0=u,w_1=Av$. For $A'$ above, or for $A'=1$, write $A'_0=\|A'\|_2$. Then for some fixed $c_0>0$,
\begin{equation}
\sup_{|h|\le1/4}\mathbb E\big[A'\big|\mathcal D_r(w_1(1+hf))-\mathcal D_r(w_0(1+hf))\big|\big]
 \le C A'_0\beta^{1+c_0}.\label{eq:C5}
\end{equation}

One may take $c_0=1/5$ for the bounds stated above and sufficiently small $a_0$.

\begin{proof}
Set $w=((1-\theta)w_0+\theta w_1)(1+hf)$, $g=(w_1-w_0)(1+hf)$ and $\phi=g/w$. Then $\|\phi\|_\infty\le H_\theta=1/[\theta(1-\theta)]$. Differentiating here needs no uniform gradient bound for $\phi$. At a fixed terminal point set $K=K^w_{0,r}$ in restart coordinates. If $|\Delta|H_\theta\le1/2$, then~\cite[(3.42)]{PP1} gives
\begin{equation}
\big[K(1+\Delta\phi)^\mu\big]^{1/\mu}
 \le \frac{W_r^{w+\Delta g}}{W_r^w}
 \le \big[K(1+\Delta\phi)^\Lambda\big]^{1/\Lambda}.
\end{equation}

Both outer terms are $1+\Delta K\phi+O(\Delta^2 H_\theta^2)$, uniformly in the kernel. Taking the weighted average is legitimate by positivity and integrability of $V_r W_r^w$. This proves local absolute continuity and the derivative $\mathcal D'_r(w)[g]$. Integrate over $[e^{-J/\beta^2},1-e^{-J/\beta^2}]$. The omitted endpoint differences cost every power by~\cite[(4.94)]{PP1} for large fixed $J$. Indeed their input differences gain $e^{-J/\beta^2}$ times the sum of the two polynomial-growth envelopes, of polynomial second norm by~\cite[(3.40)]{PP1} and independence for $Av$, against displacement costs $e^{C/\beta^2}$. Inside the interval~\cite[(4.93)]{PP1} justifies differentiation under the expectation.

Use $1<a<q<2$, $1<\ell<2$ fixed near one with $a/q>.9$, $l=\beta^{-P_*}$, $D>P_*$. With the selected law $\rho$ from \cref{sec:9.5} and $\rho P=q_r^x$, \cref{res:FP}(ii) bounds the late term, up to an arbitrarily small exponential error times $H_\theta$ and the envelope, by
\begin{equation}
C\beta^2
 [\rho (W_l^w)^a(K^w_{0,l}|\phi|)^q]^{1/q}
 [\rho(W_l^w)^\ell]^{(1-a/q)/\ell}.
\end{equation}

The short part is $\rho(W_l^w K^w_{0,l}\phi-Pg)$. Here and in~\eqref{eq:C6} $g$ denotes the increment of the interpolated input.

The earlier profiles and their mixtures satisfy the good-pair bounds for~\eqref{eq:CT5}--\eqref{eq:CT6} on $4C_z$ with threshold $C\beta^{.95}$, except on sets of negligible ordinary probability. For $u$ use~\cite[(7.3)]{PP1},~\cite[(3.40)]{PP1} and the lower comparison to the flat field, and for $v$ use~\cite[(3.40)]{PP1}. For example for a flat mass $u_0$ and the past failure event $D_z'$ one has
\begin{equation}
\mathbb P[D_z']\le
 (\mathbb E[u_0(z)\mathbf 1_{D_z'}]\mathbb E[u_0(z)^{-1}])^{1/2},
\end{equation}
with inverse moment bounded by~\cite[(2.8)]{PP1}. Each mixture inherits logarithmic oscillation and gradient bounds from the two terms, since $A$ is spatially constant and $f$ satisfies the local hypothesis. Set $M_{i,z}^*=\sup_y w_i(y)/(1+|y-z|)^4$. Their polynomial third norms by~\cite[(3.40)]{PP1} and independence give negligible second norms on failures by Hölder, uniformly in $\theta$. Fresh failure is negligible under $\rho$.

For fixed $a\le j<2$, $j>1$, the change of drift used in~\eqref{eq:CT5} on a good pair gives
\begin{equation}
|W_l^w K^w_{0,l}\phi-Pg|
 \le C\beta^{1.9}(P|g|^j)^{1/j}
 +Ce^{-c\beta^{-3}}H_\theta (M_{0,z}^*+M_{1,z}^*)D_z .\label{eq:C6}
\end{equation}

Indeed on retained paths $w(X_0)\phi(X_0)(e^I-1)=g(X_0)(e^I-1)$. Hölder with the conjugate norm of $e^I-1$ just before~\eqref{eq:CT5} leaves $H_\theta$ only on exits, with $D_z$ from~\cite[Lemma 4.10]{PP1}. The error from replacing the input outside the ball follows from~\cite[(4.94)]{PP1} applied with the same bounded test $\phi/H_\theta$ for both inputs. This use of a fixed test is pointwise in the past. For the powered term use
\begin{equation}
(W_l^w)^a |K^w_{0,l}\phi|^q
 \le H_\theta^{q-a}|W_l^w K^w_{0,l}\phi|^a
\end{equation}
with $|\phi|$ and $|g|$ for signed tests. On bad pairs use~\cite[(4.93)]{PP1} with the two envelopes. For $t_0=a/q$ the two rooted factors on failures cost $H_\theta O_J(\beta^J)$ in $L^{2/t_0}$ and $O_J(\beta^J)$ in $L^{2/(1-t_0)}$, respectively, by Jensen since $a,\ell<2$. Hölder controls all cross products without any higher moment of $A'$. Fix the endpoint cutoff exponent $J$ first, then the logarithmic clip in the fresh comparison. For example, on a failure $D$ the first rooted factor is controlled using
\begin{equation}
 \|(\rho[\mathbf1_D(W_l^w)^a])^{1/q}\|_{2/t_0}
 \le \|\mathbf1_D W_l^w\|_{L^2(\mathrm{past}\times\rho)}^{t_0}.
\end{equation}

The second rooted factor uses the same argument with $\ell$ in place of $a$. Thus the loss $H_\theta$ on failures is integrated only after obtaining arbitrary polynomial gain. On good pairs the late bound becomes
\begin{equation}
C\beta^2 H_\theta^{1-a/q}
  (q_r^x |g|^j)^{a/(qj)}
  (q_r^x |w|^\ell)^{(1-a/q)/\ell}.
\end{equation}

Indeed apply Jensen and $\rho P=q_r^x$ with $(W_l^w)^\ell\le C w(z)^\ell\le C P w^\ell$ up to negligible exits. For a deterministic probability $Q=q_r^x$ and $1<j<2$, Minkowski gives
\begin{equation}
 \|(Q|g|^j)^{1/j}\|_2
 \le (Q\|g(\cdot)\|_2^j)^{1/j}
 \le C\big(\beta^{-1/2}+\beta^{-1}d_m^{-1}(r/m)^{4/j}\big).
\end{equation}

Inside $\sqrt m$ use~\eqref{eq:C1}. Outside, the centered eighth moment and~\eqref{eq:CR11} give $Q[B(x,\sqrt m)^c]\le C(r/m)^4$. Independence of $A$ and $v$ gives the global pointwise estimate for $g$, also when $f$ depends on both fields, since $|1+hf|\le5/4$. Thus the first power mean costs $O(\beta^{-1/2})$ for $D'\ge2$. The power mean of $w$ costs $C\beta^{-1}d_m^{-1}$. Use Hölder at $2/t_0,2/(1-t_0)$ on the two powers before multiplying by $A'$. The exponent of $\beta$ is at least $2-t_0/2-(1+a_0)(1-t_0)>1+1/4$, leaving the factor $H_\theta^{1-t_0}$. The early good term in~\eqref{eq:C6} costs $C\beta^{1.9-1/2}$. Since $H_\theta^{1-a/q}$ is integrable and $\int H_\theta$ on the clipped interval costs $O(\beta^{-2})$, Cauchy--Schwarz with $A'$ proves~\eqref{eq:C5}.
\end{proof}

\subsection{Differentiating the comparison}

The comparison~\eqref{eq:C5} concerns the values of the functional along a line of inputs. The conditional measure is its derivative along that line. We use bounded variations of each fixed order, on the actual backgrounds alone.

\result{Lemma}{Derivative form of the comparison}\label{res:PJ6} Under the hypotheses of \cref{res:C5},
\begin{equation}
\mathbb E\big[A'\big|\mathcal D'_r(u)[uf]-A\mathcal D'_r(v)[vf]\big|\big]
 \le C A'_0\beta^{1+1/10}.\label{eq:PJ6}
\end{equation}
The same bound holds, with a changed constant, for signed $f$ satisfying the same smoothness, uniform and local bounds.

\begin{proof}
In original coordinates the slope $p$ on either background stays bounded by a fixed $K_{\rm s}$ in the box of radius $2e^{10\pi/\beta^2}$ about the observation through the interval, except with probability $e^{-1/\beta^2}$ or less by~\cite[(3.13), (7.7)]{PP1}. Enlarge the box by the frame travel $O(N)$ and translate the input direction. For a smooth clipping $\bar p$ agreeing below $K_{\rm s}$ and bounded by $2K_{\rm s}$, consider
\begin{equation}
\partial_j z=\tfrac12\Delta z+F(\bar p+\nabla z)-F(\bar p),
 \qquad z_0=\log(1+hf),
\end{equation}
with $j$ denoting time in this display. There is a fixed $h_*>0$ such that for $|h|\le h_*$ the following estimates hold uniformly over all finite horizons.
\begin{equation}
|z|+|\nabla z|\le C |h|,\qquad
 |\partial_h^i z|+|\nabla\partial_h^i z|\le C_i,\quad i\ge1.\label{eq:C8}
\end{equation}

Constants $C_{K_{\rm s}}$ depend on $K_{\rm s}$ and the fixed derivative bounds of $F$. For existence and the first bound use the usual short-time heat contraction on bounded functions with bounded gradient, extended by continuation. Comparison gives $|z|\le C|h|$. For the gradient, on any unit ball maximize $M=\sup\delta|\nabla z|$ through the given time, with $\delta$ distance to the sides. As in the short estimate~\cite[(4.103)]{PP1}, the heat formula on a ball of radius $c\delta/(1+M)$ at a half maximizer gives
\begin{equation}
M\le C|h|(1+M)/c+C_{K_{\rm s}} c M .
\end{equation}

Indeed the oscillation term costs the inverse radius, the drift and quadratic terms cost the radius times $C_{K_{\rm s}}|\nabla z|+C|\nabla z|^2$, and the initial gradient term is $O(|h|)$. One may use the interior heat formula with the cutoff gradient on $z$ integrated by parts against the heat kernel outside the inner half ball. Fix $c$ and then $h_*$ small. The estimate applies locally also to the true perturbation with coefficient $p$ in the stated box, by boundedness of that perturbation from comparison.

For higher derivatives the same short-time contraction gives smooth dependence in $h$ on each finite interval, since the nonlinearity has bounded derivatives on the range in question. For $Y_i=\partial_h^i z$ the drift is $DF(\bar p+\nabla z)$, bounded uniformly. The source $S_i$ is zero for $i=1$ and for $i>1$ is a finite sum of bounded coefficients times products of at least two gradients of lower variations. The initial values and their gradients are bounded. Inductively bound in addition
\begin{equation}
\sup_{t,y}\mathbf E_{t,y}[\int_0^t|\nabla Y_i(j,X_j)|^2\,dj]\le C_i
\end{equation}
for paths in this drift. Indeed $\mathbf E_{t,y}[\int_0^t |S_i(j,X_j)|\,dj]\le C_i$ by applying Cauchy--Schwarz to two factors using the earlier energy bounds, with the other gradients bounded. The backward representation then bounds $Y_i$ and its square identity gives the new energy bound. Finally the source is bounded pointwise by induction. The bounded-drift heat gradient estimate on fixed small time windows, or the preceding local argument with the quadratic term omitted, bounds $\nabla Y_i$. This proves~\eqref{eq:C8}.

On the good event the true perturbation and $z$ solve the same equation inside the box. Their difference at $(r,x)$ is bounded by $C\exp(-c e^{20\pi/\beta^2}/N)$ by stopping in the half box, since both gradients are bounded there and their averaged drift is bounded. The same estimate holds for the first variation at $h=0$ directly from the two bounded initial-value representations with coincident drifts in the box. On the exceptional event both perturbations and their first variations at zero are bounded by constants.

In $\mathcal F_r(w_i(1+hf))$ replace the dependence on $h$ in the integrand by the factor $e^{z_r(x)}$ multiplying its value at zero, interpreting the coordinates as above. For the values and first derivative at zero, the expected absolute error weighted by $A'$ is at most $A'_0$ times a negligible power. The unperturbed integrands are $c(s,r) U_{s+r}^g(x)$ and $A c(m,r)U^{\rm restart}_{m+r}(x)$. Both have polynomial third norms by the nonlinear bounds and independence of $A$ and the fresh mass. Cauchy--Schwarz with $A'$ and Hölder on failures prove the assertion, without a third moment of a linear mass. The replacement has weighted absolute derivatives of each fixed order bounded by $C_i A'_0/\beta$ by~\eqref{eq:C8}. For the second input take the fresh expectation first, using that the restarted mass has mean one, and then $\mathbb E[A'A]\le C A'_0/\beta$. The subtracted linear term has zero derivatives of order at least two.

Apply a finite difference at $h=0$ with step $\Delta=\beta^{1/20}$, using nodes $0,\Delta,\ldots,60\Delta$ and weights $\Delta^{-1}$ times fixed constants exact for the derivative of polynomials through degree 60. For small cutoffs all nodes lie in the allowed interval. Taylor's theorem and~\eqref{eq:C5} bound the weighted expectation for the derivative difference by
\begin{equation}
C A'_0(\Delta^{-1}\beta^{1+1/5}+\Delta^{60}\beta^{-1})
\end{equation}
up to negligible errors. Homogeneity removes $A$ from the second input, giving~\eqref{eq:PJ6}. By applying~\eqref{eq:PJ6} to the constant one and to $(1+f)/2$ it holds with changed constant for signed $f$ satisfying the same smoothness, uniform and local bounds.
\end{proof}

\subsection{Normalizer and averaged projection}\label{sec:11.5}

All scalar normalizers are flat, even for nonconstant initial input.

In this subsection $Q_t$ denotes the tilted path law of \cref{sec:3}. The normalizer at a cut depends on the age of the earlier field only through an entropy difference, which is small once the age exceeds $m$.

\result{Lemma}{Normalizer comparison}\label{res:CP9} Let $r\in\mathcal I_\beta$ and $m\le s\le N-r$. Then
\begin{equation}
|\log c(s,r)-\log c(m,r)|\le C\beta^{2+1/24},\qquad s\ge m .
 \label{eq:CP9}
\end{equation}

\begin{proof}
Equation~\eqref{eq:CR6} and its proof replace the first log by $\frac12\beta^2\mathbb E_{Q_{s+r}}[\int_s^{s+r}\mathsf B[d,d]\,dv]$ with error $O(\beta^{2+.06}L_0^2)$. Write $d'$ for the slope difference between the restart at $s-m$ and the restart at $s$. Then
\begin{equation}
\mathbb E_{Q_{s+r}}[\int_s^{s+r}|d-d'|^2\,dv]
 \le C\{H_*(m+r)-H_*(m)\}+C_\tau\beta^{2-\tau}
      \le C\beta^{1/4}.
\end{equation}

The first inequality is~\eqref{eq:CT12} at the cut $s-m$, with $a=m$, $b=m+r$ there. For the second use~\eqref{eq:CT12} to return to actual entropies and~\eqref{eq:CP5} to change the two masses to the corresponding linear ones. Couple those by nested histories. For $D'\ge2$,~\eqref{eq:CP5} and~\eqref{eq:SR4} give coupled nonlinear masses $U,U'$ at the two ages with
\begin{equation}
 \|U-U'\|_2\le C_\tau\big(\beta^{2-\tau}d_m^{-3}
               +\beta d_m^{-1}\sqrt{r/m}\big).
\end{equation}

Since $|x\log x-y\log y|\le C|x-y|^{1/2}(1+x+y)$, Cauchy--Schwarz and~\eqref{eq:W8} bound the entropy difference by $C_\tau\beta^{1-\tau/2}d_m^{-2}=O(\beta^{1/4})$. Thus replacing $d$ by $d'$ in the quadratic integral costs $O(\beta^{1/8}\sqrt{L_0})$ before multiplication by $\beta^2$, by~\eqref{eq:CT9}. Change law at $s-m$ in this last integral. Its second norm was $O(L_0)$ under the original law by the two full-history energies, since the initial slope cancels when the two slope differences are subtracted, and under the split law the segment has its own unsplit tilted distribution. Indeed under $P_0$ condition on the fresh noise and path down to $s-m$. The conditional mean of the additional density $U_{s-m}(X_{s-m})$ is one by stationarity and independence. The integral involving $d'$ is already measurable there. Both discarded first moments are negligible. The ratio minus one on the retained set has second norm $O(\beta\sqrt{L_0})$ by~\eqref{eq:CT9}, so the cost is $O(\beta L_0^{3/2})$. The resulting expectation multiplied by $\beta^2/2$ is $\log c(m,r)$ up to the same remainder. This proves~\eqref{eq:CP9}.
\end{proof}

The cross term between the error of the heat approximation and the heat response is, for every admissible profile and for both the nonlinear and the linear partner, the flat coefficient $b_\beta(r)$ times the local covariance.

\result{Proposition}{Averaged projection}\label{res:CP10} There is a fixed $\epsilon>0$ such that, uniformly in the bounded smooth profiles and $r\in\mathcal I_\beta$, $s\ge m$, $s+r\le N$,
\begin{equation}
\left|\mathbb E[\langle E^x_{s,r},C^x_{s,r}(X)\rangle]
    -b_\beta(r)\mathbb E[U_s(x)X_s(x)]\right|
       \le C\beta^\epsilon/r
 \label{eq:CP10}
\end{equation}
for $X=U,Z$, with the single flat coefficient in~\eqref{eq:CP3}. One may take $\epsilon=1/200$. The constant may depend on $A_0$ and the fixed bound on $|\alpha_0-\beta|/\beta^3$.

\begin{proof}
The projection step requires uniform bounds on derivatives of the convolution of $R$ with a bounded function on the plane. We therefore first smooth the clipped field at a fixed microscopic radius. Let $M=\beta^{-1/50}$, $v_M=\min(v,M)$ and $\bar v_M=\varpi*v_M$, where $\varpi$ is a fixed nonnegative smooth probability density supported in the unit ball. Then
\begin{equation}
\sup_y\|\bar v_M(y)-v_M(y)\|_2\le C M\beta^{.95}. \label{eq:PJ11}
\end{equation}

Indeed $v_M/M$ is a 1-Lipschitz function of $\log v$, and the small oscillation event on any fixed enlarged polynomial ball has failure probability smaller than every power under ordinary probability. This follows as in \cref{sec:11.3} using the size-biased estimate~\cite[(3.40)]{PP1} and~\cite[(2.8)]{PP1}. On failure use the deterministic clipping bound.

Put
\begin{equation}
h(y)=r p_r^x(y)\bar v_M(y)/M,\qquad
 \psi=M R*h,\qquad f=\psi/(C_R M).
\end{equation}

All fixed spatial derivatives of $h$ are bounded uniformly because they fall on the heat kernel at scale $\sqrt r\ge1$ and on $\varpi$. The same holds for $f$ by integration against $|R|$. Choose $C_R$ large so $\|f\|_\infty+\|\nabla f\|_\infty\le1$. On any ball $D_z$ of radius $4\beta^{-D_R}$ as in the condition preceding~\eqref{eq:C5}, let $J_z$ be the failure indicator of the small oscillation of $\log v$ on its unit enlargement. When $J_z=0$ the oscillation of $\bar v_M/M$ and its derivative supremum on $D_z$ are at most $C\beta^{.95}$ by cancellation of $\int\nabla\varpi$. Otherwise both are bounded by a constant. Since $\beta^{-D_R}/\sqrt r\le\beta^5$ for $D>2D_R+10$, it follows that
\begin{equation}
\operatorname{osc}_{D_z} f+\sup_{D_z}|\nabla f|
 \le C\beta^{.95}+C\int |R(a)|J_{z-a}\,da. \label{eq:PJ12}
\end{equation}

The last random integral has expectation at most $K_R\sup_w\mathbb P[J_w=1]$, smaller than every power uniformly in $z$. Markov at threshold $\beta^{.95}$ gives the required local condition. The events can be chosen measurable in the center by continuity of the field. This proves~\eqref{eq:PJ6} for $f$ without any truncation of the spatial tail of $R$.

Choose $a_0<10^{-4}$ sufficiently small for the preceding estimates, $0<\tau<a_0/10$ and $D'$ sufficiently large. In $r\mathbb E[\langle E^x_{s,r},C^x_{s,r}(X)\rangle]$ replace $X_s$ by $A'\bar v_M$. The scaled spatial second-norm change of $C$ is bounded by
\begin{equation}
C\beta^{-1}\big(\beta^{1/2}+M^{-1/2}d_m^{-3/2}+M\beta^{.95}\big)
   +O_j(\beta^j).
\end{equation}

Use~\eqref{eq:C1},~\eqref{eq:PJ2}, the Gaussian tail past $\sqrt m$, independence, the third moment for clipping and~\eqref{eq:PJ11}. Multiplication by $C_\tau\beta^{1-\tau}$ from~\eqref{eq:CP5} gives a positive power gain. The truncated pairing is exactly
\begin{equation}
\mathbb E\big[A'\big(
 c(s,r)^{-1}\mathcal D'_r(u)[u\psi]+
 (c(s,r)^{-1}q_r^x-p_r^x)(u\psi)\big)\big]
\end{equation}
by the covariance identity. Fubini is legitimate since the clipped test is bounded and $R$ is bounded and integrable.

Use~\eqref{eq:PJ6} in the first term and~\eqref{eq:C1} in the second to replace the earlier field by $Av$. The respective costs are
\begin{equation}
CM A'_0\beta^{1+1/10},\qquad
 CM A'_0\big(\beta^{2-\tau}\beta^{-1+1/2}
           +\beta^{-1}d_m^{-1}(r/m)^4\big),
\end{equation}
where the second estimate uses~\eqref{eq:CR13},~\eqref{eq:CR6} and the displacement bounds inside and outside $\sqrt m$. Both save a positive power. In this step the test $\psi$ depends on $v$ and may correlate with the derivative. The restart derivative after the fresh average is measurable in the noise on $[s-m,s]$, as are $v$ and $\psi$. Only $AA'$ is taken out of that expectation. In particular the $q_r^x$ terms cancel before any averaging over $v$, giving
\begin{equation}
\mathbb E[AA']\,
 \mathbb E\big[(c(m,r)c(s,r)^{-1}\Gamma^{x,{\rm restart}}_{m,m+r}
              -v p_r^x)\psi\big].
\end{equation}

By~\eqref{eq:CP9}, $\mathbb E[\Gamma^{x,{\rm restart}}_{m,m+r}1]=1$ and positivity of that measure, replacing the ratio by one costs $C\beta^{-2}M\beta^{2+1/24}$. Finally remove both smoothing and clipping in the restart pairing at cost bounded by
\begin{equation}
C\beta^{-2}\beta^{2-\tau}d_m^{-2}
       (M^{-1/2}d_m^{-3/2}+M\beta^{.95})
\end{equation}
using~\eqref{eq:CP5} and~\eqref{eq:PJ11}. This saves a positive power. We obtain $\mathbb E[AA']z_m r b_\beta(r)+O(\beta^\epsilon)$. The two norm estimates in~\eqref{eq:C1} and the ordinary second norms imply
\begin{equation}
|\mathbb E[AA']z_m-\mathbb E[U_s(x)X_s(x)]|\le C\beta^{-2+1/2}.
\end{equation}

Apply~\eqref{eq:CP6} with $\eta=1/2$. To collect the errors, use $A'_0\le C/\beta$, $d_m^{-1}\le\beta^{-a_0}$ and $r/m=\beta^{D'}$. Lower bounds on the exponents for clipping, differentiation and normalization, respectively, are
\begin{equation}
 \frac1{100}-\tau-\frac72 a_0,\qquad
 \frac1{10}-\frac1{50},\qquad \frac1{24}-\frac1{50}.
\end{equation}

The spatial tail in the replacement of $u$ has exponent at least $4D'-2-a_0-1/50$ and the final covariance replacement gains $1/2-a_0/2$. Smoothing gains at least $.95-1/50-\tau-2a_0$. Hence $\epsilon=1/200$ works simultaneously for $X=U,Z$. All constants may depend on $A_0$ and the fixed bound on $|\alpha_0-\beta|/\beta^3$. This is~\eqref{eq:CP10}.
\end{proof}

We now choose
\begin{equation}
I_\beta=\int_0^\infty b_\beta(r)\,dr,\qquad
 \widehat\alpha=\beta(1+\beta^2 I_\beta)
 \label{eq:CP11}
\end{equation}
and use $\alpha_0=\widehat\alpha$ for all profiles. By~\eqref{eq:CP6} this amplitude is in the range already treated. The proof of relative second-norm comparison will use boundedness of $I_\beta$, independently of the calculation of its limit.

\section{Mixed covariance renewal for the signed spatial covariance}\label{sec:12}

\result{Proposition}{Mixed covariance comparison}\label{res:SR2} Use the microscopic initial mass $f=f_0$ and write $\alpha=\beta$, $K=\|R\|_1$, $S=R(0)$, $w(h)=1+\log(1+|h|)$. For some fixed $\delta>0$
\begin{equation}
\sup_{t\le N,x}\|U_t(x)-Z_t(x)\|_2\le C\beta^{-1+\delta}.
 \label{eq:SR2}
\end{equation}

The self covariance sees the correction twice and the mixed covariance only once. Both must be matched before summing the returns. The return mass one is the signed integral of $R$, so the kernel keeps its sign in the leading term. Absolute values cost $\|R\|_1$ and enter in the errors and away from the diagonal.

Fix $0<a_0<10^{-4}$ sufficiently small, $\tau<a_0/10$ and $D'\ge2$ sufficiently large. With $\epsilon=1/200$ in~\eqref{eq:CP10}, the omitted lags in~\eqref{eq:SR6} cost $O(\beta^{a_0-\tau}+\beta^{2-\tau}|\log\beta|)$. Take $\xi=a_0/2$ and $\delta=a_0/4$ in~\eqref{eq:SR2}. \cref{sec:15} chooses a smaller loss afresh in~\eqref{eq:SL3a} and~\eqref{eq:Q4}. Only $\int|b_\beta|\le C$ is needed here.

\cref{res:SR5} writes the self and the mixed covariance as renewal equations with a small source. \cref{res:SR10} subtracts the linear covariance and shows that the corrected amplitude~\eqref{eq:CP11} cancels the projection term. \cref{sec:12.3} collapses the separation of the two points and absorbs the return.

\subsection{The self and mixed covariance equations}

Write $X=U$ or $Z$, $\alpha_X=\alpha$ or $\widehat\alpha$, $n_X=2$ or $1$ respectively, and $a_X=\alpha\alpha_X$. Set
\begin{equation}
F_t(x,y)=\mathbb E[U_t(x)X_t(y)],\qquad
 G_t(x,y)=\mathbb E[Z_t(x)Z_t(y)],\qquad
 A_t(x,y)=P_t f(x)P_t f(y),
\end{equation}
\begin{equation}
\begin{aligned}
 K_r H(x,y)&=\iint p_r(x-z)p_r(y-z')R(z'-z)H(z,z')\,dz\,dz',\\
 L_X H(x,y)&=H(x,x)+\mathbf 1_{\{X=U\}}H(y,y).
 \end{aligned}
\end{equation}

These functions are defined for all pairs $(x,y)$, with no restriction on $|x-y|$.

\result{Lemma}{Self and mixed covariance equations}\label{res:SR5} The exact linear equation and the measured nonlinear projection are
\begin{equation}
\begin{aligned}
 G_t&=A_t+\widehat\alpha^2\int_0^t K_rG_{t-r}\,dr,\\
 F_t&=A_t+a_X\int_0^t(K_r+b_\beta(r)L_X)F_{t-r}\,dr+E_t .
 \end{aligned}\label{eq:SR5}
\end{equation}

For sufficiently small fixed $\tau>0$ there is $\xi>0$ such that
\begin{equation}
\|E_t\|_\infty\le C_\tau\beta^{-\tau},\qquad
 |E_t(x,y)|\le C_\tau\left(\beta^\xi+\beta^{2-\tau}w(y-x)\right).
 \label{eq:SR6}
\end{equation}

\begin{proof}
Use~\eqref{eq:PJ0} and the linear mild equation. At $s=t-r$ the integrands after removing their amplitudes are $C^x_{s,r}(U)+E^x_{s,r}$ for $U_t(x)$ and $C^x_{s,r}(Z)$ for $Z_t(x)$. The heat-heat term in their isometry is exactly $K_r$ by the covariance identity. The products of initial means differ from $A_t$ by $O_\tau(\beta^{2-\tau})$ by~\eqref{eq:D7}. By~\eqref{eq:CP5},~\eqref{eq:PJ2} and the second moments, each mixed term before integration costs $C_\tau\beta^{-\tau}/(1+r)$ and the term with two errors costs $C_\tau\beta^{2-2\tau}/(1+r)$. Integrating with $a_X$ and using~\eqref{eq:CP6} and $\sup |F|\le C\beta^{-2}$ gives the global estimate.

For the finer estimate first bound the omitted logarithmic lengths. The range $r<\beta^{-D}$ contributes $O(1+|\log\beta|)$ in $dr/(1+r)$. The range $t-r<r\beta^{-D'}$ contributes at most $\log(1+\beta^{-D'})$ by integrating from $t/(1+\beta^{-D'})$ to $t$. If $d_m<\beta^{a_0}$ then $\log(1+r)\ge (4\pi-\beta^{a_0})/\beta^2-D'|\log\beta|-\log 2$. Since $\log(1+N)=4\pi/\beta^2+O(1)$ this last range contributes at most $\beta^{-2+a_0}+O(1+|\log\beta|)$. The mixed terms on this union thus save a power for $\tau<a_0/10$. The subtracted projection on the part of $\mathcal I_\beta$ with $t-r<r\beta^{-D'}$ costs $O(\beta^{2-a_0}(1+|\log\beta|))$ by~\eqref{eq:CP6}. On retained lags change only the heat center. Indeed with $h=y-x$, by~\eqref{eq:PJ2} and the mean value bound in spatial second norm,
\begin{equation}
\|C^y_{s,r}(X)-C^x_{s,r}(X)\|_{L^2(\Omega\times dz)}
 \le \sqrt K\sup_z\|X_s(z)\|_2\,\|p_r^y-p_r^x\|_2
 \le \frac{C\min(1,|h|/\sqrt r)}{\beta\sqrt r}.
\end{equation}

Pairing with $E^x_{s,r}$ by~\eqref{eq:CP5}, the unintegrated change costs
\begin{equation}
C_\tau\beta^{-\tau} r^{-1}\min(1,|h|/\sqrt r),
\end{equation}
where splitting at $1\vee |h|^2$ gives $\int_1^\infty \min(1,|h|/\sqrt r)\,dr/r\le2w(h)$. Each recentered term gives a diagonal value in $L_X F$ by~\eqref{eq:CP10}. Its integrated remainder is at most $C a_X\beta^\epsilon\log N\le C'\beta^\epsilon$, uniformly in the smooth input. This proves~\eqref{eq:SR6}.
\end{proof}

\subsection{The source term in the difference equation}

The linear covariance $G$ is smooth in time and varies only logarithmically with the separation. The projection term applied to $G$ is therefore $n_XI_\beta G_t$ up to a small error, and this is exactly what the change of amplitude from $\beta$ to $\widehat\alpha$ compensates.

\result{Lemma}{The difference equation}\label{res:SR10} (i) The linear covariance satisfies $|G_t(x,y)|\le C/d(t)$,
\begin{equation}
|\partial_t G_t(x,y)|
 \le C\left(\varepsilon^2/d(t)+\beta^2/[(1+t)d(t)^2]\right),
 \label{eq:SR7}
\end{equation}
and
\begin{equation}
|G_t(x,y)-G_t(x,x)|+|G_t(x,y)-G_t(y,y)|\le Cw(y-x).
 \label{eq:SR8}
\end{equation}
(ii) The projection of the linear covariance satisfies
\begin{equation}
\left|\int_0^t b_\beta(r)L_X G_{t-r}(x,y)\,dr
       -n_X I_\beta G_t(x,y)\right|
 \le C(\beta^{-a_0}+w(y-x)).
 \label{eq:SR9}
\end{equation}
The left side is also at most $C\beta^{-2}$ everywhere.

\noindent(iii) The difference $D=F-G$ satisfies
\begin{equation}
D_t=a_X\int_0^t(K_r+b_\beta(r)L_X)D_{t-r}\,dr+\mathcal E_t ,
 \label{eq:SR10}
\end{equation}
where the source $\mathcal E_t$ satisfies~\eqref{eq:SR6} after a decrease of $\xi$.

\begin{proof}
By Feynman--Kac, $|G_t(x,y)|\le C/d(t)$ by~\eqref{eq:SR3}. For~\eqref{eq:SR7}, the two-copy generator acting on $f\otimes f$ is bounded in absolute value by $C(\varepsilon^2+b|R(y-x)|)$, with $b=\widehat\alpha^2$. Apply its positive semigroup, using~\eqref{eq:SR3} on the difference coordinate. Equivalently apply Itô's formula with the Feynman--Kac weight and integrate in time. For a spatial difference use the first equation of~\eqref{eq:SR5}. At $r\ge1$ changing one starting point by $h$ gives
\begin{equation}
\|K_r(\cdot)(x,y)-K_r(\cdot)(x,x)\|_{\infty\to\mathbb R}
 \le CK r^{-1}\min(1,|h|/\sqrt r)
\end{equation}
by the supremum of the heat difference and the unit integral of the other heat density. Below one the cost is at most $2S$. Using $\widehat\alpha^2\sup |G|\le C$, this gives~\eqref{eq:SR8}.

If $4\pi-\beta^2\log(2+t)\ge\beta^{a_0}/2$, then $|G_s|\le C\beta^{-a_0}$ through $t$. Otherwise the support of $b_\beta$ is contained in $r\le t\exp(-\beta^{-2+a_0}/3)$, by the same logarithmic cutoffs, separated by $\beta^{a_0}/2$ in the gap variable, so the full support lies below $t$. Since $d(t)\ge\beta^2$ and $\varepsilon^2 t\le T_0$, on that support~\eqref{eq:SR7} gives $\|G_t-G_{t-r}\|_\infty\le C\beta^{-2}r/t$. These two cases control the replacement of the projection by its full integral even for $t$ near the end of the lag interval. Hence~\eqref{eq:CP6} and~\eqref{eq:SR8} imply~\eqref{eq:SR9}. The left side is also at most $C\beta^{-2}$ everywhere.

Subtract the linear equation from the second in~\eqref{eq:SR5}. For $D=F-G$ the resulting equation has the form~\eqref{eq:SR10}. The new source satisfies~\eqref{eq:SR6} after a decrease of $\xi$. Indeed its difference from $E_t$ is
\begin{equation}
\left(\frac{a_X}{\widehat\alpha^2}-1\right)(G_t-A_t)
   +a_X\int_0^t b_\beta(r)L_X G_{t-r}\,dr .
\end{equation}

Use~\eqref{eq:SR9}, the bounded source $A_t$ and
\begin{equation}
a_X/\widehat\alpha^2=(1+\alpha^2 I_\beta)^{-n_X},\qquad
 a_X/\widehat\alpha^2-1+n_X a_X I_\beta=O(\beta^4).
\end{equation}

Indeed for $z=\alpha^2 I_\beta$ the second expression equals $z^2(3+2z)/(1+z)^2$ when $X=U$, and $z^2(2+z)/(1+z)$ when $X=Z$. Both remainders are $O(\beta^4)$ before multiplication by $G_t=O(\beta^{-2})$. The global bound follows from the crude estimate in~\eqref{eq:SR9}.
\end{proof}

\subsection{Collapsing the separation before absorption}\label{sec:12.3}

\begin{proof}[Proof of \cref{res:SR2}]
Fix $0<\ell<1$, put $N_\ell=\ell N$, and let
\begin{equation}
M=\sup_{t\le N,x,y}e^{-t/N_\ell}|D_t(x,y)|,\qquad
 H=\sup_{t\le N,x}e^{-t/N_\ell}|D_t(x,x)|.
\end{equation}

Both are finite by the second moment bounds. The key estimate is
\begin{equation}
e^{-t/N_\ell}|D_t(x,x+h)-D_t(x,x)|
 \le C_\tau(\beta^\xi+\beta^{2-\tau}w(h))+C\beta^2 w(h)M .
 \label{eq:SR11}
\end{equation}

Indeed subtract~\eqref{eq:SR10} at the two starts. For the heat term use the operator difference in the proof of \cref{res:SR10}, integrated in $r$, and for the $b_\beta$ term use $2\int |b_\beta|\,H$. Both carry the factor $a_X=O(\beta^2)$. The source terms satisfy the second bound in~\eqref{eq:SR6}.

In~\eqref{eq:SR10}, replace $D_{t-r}(z,z+h)$ in $K_r$ by $D_{t-r}(z,z)$. For $r\ge1$ the absolute discounted error after time integration is at most
\begin{equation}
C_\tau(\beta^\xi+\beta^{2-\tau})+C\beta^2 M
 \label{eq:SR12}
\end{equation}
because~\eqref{eq:SR11} integrates against $|R(h)|w(h)$, $\sup p_r\le C/r$, and $\beta^2\int_1^N dr/r$ is bounded. Lags below one may be left wholly as an error $CS\beta^2 M$. At all pairs of starts, the remaining term is bounded by $C H$ by the same integration with $|R|$. Consequently
\begin{equation}
M\le C_\tau\beta^{-\tau}+CH+C\beta^2 M
 \quad\Longrightarrow\quad M\le C_\tau\beta^{-\tau}+C'H .
 \label{eq:SR13}
\end{equation}

Up to absorption all constants are independent of $\ell$. In particular inserting~\eqref{eq:SR13} in~\eqref{eq:SR12} costs $O_\tau(\beta^{2-\tau})+O(\beta^2)H$. The rough estimate at large separations therefore never multiplies the logarithmically divergent return.

At equal starts replace the second heat factor $p_r(x-z-h)$ by $p_r(x-z)$ in the collapsed term above unit lag. Its discounted integrated cost is at most
\begin{equation}
C\beta^2 H\int |R(h)|w(h)\,dh
\end{equation}
by the supremum of the heat difference and integration of the first heat density. The remaining signed integral uses precisely $\int R(h)\,dh=1$. Its norm multiplier is $1/(4\pi r)$ because $\int p_r^2=1/(4\pi r)$. The $b_\beta$ contribution costs $C\beta^2 H$ by~\eqref{eq:CP6}. Combining the diagonal source estimate,~\eqref{eq:SR12} and~\eqref{eq:SR13} gives
\begin{equation}
H\le C_\tau(\beta^\xi+\beta^{2-\tau})
 +\left[C\beta^2+\frac{a_X}{4\pi}\int_1^N e^{-r/N_\ell}\frac{dr}{r}\right]H .
\end{equation}

Splitting at $N_\ell\ge1$ bounds the integral by $\log N+\log\ell+1$. Since $a_X\log N=4\pi+O(\beta^2)$ and $a_X\ge\beta^2/2$, the coefficient is at most $1+\beta^2(C_2+\log\ell/(8\pi))$ with one $C_2$ for both equations. Fix $\ell=e^{-8\pi(C_2+1)}$ before decreasing $\beta$. Write $D^U,D^Z$ for the two differences. Removing the discount costs at most $e^{1/\ell}$, so
\begin{equation}
\mathbb E[(U_t(x)-Z_t(x))^2]
   =D_t^U(x,x)-2D_t^Z(x,x)
   \le C_\ell\beta^{-2+\min(\xi,2-\tau)} .
\end{equation}

Taking the square root proves~\eqref{eq:SR2}.
\end{proof}

This proof uses the logarithmic spatial moment of $|R|$ only to integrate the separation costs and to control the resolvent remainder. It does not require any spatial power moment of $R$ or any first norm bound on the realizing filter.

\section{Weak return and the two angular tensors}\label{sec:13}

\subsection{Weak Gaussian approximation at a fixed gap}

Continue at multiplier one in the frame~\eqref{eq:MF20}, suppressing bars on the fields and displacement laws. Fix $0<d<1/2$ and $\rho=\beta^2\log r/(4\pi)\in[d,1-d]$. Polynomial changes of duration fit in the enlarged range $[d/2,1-d/2]$. All horizons $t$ in this subsection satisfy $\beta^2\log(2+t)/(4\pi)\le1-d/2$. When a comparison requires doubling, decrease the fixed gap once more. By~\eqref{eq:CT9}, energy moments are bounded and switching finitely many cuts costs $o(1)$ on bounded tests. For polynomial expressions in energies with bounded higher moments on the respective laws, work on the common ratio set and then discard its negligible complement. At a fixed gap the rough errors of order $\beta^{2-\tau}$ improve to $o(\beta^2)$, because the energy carried by any polynomial range of scales vanishes in the limit. The lag law is then Gaussian to this precision in a weak sense, and its pairing with the heat kernel is given by a tensor $\mathcal A_r$ defined in the lemma.

\result{Lemma}{Weak Gaussian approximation at a fixed gap}\label{res:CP15} (i) An energy shell of polynomial ratio has vanishing mean,
\begin{equation}
\mathbb E_{Q_t}[\int_{s+u}^{s+v}|p_j-p_j^s|^2(X_j)\,dj]=o_d(1),
 \qquad 0<u<v\le t-s,\quad v/u\le\beta^{-C}.
 \label{eq:CP12}
\end{equation}
(ii) If $v$ is at the indicated interior logarithmic scales, for a fixed bounded smooth profile $f$ with bounded first two derivatives and $f_v(y)=f(y/\sqrt v)$ one has
\begin{equation}
\mathbb E[U_v(0)|K_{0,v}f_v(0)-P_v f_v(0)|^2]=o_d(1).
 \label{eq:CP13}
\end{equation}
(iii) Let $\mathcal A_r=r^{-1}\mathbb E_{Q_r}[\int_0^r \mathcal J_v(X_v)^\mathsf T \mathcal J_v(X_v)\,dv]$ with $\mathcal J_v=\nabla K_{0,v}\mathrm{id}$. Then
\begin{equation}
\mathcal D_3(g_r-G_r)=o_d(\beta^2),\qquad
 (q_r-p_r)h_r=\frac{\beta^2}{16\pi}
                   \mathsf B:(\mathcal A_r-I)+o_d(\beta^2),
 \label{eq:CP15}
\end{equation}
and $\operatorname{tr}\mathcal A_r\le2+o_d(1)$.

\begin{proof}
For (i), in~\eqref{eq:CT12} replace $H_*$ by the corresponding entropies up to $O_{*,\tau}(\beta^{2-\tau})$. Equation~\eqref{eq:CP5} replaces the nonlinear masses by the linear ones in the same frame, using the fixed-gap bound also at shorter ages. Coupling the latter with common right endpoint and using the linear calculation~\eqref{eq:AN7} below, which uses no nonlinear estimates, gives squared increment at most $C_d\beta^2(1+\log((1+v)/(1+u)))$. Cauchy--Schwarz with $|x\log x-y\log y|\le C|x-y|^{1/2}(1+x+y)$ for $x,y\ge0$ finishes the argument. Interpolation with~\eqref{eq:CT9} shows that the shell energy tends to zero in each fixed norm.

For (ii), for compact profiles~\eqref{eq:AN16} gives convergence in first norm under the tilt, hence in second norm by boundedness. Its proof uses only the flat coupling, the first split,~\eqref{eq:AN9} and a displacement moment. For general profiles take a smooth cutoff on a rescaled ball of radius $\varrho$. The fourth displacement moment and the Gaussian tail give squared error $O_f(\varrho^{-4})$.

For (iii), at a doubling $t=2s$ put $b=\beta^2s$. Use~\eqref{eq:CR2} on $(X_0-2m_s)/\sqrt t$ with a linear or quadratic test of bounded coefficients, or with $\|D^3 f\|_\infty\le1$ after quadratic Taylor subtraction. The covariance tends to zero before multiplication by $\beta^2$. Indeed, discard the energy after $s+b$ and replace the full slope on $[s,s+b]$ by that restarted at $s-b$. By~\eqref{eq:CP12} at both cuts and Cauchy--Schwarz with the bounded energy moments the errors are $o_d(1)$ in second norm. Switch to the four pieces at $s-b,s,s+b$ as in~\eqref{eq:CV13}. The central integral has bounded moments on the common ratio set and polynomial cost off it by the unweighted comparison in~\eqref{eq:CT9}. Both central displacements divided by $\sqrt t$ have fixed norms $O_d(\beta)$ by~\eqref{eq:CR11} and the centered moment bounds. Dropping them from the test costs $O_d(\beta)$ in second norm because $|\nabla f(y)|\le C(1+|y|^2)$. Recenter each piece at its terminal point. The resulting test and central integral depend on disjoint pieces.

For the mixed term of~\eqref{eq:CR2}, the part after $s+b$ is $o_d(1)$ by~\eqref{eq:CP12} and Cauchy--Schwarz with the martingale bracket. On the central part we claim
\begin{equation}
\mathbb E_Q[\int_s^{s+b}|\nabla Y_v(X_v)|^2dv]=o_d(1).
 \label{eq:CP14}
\end{equation}

Truncate the scaled test smoothly at fixed radius. The omitted bracket tends uniformly to zero with increasing radius by the martingale isometry and higher displacement moments. For $v=s,s+b$ replace $K_{0,v} f_{\rm test}(X_v)$ by $P_v f_{\rm test}(X_v)$ in second norm. Indeed, split at $v$. The earlier law is independently selected at the known position $X_v$. The scaled positions are tight by~\eqref{eq:CR11} and the moment bounds. For these positions in a compact set the translated, rescaled, truncated profiles have common compact support and uniform first derivative bounds. A finite smooth net in supremum norm and~\eqref{eq:CP13} thus suffice. Switch back using boundedness. The two heat values differ by $o_d(1)$ in second norm since $b/t\to0$ and $(X_s-X_{s+b})/\sqrt t\to0$ in probability by the split and~\eqref{eq:CR11}. By isometry the squared second norm of the original difference is~\eqref{eq:CP14}, which implies the desired bound on the mixed term by Cauchy--Schwarz.

Equation~\eqref{eq:CR2} now gives $o_d(\beta^2)$ for each of the doubling errors on this test class. The linear and quadratic tests control the changes of mean and covariance. After recentering, the contraction in~\eqref{eq:CR5} becomes $\mathcal D_3(g_t-G_t)\le 2^{-1/2}\mathcal D_3(g_s-G_s)+o_d(\beta^2)$. From the larger compact interval to the smaller one there are at least $c_d\beta^{-2}$ doublings, suppressing the initial rough bound. This gives the first statement of~\eqref{eq:CP15}.

For the second statement put $a_r=\bar m_r/\sqrt r$, where $\bar m_r$ is the residual mean in the observation frame. The normalized Gaussian pairing is
\begin{equation}
\int p_1(y+a_r)G_r(y)\,dy
 =\frac{\exp(-a_r^{\mathsf T}(I+D_r)^{-1}a_r/2)}
             {2\pi\sqrt{\det(I+D_r)}} .
\end{equation}

By~\eqref{eq:CR13}, $a_r=O_d(\beta^2)$, so the numerator is $1+O_d(\beta^4)$. The derivative at $D_r=I$ maps $E$ to $-\operatorname{tr}E/(16\pi)$. Equation~\eqref{eq:CR1} implies $\operatorname{tr}(D_r-I)=\beta^2\mathsf B:(I-\mathcal A_r)+o_d(\beta^2)$. The first assertion of~\eqref{eq:CP15} applies to the translated heat test since its third derivatives are bounded uniformly. This proves the claimed sign and factor. By the centered martingale square identity $\operatorname{tr}\mathcal A_r\le\operatorname{tr} D_r=2+o_d(1)$.
\end{proof}

\subsection{Angular terms in the projected return}

Continue at the fixed gap. Write $a=\beta^2 r$, $w_M=U_m\wedge M$, $\Phi=R*(h_r w_M)$, $Q=Q_{m+r}$, $P$ for its split at $m$, and define
\begin{equation}
\begin{aligned}
 Y_v^M&=K_{m,v}w_M,\qquad \bar w=\mathbb E_{Q_{m+a}}[w_M(X_m)],\\
 \mathcal B_{r,M}
  &=\frac1{z_m}\mathbb E_{Q_{m+a}}\Big[\int_m^{m+a}
    \left[\operatorname{sym}(d_v\otimes\nabla Y_v^M)
           +\tfrac12(Y_v^M-\bar w)d_v\otimes d_v\right](X_v)\,dv\Big] .
 \end{aligned}
\end{equation}

Here $\operatorname{sym}A=(A+A^{\mathsf T})/2$ and $d_v=p_v-p_v^m$. The two terms in the second line of~\eqref{eq:CP6} are now evaluated. The first is the position term of \cref{res:CP15}. The second is the tested effect of a split, which \cref{res:CR2} expresses through the tensor $\mathcal B_{r,M}$.

\result{Proposition}{Angular form of the return coefficient}\label{res:CP16} At a fixed gap and for fixed $M\ge1$,
\begin{equation}
\frac{4\pi r}{\beta^2} b_\beta(r)
  =\mathsf B:\left[\frac{\mathcal A_r-I}4+\mathcal B_{r,M}\right]
       +O_d(M^{-1/3})+o_{d,M}(1).
 \label{eq:CP16}
\end{equation}

\begin{proof}
Work at a positive logarithmic gap, keep $M$ fixed through the changes of measure, and let $M\to\infty$ after $\beta\downarrow0$. For the first term of~\eqref{eq:CP6} use
\begin{equation}
\sup_y\left|\mathbb E[U_m(y)\Phi(y)]-z_m h_r(y)\right|
    \le C_d M^{-1}+o_{d,M}(1).
\end{equation}

For each fixed displacement this is the local oscillation estimate and the smooth heat bound as in the estimate following~\eqref{eq:CP8}. Use boundedness of $w_M$, $\int R=1$, dominated convergence against $|R|$, and the third moment for the omitted tail. The error is multiplied by $O_d(\beta^2)$ by~\eqref{eq:CR13}, and~\eqref{eq:CP15} gives the indicated position term.

For the second term of~\eqref{eq:CP6} apply~\eqref{eq:CR2}. In both integrals discard $[m+a,m+r]$ by~\eqref{eq:CP12}, Cauchy--Schwarz, the bounded test bracket and the high energy moments. On the remaining interval change to the product split at $m+a$ with \textbf{no} split at $m$. This costs $o_{d,M}(1)$ before the factor $\beta^2$, by~\eqref{eq:CT9} and bounded higher moments of the same integrals under both laws. The conditional value $K_{m,v}\Phi$ on this earlier segment is identical for fixed environment and position in both laws. The martingale bracket is bounded in fixed norms under the new law as well.

In this product replace $\Phi(X_m)$ by $h_r(X_{m+a})w_M(X_m)$. The difference has vanishing second norm. To see it, temporarily split also at $m$ and use local oscillation for the convolution and~\eqref{eq:CR11} for the displacement of length $a$ divided by $\sqrt r$. Return to the product without this last split by boundedness and~\eqref{eq:CT9}. The replacement is valid in the covariance by Cauchy--Schwarz. With $X_{m+a}$ initially known, the difference in conditional values has expected bracket at most this squared error, giving the gradient replacement. Thus both terms factor with the later heat average
\begin{equation}
\mathbb E_{q_{r-a}}[h_r]=(4\pi)^{-1}+o_d(1)
\end{equation}
by spatial recentering of the earlier segment. In the remaining covariance one projects $w_M(X_m)$ onto $Y_v^M(X_v)$ at each $v$. It follows that
\begin{equation}
(\mathbb E_Q-\mathbb E_P)[\Phi(X_m)]
    =\frac{\beta^2}{4\pi}\, z_m\,\mathsf B:\mathcal B_{r,M}
          +o_{d,M}(\beta^2).
\end{equation}

This proves~\eqref{eq:CP16}.
\end{proof}

The square bracket correction of~\eqref{eq:CU15} is contained in~\eqref{eq:CV15} and~\eqref{eq:CR2} and does not enter $\mathcal B_{r,M}$ separately.

\section{Directional lower bounds and angular saturation}\label{sec:14}

Two matrices record, respectively, the sensitivity of a backward path to its endpoint and the slope energy contributed by the past. Their angular averages are unknown. Spatially resolved Gaussian tests give a lower bound in each direction. Equality in the trace bound then forces all the directional limits and permits a second, weighted test.

\subsection{The angular theorem}\label{sec:14.1}

Use the moving frame with multiplier one. Write $p_j(x)$ for the heat kernel, $M_j=\mathbb E[e^{H_j(0)}]$, $U_j=e^{H_j}/M_j$, and $U^{[i,j]}$ for the normalized mass started flat at $i$. Under $Q_t$ we sample the environment with density $U_t(0)$ and run the backward diffusion $X$ from $(t,0)$ with transitions $K_{i,j}$. Put
\begin{equation}
\begin{gathered}
 t_w=e^{4\pi w/\beta^2},\qquad
 \frac{\beta^2\log r}{4\pi}\longrightarrow\rho_*\in(0,1),\\
 m=r\beta^{-D_1},\quad a=\beta^2r,\quad T=m+a,\\
 V(w)=-\log(1-w),\qquad V_*=V(\rho_*).
 \end{gathered}
\end{equation}

Here $D_1=D'$ is the lag exponent in~\eqref{eq:CP3}. Define
\begin{equation}
\begin{aligned}
 \mathcal Y_j &=K_{0,j}{\rm id},\qquad
 \mathcal J_{ik,j}=\partial_k\mathcal Y_j^i,\\
 d_j&=\nabla H_j-\nabla H_j^0,\quad m<j\le T,\\
 \mathcal A_r&=\frac1r\mathbb E_{Q_r}\Big[\int_0^r
        (\mathcal J_j^{\mathsf T}\mathcal J_j)(X_j)\,dj\Big],\\
 \mathscr R_\beta(I)&=\int_m^T
     \mathbf 1_{\{\beta^2\log(j-m)/(4\pi)\in I\}}
           (d_j\otimes d_j)(X_j)\,dj .
 \end{aligned}                                                    \label{eq:AN1}
\end{equation}

Here $H^0$ starts at zero at $m$ in the same noise. For $w_M=U_m\wedge M$, $Y_j^M=K_{m,j}w_M$, $\bar w=\mathbb E_{Q_T}[w_M(X_m)]$ and $z_m=\mathbb E[U_m(0)^2]$, set
\begin{equation}
\mathcal B_{r,M}=\frac1{z_m}\mathbb E_{Q_T}\Big[\int_m^T
  \left[\operatorname{sym}(d_j\otimes\nabla Y_j^M)
          +\tfrac12(Y_j^M-\bar w)d_j\otimes d_j\right](X_j)\,dj\Big] .
                                                               \label{eq:AN2}
\end{equation}

All estimates are uniform for $\beta^2\log(2+t)/(4\pi)\le1-d$, allowing a slightly smaller fixed gap as needed. The linear estimates through~\eqref{eq:AN9} and the argument of~\eqref{eq:AN16} can precede~\eqref{eq:CP12}--\eqref{eq:CP16}. We separate the inputs.

\par\smallskip\noindent\(\bullet\)\enspace By~\eqref{eq:CP5}, $\sup_{t,x}\|U_t(x)-Z_t^{\rm lin}(x)\|_2=o(\beta)$ for the flat unit-start linear Itô mass in the same frame and noise at coefficient $\beta$. Equation~\eqref{eq:AN6} bounds its second moment and permits coefficient changes of order $\beta^3$. Uniform inverse moments follow from~\cite[(2.8)]{PP1} by convexity.
\par\smallskip\noindent\(\bullet\)\enspace At a deterministic cut $s$ use $M_t/(M_sM_{t-s})=1+o(1)$, the fixed-gap bound $\|\int_s^t|d_j|^2(X_j)dj\|_{2,Q_t}=O(1)$, and
\begin{equation}
\mathbb E_{Q_t}\Big[\int_s^t
 \left(|DF(\nabla H_j)-DF(\nabla H_j^0)-d_j|^2+
 |Q_{1,j}-\tfrac12|d_j|^2|\right)(X_j)\,dj\Big]=o(1),
\end{equation}
where $H^0$ restarts at $s$ and $Q_{1,j}=DF(\nabla H_j)\cdot d_j-F(\nabla H_j)+F(\nabla H^0_j)$. The deterministic ratio and energy bounds follow from~\eqref{eq:CR6} and~\eqref{eq:CT9}. Apply~\eqref{eq:CU15} and~\eqref{eq:CT8} to the first integrand. For the second, Taylor expansion at small slopes gives $o(1)|d_j|^2$ on retained cores. Elsewhere use bounded Hessian and the negligible discarded energy as in~\eqref{eq:CU13}, with~\eqref{eq:CT8} on the initial part. The joint law is $o(1)$ in total variation from the split law $P$ recentered at $X_s$. Indeed~\eqref{eq:CT9} and the deterministic ratio imply $\log(dQ_t/dP)\to0$ in $Q_t$-probability, hence $\mathbb E_{Q_t}[(1-dP/dQ_t)_+]\to0$. Equivalently~\cite[(5.3)]{PP1} gives a stochastic integral with integrand $w_j-d_j$ and drift $|w_j|^2/2-Q_{1,j}$ apart from the deterministic ratio, where $w_j=DF(\nabla H_j)-DF(\nabla H_j^0)$. The two displayed errors and Cauchy--Schwarz make both terms small. Iterate for any fixed number of cuts.
\par\smallskip\noindent\(\bullet\)\enspace Under $Q_s$ the displacement fourth moment is $O(s^2)$ by \cref{sec:6} and~\eqref{eq:CR11}. Use the duration, kernel, oscillation and redraw estimates of~\cite[(4.37)--(4.38), (4.41), (4.45)]{PP1} in the versions established in \cref{sec:3}. Deterministic translations cancel at matching times.
\par\smallskip\noindent\(\bullet\)\enspace To pass from the tensors to the return coefficient use~\eqref{eq:CP16},
\begin{equation}
\frac{4\pi r}{\beta^2} b_\beta(r)
  =\mathsf B:\left[\frac{\mathcal A_r-I_2}{4}+\mathcal B_{r,M}\right]
            +O_d(M^{-1/3})+o_{d,M}(1),\qquad
 \mathsf B=\tfrac12 D^4F(0):\Sigma,                             \label{eq:AN3}
\end{equation}
and its integrable end estimate~\eqref{eq:CP6}. Only the last step, \cref{res:AN29}, uses these estimates.

\result{Theorem}{Angular identification}\label{res:AN4} Under the first three inputs, for every interval $I$,
\begin{equation}
\begin{gathered}
 \mathscr R_\beta(I)\to\frac{I_2}{2}\int_{I\cap(0,\rho_*)}dV(u)
                 \quad\text{in }L^1(Q_T),\\
 \mathcal A_r\to I_2,\qquad
 \lim_{M\to\infty}\lim_{\beta\downarrow0}\mathcal B_{r,M}
                 =\frac{V_*}2 I_2.
 \end{gathered}\label{eq:AN4}
\end{equation}

For the bracket on half-lines the expected supremum of the error also tends to zero. The limiting isotropy requires no microscopic rotational symmetry. The lower bounds come from the ordered pairings~\eqref{eq:AN22}. Their trace is fixed independently by the mean energy in~\eqref{eq:AN25}, forcing saturation.

\subsection{Recovering ordinary moments from path averages}

\result{Lemma}{Fractional moments}\label{res:AN5} Let $\phi$ be a stationary nonnegative test of the past at $s\le t$, jointly stationary with $U_s$, and $\nu$ a positive deterministic parameter measure of uniformly bounded mass. Allow $s$ to depend on the parameter. If $\int\mathbb E[\phi(0)^2]\,d\nu\le e^{C/\beta^2}$, then for $\eta=9/10$,
\begin{equation}
\int\mathbb E[\phi(0)^\eta]\,d\nu
 \le C\left(\int\mathbb E_{Q_t}[\phi(X_s)]\,d\nu\right)^\eta+o(1) .       \label{eq:AN5}
\end{equation}

\begin{proof}
First take $0\le\phi\le1$ at one parameter. The assertion at $s=t$ follows from Hölder and inverse moments. Use the fresh evolution on $[s,t]$, denote its duration by $b$, and use fresh ages $v$. Put $u=U_s$, $Z=H-H^0-\log M_s$, $W=e^Z$, $Y=K_{s,s+v}\phi$, and $G=W^\alpha Y^q$ with $q=.98$, $\alpha=(1+q)/2$. For the moment clip logarithms of $u$ and of the test to fixed multiples of $\beta^{-2}$, using the clipped input in both $W$ and $Y$. Write $\mathcal L$ for the forward equation operator with the fresh drift moved to the left. With $P=\nabla H^0$, $D=\nabla Z$, $r'=\nabla\log Y$,
\begin{equation}
\begin{aligned}
 G^{-1}\mathcal LG
 &=\alpha\left(F(P+D)-F(P)-DF(P)\cdot D-\alpha|D|^2/2\right)\\
 &\quad+q(DF(P+D)-DF(P)-\alpha D)\cdot r'
 +q(1-q)|r'|^2/2 .
 \end{aligned}
\end{equation}

At the limiting Hessian $I_2$ the quadratic form for each component has positive diagonal and determinant $q(1-\alpha)(\alpha-q)/4$. On small slopes it thus dominates $c|D|^2$, and globally it dominates $c'|r'|^2-C|D|^2$.

For $q<1$ the positive square bounds the propagated test by its terminal value. Let $l$ be the polynomial delay in~\cite[(4.38)]{PP1}, capped at $b$. Conditional on the past set
\begin{equation}
 [f]_v=\mathbb E_{\rm new}\big[U^{[s,t]}(0)(K^0_{s+v,t} f_v)(0)\big],
 \qquad D_G=\int_l^b[G|D|^2]_v\,dv .
\end{equation}

Under the fresh backward kernel at fixed noise, $\mathcal L Z\ge\mu |D|^2/2$ and bounded clipped $Z$ give $\mathbf E^0[\int |D|^2]\le C\beta^{-2}$ from every point. Ordering two times gives second moment $O(\beta^{-4})$. Thus after spatial stopping the global lower bound controls $\int_l^b[G|r'|^2]_v\,dv$ by the bounded endpoint terms and $C D_G$. Passing to the limit in the kernel identity~\cite[(4.56)]{PP1} gives
\begin{equation}
 [G]_v\le [G]_b+C D_G,\qquad
 [G]_b-[G]_l\ge cD_G-C\mathcal E_G ,
\end{equation}
where $l\le v\le b$ and $\mathcal E_G$ is the part of $D_G$ on discarded cores and paths in~\cite[(4.57)]{PP1}. The second inequality uses small slopes on every retained core. The first replaces the initial estimate used there for $q>1$.

Use cores of length at most $2w$ with the spacing and the delay $h$ of \cref{sec:4}, so $h$ exceeds the duration of the redraw. If $l=b$, the late comparison is immediate. Otherwise choose $l$ large enough for oscillation from $l-3h$ onwards. Write $\langle I\rangle_G=\int_I[G|D|^2]_v\,dv$. For a core $I$ ending at $b'$ with $e=b'+h\le b$ put $u'=b'-h$, $z=X_{s+e}$,
\begin{equation}
 g=P_{1.8h}|Z_{u'}-(P_{1.8h}Z_{u'})(z)|^2(z),\qquad G^-=G_{u'}(z).
\end{equation}

Let $E(z)$ be the recent failure with ordinary probability at most $\eta_\beta=O_k(\beta^k)$ for every $k$ at fixed $z$. Under the fresh tilt and path write $\mathbf E$ for expectation. Up to additive errors specified below,~\cite[(4.38), (4.41), (4.64)]{PP1} give
\begin{equation}
\begin{aligned}
 \mathbf E\Big[\mathbf1_{E(z)}\int_I (G|D|^2)_v(X_{s+v})\,dv\Big]
 &\le C\beta^{-C}\mathbf E[\mathbf1_{E(z)}G^-g]\\
 &\le C\beta^{-C}\eta_\beta\mathbf E[G^-g]\\
 &\le C\beta^{-C}\eta_\beta\langle[u',e]\rangle_G .
\end{aligned}
\end{equation}

Indeed condition on noise and center for both energy comparisons in~\cite[(4.64)]{PP1}, which concern $Z$ alone. Oscillation compares $G$ with $G^-$ in both directions at polynomial cost. The random center can depend on the redrawn noise through the drift. Drop the simultaneous event by positivity before redrawing. At fixed $z$, $G^-g$ precedes the redraw, so divide by its deterministic bound $C\beta^{-4}e^{K/\beta^2}$ to apply~\cite[(4.41)]{PP1}. Here $G^{\pm1}\le e^{K/\beta^2}$.

Before $l$, conditioning at $X_{s+l}$ and using oscillation with the energy bound costs $C\beta^{-C}[G]_l$ on $[l-2h,l]$, also for the supremum of $[G]_v$. For terminal cores $e>b$, replace the terminal tilt by the tilt at $u'$ using~\cite[(4.20)]{PP1}. Independence at the deterministic center gives the factor $\eta_\beta$. Restoring the tilt, the path stays near that center until $u'$ with conditional probability at least half on simultaneous success. Oscillation therefore bounds this cost by $C\beta^{-C}\eta_\beta[G]_{u'}$ as in~\cite[(4.70)]{PP1}.

Take tilted exit and simultaneous failure probabilities and additive redraw errors below $e^{-A/\beta^2}$ with $A/2>2K+C_0+1$, $b\le e^{C_0/\beta^2}$. The energy second moment and Cauchy--Schwarz cost at most $C\beta^{-C}\exp((K-A/2)/\beta^2)$ per core. Since $[G]_l\ge e^{-K/\beta^2}$, the summed additive cost is $o(\beta^k)[G]_l$. Only these errors are multiplied by the full block count. Polynomial overlap and polynomially many terminal cores give
\begin{equation}
 \mathcal E_G\le C_k\beta^k([G]_l+[G]_b+D_G).
\end{equation}
Absorb first into $cD_G$ and then into $[G]_l$ to obtain $[G]_l\le 2[G]_b$. The clipping levels determine $K$ before $A$ is chosen. The delay exponent is independent of both by~\cite[Proposition 4.4(iv)]{PP1}.

We now pass from clipped histories to the actual ones at the two faces only. For $0\le\phi\le1$ replace it by its maximum with $e^{-D_0/\beta^2}$. The change in $G$ is bounded by $W^\alpha e^{-qD_0/\beta^2}$. Smooth approximations with the same bounds are sufficient since positive-time kernels have densities. For the height clipping at $\pm D_0/\beta^2$, take $b_0>\max(4,\Lambda)$, $P'$ the fresh transition to the initial face, and let $\tilde u$ be the clipped input. Put
\begin{equation}
B=P'(u^{b_0}+\tilde u^{b_0}),\qquad D'=P'|u-\tilde u|^{b_0}.
\end{equation}

\cite[(4.93)--(4.94)]{PP1} at $\lambda=1$ give an error in $G=W^{\alpha-q}(WY)^q$ at most $C B^{\alpha/b_0}(D'/B)^\sigma$ for some $\sigma>0$ which may be decreased arbitrarily. One can take $\sigma=(\alpha-q)\mu/(2b_0)$ with the looser curvature bounds of \cref{sec:3}. Indeed use $|x^p-y^p|\le |x-y|^p$ for $0<p<1$, $0\le WY\le W$ and the two bounds in~\cite[(4.94)]{PP1}. The two differences of powers give exponents $(\alpha-q)\mu/(2b_0)$ and $q\mu/(2b_0)$ on $D'/B$, respectively, and $D'/B\le 2^{b_0-1}$. At either $l$ or $b$, after the outer fresh average $[\,\cdot\,]$, $P'$ composes to the fresh displacement. Set $A=1+\sup_y u(y)/(1+|y|)^4$ for the envelope. Then $\sup_\beta\mathbb E[A^{3/2}]<\infty$ for small cutoffs. On unit cells use Hölder with the second moment at the center and the uniform exponential slope moments from~\cite[(3.7)]{PP1}, then sum the weights. On $A>e^{D_0/(2\beta^2)}$ bound the error by $C B^{\alpha/b_0}$, costing $Ce^{C/\beta^2}\mathbb E[A^\alpha\mathbf 1_{\{A>e^{D_0/(2\beta^2)}\}}]$ by crude polynomial displacement moments. Otherwise the upper clipping occurs only for $1+|y|\ge e^{D_0/(9\beta^2)}$ for small $\beta$. The lower clipping costs at most $Ce^{-D_0/\beta^2}$ pointwise. Hence the averaged $D'$ is bounded by $C A^{b_0}e^{(C-cD_0)/\beta^2}$ by increasing the fixed displacement order. Likewise the averaged $B$ is at most $C A^{b_0}e^{C/\beta^2}$. Hölder and averaging over $A$ show that for each fixed $J$ the transfer at both faces costs at most $C_J e^{-J/\beta^2}$ by choosing $D_0$ sufficiently large. All displacement moments here need only grow as fixed powers of $1+t$, by~\cite[(3.1)]{PP1}. The same bound covers the floor.

On the actual early segment of length $l$ the two slopes are bounded and exceed the small threshold on a polynomial ball about the delayed starting point for bounded total time by the simultaneous duration estimate. Thus $\mathcal LG\ge -C\mathbf 1_{\rm bad\,time}G$ before lateral exit. The integrating factor along the backward fresh path gives $G_l\ge c K^0_{s,s+l}(u^\alpha\phi^q)$ up to the omitted lateral paths. Drop the nonnegative boundary value and send the floor to zero by bounded convergence on the ball. To justify the average, cover an exponential ball about the final point with the simultaneous event of both flat histories, using the delay exponent already fixed. Choose the ball exponent so that its exit by the fresh path has any prescribed exponential accuracy by the crude displacement moments. On this event the fresh drift is bounded and the short-ball exit is superexponentially small by taking radius at least $(1+l)^2\beta^{-4}$. In discarding any of these failures from the initial-face lower bound the integrand $u^\alpha\phi^q$ has bounded second moment under the fresh path law, since the past is independent and stationary. Consequently
\begin{equation}
\mathbb E[u(0)^\alpha\phi(0)^q]\le
 C_J\mathbb E[G_b]+C_J e^{-J/\beta^2}
\end{equation}
with the expectation on the right taken under the fresh tilt, also averaging the past. Hölder for $G_b=(W_bY_b)^q W_b^{\alpha-q}$ uses $(\alpha-q)/(1-q)=1/2$. The inequality is uniform in the test and the cut. The first moment of $W_b$ under this law is $M_t/(M_sM_{t-s})$, and that of $W_bY_b$ is this same ratio times $\mathbb E_{Q_t}[\phi(X_s)]$. This proves the desired comparison for bounded tests up to the additive error.

For unbounded tests take $D=e^{D_2/\beta^2}$, $\phi_D=\phi\wedge D$. Applying the estimate to $\phi_D/D$ yields
\begin{equation}
\mathbb E[U_s(0)^\alpha\phi_D(0)^q]\le
 C_J\big(\mathbb E_{Q_t}[\phi(X_s)]\big)^q+C_J e^{(qD_2-J)/\beta^2}.
\end{equation}

Hölder with the inverse moment of order $\alpha\eta/(q-\eta)$ from~\cite[(2.8)]{PP1}, then Jensen in $\nu$, gives~\eqref{eq:AN5}. Indeed the omitted integral costs at most $D^{\eta-2} e^{C/\beta^2}$, so choose $(2-\eta)D_2>C$ and $J>qD_2+1$. The required crude moments follow below from the polynomial variation and displacement bounds of~\cite[Sect.~3]{PP1}, since times and reciprocal scales are at most exponential in $\beta^{-2}$.
\end{proof}

\subsection{Linear return estimates for signed covariance}

All Gaussian tests below are computed on the linear equation, where the second moment solves a scalar renewal equation. The lemma gives the resolvent bound at a positive gap, the second moment and its increments, an approximate product structure across a cut, the lognormal limit of the mass and decorrelation at separated points. No positivity or compact support of $R$ is used. Beyond its boundedness and integrability, only the signed integral $\int R=1$ and one logarithmic moment of $|R|$ enter.

\result{Lemma}{Linear return estimates}\label{res:AN6} Let $Z_t=Z_t^{\rm lin}$ with $\alpha\asymp\beta$ and $\alpha^2\log(2+t)/(4\pi)\le1-d$ for fixed $d>0$. Let $\mathcal Z_{i,j}$ denote its evolution from time $i$ to time $j$ driven by $\mathcal W=W^\chi=\chi*W$ in the moving frame, and write $Q_v^{\rm gap}=e^{v(\Delta+\alpha^2 R)}$.

\noindent(i) For $0\le v\le t$ one has
\begin{equation}
\sup_z Q_v^{\rm gap}1(z)\le C,\qquad
 \alpha^2\sup_z\int_0^t Q_v^{\rm gap}|R|(z)dv\le C,\qquad
 \|(1-\mathcal K)^{-1}D\|_*\le C\|D\|_* .                   \label{eq:AN6}
\end{equation}
Here $\mathcal K$ is stochastic heat convolution with $\alpha\,d\mathcal W$, the norm is the supremum of pointwise second norms, and adapted errors $D$ may use an independent earlier filtration. In particular $\|Z_t\|_2\le C$, and varying the coefficient by $O(\beta^3)$ changes $Z_t$ by $O(\beta^2)$ in this norm.

\noindent(ii) For $f(t)=\mathbb E[Z_t(0)^2]$,
\begin{equation}
f(t)=\big(1-\alpha^2\log(1+t)/(4\pi)\big)^{-1}+O(\beta^2),
 \qquad \mathbb E[|Z_t(x)-Z_t(y)|^2]\le C\beta^2\log(2+|x-y|).
                                                               \label{eq:AN7}
\end{equation}
For flat restarts of lengths $s\le t$ at a common end time and location, the squared second norm of the difference is $f(t)-f(s)$.

\noindent(iii) Uniformly for $0\le h\le t$,
\begin{equation}
\|Z_t(x)-Z^{[t-h,t]}(x)P_h Z_{t-h}(x)\|_2\le C\beta^2 ,       \label{eq:AN8}
\end{equation}
and for $0<h\le t$ and deterministic bounded Lipschitz $f$,
\begin{equation}
\|\mathcal Z_{0,h} f(\cdot/\sqrt h)(0)-(P_1 f)(0)\mathcal Z_{0,h}1(0)\|_2
 \le C_f\beta .                                                \label{eq:AN9}
\end{equation}
For $h>0$ and a flat linear field $g$ one has $\|P_h g(x)-P_h g(0)\|_2^2\le C\beta^2\log(1+|x|^2/h)$.

\noindent(iv) For $\alpha=\beta$ and $\beta^2\log t/(4\pi)\to w_*\in(0,1)$,
\begin{equation}
\begin{aligned}
 (Z_t(0),U_t(0))&\Longrightarrow (W_{w_*},W_{w_*}),\\
 \log W_w&\sim N(-V(w)/2,V(w)),\qquad
 \mathbb E[U_t(0)^2]\to e^{V(w_*)}.
\end{aligned}\label{eq:AN10}
\end{equation}
(v) For $h=\beta^2 s$ with $s$ in the interior log range, let $B(x)$ be either $Z_h(x)$ or $Z_h(x)(Z_h(x)\wedge M)$. Then
\begin{equation}
\sup_{|x-y|>\sqrt{\beta s}}|\operatorname{Cov}\big[B(x),B(y)\big]|\to0 .
                                                               \label{eq:AN11}
\end{equation}

\begin{proof}
In~\cite[(6.24), (6.32)]{PP1} put $B=4\pi/\alpha^2$, $\epsilon_0=e^{-B/2}$ and $k=cB$ with $c>0$ smaller than the retained gap. Then $\alpha^2=2\pi/\log(1/\epsilon_0)$, so~\cite[(6.1)]{PP1} has spectral label $\eta=-c_\chi$ at this auxiliary cutoff, and $\epsilon_0^2 t\le e^{-k/2}$. This gives~\eqref{eq:AN6}. The first inequality bounds $\|Z_t\|_2$. Varying the coefficient by $O(\beta^3)$ costs $O(\beta^2)$ in this norm by the last inequality and $(Z_t-1)/\alpha$ for the stochastic convolution without the coefficient.

For (ii) put $m(t,x)=\mathbb E[Z_t(0)Z_t(x)]$, so that $f(t)=m(t,0)$. Stationarity and isometry give
\begin{equation}
m(t,x)=1+\alpha^2\int_0^t p_{2s}*(R\,m(t-s,\cdot))(x)\,ds .
\end{equation}

Below unit lag use $\|R\|_\infty$ and above it use the uniform kernel difference bound $Cs^{-1}\min(1,|x|/\sqrt s)$ for translation by $x$. Thus $|m(t,x)-f(t)|\le C\beta^2\log(2+|x|)$. Since $\int |R(x)|\log(2+|x|)dx<\infty$, replacing $m(t-s,x)$ by $f(t-s)$ and $p_{2s}(x)$ by $1/(4\pi s)$ above unit lag in the equation at zero costs $O(\beta^2)$. This uses the signed integral $\int R=1$. The resulting scalar equation $f(t)=1+\alpha^2\int_1^t f(t-s)ds/(4\pi s)+O(\beta^2)$, with zero integral if $t\le1$, is a contraction on the gap horizon, with coefficient $\alpha^2\log_+t/(4\pi)$. The approximation in~\eqref{eq:AN7} solves it up to $O(\beta^2)$ since $\int_1^t \log((1+t)/(1+t-s))\,ds/s\le\int_0^1 -\log(1-z)\,dz/z$ for $t\ge1$. Consequently~\eqref{eq:AN7} holds. For flat restarts of lengths $s\le t$ at a common end time and location, the squared second norm of the difference is $f(t)-f(s)$ by conditioning on the common noise.

For the product estimate~\eqref{eq:AN8} with input $g=Z_{t-h}$, let $Z^0$ be the fresh flat mass. At age $b\le h$ the error $\mathcal Z_{0,b}g-(P_b g) Z_b^0$ satisfies~\eqref{eq:AN6} with forcing
\begin{equation}
\alpha\int_0^b\int p_{b-j}(x-y)
 \{P_jg(y)-P_bg(x)\}Z^0_j(y)\,\mathcal W(dj,dy)
\end{equation}
in fresh time. For $0<j<b$, $w=b-j$, the second norm squared of the difference in braces is bounded by
\begin{equation}
C\beta^2\left(\log(b/j)+|x-y|^2/b\right).
\end{equation}

Indeed split at $P_b g(y)$. The mild isometry uses bounded second moments and Young with $\|R\|_1$ to give the squared time-change estimate by integrating $C\beta^2\|p_{v+j}-p_{v+b}\|_2^2$ over $v>0$. This is proportional to $\beta^2\log((b+j)^2/(4bj))\le C\beta^2\log(b/j)$ by the heat convolution identity. For the other term integrate $C\beta^2 |x-y|^2\|\nabla p_{v+b}\|_2^2$. Independence from the fresh noise and Young at the last insertion now bound the forcing second moment by $C\beta^4\int_0^b(\log(b/j)+w/b)\,dj/w=O(\beta^4)$. Apply~\eqref{eq:AN6}. For $g=f(\cdot/\sqrt h)$ with deterministic bounded Lipschitz $f$, the squared difference in braces is at most $C_f(|x-y|^2+w)/h$ by the heat semigroup. The same proof gives~\eqref{eq:AN9}. The bound $\|P_h g(x)-P_h g(0)\|_2^2\le C\beta^2\log(1+|x|^2/h)$ for a flat linear field $g$ follows by integrating the minimum of the gradient and size bounds for each heat difference.

For (iv) and fixed $k$ put $s_0=0$, $s_i=t^{i/k}$, $1\le i\le k$. The independent variables $A_i=P_{s_{i-1}}Z^{[t-s_i,t-s_{i-1}]}(0)$ have mean one. Write $Z^{(i)}=Z^{[t-s_i,t]}(0)$. Then~\eqref{eq:AN8} gives $\|Z^{(i)}-Z^{(i-1)}A_i\|_2\le C\beta^2$. Independence across the cut and~\eqref{eq:AN7} give $Z_t(0)-\prod_i A_i\to0$ in second norm and $\mathbb E[(A_i-1)^2]\to (w_*/k)/(1-iw_*/k)=v_i$ by the limiting second-moment ratios. Choose $0<\zeta<1$ with $(1+\zeta)w_*<1$. Gaussian hypercontractivity bounds $\|A_i-1\|_{2+\zeta}$ by its second norm at coefficient $\beta\sqrt{1+\zeta}$, since order-$n$ chaos scales as $\beta^n$. Thus $\limsup\mathbb E[|A_i-1|^{2+\zeta}]\le C k^{-1-\zeta/2}$. For $x>-1$ the second-order Taylor error for $(1+x)^{\mathrm i\theta}$ at zero is $O_\theta(|x|^{2+\zeta})$, also for $|x|\ge1/2$. The characteristic function of the logarithm is therefore given up to $O_\theta(k^{-\zeta/2})$ in the limit by $\prod_i(1+\mathrm i\theta(\mathrm i\theta-1)v_i/2)$, tending to $\exp(\mathrm i\theta(\mathrm i\theta-1)V(w_*)/2)$. Transfer the logarithm for fixed $k$ by~\cite[(2.8)]{PP1}, then send $k\to\infty$ and use the flat coupling. At $w_*=0$ use~\eqref{eq:AN7}.

For (v) and $\Phi$ Lipschitz, expose the noise in reverse time. In the Gaussian martingale representation of $\Phi(Z_h(x))$, the integrand at age $v$ is $\beta\check\chi$ convolved with a signed measure dominated in variation by $\operatorname{Lip}(\Phi)$ times the unnormalized Brownian endpoint measure at $v$. Indeed insert the evaluation vector into the path exponential, bound $\Phi'$ and integrate the remaining noise of mean exponential one. Lipschitz approximation is valid since the derivative norm of the mass is bounded by $\beta\sqrt{hR(0)}Z_h(x)$. Isometry and the two-path formula give the covariance bound $\operatorname{Lip}(\Phi)^2 A_h(x-y)$, where
\begin{equation}
A_h(z)=\beta^2\int_0^h Q_v^{\rm gap}|R|(z)\,dv
 =\beta^2\int_0^h P_{2v}(|R|+R A_{h-v})(z)\,dv .
\end{equation}

By~\eqref{eq:AN6}, $A_h\le C\beta^2\int_0^h P_{2v}|R|\,dv$. Below unit lag this costs $O(\beta^2)$. Above unit lag the part $|y|\le |z|/2$ costs $C\beta^2\|R\|_1\int_1^h e^{-c|z|^2/v}dv/v=o(1)$ since $|z|^2/h\ge\beta^{-1}$. The remaining bound is $C\beta^2\log(2+h)\int_{|y|>|z|/2}|R(y)|\,dy=o(1)$. Both functions defining $B$ are Lipschitz on $[0,\infty)$ with fixed $M$. This proves~\eqref{eq:AN11}.
\end{proof}

\subsection{Joint Gaussian tests and recovery of the terminal mass}

Take $v$ with $\beta^2\log v/(4\pi)\to\rho_*$. For an interval $I\Subset(0,\rho_*)$, a smooth rapidly decreasing profile $\psi$ and $M<\infty$, put
\begin{equation}
\begin{aligned}
 V_{b,s,M}(z)&=U^{[b-\beta^2s,b]}(z)\wedge M,\\
 \Xi_I^{\psi,M}(x,v)
  &=\beta\int_{\beta^2\log s/(4\pi)\in I}\int
       s^{-1}\psi((x-z)/\sqrt s)V_{v-s,s,M}(z)\,\mathcal W(d(v-s),dz).
 \end{aligned}                                                  \label{eq:AN12}
\end{equation}

All stochastic integrals run forward in physical time. Also allow $v=m+l$, $l=t_u$ with $u\in(0,\rho_*)$, and $0<c<C<\infty$. Define a probe
\begin{equation}
P(x;m,l)=\sqrt l\int_{cl\le h\le Cl}\int
 (l+h)^{-3/2}\nabla p_1((x-z)/\sqrt{l+h})V_{m-h,l+h,M_0}(z)
                       \,\mathcal W(d(m-h),dz).                  \label{eq:AN13}
\end{equation}

The probe $P$ is distinct from heat convolution. Construct the fields at deterministic centers, running all integrals forward in physical time. The clips are predictable by left approximation in the isometry. For $0\le k\le4$ spatial derivatives act only on the profiles. Young's inequality bounds their brackets by $C\beta^2\int s^{-1-k}\,ds$ for a block and $Cl\int_{cl}^{Cl}(l+h)^{-2-k}\,dh$ for a probe. Thus the $k$th derivative has every fixed norm $O(R_0^{-k/2})$, with $R_0$ the least lag or $l$. Simple predictable approximation in integrated spatial Sobolev norm on balls and local embedding give jointly measurable, spatially $C^1$ versions for almost every parameter, translation covariant by isometry and continuity. For a fixed parameter apply the construction just to that parameter. Along any chosen sequence of cutoffs the joint versions agree with those versions outside a single null set of parameters, which suffices for the subsequent integrations. Only then evaluate at $X_v$. When splitting at $v$, condition on the displacement before applying the earlier tilt $U_v(X_v)$ and recenter by stationarity. No forward predictability of the center is used.

The blocks are stochastic integrals over disjoint ranges of logarithmic scale whose brackets become deterministic in the limit. They are therefore asymptotically Gaussian, and the terminal mass is the exponential of the block with the heat profile.

\result{Lemma}{Joint Gaussian limits}\label{res:AN14} Write $H_w(M,M')=\mathbb E[(W_w\wedge M)(W_w\wedge M')]$, with the same lognormal on both factors, and $z_M(w)=H_w(M,\infty)$. At a common center the blocks converge jointly to centered Gaussian variables with covariance
\begin{equation}
\mathbb E[G_I^{\psi,M}G_J^{\varphi,M'}]
     =4\pi\langle\psi,\varphi\rangle_{L^2}\int_{I\cap J}H_w(M,M')\,dw .
                                                               \label{eq:AN14}
\end{equation}

At fixed $u$ the probes converge to an independent Gaussian family with covariance between components $i,j$ given by
\begin{equation}
\frac{\delta_{ij}H_u(M_0,M'_0)}{8\pi}
 \int_{[c,C]\cap[c',C']}(1+y)^{-2}\,dy .
\end{equation}

The kernel in~\eqref{eq:AN14} is positive semidefinite and extends to the labels with infinite level by convergence in second norm. Jointly with these tests the mass $U_v(x)$ converges to
\begin{equation}
W_{\rho_*}=\exp\big(G_{(0,\rho_*)}^{p_1,\infty}-V_*/2\big).
                                                               \label{eq:AN15}
\end{equation}

\begin{proof}
In the expected brackets, dropping a translation in a profile times restart costs $o(1)$ for a fixed translation by~\eqref{eq:AN7}, the flat coupling, and $L^2$ translation continuity at scale $\sqrt s$ or $\sqrt{l+h}$. Integrate against $|R|$ last, using Young for domination. Since $\int R=1$, the mean bracket is given by $\beta^2 ds/s=4\pi\,dw$ and~\eqref{eq:AN10}. The probe uses $\int\partial_i p_1\partial_jp_1=\delta_{ij}/(8\pi)$. Each spatially integrated product after dividing by the deterministic bracket density is bounded by a constant. At lags $s\le s'$ their restarts are independent if $s'>(1+\beta^2)s$. Hence the bracket variance for log blocks is $O(\beta^4)$ by integrating the narrow overlap strip in $dw\,dw'$. For the probes the overlap in $h/l$ has width $O(\beta^2)$ giving variance $O(\beta^2)$. The cross bracket costs $O(\beta)$ by Cauchy--Schwarz over the bounded log-length physical probe interval. The bounded-bracket exponential martingale gives the Gaussian characteristic functions and uniform moments give polynomial convergence.

Pair $Z_v^{\rm lin}(0)$ with blocks on strictly separated intervals. Let $\Phi$ be the product excluding the newest block with interval $I$. By predictability of $\Phi$ on this interval, the mild isometry gives
\begin{equation}
\beta^2\int_{\beta^2\log s/(4\pi)\in I} ds
 \iint p_s(y)R(y-z)s^{-1}\psi(-z/\sqrt s)
  \mathbb E[Z_{v-s}^{\rm lin}(y)V_{v-s,s,M}(z)\Phi]\,dy\,dz .
\end{equation}

First restrict $|y-z|\le D$ at cost $C\int_{|h|>D}|R(h)|dh$ by Cauchy--Schwarz and Young. In $Z_{v-s}^{\rm lin}(y)$ separate the final $h=\beta^2 s$ units by~\eqref{eq:AN8}, moving the restart center to $z$ by~\eqref{eq:AN7}. The integrated error tends to zero at fixed $D$. The fresh factor times the clip is independent of the earlier factors and has mean $z_M(w)+o(1)$ by~\eqref{eq:AN10} and the flat comparison. Its complementary factor is $P_h Z^{\rm lin}_{v-s-h}(y)$. If $\Phi$ is nonempty, project this factor and $Z^{\rm lin}_v(0)$ onto the noise through $v-R_0$, where $R_0$ is the smallest lag of the remaining blocks. Their conditional expectations differ in second norm by $C(|y|/\sqrt{R_0}+s/R_0)$ using the heat first-norm difference at ages $R_0-s$ and $R_0$. This tends to zero after spatial averaging by strict separation. For the empty product both means equal one. Restoring the full signed integral gives the factor $4\pi\langle p_1,\psi\rangle\int_I z_M(w)\,dw$ times the expectation for the remaining product, up to $o(1)$. Iteration computes every such pairing.

Take disjoint separated intervals $I_i$ approximating $(0,\rho_*)$ and $P_\beta=\prod_i(1+\Xi_{I_i}^{p_1,M})$. For fixed intervals the squared distance in ordinary second norm between $Z_v^{\rm lin}(0)$ and $P_\beta$ tends to
\begin{equation}
e^{V_*}-2\prod_i\left(1+\int_{I_i}z_M(w)dw\right)
          +\prod_i\left(1+\int_{I_i}H_w(M,M)dw\right).
\end{equation}

This is also the Gaussian distance squared between the variable in~\eqref{eq:AN15} and the corresponding Gaussian polynomial, by Gaussian exponential tilting. Send the mesh and omitted length to zero, then $M$ to infinity. Both products tend to $e^{V_*}$ since $H_w(\infty,\infty)=V'(w)$. Insert these polynomials in bounded Lipschitz tests to obtain~\eqref{eq:AN15}, jointly with the independent limiting probes.
\end{proof}

\subsection{Recovering the kernel from the flat coupling}

The backward kernel is reached from the linear equation through a shift of the noise. A Cameron--Martin shift of the noise by a spatial profile changes the nonlinear and the linear mass in the same way to first order, and the first variation of the nonlinear mass is the kernel average of the profile.

\result{Lemma}{Kernel from a flat start}\label{res:AN16} Let $w=\beta^2\log s/(4\pi)$ range in a compact subinterval of $(0,1)$ and keep each terminal time in the fixed-gap range. For $f\in C_c^\infty$ put $f_s(x)=f(x/\sqrt s)$ and $K^0=K_{0,s}(0,\cdot)$ from a flat start. Then
\begin{equation}
\mathbb E[U_s |K^0 f_s-P_1f(0)|]\longrightarrow0 .            \label{eq:AN16}
\end{equation}
Moreover the selected displacement divided by $\sqrt s$ has limiting second moment matrix $I_2$.

\begin{proof}
Fix $0<\delta<1/2$. Translate the Gaussian noise by the deterministic Cameron--Martin direction given by integrating the spatial evaluation vectors against
\begin{equation}
b(j,x)=\mathbf 1_{[0,\delta s]}(j) f_s(x)/(\delta s).
\end{equation}

Its squared norm is at most $\|R\|_1\|f\|_2^2/\delta$ by Young's inequality. The added forcing is $\beta\mathbf1_{[0,\delta s]}g_s/(\delta s)$, $g_s=R*f_s$. Since $\int R=1$, dominated convergence gives $\|g_s-f_s\|_\infty\to0$. Keep the denominator unchanged.

For a multiple $\theta\in[0,1]$ of the shift the first height variation is bounded by $C\beta$. Its value at $(s,0)$ at $\theta=0$ is $\beta$ times the conditional path average of
\begin{equation}
A(X)=\frac1{\delta s}\int_0^{\delta s}g_s(X_j)\,dj .
\end{equation}

For every shift parameter the first variation plus its accumulated source along the backward path is a martingale bounded by $C\beta$. Its expected bracket controls the integrated squared gradient. The second variation has source bounded by the Hessian norm times this gradient square, hence is $O(\beta^2)$ uniformly in the environment.

Write $\mathbf E^0$ for conditional path expectation and $\mathcal Z_{0,s}[\,\cdot\,]$ for the Brownian path integral from $(s,0)$ with the exponential weight of the linear equation. It extends the evolution of \cref{res:AN6} to functionals of the path, and $\mathcal Z_{0,s}[1]=Z_s^{\rm lin}(0)$. The respective mass increments divided by $\beta$ are $U_s\mathbf E^0[A]+O(\beta U_s)$ and $\mathcal Z_{0,s}[A]+O(\beta\mathcal Z_{0,s}[1])$, since translation multiplies the linear weight by $e^{\beta A}$. The translated coupling error is $o_\delta(\beta)$ in first norm by Cauchy--Schwarz with the Cameron--Martin density. Therefore
\begin{equation}
\|U_s\mathbf E^0[A]-\mathcal Z_{0,s}[A]\|_1=o(1).
\end{equation}

Replace $A$ by $f_s(X_0)$. For $j\le\delta s$ split at $j$ to bound the mean absolute difference of tests by $C_f\sqrt{j/s}+o(1)$ using the earlier displacement moment. The noise average in the linear law leaves Brownian motion, giving the same bound. By~\eqref{eq:AN9}, $\|\mathcal Z_{0,s}[f_s(X_0)]-(P_1 f)(0)\mathcal Z_{0,s}[1]\|_2=O(\beta)$. Apply the coupling and let $\delta\downarrow0$. This proves~\eqref{eq:AN16}. By the fourth moment the selected displacement divided by $\sqrt s$ has limiting second moment matrix $I_2$.
\end{proof}

The same holds for the kernel of the full history, also when the test is multiplied by a local functional of a short restart before the earlier face. The local functional averages out because its values at distant points decorrelate.

\result{Lemma}{The full kernel and local tests}\label{res:AN17} Set $u'=v'-s\ge\beta^2s$, let $K$ be the full kernel from $(v',0)$ to $u'$, and let $K^0$ be the kernel for a flat start at $u'$ on this segment. Put
\begin{equation}
h=\beta^2s,\qquad V_M=U^{[u'-h,u']}\wedge M,\qquad
 F_s=R*[\psi(-\cdot/\sqrt s)V_M],\qquad
 z_M(w)=\mathbb E[W_w(W_w\wedge M)]
\end{equation}
with $\psi$ smooth compactly supported. In ordinary probability,
\begin{equation}
K f_s-P_1 f(0)\to0,\qquad
   K(f_s F_s)-z_M(w)P_1(f\psi(-\cdot))(0)\to0 .                 \label{eq:AN17}
\end{equation}

The claims include $f=1$. One may take $h\le u'$ with $h\asymp\beta^2s$.

\begin{proof}
For a bounded random test $G$ at the earlier face, the total variation estimate gives
\begin{equation}
\mathbb E\Big[\left|U_{v'}K G
       -U^{[u',v']} K^0(U_{u'}G)\right|\Big]=o(1).
\end{equation}

Indeed the sign inside the absolute value is a bounded test of the environment. For the second limit in~\eqref{eq:AN17}, replace $F_s$ by $\psi(-\cdot/\sqrt s)V_M$ on the product side. The uniform pointwise second-norm error tends to zero by the flat coupling,~\eqref{eq:AN7} and spatial translation continuity, integrating $|R|$ last. This suffices by the second norm of the earlier tilt and independence of the later piece. For either limit one may also subtract a bounded constant from the tested expression, using the same switch with $G=1$.

Under earlier ordinary noise, on $|x|\le D'\sqrt s$ at each fixed $D'$, replace $U_{u'}(x)$ by
\begin{equation}
A_0 V^{\rm lin}(x),\qquad A_0=P_h Z_{u'-h}^{\rm lin}(0),\qquad
 V^{\rm lin}=Z^{\rm lin,[u'-h,u']}.
\end{equation}

The second-norm error is $o(1)$ uniformly there by the flat coupling,~\eqref{eq:AN8} and the smoothed increment estimate after~\eqref{eq:AN9}, whose squared error is at most $C\beta^2(1+\log_+(D'^2s/h))$. In the product with $V_M$ replace the clip by $V^{\rm lin}\wedge M$ in first-norm error by Cauchy--Schwarz. The tails cost $O(D'^{-2})$ by the later displacement moment and the uniform earlier first moments. What remains has an independent factor $A_0$, and the two possible local factors are $B=V^{\rm lin}$ and $B=V^{\rm lin}(V^{\rm lin}\wedge M)$.

Here is why $B$ can be replaced by its mean inside $K^0$ in first norm under the later tilt. For each bounded deterministic multiplier the conditional variance over $B$ of the kernel integral is bounded by a constant times
\begin{equation}
o(1)+(K^0\otimes K^0)\{|x-y|\le \beta^{1/2}\sqrt s\}.
\end{equation}

Use~\eqref{eq:AN11} for distant pairs and second moments otherwise. By~\eqref{eq:AN16} a countable determining class gives weak convergence of the rescaled $K^0$ in probability under the later tilt to the standard Gaussian. Their tensor squares converge as well. A fixed closed neighborhood of the diagonal has arbitrarily small limiting mass as its width decreases, proving the claim.

The means of $B$ are one and $z_M(w)+o(1)$ by~\eqref{eq:AN10}. Subtract the proposed limit times the constant test and apply~\eqref{eq:AN16}. This proves~\eqref{eq:AN17} in first norm weighted by $U_{v'}$, hence in probability by \cite[(2.8)]{PP1}. One may take $h\le u'$ with $h\asymp\beta^2s$ since the limiting label is unchanged.
\end{proof}

\subsection{Centered tests at two different time scales}\label{sec:14.6}

The tests of \cref{res:AN17} are deterministic profiles. The coordinate and the height difference are random functions of the earlier noise, known at the earlier face, with controlled increments. For such a test the covariance under the kernel with a local functional is asymptotically the Gaussian covariance.

\result{Lemma}{Covariance with a centered test}\label{res:AN18} Use a bounded positive deterministic parameter measure $d\nu$ and work in $d\nu\,d\mathbb P$. Suppose $g(y)$ is known through $u'$ and satisfies
\begin{equation}
g(0)=0,\qquad
 \int\mathbb E[|g(y)-g(z)|^{9/5}]\,d\nu\le C |y-z|^{9/5}.
\end{equation}

Write $g_s(x)=g(x/\sqrt s)$. Keep $u'$ and the profiles and restart duration in $F_s$ fixed but allow transition duration $s'=s-b$, $0\le b=o(s)$. This only dilates the deterministic profiles in~\eqref{eq:AN17} by a factor tending to one and changes the allowed ratio $h/(\beta^2s')$ by $1+o(1)$.

For $[g]_L=(-L)\vee(g\wedge L)$, at fixed $L$,
\begin{equation}
\operatorname{Cov}_K\big[[g_s]_L,F_s\big]
   -z_M(w)\operatorname{Cov}_{p_1}\big[[g]_L,\psi(-\cdot)\big]\to0          \label{eq:AN18}
\end{equation}
in integrated measure. Moreover $K\{|g_s|>L\}\to0$ in integrated measure in the successive limits $\beta\downarrow0$, $L\to\infty$.

\begin{proof}
Hold $s,b$ fixed over $d\nu$. Let $q$ be the annealed fresh displacement law at $s'$ scaled by $1/\sqrt s$, with bounded fourth moment. For any past test $0\le b_0\le1$, splitting once gives
\begin{equation}
\int \mathbb E[U_{u'+s'} K b_0]\,d\nu
 =\int\!\int \mathbb E[U_{u'}(\sqrt s\,y)b_0(\sqrt s\,y)]\,q(dy)\,d\nu+o(1).
\end{equation}

Up to $o(1)$ this is bounded by $C(\iint\mathbb E[b_0(\sqrt s\,y)]q(dy)\,d\nu)^{1/2}$. Thus small approximation errors in this integral are small in $K$-probability by lower tightness of $U_{u'+s'}$. Approximate $[g]_L$ on a fixed ball by a smooth partition of mesh $\epsilon$ with coefficients $[g(y_i)]_L$ at the centers. The integrated first-norm error at each point is $O(\epsilon)$ by the increment estimate. The fourth moment controls the tails. Repeat with $p_1(y)dy$ and apply~\eqref{eq:AN17} to each partition function before refining. Taking $b_0=\mathbf1_{\{|g_s|>L\}}$ similarly gives
\begin{equation}
K\{|g_s|>L\}\longrightarrow0
\end{equation}
in integrated measure in the successive limits $\beta\downarrow0$, $L\to\infty$.
\end{proof}

The lemma is applied to two centered tests, the coordinate and the gradient difference. In both cases the truncation is removed and the covariance is identified with the response to an impulse of the noise.

\subsubsection{The coordinate}

Let $\mathcal Y_j=K_{0,j}{\rm id}$, with Jacobian $\mathcal J_{ik,j}=\partial_k\mathcal Y^i_j$. Take $\delta r\le v\le r$ with measure $dv/r$, $0<\delta<1$ fixed, $s=\exp(4\pi w/\beta^2)$ with $w$ in a compact interior interval below $\rho_*$ and
\begin{equation}
u'=v-s,\qquad
 g(y)=\frac{\mathcal Y^i_{u'}(\sqrt s\,y)-\mathcal Y^i_{u'}(0)}{\sqrt s}.
\end{equation}

The ordinary increment bound follows from~\eqref{eq:AN5} on $|\mathcal J_j|^2$ with measure $dj/r$, spatial stationarity and integration on a straight segment. The selected first moment is bounded by the conditional variance identity for the coordinate and the terminal displacement moment.

Write $\mathbf E_{v,x}$ for conditional path expectation and set
\begin{equation}
C_s(v,x)=\frac1s\mathbf E_{v,x}[\int_{v-s}^v |\mathcal J_j(X_j)|^2\,dj] .
\end{equation}

At $x=X_v$ under $Q_r$, integration with $dv/r$ counts a given $j$ over length at most $s$. Consequently the selected first moment is bounded. This is a stationary past test at $v$, so~\eqref{eq:AN5} bounds $C_s(v,0)$ in integrated order $.9$. In particular $\operatorname{Var}_K[g_s]\le C_s(v,0)$ by the conditional square identity. The covariance error from replacing $g_s$ by $[g_s]_L$ is at most
\begin{equation}
C\|F_s\|_\infty
       (\operatorname{Var}_K[g_s])^{1/2} K\{|g_s|>L\}^{1/2}.
\end{equation}

Use two independent draws from $K$. The one-Lipschitz remainder $x-[x]_L$ vanishes off the tail. Thus~\eqref{eq:AN18} holds without the truncation. On the Gaussian side use the ordinary increment bound. Both untruncated covariances have integrated $9/5$ bounds, so the approximation also holds in every strictly smaller order.

Let $u'=v-s$. In Gaussian duality an impulse with spatial shape $F_s$ at $u'$ gives, by differentiating the coordinate evolution and dividing by $\beta\sqrt s$, the response
\begin{equation}
\int_{u'}^v K_{j,v}\left(
 D^2F(\nabla H_j)[\nabla\mathcal Y^i_j/\sqrt s,\nabla K_{u',j}F_s]\right)(0)\,dj .
\end{equation}

In this expression the replacement of $D^2F$ by $I_2$ costs $o(1)$ in these same smaller orders. To verify this, insert $|D^2F(\nabla H_j)-I_2|^2$ inside the integral defining $C_s$, calling the result $C_s^*$. The selected first moment now tends to zero. Indeed it is bounded by
\begin{equation}
\frac1r\mathbb E_{Q_r}\Big[\int_{\delta r/2}^r
       |\mathcal J_j|^2 |D^2F(\nabla H_j)-I_2|^2(X_j)\,dj\Big] .             \label{eq:AN19}
\end{equation}

Both fields are evaluated on the path. On retained cores small slopes give a uniform $o(1)$ Hessian difference. For discarded cores center the terminal coordinate at the displacement mean, clip at radius $\beta^{-3}\sqrt r$ and divide by this radius. Let $Y$ be its bounded homogeneous response. At the delayed center $z$ of~\eqref{eq:AN5} the conditional integrated gradient energy is bounded by
\begin{equation}
\operatorname{Var}_{K_{b'-h,b'+h}(z,\cdot)}\big[Y_{b'-h}\big] .
\end{equation}

Write $I_z(c)$ for this conditional energy from $c$ to $b'+h$, and $g_z$ for the $P_{1.8h}$ variance of $Y_{b'-h}$ at $z$. With $w$ the core width, the two comparisons on simultaneous success are
\begin{equation}
 I_z(b'-2w)\le C\beta^{-C}g_z+\epsilon_\beta,\qquad
 g_z\le C\beta^{-C}I_z(b'-h)+\epsilon_\beta ,
\end{equation}
where $\epsilon_\beta=O(e^{-c\beta^{-3}})$. For the first use the conditional square identity starting at the later face $b'-2w$. Subtract the $P_{1.8h}$ average of $Y_{b'-h}$. Propagating the centered values to $b'-2w$ costs a polynomial times the $P_{1.07h}$ average of their absolute values by~\cite[(4.37)]{PP1}. After squaring, Gaussian Cauchy--Schwarz allows variance $0.65h$ on the squared values since $1.07<2(0.65)$. Propagating again adds at most $1.07h$ so the total is below $1.8h$. Thus the upper bound is polynomial times the $P_{1.8h}$ variance at $z$ plus a superexponential error. In reverse, the lower kernel bound at variance $1.90h$ from~\cite[(4.37)]{PP1} controls this variance by a polynomial times the conditional integrated energy on the enlarged interval, taking $Y_{b'+h}(z)$ as competitor. For the recent failure $E_z$,~\cite[(4.41)]{PP1} gives
\begin{equation}
 \mathbb E_{Q_r}[\mathbf1_{E_z} g_z]
 \le 2\eta_\beta\mathbb E_{Q_r}[g_z]+e^{-A/\beta^2},
\end{equation}
since $0\le g_z\le1$ uses only the earlier noise at fixed $z$. Remove the simultaneous restriction before redrawing and restore it on the right by boundedness. Sum the second comparison with the factor $\eta_\beta$, smaller than every power. The enlarged intervals have polynomial overlap and total expected energy before overlap at most one. Only the additive errors accumulate over every block, so take $A>4\pi+1$ and the simultaneous accuracy larger still. Pay exits by exponential probability and the fourth moment of the bracket of the bounded martingale. For terminal blocks use fixed-center recent failure and the second norm of the tilt. Simultaneous failures cost their probability since conditional energy is at most one. Restoring the scale costs $O(\beta^{-6})$ after division by $r$. Removing the clip costs $O(\beta^6)$ for the normalized squared gradient of the difference by the fourth displacement moment and the conditional square identity. The fixed lower fraction of $r$ avoids the initial polynomial interval. This proves the vanishing of~\eqref{eq:AN19}.

Apply the vanishing version of~\eqref{eq:AN5} to $C_s^*$. In the coordinate response the first propagated gradient is $\nabla\mathcal Y^i_j/\sqrt s$ by composition. Conditional Cauchy--Schwarz with the bracket of the bounded propagated $F_s$ therefore bounds the Hessian replacement error by $\|F_s\|_\infty\sqrt{C_s^*(v,0)}$. With identity Hessian the remaining expression is exactly the kernel covariance. This proves the response version of~\eqref{eq:AN18}.

\subsubsection{The gradient difference}

Take $l=\exp(4\pi u/\beta^2)$, $u\in J\Subset(0,\rho_*)$, with measure $du$, and fix the log scale $w$ of $s$ strictly below $J$. Allow a previously removed lag $b=o(s)$, fixed independently of $l$ at each choice of inner scales. Put
\begin{equation}
v'=m+l-b,\qquad u'=m+l-s,\qquad \gamma_s=\beta\sqrt{s/l},\qquad
 g(y)=\frac{Z_{l-s}(\sqrt s\,y)-Z_{l-s}(0)}{\gamma_s},
\end{equation}
where $Z_c$ is the full minus restarted height field at $m+c$ up to a deterministic constant. Here $K^1=K$ uses the full drift on $[u',v']$ and $K^0$ now uses the drift of the restart at $m$ on that same interval. With $w_j=DF(\nabla H_j)-DF(\nabla H^0_j)$ put
\begin{equation}
A_s=\mathbf E_{v',0}[\int_{u'}^{v'} |d_j|^2\,dj],\qquad
 B_s'=\mathbf E_{v',0}[\int_{u'}^{v'} |w_j-d_j|^2\,dj] .
\end{equation}

In integrated ordinary order $.9$ one has
\begin{equation}
A_s/\gamma_s^2=O(1),\qquad B_s'/\gamma_s^2=o(1).           \label{eq:AN20}
\end{equation}

At $X_{v'}$ under $Q_T$ the path expectation continues that path. The measure $du/\gamma_s^2=dl/(4\pi s)$ counts each $j$ for an $l$-length at most $s-b$. Thus the selected first moments are $O(1)$ and $o(1)$ respectively by the assumed energy bounds. Both are stationary past tests at $v'$, so~\eqref{eq:AN5} gives~\eqref{eq:AN20}. The ordinary increment bound on $g$ follows likewise from~\eqref{eq:AN5} for $(j/\beta^2)|d_{m+j}|^2$ using $\beta^2dj/(4\pi j)$, $j=l-s$. Indeed for $s$ fixed the integrand $(l|d_{m+l-s}|^2/\beta^2)^{9/10}\,du$ acquires just the factor $(j/(j+s))^{1/10}$ relative to the corresponding integrand at $j$.

To compare the two kernels use the conditional path likelihood $\mathsf L'=d\mathbf P^0/d\mathbf P^1$ for the restarted law against the full law on this short interval.~\cite[Sect.~3]{PP1} gives the crude polynomial growth bound on the drift and nonexplosion, so the identity follows by stopping on balls. Under the first law (superscript $1$), $\log\mathsf L'=-\int w_j\,dB_j-\tfrac12\int|w_j|^2dj$ in backward order. Thus $\mathbf E_1[|\mathsf L'-1-\log\mathsf L'|]=\tfrac12\mathbf E_1[\int|w_j|^2dj]\le C A_s$. The height increment on the same path equals $\int d_j\,dB_j$ plus drift of absolute first moment at most $C A_s$ by~\cite[(5.3)]{PP1}. Their martingales cancel up to a term of second norm $\sqrt{B_s'}$. Pair the resulting sum with $F_s-K^1 F_s$ under the first law. Using also the relative entropy bound on total variation gives
\begin{equation}
\begin{aligned}
 |(K^1-K^0)F_s/\gamma_s-\operatorname{Cov}_{K^1}\big[g_s,F_s\big]|
       &\le C\|F_s\|_\infty(A_s+\sqrt{B_s'})/\gamma_s,\\
 |(K^1-K^0)F_s/\gamma_s|
       &\le C\|F_s\|_\infty\sqrt{A_s}/\gamma_s .
 \end{aligned}
\end{equation}

The first right side tends to zero in integrated measure. For removal of the truncation in~\eqref{eq:AN18}, along a first-law path $g_s(X_{u'})$ equals a conditional constant plus a martingale terminal value of conditional second moment $A_s/\gamma_s^2$ and a drift of conditional absolute first moment at most $C A_s/\gamma_s$. This follows by the height-difference equation and bounded Hessian. Use the two-draw proof above, bounding the martingale difference by Cauchy--Schwarz on the tail event and the drift difference in absolute first moment. The covariance truncation error is at most
\begin{equation}
C\|F_s\|_\infty\left(
   \frac{\sqrt{A_s}}{\gamma_s} K^1\{|g_s|>L\}^{1/2}
                  +\frac{A_s}{\gamma_s}\right).
\end{equation}

Thus the error vanishes in integrated measure in the indicated successive limits. The normalized \textbf{kernel difference} and the Gaussian covariance have integrated order $9/5$ by the second Girsanov bound and the ordinary increment estimate. It follows that
\begin{equation}
\frac{(K^1-K^0)F_s}{\gamma_s}
       -z_M(w)\operatorname{Cov}_{p_1}\big[g,\psi(-\cdot)\big]\to0         \label{eq:AN21}
\end{equation}
in every integrated order below $9/5$. In both responses take order $3/2$ and pair with the product of older blocks and probes in order three. These products have bounded norms by the deterministic bracket bounds. The estimates are uniform over separated log intervals by applying the argument to any converging sequence of inner log labels. The outer measure stays fixed during this step.

\subsection{Ordered contractions with the original time labels}

Keep all block labels fixed during removal. For the coordinate take $v-b$ as response time with earlier face $v-s$. The energy is divided by $s$ and selected at $X_{v-b}$. The counting bound $s-b\le s$ leaves~\eqref{eq:AN19} unchanged. The change from $v$ to $v-s$ preserves $dv/r$.

Gaussian integration by parts pairs the newest block with the Jacobian of the coordinate, or with the slope difference, and by the two responses of \cref{sec:14.6} produces a constant matrix and the same quantity at the earlier face. Iteration gives ordered matrix products. The Jacobian receives the newest factor on the right and the slope difference on the left.

\result{Lemma}{Ordered contractions}\label{res:AN22} Use finite levels and compact smooth profiles in~\eqref{eq:AN12}--\eqref{eq:AN15}. At $v=m+l$ include a probe $P_i$ as in~\eqref{eq:AN13}. For $v\in[\delta r,r]$ omit the probe. Set
\begin{equation}
\mathsf H(y)=D^2p_1(y)=(yy^{\mathsf T}-I_2)p_1(y),\qquad
 C_I=4\pi\int_I z_M(w)\,dw\int \mathsf H(y)\psi(y)\,dy .
\end{equation}

Order strictly separated interior block intervals by increasing lag, and use $C_i$ for the matrix of block $i$. Write $D_l=(\sqrt l/\beta)d_{m+l}$. The two ordinary pairings are
\begin{equation}
\begin{aligned}
 &\int_{\delta r}^r\mathbb E[\mathcal J_v(0)\Xi_1\cdots\Xi_k]\,dv/r
        \to(1-\delta) C_k\cdots C_1,\\
 &\int_{J'}\mathbb E[D_l(0)P_i\Xi_1\cdots\Xi_n\Phi_+]\,du\\
 &\qquad\to C_1\cdots C_n e_i\,\mathbb E[\Phi_+^G]
     \int_{J'}\frac{z_{M_0}(u)}{8\pi}
       \left(\frac1{1+c}-\frac1{1+C}\right)du .
 \end{aligned}\label{eq:AN22}
\end{equation}

In the second line $J'\subset J$ is an interval. The numbered blocks lie below $J$ and $\Phi_+$ is a product above $J$ with Gaussian limit $\Phi_+^G$. The log fraction of $m+l$ tends to $\rho_*$ as required in~\eqref{eq:AN15}. The identities include empty block products, retaining one probe in the gradient identity.

\begin{proof}
Under ordinary noise,~\cite[Lemma 3.2]{PP1} gives the impulse $\beta K_{u',v}(\chi*f)$ and the mixed coordinate variation, extending to coordinates by smooth truncation and polynomial displacement moments. Conditional Cauchy--Schwarz and the martingale isometry bound the latter functional of $f\in L^2$ in norm by $C\beta\|\chi\|_2(K_{u',v}|\mathcal Y_{u'}^i|^2)^{1/2}$. By composition the expected integrated derivative square is at most $Cv\beta^2 R(0)\mathbb E[K_{0,v}|{\rm id}|^2]$. For a height use $v\beta^2R(0)$. For a simple predictable integrand Gaussian integration by parts differentiates only the field since the coefficient is measurable before the increment. Extend by isometry. The two filters then give $R$.

Move the spatial derivative from the field to the product by stationarity, subtracting the identity function from the coordinate. The identity derivative contributes zero in a nonempty product by centering of the newest integral. Apply duality to this newest block with older factors $\Phi$ inside the integral. In the coordinate case a spatial impulse at $v-s$ gives $\beta\sqrt s$ times the coordinate response above at $v-b$, since the other input is the coordinate at $v-s$. The derivative of the spatial profile has prefactor $\beta s^{-3/2}$. In the second pairing the impulse gives $\beta(K^1-K^0)$ and the slope scale is $\sqrt l/\beta$. The resulting measures for the two responses with the minus sign from stationarity are respectively
\begin{equation}
-4\pi\,dw,\qquad -4\pi\,dw/\gamma_s,\qquad
                      dw=\beta^2ds/(4\pi s).
\end{equation}

The term differentiating $\Phi$ has the undifferentiated profile and $\sqrt s\,\nabla\Phi$. Its integral tends to zero by the response bounds of \cref{sec:14.6} and the $O(R_0^{-1/2})$ bounds in each fixed norm for $\nabla\Phi$, with $R_0$ the smallest remaining lag scale. A fixed gap $\Delta>0$ between successive log intervals gives $\sqrt{s/R_0}\le C e^{-2\pi\Delta/\beta^2}$. Thus older labels and their derivatives remain fixed when the newest noise increment is paired.

In the surviving covariance write $g(y)$ as the straight-line integral of the appropriate derivative at $\theta\sqrt s\,y$, $0\le\theta\le1$. It is row $i$ of $\mathcal J_{v-s}$ applied to $y$ or $(\sqrt l/\beta)d_{m+l-s}\cdot y$. Translate the shift onto $\Phi$ by stationarity. Replacing that translated factor by its value at zero costs $O(|y|^2\sqrt{s/R_0})$ after integration in the outer variable, by the ordinary $9/5$ bound and the derivative estimate just used. The covariance centering now contributes zero by the Gaussian first moment, and
\begin{equation}
-\int y_k p_1(y)\partial_j\psi(-y)\,dy
                        =\int \mathsf H_{jk}(y)\psi(y)\,dy .
\end{equation}

Thus with $J^{(b)}=\mathcal J_{v-b}$, $D^{(b)}=(\sqrt l/\beta)d_{m+l-b}$, $\mathcal E_\nu$ denoting integrated expectation and $C(w)=4\pi z_M(w)\int\mathsf H\psi$, the two recursions are
\begin{equation}
\begin{aligned}
 \mathcal E_\nu[J^{(b)}\Xi_I\Phi]&=\int_I\mathcal E_\nu[J^{(s)}\Phi]C(w)\,dw+o(1),\\
 \mathcal E_\nu[D^{(b)}\Xi_I\Phi]&=\int_I C(w)\mathcal E_\nu[D^{(s)}\Phi]\,dw+o(1).
 \end{aligned}
\end{equation}

Here $s=t_w$. Retain the original $l$ in the prefactor and every older label at $v$. Integration multiplies each uniform remainder by at most the product of the lengths of the remaining intervals and bounded matrix norms. Thus finite iteration leaves an $o(1)$ error. Right multiplication adds the newest coordinate factor last, while left multiplication places the newest gradient factor first. At the end the coordinate expectation is $I_2$ since $\mathcal Y_j-{\rm id}$ is stationary, also with a constant transport.

For the probe only the full kernel responds to the impulse at $m-h$. With $b/l\to0$, the scale in~\eqref{eq:AN17} is now $l+h-b$ with nominal profile and restart scales $l+h$. The omitted derivative on $\Phi_+$ costs $O(\sqrt{l/R_+})$ for the smallest lag $R_+$ above $J$. The measure of the remaining term is $-l\,dh/(l+h)^2$. Its deterministic profile is $\partial_{ji}p_1$, allowed by smooth compact approximation in supremum and second norm. Thus the spatial factor with its sign is $-\int p_1\partial_{ji}p_1=\delta_{ji}/(8\pi)$. Integration over $cl<h<Cl$ and the joint block convergence give~\eqref{eq:AN22}.
\end{proof}

The order matters even with profiles invariant under $y\mapsto-y$. Take $\psi_1=(y_1^2-1/2)p_1$, $\psi_2=y_1y_2p_1$ by compact approximation. Under $4\pi p_1^2$ the fourth moments are $3/4$ on one axis and $1/4$ for the mixed square. After dividing out $\int_{I_i}z_M(w)\,dw$, the matrices are $E_{11}/2$ and $(E_{12}+E_{21})/4$ in matrix units. The normalized products are $E_{21}/8$ in the coordinate calculation and $E_{12}/8$ in the gradient calculation.

\subsection{Saturation by explicit Gaussian polynomials}\label{sec:14.8}

On the limiting Gaussian space of~\eqref{eq:AN14} let
\begin{equation}
B_w=G_{(0,w)}^{p_1,\infty},\quad N_{ij,w}=G_{(0,w)}^{\mathsf H_{ij},\infty},
 \quad W_w=e^{B_w-V(w)/2}.
\end{equation}

The lognormals in~\eqref{eq:AN14} specify deterministic inner products. Starting at $I_2$, solve
\begin{equation}
dA=dN\,A,\qquad dC=C\,dN .
\end{equation}

The products have opposite order. For each $u$ write $P^\infty(u)$ for the independent full Gaussian probe, taking $c\downarrow0,C_{\rm end}\uparrow\infty$ and removing its clip in mean square. Its covariance is $V'(u)I_2/(8\pi)$. Here $C_{\rm end}$ denotes the upper probe endpoint. Define the two Gaussian targets
\begin{equation}
Y^{\rm coord}=A_{\rho_*},\qquad
         Y^{\rm grad}(u)=C_u P^\infty(u).
\end{equation}

Only single-$u$ expectations are integrated. For their joint realization take two independent Gaussian noises with control $dy\,d\gamma_0(z)$ on $(0,\infty)\times\mathbb R$, independent of the blocks, where $\gamma_0$ is standard normal. Use one noise per component and the kernel
\begin{equation}
\frac{\mathbf1_{[c,C]}(y)}{\sqrt{8\pi}(1+y)}
 \left(\exp\big(\sqrt{V(u)}z-V(u)/2\big)\wedge M_0\right).
\end{equation}

Here $y=h/l$. Integrating the product of two such kernels gives exactly the probe covariance, including the diagonal factor in the component indices.

By~\eqref{eq:AN14},
\begin{equation}
d[B]=dV,\qquad d[B,N]=-\tfrac12 I_2\,dV,\qquad
     dN^{\mathsf T}dN=dN\,dN^{\mathsf T}=I_2\,dV .
\end{equation}

The last equalities are matrix brackets. Indeed $4\pi p_1^2$ is the density of a Gaussian of covariance $I_2/2$, under which $yy^{\mathsf T}-I_2$ has mean $-I_2/2$ and its matrix square has mean $I_2$. The drift of $W A^{\mathsf T}A$ vanishes, and so does that of $W C C^{\mathsf T}$. All fixed moments exist on this finite clock by Itô's rule and Gronwall. Conditioning at $u$ therefore gives
\begin{equation}
\mathbb E[W_{\rho_*} A_{\rho_*}^{\mathsf T} A_{\rho_*}]=I_2,\qquad
 \mathbb E[W_{\rho_*} Y^{\rm grad}(u)Y^{\rm grad}(u)^{\mathsf T}]
                                 =\frac{V'(u)}{8\pi} I_2 .         \label{eq:AN23}
\end{equation}

The ordered Itô expansions of $A,C$ paired with separated Gaussian products give exactly~\eqref{eq:AN22}. Every paired increment gives $C_i$ by~\eqref{eq:AN14}. For $C_u$ none of the intervals above $u$ can be paired, and the probe covariance supplies the last factor.

Testing the Jacobian or the slope difference against a polynomial in the blocks and completing the square gives a lower bound for its second moment under the tilted law. On the Gaussian side the targets have ordered chaos expansions in exactly these blocks, so the bound can be saturated.

\result{Lemma}{Directional lower bounds}\label{res:AN24} For a unit vector $e$, take $Y=A_{\rho_*}e$ or $Y=e\cdot Y^{\rm grad}(u)$ and the corresponding $Y_\beta=\mathcal J_v e$ or $e\cdot D_l$. Use $(Q,d\nu)=(Q_r,dv/r)$ on $[\delta r,r]$ or $(Q_T,du)$ on $J$. Let $P_\beta$ be a linear combination of products in~\eqref{eq:AN22}, with step coefficients in $u$ allowed, each step serving as its own $J$ with separated blocks. Write $P$ for the corresponding Gaussian polynomial. Then
\begin{equation}
\liminf_{\beta\downarrow0}\int\mathbb E_Q[|Y_\beta(X_v)|^2]\,d\nu
     \ \ge\ \int\!\left(2\mathbb E[Y\cdot P]
                   -\mathbb E[|P|^2/W_{\rho_*}]\right)d\nu .     \label{eq:AN24}
\end{equation}
The polynomial can be chosen so that the right side is arbitrarily close to $\int\mathbb E[W_{\rho_*}|Y|^2]\,d\nu$. By~\eqref{eq:AN23} this integral is $1-\delta$ for the coordinate and $\int_J dV/(8\pi)$ for the gradient. Consequently $\mathcal A_r\to I_2$, and $\liminf_{\beta\downarrow0}\mathbb E_{Q_T}[e^{\mathsf T}\mathscr R_\beta(J)e]\ge\frac12\int_J dV$ for every compact interval $J\subset(0,\rho_*)$.

\begin{proof}
At $X_v$ use $|Y_\beta|^2\ge2Y_\beta\cdot T_\beta-|T_\beta|^2$ with $T_\beta=[P_\beta/U_v]_L$ clipped componentwise. Split the right side at $v$, first truncating $Y_\beta$ above $K$ at cost $O(L/K)$ by the selected integrated second moment. On the product side the earlier tilt is $U_v$ by recentering. The cost on this side is bounded, up to a constant, by
\begin{equation}
 \int\mathbb E[|Y_\beta|\,|P_\beta|\mathbf1_{\{|Y_\beta|>K\}}]\,d\nu
 \le C K^{-1/5}\|Y_\beta\|_{9/5}^{6/5}\|P_\beta\|_3 ,
\end{equation}
using $U_v|T_\beta|\le|P_\beta|$ and ordinary integrated norms. Hence the split uses only bounded tests at fixed $K,L$ before $K\to\infty$. Send $L\to\infty$ after $\beta\downarrow0$. The ratio clip activates with vanishing probability by lower tightness of $U_v$ and the moments of $P_\beta$. Uniform integrability of $|Y_\beta||P_\beta|$ thus gives the pairing in~\eqref{eq:AN22} in these successive limits. For the squared test use~\eqref{eq:AN15} at fixed $L$, the second moment of $U_v$, then monotone convergence. This gives~\eqref{eq:AN24}. For the coordinate the integration on the right multiplies by $1-\delta$.

For an explicit approximation of $W_{\rho_*}Y$ in squared norm with density $W_{\rho_*}^{-1}$, put $dM=dN+I_2\,dB$. Then $e^{V/2}WA$ solves the left equation with integrator $dM$, and $e^{V/2}WC$ the right equation, by $d[B,N]=-I_2\,dV/2$. In the gradient case multiply the latter at $u$ by $e^{-V(u)/2}$, the independent probe, and $W_{\rho_*}/W_u$, which is the scalar stochastic exponential on $(u,\rho_*)$. These formulas have ordered Itô expansions with deterministic kernels. They converge in fourth norm on compact clocks. The order-$k$ second norm is at most $C_0^k/\sqrt{k!}$ by ordered isometry, and Gaussian hypercontractivity costs at most $3^{k/2}$ for passage to fourth norm. For the independent factors one can use their separate fourth norms. In particular the approximation is valid in the required weighted second norm by Hölder.

At finite order approximate by time rectangles and compact smooth spatial tests, discarding neighborhoods of coincident times, endpoints and the clock variable $u$ when present. The coincidence sets are null for product measure. The same isometry and fourth-norm bounds control the error. Refine the $u$-steps so their closures are separated from the blocks used. The rectangles yield ordered products of independent increments. Approximate infinite levels and probe intervals by finite ones using~\eqref{eq:AN14} and Gaussian moments. For the weighted distance, the identity
\begin{equation}
2\mathbb E[Y\cdot P]-\mathbb E[|P|^2/W_{\rho_*}]
 =\mathbb E[W_{\rho_*}|Y|^2]-\mathbb E[|P-W_{\rho_*}Y|^2/W_{\rho_*}]
\end{equation}
explains the division by the selected mass. It follows that the lower bound in~\eqref{eq:AN24} can be made arbitrarily close to $\int\mathbb E[W_{\rho_*}|Y|^2]\,d\nu$.

The coordinate lower bound is $1-\delta$. Let $\delta\downarrow0$. As in \cref{res:CP15}, the conditional martingale isometry and the law of total variance give
\begin{equation}
\operatorname{tr}\mathcal A_r=\frac1r\mathbb E\!\left[U_r(0)\operatorname{tr}\operatorname{Cov}_{K_{0,r}(0,\cdot)}[\mathrm{id}]\right]\le\operatorname{tr}D_r=2+o(1),
\end{equation}
where the last equality follows from the limiting second moment in \cref{res:AN16}. For each unit vector the lower bound in its perpendicular direction therefore gives a matching upper bound. Polarization yields $\mathcal A_r\to I_2$. For the gradient the lower bound is $\int_J dV/(8\pi)$. Conversion to $\mathscr R_\beta(J)$ multiplies by $4\pi$ since $du=\beta^2dl/(4\pi l)$.
\end{proof}

\subsection{From the trace to concentration}

The directional lower bounds add up to the trace, which is known independently from the mean of the logarithm of the mass. Equality in a completed square forces the slope difference to be close to its polynomial approximant. Approximants at two distinct logarithmic scales are asymptotically uncorrelated, so the bracket concentrates. Use
\begin{equation}
Z_b(x)=H_{m+b}(x)-H^0_{m+b}(x)-\log M_m
\end{equation}
where $H^0$ starts at $m$, and put $R_*=\mathscr R_\beta(\mathbb R)$.

\result{Lemma}{Trace identity and concentration}\label{res:AN25} Assume the first three inputs of \cref{sec:14.1}.

\noindent(i) Along the backward path the height difference gives
\begin{equation}
Z_0(X_m)-Z_a(0)=N_*+\tfrac12\operatorname{tr}R_*+o_{L^1(Q_T)}(1),
 \qquad N_*=\int_m^T d_j(X_j)\cdot dB_j^{\rm path},                \label{eq:AN25}
\end{equation}
and $\mathbb E_{Q_T}[\operatorname{tr}R_*]\to V_*$.

\noindent(ii) For every interval $I$ the first assertion of~\eqref{eq:AN4} holds. For half-lines the expected supremum of the error tends to zero.

\begin{proof}
In~\eqref{eq:AN25} the integral is in backward order with the entire environment initially revealed. The drift is exactly $Q_{1,j}$ in the notation of the cut assumptions. Its replacement by $|d_j|^2/2$ has vanishing first-norm error there.

Here $Z_a(0)\to0$ in first norm. Indeed $e^{Z_a(0)}=[M_T/(M_mM_a)]U_T/U^{[m,T]}$. The scalar factor tends to one. The mass difference vanishes in second norm by flat coupling and~\eqref{eq:AN7} since $(m+a)/a$ is polynomial. Lower tightness and the second moment of $U_T$ give convergence of the log difference in tilted probability, and~\cite[(2.8)]{PP1} gives uniform log moments. At $m$, split for bounded tests. The limit of $Z_0(X_m)=\log U_m(X_m)$ is the size-biased lognormal logarithm of mean $V_*/2$. Uniform integrability follows from~\eqref{eq:AN25} since the exact drift is bounded by $C\operatorname{tr}R_*$, with bounded second moment. Hence
\begin{equation}
\mathbb E_{Q_T}[\operatorname{tr}R_*]\to V_* .
\end{equation}

Fix a unit vector $e$ and complete it to an orthonormal pair $e,e^\perp$. Put $V(J)=\int_J dV$ for a compact interval $J\subset(0,\rho_*)$. Subtract from the total trace the $e^\perp$ component on $J$ and both components on compact intervals exhausting its complement. Positivity and~\eqref{eq:AN24} give
\begin{equation}
 \limsup_{\beta\downarrow0}\mathbb E_{Q_T}[e^{\mathsf T}\mathscr R_\beta(J)e]
 \le V_*-\tfrac12 V(J)-(V_*-V(J))=\tfrac12 V(J).
\end{equation}
This meets the directional lower bound. Polarization identifies the mean matrix, and the omitted ends have arbitrarily small expected trace. The next step shows that the random brackets concentrate at that mean, by testing two distinct logarithmic scales.

Equality yields bounded approximations of $D_l(X_v)$ in integrated second norm on $J$, using only clipped blocks below the current $u$-step and finitely many probes with $0<c<C<\infty$. To see this, expand the squared distance to the ratio tests of~\eqref{eq:AN24}. Write $T_{\beta,L}=[P_\beta/U_v]_L$ with the polynomials and $Y_\beta$ of~\eqref{eq:AN24}. For each fixed polynomial approximation,
\begin{equation}
\begin{aligned}
 &\lim_{L\to\infty}\limsup_{\beta\downarrow0}
 \int_J\mathbb E_{Q_T}\!\left[|Y_\beta(X_v)-T_{\beta,L}(X_v)|^2\right]du\\
 &\qquad=\int_J\mathbb E\!\left[W_{\rho_*}|Y-P/W_{\rho_*}|^2\right]du .
 \end{aligned}
\end{equation}

The mixed pairing needs convergence only in those successive limits. Choose $P$ making this small. Next approximate $Y=e\cdot C_uP^\infty(u)$ in the same weighted norm using the ordinary ordered series of $C_u$ with blocks below $u$, the rectangle approximation in fourth norm, and finite probes. Clipping each scalar input at a further fixed level gives bounded Lipschitz approximants by Gaussian moments. For such an approximant and fixed large ratio clip $L$, the distance between the two bounded tests under $Q_T$ converges to the Gaussian distance with weight $W_{\rho_*}$ by the split at $v$ and~\eqref{eq:AN15}. The triangle inequality proves the assertion. The smaller family involves no division by the selected mass.

For concentration take two distinct fixed log scales $u_1<u_2$ in $J$, with $l_i=\exp(4\pi u_i/\beta^2)$, $v_i=m+l_i$. Let $S_i$ be any bounded Lipschitz function of finitely many inputs of the smaller family at $u_i$, with function, labels and clipping levels independent of $\beta$. Products of such tests are allowed. Except at finitely many step boundaries,
\begin{equation}
\operatorname{Cov}_{Q_T}\big[S_1,S_2\big]\longrightarrow0 .         \label{eq:AN26}
\end{equation}

Take $h_*=\sqrt{l_1l_2}$ and split at
\begin{equation}
t_-=m-h_*,\qquad t_+=m+h_* .
\end{equation}

The switch costs $o(1)$ by boundedness. The smaller test uses only the recentered middle piece since its earliest restart starts no earlier than $m-C' l_1$ for some fixed $C'$, and $v_1<t_+$. All blocks below $u_2$ used in $S_2$ lie wholly in the last piece, including their restarts, because their lags are $o(l_2)$. All its probes lie wholly in the first piece since the pre-cut distances exceed $c l_2$ for a fixed $c>0$.

There is still dependence through the center of each larger probe. In first-piece coordinates this center is
\begin{equation}
X_{v_2}-X_{t_-}=(X_{v_2}-X_{t_+})+(X_{t_+}-X_{t_-}).
\end{equation}

Omit the last summand. Its first moment under the product is $O(\sqrt{h_*})$. At every deterministic center the first-piece expected absolute derivative of the probe is at most $C/\sqrt{l_2}$ by Cauchy--Schwarz with the density $U_{t_-}$ and the ordinary isometry for the deterministic profile derivative. The two displacements in the display are independent of the first recentered piece. Integrating on the straight segment therefore bounds the error in first norm by $C\sqrt{h_*/l_2}=o(1)$, also after the bounded Lipschitz operations. The modified larger test depends only on the first and last pieces. Its covariance with $S_1$ under the product law is zero. If $\eta_\beta$ denotes the total variation cost of the two cuts, boundedness controls the changes in the product expectation and both means. Consequently
\begin{equation}
 \big|\operatorname{Cov}_{Q_T}[S_1,S_2]\big|
 \le C\big(\eta_\beta+e^{-\pi(u_2-u_1)/\beta^2}\big)
\end{equation}
for each fixed pair and all sufficiently small $\beta$. This proves~\eqref{eq:AN26}. No rate for the two cuts as $u_2-u_1\downarrow0$ is needed since the tests are bounded independently of their separation.

By Fubini and bounded convergence off the null diagonal, the integral over $J$ of any one such bounded test minus its expectation tends to zero in second norm under $Q_T$. Apply this to products of the components of an approximant to $D_l(X_v)$. The integrated first-norm error for the matrix square tends to zero with the approximation error by Cauchy--Schwarz and the bounded selected energy. Hence
\begin{equation}
\mathscr R_\beta(J)-\mathbb E_{Q_T}[\mathscr R_\beta(J)]
                         \longrightarrow0\quad\text{in }L^1(Q_T).
\end{equation}

Positivity controls omitted intervals by their expected traces, proving the interval assertion of~\eqref{eq:AN4}. For half-lines, take a finite grid with successive limiting trace masses at most $\epsilon$, including the end intervals. Monotonicity of every scalar directional bracket bounds the supremum error by the maximum at the grid and $\epsilon$. Use a finite polarizing set of directions and then let $\epsilon\downarrow0$.
\end{proof}

\subsection{A terminal identity for the mixed tensor}

\begin{proof}[Proof of \cref{res:AN4}]
The first assertion of~\eqref{eq:AN4} and the statement on half-lines are \cref{res:AN25}(ii). The limit $\mathcal A_r\to I_2$ is contained in \cref{res:AN24}. For the mixed tensor and a fixed symmetric matrix $S$ set
\begin{equation}
N_*^S=\int_m^T (S d_j)(X_j)\cdot dB_j^{\rm path},\quad
 w_M=U_m\wedge M,\qquad \bar w=\mathbb E_{Q_T}[w_M(X_m)].
\end{equation}

For $z_m=\mathbb E[U_m(0)^2]$ the following identity is exact.
\begin{equation}
z_m S:\mathcal B_{r,M}
   =\mathbb E_{Q_T}[w_M(X_m)N_*^S]
     +\frac12\mathbb E_{Q_T}
          [(w_M(X_m)-\bar w)\, S:R_*].                         \label{eq:AN27}
\end{equation}

Indeed the mixed gradient part is the cross bracket with the bounded martingale $K_{m,j}w_M(X_j)$. Its initial value, measurable with the environment, pairs to zero with the stochastic integral. For the finite variation term project the terminal value onto the path filtration at $j$ under the integral. Both uses condition on the same environment.

The second expectation tends to zero at fixed $M$ by bracket concentration. The terminal brackets of $N_*,N_*^S$ are respectively $\operatorname{tr}R_*$ and $S^2:R_*$ and their cross bracket is $S:R_*$. Consequently their joint limit is a centered Gaussian $(G,G_S)$ with
\begin{equation}
\mathbb E[G^2]=V_*,\qquad
     \mathbb E[G G_S]=\tfrac12 V_*\operatorname{tr}S .
\end{equation}

For a direct proof, stop any linear combination at a deterministic bracket level strictly above its limit. The stopped complex exponential martingale has bounded modulus, its terminal bracket converges to the constant limit in probability, and the probability of stopping tends to zero. This proves the Gaussian characteristic function, including for a zero limiting variance.

Equation~\eqref{eq:AN25} and concentration of the bracket identify the joint limit. In particular the clipped variable $w_M(X_m)$ converges together with the integrals to $\min(e^{G+V_*/2},M)$. The bounded second norm of $N_*^S$ permits taking expectations. Gaussian integration by parts in the first term of~\eqref{eq:AN27} now gives
\begin{equation}
\lim z_m S:\mathcal B_{r,M}
      =\frac{V_*}{2}\operatorname{tr}S\,
           \mathbb E[e^{G+V_*/2}\mathbf 1_{\{G+V_*/2<\log M\}}].
\end{equation}

Completing the square gives the last expectation as
\begin{equation}
 e^{V_*}\Phi_{\rm N}\!\left(\frac{\log M-3V_*/2}{\sqrt{V_*}}\right),
\end{equation}
where $\Phi_{\rm N}$ is the standard normal distribution function. Division by the limit $e^{V_*}$ of $z_m$ from~\eqref{eq:AN10} cancels the prefactor. On any compact interior log interval the remaining factor tends uniformly to one as $M\to\infty$. This proves~\eqref{eq:AN4}.
\end{proof}

The fourth input now turns the angular theorem into the value of the return coefficient and of the corrected amplitude~\eqref{eq:CP11}.

\begin{figure}[tbp]
\centering
\includegraphics[width=\linewidth]{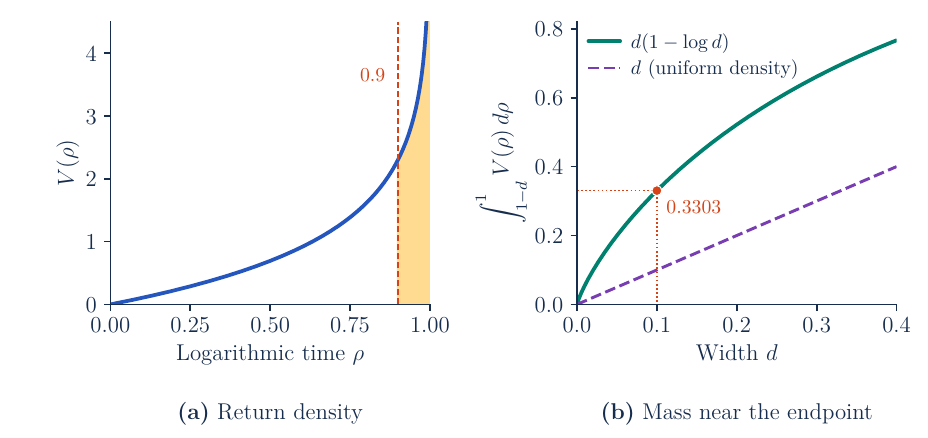}
\caption{The label shift accumulates over all logarithmic scales, with the largest density at the longest lags. (a) The return density $V(\rho)=-\log(1-\rho)$ of~\eqref{eq:AN28} in the logarithmic time $\rho$. It has integral one and an integrable singularity at $\rho=1$. The shaded interval is $[0.9,1]$. (b) The integral $d(1-\log d)$ of $V$ over the final interval $[1-d,1]$, compared with the value $d$ for a uniform density. The last tenth of the logarithmic time carries about $33\%$ of the shift $4\pi\operatorname{tr}\mathsf B$. The endpoint bounds in the proof of \cref{res:AN29} justify passing to the limit in the integral.}
\label{fig:returnclock}
\end{figure}

\result{Corollary}{Return density and amplitude}\label{res:AN29} Under all four inputs of \cref{sec:14.1}, let $r_\beta(\rho)=\exp(4\pi\rho/\beta^2)$. On each compact interval $K\subset(0,1)$,
\begin{equation}
\sup_{\rho\in K}\left|\frac{4\pi r_\beta(\rho)}{\beta^2}b_\beta(r_\beta(\rho))
           -\tfrac12\operatorname{tr}(\mathsf B)V(\rho)\right|\longrightarrow0.\label{eq:AN28}
\end{equation}
Thus the density $V$ in \cref{fig:returnclock} is multiplied by the signed factor $\tfrac12\operatorname{tr}\mathsf B$. Extending $b_\beta$ by zero outside the lag interval of~\eqref{eq:CP3}, we have
\begin{equation}
I_\beta=\int_0^\infty b_\beta(r)\,dr\longrightarrow
       \tfrac12\operatorname{tr}\mathsf B .
                                                               \label{eq:AN29}
\end{equation}

\begin{proof}
Substitution of~\eqref{eq:AN4} in~\eqref{eq:AN3} gives~\eqref{eq:AN28}. Compact interior uniformity follows by subsequences of the log labels, sending $M\to\infty$ last. To remove the ends use the estimate $r|b_\beta(r)|\le C_\zeta\beta^2 d_m^{-\zeta}$, $0<\zeta<1$, on the retained lag interval, with $d_m$ the subcritical gap comparable to $1-\beta^2\log(1+m)/(4\pi)$ there. The retained interval exhausts $(0,1)$ in log coordinates, with $b_\beta$ extended by zero elsewhere. In the upper tail change variables to $1-\beta^2\log(1+m)/(4\pi)$ whose derivative in $\rho$ is $-m/(1+m)$. Since $m=r\beta^{-D_1}$ the logarithmic shifts are $O(\beta^2|\log\beta|)$ at both ends. Thus the contribution outside $[d,1-d]$ costs $O_\zeta(d+d^{1-\zeta})+o(1)$. As $\int_0^1-\log(1-\rho)d\rho=1$, this gives~\eqref{eq:AN29}.
\end{proof}

In particular the trace-free part vanishes after contraction with the two limiting tensors. With $\widehat\alpha=\beta(1+\beta^2 I_\beta)$ the inverse square changes by $-2I_\beta+o(1)$, giving label increment $4\pi\operatorname{tr}\mathsf B=2\pi\Sigma:D^2\Delta F(0)$ in~\cite[(1.9)]{PP1}. The exclusion of further cubic terms uses the projection formula.

\subsection{A signed anisotropic covariance}

\begin{figure}[tbp]
\centering
\includegraphics[width=\linewidth]{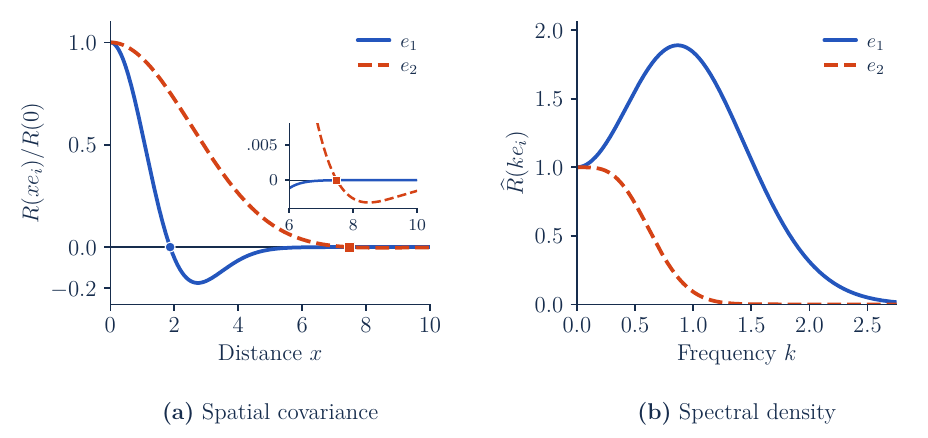}
\caption{The covariance~\eqref{eq:signedR} of \cref{res:signed} along its principal axes $e_1,e_2$, and its spectral density. (a) The covariance is negative beyond $\sqrt{7/2}$ on the first axis and beyond $4\sqrt{7/2}$ on the second. The inset enlarges the second sign change. (b) The spectral density is nonnegative and larger along the first axis. This gives $\Sigma_{11}>\Sigma_{22}$, and the quartic perturbation in $p_1$ produces the shift $4\pi\operatorname{tr}\mathsf B=1/5$.}
\label{fig:signedcovariance}
\end{figure}

\result{Example}{Nonzero drift and label shift}\label{res:signed} Take $\widehat R(k)=e^{-k_1^2-4k_2^2}(1+4|k|^2)$. The real even filter with $\widehat\chi=\sqrt{\widehat R}$ belongs to $L^2$. This spectrum satisfies~\eqref{eq:J1}, and its inverse Fourier transform
\begin{equation}
R(x)=\frac{1}{8\pi}
     \left(\frac72-x_1^2-\frac{x_2^2}{16}\right)
     e^{-x_1^2/4-x_2^2/16}\label{eq:signedR}
\end{equation}
takes both signs (\cref{fig:signedcovariance}). This follows by applying $1-4\Delta$ to the inverse Fourier transform of the Gaussian. In particular the integral is one. Take
\begin{equation}
F(p)=\tfrac12|p|^2+\tfrac1{20}(1-\cos p_1)^2
                          +\tfrac14(\sin p_2-p_2).
\end{equation}

The absolute perturbations of the two diagonal Hessian entries are at most $4/20$ and $1/4$ by differentiation, and all required higher derivatives are bounded. For the Gaussian part in the contraction, use $(k_1,2k_2)$ as isotropic coordinates. The first angular fraction has mean $\tfrac2\pi\int_0^\infty ((1+t^2)(1+t^2/4))^{-1}dt=2/3$ by partial fractions, and the second is $1/3$. The added $4|k|^2$ term cancels the denominator and contributes $4$ times the Gaussian coordinate variances $1/2,1/8$. Hence
\begin{equation}
\Sigma=\frac1{8\pi}\operatorname{diag}(8/3,5/6),\quad
 \mathsf B=\operatorname{diag}(1/(20\pi),0),\quad
 4\pi\operatorname{tr}\mathsf B=1/5 .
\end{equation}

The cubic contraction in the leading velocity is $(0,-5/(384\pi))\beta^2$. This example violates the scalar identity for every nondegenerate covariance and requires the asymmetric argument as well.

\section{Logarithms and convergence for smooth initial data}\label{sec:15}

We work in macroscopic variables. Set $B=\log(\varepsilon^{-2})$, $\alpha=\widehat\alpha$ from~\eqref{eq:CP11} and $b=\alpha^2$. By~\eqref{eq:AN29} the tuning is
\begin{equation}
b=\frac{2\pi}{\log(1/\varepsilon)}+
   \frac{\pi(\vartheta-\gamma+c_\chi+4\pi\operatorname{tr}\mathsf B)}
        {\log(1/\varepsilon)^2}
   +o\big((\log(1/\varepsilon))^{-2}\big).
\end{equation}

Thus~\cite[Theorem 6.1]{PP1} gives the linear flow with the label $\theta'$ of~\eqref{eq:P2}. The bound~\eqref{eq:Q4} is too large for~\cite[(6.36)]{PP1}, and~\eqref{eq:SR2} allows a growing pointwise error. We first restrict the mass on an earlier, wider heat ball. A signed two-particle estimate then propagates the gain to the final narrow ball, where two normalized endpoints can be compared. All constants are uniform for the smooth class of \cref{sec:11.1}. Write $U=U^g$ and $Z=Z^g$ in the translated frame, with $f=e^g$ in macroscopic coordinates and the flat normalizer for $U$.

\subsection{Two bounds for a final interaction}

Write $R_\varepsilon(y)=\varepsilon^{-2}R(y/\varepsilon)$. We use the gap and adapted-error estimates~\cite[Lemmas 6.2--6.3]{PP1}. Their hypotheses follow from~\eqref{eq:J1} and the preceding expansion with $\eta=\theta'-\gamma$.

\result{Lemma}{Two bounds for a final interaction}\label{res:SL1} Let $k_0$ be the threshold of~\cite[Lemma 6.2]{PP1}. Take $2k_0\le k\le B$, $0<H\le e^{-k/4}$, and take $\bar b=b$ or $\bar b=b(1+c_0k/B)$ with $c_0>0$ equal to half the perturbation constant in~\cite[Lemma 6.2]{PP1}, so that~\cite[(6.24)--(6.25)]{PP1} apply at $k/2$. Put $\mathcal Q_l^{\bar b}=e^{l(\Delta+\bar b R_\varepsilon)}$. For $J\ge0$ integrable,
\begin{equation}
\begin{aligned}
 \int_0^H \mathcal Q_l^{\bar b}J(0)\,dl
 &\le C B^2 k^{-1}\|J\|_1
 &&\text{if } J=0\text{ on }|y|<\sqrt H/16,\\
 \sup_z \mathcal Q_l^{\bar b}J(z)
 &\le C B^2(k^2 H)^{-1}\|J\|_1
 &&\text{if } H/4\le l\le H .
 \end{aligned}
 \label{eq:SL1}
\end{equation}

The restriction on the first line applies only to the free part of the estimate. For the unrestricted $J=|R_\varepsilon|$ the integral is bounded by $CB^2/k$ by~\cite[(6.24)]{PP1}. For $H=m=e^{-k/4}$ in particular,
\begin{equation}
\int_{|y|>\sqrt m/16}|R_\varepsilon(y)|\,dy\le C/B,\qquad
 \int_0^m \mathcal Q_l^{\bar b}\big(|R_\varepsilon|\mathbf 1_{|\cdot|>\sqrt m/16}\big)(0)\,dl
 \le CB/k .
 \label{eq:SL2}
\end{equation}

\begin{proof}
At $\zeta=1/H$ write $G=(\zeta-\Delta)^{-1}$ and $G^{\bar b}=(\zeta-\Delta-\bar b R_\varepsilon)^{-1}$. Write $\mathfrak a=|R|^{1/2}$, $\mathfrak s=\operatorname{sgn}(R)\mathfrak a$, $T_u f(r)=u(r)f(\varepsilon r)$. Formula~\cite[(6.25)]{PP1} gives
\begin{equation}
G^{\bar b}-G=GT_{\mathfrak a}^*D_\zeta T_{\mathfrak s}G,\qquad
 \|D_\zeta\|\le C/k,\qquad
 \sup_z\|T_uG\delta_z\|_2\le CB\quad(u=\mathfrak a,\mathfrak s).
\end{equation}

Integrate the last bound against $J$ on one side and evaluate at zero on the other. The free kernel $G_\zeta(y)$ is bounded uniformly for $|y|\ge\sqrt H/16$ by scaling. This bounds $G^{\bar b}J(0)$ by the first right hand side of~\eqref{eq:SL1}, up to a constant. The resolvent represents a positive Laplace integral by Feynman--Kac, so truncation at $H$ costs at most $e$. The calculation holds first for bounded compact inputs and almost every evaluation point in $|z|<\sqrt H/32$, with the free bound there using distance $\sqrt H/32$. Lower semicontinuity of the positive time integral and monotone approximation give the stated evaluation.

For the second line choose $\zeta=2/l$. The spectrum of $\Delta+\bar bR_\varepsilon$ is below $\zeta/2$. As in the estimates after~\cite[(6.27)]{PP1},
\begin{equation}
\sup_z\|G^{\bar b}\delta_z\|_2\le C\zeta^{-1/2}B/k,\qquad
 \sup_{a\le\zeta/2}(\zeta-a)^2 e^{la}\le C\zeta^2.
\end{equation}

Apply the spectral bound between the resolvents of two point masses, first heat-smoothed and then by continuity of the positive-time kernel. This gives the second line upon integration in the second point.

For~\eqref{eq:SL2} note that $\log(\sqrt m/(16\varepsilon))\ge3B/8-\log16$. The first bound is then the logarithmic moment of $|R|$, and the second follows from the first line of~\eqref{eq:SL1}. This is the only use of the logarithmic moment in the localization argument.
\end{proof}

Write
\begin{equation}
\mathscr A_{\bar b}=\tfrac12(\Delta_y+\Delta_{y'})+\bar bR_\varepsilon(y-y').
\end{equation}

Its semigroup preserves positivity. Starting both coordinates at $z$, their center has law $p_{l/2}(\cdot-z)$ independent of the gap, and the gap evolves by $\mathcal Q_l^{\bar b}$ from zero. In all applications below the potential inside this semigroup keeps its sign. Absolute values are taken of the single factor $R_\varepsilon$ outside the semigroup in the Duhamel formula, called the exposed interaction.

\subsection{An earlier cut}

The moment estimate and~\eqref{eq:Q4} imply the following bounds.
\begin{equation}
\begin{aligned}
 \sup_{s\le T,y}\|U_s(y)\|_2&\le C\sqrt B,\\
 \mathbb E[(P_hU_s)(y)^2]&\le C\left(1+\log_+\frac{T}{h+\varepsilon^2}\right)
 &&(s+h\le T),\\
 D^u_w&=U_w-P_{w-u}U_u-\alpha\int_u^w P_{w-j}(U_j\,dW_j^{\chi_\varepsilon}),\\
 \sup_{u\le w\le T,y}\|D^u_w(y)\|_2&\le C_\tau\beta^{1-\tau}.
 \end{aligned}
 \label{eq:SL3}
\end{equation}

Here and below $\|\cdot\|_2$ on a random scalar is the probability norm. The second line also follows from the other bounds in~\eqref{eq:SL3}. Apply $P_h$ to the representation from zero. The free term is bounded, the residual satisfies the last line, and by isometry the squared convolution norm is at most
\begin{equation}
C b B\int_h^{s+h}(\varepsilon^2+l)^{-1}\,dl
\end{equation}
using the deterministic kernel bound~\eqref{eq:SL7}, stated in the proof of \cref{res:SL9}, with both widths $l$. This gives the asserted estimate at all widths, including zero.

Here $W$ is the common translated white noise. All estimates on stochastic integrals are independent of its realization as a translation of the original noise. For $0\le d\le t$ write $U_d(t)=P_d U_{t-d}$ and similarly $Z_d(t)$, with the profile as superscript where needed. Define $k_d=1+\log_+(1/(d\vee\varepsilon^2))$. The same argument applies to $Z$, which has zero residual. Hence for $Y=U,Z$,
\begin{equation}
\sup_x\mathbb E[Y_d^g(t,x)^2]\le C_{A_0} k_d,\qquad
 \sup_x\mathbb E[Y_d^g(t,x)^{-p}]\le C_{p,A_0} k_d^{p(p+1)/2},\qquad p>0.
 \label{eq:ID6}
\end{equation}

For the inverse bound, convexity of $F$ makes a convex combination of heights a supersolution at the combined Gaussian shift. Thus the mass is log convex on Gaussian slices, also after deterministic translation and heat averaging by Hölder. The linear mass has the same property by its path representation. Each flat average has mean one, so~\cite[Lemma 2.2]{PP1} gives~\eqref{eq:ID6} directly. Comparison costs at most $e^{pA_0}$ in the inverse bound for a nonflat label.

The available bound~\eqref{eq:SL3} on the pointwise second moment of the mass is of order $B$. On the event that a wide heat average at a slightly earlier time is moderate, it is smaller by a power of $k$ near the observation point.

\result{Lemma}{Localized second moment}\label{res:SL4} Fix $0<t\le T$. With $\delta$ from~\eqref{eq:SR2}, choose
\begin{equation}
0<b_1<\min(1/4,\delta/8),\quad
 0<\tau<\min(b_1/16,1/10),\quad
 B^{b_1}\le k\le B .
\end{equation}

Use $m=e^{-k/4}$, $n=e^{-k/2}$, $v_0=t-m$, $v'=t-2n$, $v=t-n$, $\gamma_0=1/32$. For large $B$ these times are positive and ordered. For each $x$ take
\begin{equation}
A=\{P_{32m}U_{v_0}(x)\le k^{\gamma_0}\}\in\mathcal F_{v_0}.
\end{equation}

The complement has probability at most $Ck^{-\gamma_0}$, and
\begin{equation}
\sup_{v'\le w\le t,\,|z-x|\le\sqrt m}
 \|\mathbf 1_A U_w(z)\|_2\le C\sqrt B\, k^{-1/2+\gamma_0}.
 \label{eq:SL4}
\end{equation}

\begin{proof}
The bound on the complement follows by comparison to the mean-one flat mass. Start the linear equation at $v_0$ from $U_{v_0}$, with solution $\widetilde U$. Apply~\cite[(6.32)]{PP1} with parameter $k/2$ on the interval of length $m$ to $U-\widetilde U$ with error $D^{v_0}$. This costs at most $C(B/k)\beta^{1-\tau}$ in second norm, admissible in~\eqref{eq:SL4} since $B^{\tau/2}\le k^{1/32}$. Put $M=w-v_0\in[m/2,m]$ and
\begin{equation}
\mathsf F_h(y,y')=\mathbb E[\mathbf 1_A(P_hU_{v_0})(y)(P_hU_{v_0})(y')].
\end{equation}

Conditioning on the older field and applying Duhamel at the last interaction in reverse time gives
\begin{equation}
\mathbb E[\mathbf 1_A \widetilde U_w(z)^2]
 =\mathsf F_M(z,z)+b\int_0^M
 \left[e^{l\mathscr A_b}\left(R_\varepsilon(y-y')\mathsf F_{M-l}(y,y')\right)\right](z,z)\,dl.
 \label{eq:SL5}
\end{equation}

For fixed cutoff this follows directly by expansion for bounded potential, with integrability from~\eqref{eq:SL3}. In estimating the integral, replace the displayed multiplier $R_\varepsilon$ by $|R_\varepsilon|$ using positivity of the semigroup.

For $l\le M/2$ put $h=M-l\ge m/4$. On $A$ the ratio of the Gaussian densities gives
\begin{equation}
(P_hU_{v_0})(y)
 \le \frac{32m}{h}\exp\!\left(\frac{|y-x|^2}{2(32m-h)}\right)k^{\gamma_0}
 \le C e^{|y-x|^2/(62m)}k^{\gamma_0}.
\end{equation}

On $|y-y'|\le\sqrt m/16$ the product averaged over the independent center is at most $C k^{2\gamma_0}$ since $|z-x|\le\sqrt m$ and $l\le m$. This also bounds $\mathsf F_M(z,z)$. By~\cite[(6.24)]{PP1}, the contribution for these gaps is at most $C b k^{2\gamma_0} B^2/k$. On the remaining gaps, use $\mathbf 1_A\le1$ and bound $\mathsf F_h\le C k$ by~\eqref{eq:SL3} and Cauchy--Schwarz. Equation~\eqref{eq:SL2} bounds this contribution by $C b k B/k\le C$.

For $M/2\le l\le M$ use $\mathbf 1_A\le1$ again and $\mathsf F_h\le C(1+\log_+(T/h))$ for $h>0$. The second line of~\eqref{eq:SL1} with $H=m$ applies since $l\ge m/4$. This costs
\begin{equation}
C b\frac{B^2}{k^2m}\int_0^m(1+\log_+(T/h))\,dh\le C B/k.
\end{equation}

Combining these estimates in~\eqref{eq:SL5} proves~\eqref{eq:SL4}.
\end{proof}

\subsection{Propagating a localized error}

On the event $A$ the defect of the nonlinear mass in the linear equation is smaller near the observation point than globally. The signed two-particle formula carries this gain through the linear resolvent.

\result{Lemma}{Propagation of a localized error}\label{res:SL9} Keep the choices of $k$, the times and the event $A$ of \cref{res:SL4}. (i) For $u=v$ or $v'$ put $D_w=\mathbf 1_A D^u_w$ on $u\le w\le t$. Then
\begin{equation}
\begin{aligned}
 \sup_{w,z}\|D_w(z)\|_2&\le D_*:=C B^{-1/2+\tau/2},\\
 \sup_{w,\,|z-x|\le\sqrt m/2}\|D_w(z)\|_2&\le d_*:=C B^{-1/2} k^{-3/8}.
 \end{aligned}
 \label{eq:SL6}
\end{equation}
(ii) Let $V$ be the linear continuation from $U_v$ on $[v,t]$, and write $Y=\mathbf 1_A(U-V)$. Then
\begin{equation}
\sup_{v\le w\le t,\,|z-x|\le\sqrt m/4}\|Y_w(z)\|_2\le C(B/k)d_* .
 \label{eq:SL8}
\end{equation}
(iii) Take $d_1=e^{-k}$, and $d_2=e^{-2k}$ if $2k\le B$, $d_2=0$ otherwise. Then
\begin{equation}
\|\mathbf 1_A(U_{d_i}(t,x)-P_{d_i}V_{t-d_i}(x))\|_2
 \le C\sqrt{B/k}\,d_*\le C k^{-7/8}.
 \label{eq:SL9}
\end{equation}

\begin{proof}
The first bound in~\eqref{eq:SL6} is~\eqref{eq:SL3}. For the second, use~\eqref{eq:PJ0} rescaled at cut $u$. The conditional initial term uses~\eqref{eq:SL3a} at $u$. The stochastic integral uses~\eqref{eq:SL3a} at each $j\in[u,w]$, with the indicator moved inside by $A\in\mathcal F_u$. The local factor is $b_0=C k^{-1/2+\gamma_0}$ by~\eqref{eq:SL4}, and the admissible radius in units of $\sqrt{\varepsilon^2+w-j}$ is at least $c\sqrt{m/n}$. Thus the conditional term costs $C_\tau\beta^{1-\tau}k^{-15(1-\tau)/32}$ up to arbitrary powers of $\beta$. The integrand error has this same bound multiplied by $C\beta(\varepsilon^2+w-j)^{-1/2}$ in spatial and probability second norm. Its squared factor integrates to $O(1)$.

For the coefficient change $|\alpha-\beta|\le C\beta^3$, the corresponding linear integrand at lag $l=w-j>0$ without the coefficient has squared norm at most
\begin{equation}
C B(k^{-1+2\gamma_0}+e^{-c m/n})(\varepsilon^2+l)^{-1}.
\end{equation}

Use Cauchy--Schwarz for the two values of $\mathbf 1_A U_j$,~\eqref{eq:SL4} on the ball of radius $\sqrt m$ and the global bound elsewhere. A heat kernel factor over a distance larger than $\sqrt m/2$ contributes at most $Ce^{-c m/n}$, by doubling its variance. For both widths $l$ and $2l$,
\begin{equation}
\iint p_{l_1}(z-y)p_{l_2}(z-y') |R_\varepsilon(y-y')|\,dy\,dy'
 \le C\min\{\varepsilon^{-2},l^{-1}\}
 \label{eq:SL7}
\end{equation}
by the supremum and integral bounds on $R$. This also justifies the isometry for a signed covariance. The coefficient change after integration therefore costs at most $C B^{-1/2}k^{-1/2+\gamma_0}$ in second norm. Since $-15(1-\tau)/32+\tau/(2b_1)<-3/8$, this proves~\eqref{eq:SL6}.

For (ii) use $u=v$ in~\eqref{eq:SL6}. We have $Y=D+\mathcal K Y$ with the stochastic convolution of~\cite[(6.32)]{PP1} starting at $v$. Globally~\cite[(6.32)]{PP1} gives $\sup_{w,z}\|Y_w(z)\|_2\le C(B/k)D_*$. For the local bound~\eqref{eq:SL8} use $r=1+c_0k/B$, $b'=rb$, $C_j(y,y')=\mathbb E[D_j(y)D_j(y')]$. By~\cite[(6.34)]{PP1}
\begin{equation}
\sum_{i\ge1}r^i\mathbb E[|(\mathcal K^i D)_w(z)|^2]
 =b'\int_0^{w-v}
 \left[e^{l\mathscr A_{b'}}\big(R_\varepsilon(y-y')C_{w-l}(y,y')\big)\right](z,z)\,dl .
\end{equation}

When $|y-y'|\le\sqrt m/16$ and $|(y+y')/2-z|\le\sqrt m/16$,~\eqref{eq:SL6} gives $|C_{w-l}(y,y')|\le d_*^2$. Elsewhere use $D_*^2$. The center exception costs $Ce^{-c m/n}$ independently of the gap. For the gap exception enlarge the integral in $l$ to $m$ after taking absolute values at the exposed interaction, and use~\eqref{eq:SL2}. The full right hand side is at most
\begin{equation}
C (B/k)\big[d_*^2+(e^{-c m/n}+B^{-1})D_*^2\big]\le C(B/k)d_*^2 ,
\end{equation}
since $D_*^2/d_*^2\le C B^\tau k^{3/4}\le C B$. Include the zeroth term and apply Cauchy--Schwarz with $\sum_{i\ge0}r^{-i}\le C B/k$ to obtain~\eqref{eq:SL8}. This step requires no exponential spatial moment of the covariance.

For (iii) and $d=d_i$ the smoothed residual at $x$ costs $C(d_*+e^{-c m/n}D_*)$ in second norm. For the convolution at $x$ use~\eqref{eq:SL8} for $|z-x|\le\sqrt m/4$ and the global bound elsewhere. A heat kernel factor leaving this ball again contributes at most $Ce^{-c m/n}$, since all heat widths after smoothing are at most $n$. By~\eqref{eq:SL7} the squared multiplier is at most
\begin{equation}
C b\int_d^n(\varepsilon^2+l)^{-1}\,dl\le C k/B ,
\end{equation}
including $d=0$ since then $B<2k$. This gives~\eqref{eq:SL9}.
\end{proof}

\subsection{Endpoint contraction and one logarithmic increment}

Let $\widehat K_{d,n}$ denote the reverse linear kernel using elapsed times $[d,n]$ measured backwards from time $t$. Put
\begin{equation}
\nu_i=p_{d_i}(\cdot-x)\widehat K_{d_i,n},\qquad
 M_i=\nu_i(1),\qquad \mu_i=\nu_i/M_i,\qquad \eta=\mu_1-\mu_2 .
\end{equation}

Use $p_0(\cdot-x)=\delta_x$. Then
\begin{equation}
P_{d_i}V_{t-d_i}(x)=M_i\mu_i(U_v),\qquad
 E(\eta)=\int_0^\infty\|P_l\eta\|_{L^2(dy)}^2\,dl.
\end{equation}

The measures $\nu_i$ are independent of $\mathcal F_v$. The two smoothed masses are compared through their normalized endpoint measures, which contract towards each other under the linear flow. What remains of the logarithmic increment is a factor depending only on the fresh linear noise.

\result{Lemma}{One logarithmic increment}\label{res:SL13} In the setting of \cref{res:SL4,res:SL9}, let $X_i(x)=\log M_i$. For some $c_2>0$,
\begin{equation}
\sup_x\|\log U_{d_1}(t,x)-\log U_{d_2}(t,x)-X_1(x)+X_2(x)\|_2\le C_t k^{-c_2}.
 \label{eq:SL13}
\end{equation}
The two $X_i$ are common to all profiles and depend only on the fresh linear noise.

\begin{proof}
Use the event $G=G_{16}$ in~\cite[Sect.~6.7]{PP1} on the elapsed-time grid $s_j=e^{-k(1-j/32)}$, $0\le j\le16$. The linear contraction following~\cite[(6.45), (6.47)]{PP1} gives, for $q=1/40$,
\begin{equation}
\mathbb P[G^c]\le Ck^{-q}\log k,\qquad
 \mathbb E[\mathbf 1_G E(\eta)]\le C k^{-12},\qquad
 \mathbf 1_G\int |y-x|\,|\eta|(dy)\le C\sqrt n\, k^{2q}.
 \label{eq:SL10}
\end{equation}

Each $M_i$ has bounded second and inverse first moments. Also, for $\ell\ge1$,
\begin{equation}
\|\mu_i(\{|y-x|>\ell\sqrt n\})\|_2\le C e^{-c \ell^2}.
 \label{eq:SL11}
\end{equation}

For the tail fraction $a$, use $\mathbb E[a^2]\le(\mathbb E[M_i a]\mathbb E[M_i^{-1}])^{1/2}$ and the heat mean $p_n(\cdot-x)$ of $\nu_i$. Convolution by $p_n$ preserves the estimate with mean $p_{2n}(\cdot-x)$.

We claim
\begin{equation}
\|\mathbf 1_{A\cap G}\eta(U_v)\|_2\le C k^{-3/4}.
 \label{eq:SL12}
\end{equation}

Condition on the fresh interval $[v,t]$. For $k\le\sqrt B$ discard $A$ and apply~\eqref{eq:Q5} to $\eta$. The deterministic term costs $C_t\sqrt n\,k^{2q}$ on $G$ by cancellation and the heat gradient bound. The other terms cost $C_t(k^{-6}+\beta^{1-\tau})\le C_t k^{-3/4}$ by~\eqref{eq:SL10}.

For $k>\sqrt B$ restart at $v'=t-2n$. The contribution of $P_n U_{v'}$ costs
\begin{equation}
C\sqrt B\,\big\|\mathbf 1_G\|P_n\eta\|_1\big\|_{L^2(\Omega)}
 \le C\sqrt B\,(k^{-5}+e^{-c k^2})
\end{equation}
by~\eqref{eq:SL3}, Cauchy--Schwarz on $B(x,k\sqrt n)$ with $n\|P_n\eta\|_2^2\le E(\eta)$ and~\eqref{eq:SL11} outside. For the stochastic convolution over $[v',v]$ the conditional squared norm is bounded by $Cb B\|R\|_1 E(\eta)$ by isometry and Young's inequality. This costs $Ck^{-6}$ on $G$. For $D_v^{v'}$ keep $A$ and apply~\eqref{eq:SL6} inside $B(x,\sqrt m/2)$ and~\eqref{eq:SL11} outside, at cost $C(d_*+e^{-c m/n}D_*)$. This proves~\eqref{eq:SL12} since $\sqrt B<k\le B$.

Let $h_0=1/64$. Intersect $A\cap G$ with
\begin{equation}
k^{-h_0}\le M_i\le k^{h_0},\qquad U_{d_i}(t,x)\ge k^{-1/2-h_0}
 \quad(i=1,2).
\end{equation}

By~\eqref{eq:ID6} at $p=h_0$ the lower mass threshold fails with probability $O(k^{-h_0^2/2})$, since $k_{d_i}\le1+2k$ even at $d_i=0$. The other failures also cost a negative power by~\eqref{eq:SL10} and the moment bounds. On success~\eqref{eq:SL9} and~\eqref{eq:SL12} bound the second norm of the difference of $\log(U_{d_i}/M_i)$ by $C k^{1/2+2h_0}(k^{-3/4}+k^{h_0-7/8})$. On its complement apply Hölder's inequality with the fourth norms of $\log U_{d_i}$ and $X_i(x)=\log M_i$, of order $O(1+\log k)$ by integration of the two tails. This gives~\eqref{eq:SL13} for some $c_2>0$.
\end{proof}

\subsection{Centering, quantitative comparison and the limiting law}\label{sec:15.5}

For the reference centering write
\begin{equation}
H_d^g=\log U_d^g(t)-\mathbb E[\log U_d^0(t)],\qquad
 R_d^g=\log(U_d^g(t)/U_d^0(t)).
\end{equation}

The increments of \cref{res:SL13} are summable over doubling $k$ above $B^{b_1}$. Below that level the nonlinear and the linear smoothed masses are compared directly by \cref{res:SR2}. Together these remove the smoothing.

\result{Proposition}{Removal of smoothing for smooth data}\label{res:SL15} (i) For a finite signed spatial test $\nu$ with $\mathcal E_t(\nu)=\int_0^t\|P_l\nu\|_{L^2(dy)}^2\,dl<\infty$,
\begin{equation}
\|\langle U_t-Z_t,\nu\rangle\|_2
 \le C\beta^\delta\sqrt{\mathcal E_t(\nu)}
       +C_\tau\beta^{1-\tau}\|\nu\|_{\rm TV}. \label{eq:ID7}
\end{equation}
(ii) There is $c_3>0$ such that for every $a>0$, $\psi\in C_c^\infty$ and $\varepsilon^2\le d\le d_0(t)<\min(e^{-1},t/2)$,
\begin{equation}
\|\psi(H_d^g-H_0^g)\|_{L^2(\Omega;H^{-a})}
 +\sup_x\|R_d^g(x)-R_0^g(x)\|_2
 \le C_{t,A_0,\psi,a} |\log d|^{-c_3}
 \label{eq:SL15}
\end{equation}
In particular,
\begin{equation}
\sup_x\left\|
 \log\frac{U_d^g(t,x)}{U_d^0(t,x)}
 -\log\frac{U_0^g(t,x)}{U_0^0(t,x)}
 \right\|_2
 \le C_{t,A_0} |\log d|^{-c_3}.
 \label{eq:ID8}
\end{equation}
This holds uniformly for smooth exterior tests $f_\varrho\in[0,1]$ vanishing inside radius $\varrho$ and equal to one beyond $2\varrho$, obtained by dilation of one cutoff with $\varrho\ge1$.

\noindent(iii) For smooth inputs~\eqref{eq:C} holds, with individual centering.

\begin{proof}
Subtracting the flat expectation in~\eqref{eq:SL13} leaves the centered local factors, whose spatial averages satisfy~\cite[(6.64)]{PP1}. Subtracting the flat field itself cancels the factors exactly. For every $a>0$, $\psi\in C_c^\infty$, we obtain
\begin{equation}
\|\psi(H_{d_1}^g-H_{d_2}^g)\|_{L^2(\Omega;H^{-a})}
 +\sup_x\|R_{d_1}^g(x)-R_{d_2}^g(x)\|_2\le C k^{-c_2}
 \label{eq:SL14}
\end{equation}
after decreasing $c_2$ if necessary. In applying~\cite[(6.64)]{PP1} one can use any smaller positive order below one. For the pointwise error use the ordinary spatial second norm after multiplication by $\psi$. Summation over doubling $k$ through the last value at most $B$ gives~\eqref{eq:SL14} with $d_1=e^{-k}$ and $d_2=0$ throughout $B^{b_1}\le k\le B$.

For the quantitative comparison (i), in the difference of the two mild equations from zero, the free evolutions agree. At the last insertion with the test already applied,~\eqref{eq:SR2} and Young's inequality give a squared cost at most $C b \|R\|_1\beta^{-2+2\delta}\mathcal E_t(\nu)$. The residual is bounded by~\eqref{eq:SL3}. This proves~\eqref{eq:ID7}.

For $1\le k\le B^{b_1}$ and $d=e^{-k}<t/2$, test at the smoothed mass. The heat energy of the translated density through $t-d$ is $(4\pi)^{-1}\log(t/d)$. By~\eqref{eq:ID7} and~\eqref{eq:ID6},
\begin{equation}
\begin{aligned}
 \sup_x\|U_d(t,x)-Z_d(t,x)\|_2
   &\le C(\beta^\delta\sqrt k+\beta^{1-\tau}),\\
 \sup_x\|\log U_d(t,x)-\log Z_d(t,x)\|_2
   &\le C[k(\beta^\delta\sqrt k+\beta^{1-\tau})]^{1/4}\le C B^{-c_1}.
 \end{aligned}\label{eq:K12}
\end{equation}

Indeed $|\log u-\log v|^2\le C |u-v|^{1/2}(u^{-1/2}+v^{-1/2})$ for $u,v>0$. Cauchy--Schwarz and the inverse first moments give the second line, with $c_1>0$ by the choices of $b_1,\tau$.

Put $k_*=B^{b_1}$. Compare the two fields at $k_*$ using~\eqref{eq:K12}, then remove smoothing by~\eqref{eq:SL14} and the linear~\cite[(6.41)]{PP1}. The zero-width logarithms, each centered by its own flat expectation, differ by at most $C(k_*^{-c_2}+B^{-c_1}+k_*^{-c_*})$ in the localized norm, with $c_*>0$ the exponent of~\cite[(6.41)]{PP1}. The same estimate holds pointwise in second norm for the relative logarithms by cancellation of the common factors in the two linear instances of~\cite[(6.56)]{PP1}. For $k\le k_*$, repeat~\eqref{eq:K12} and compare the linear field to zero smoothing. Combining with~\eqref{eq:SL14} for $k\ge k_*$ gives~\eqref{eq:SL15} for some $c_3>0$. The bounded range below the threshold in~\cite[(6.41)]{PP1} follows from~\eqref{eq:ID6} at fixed smoothing. The bound~\eqref{eq:ID8} is the second term of~\eqref{eq:SL15}.

For (iii) and smooth inputs,~\eqref{eq:ID7} compares masses on compact smooth tests and heat densities on the same translated noise. The mean bound $\mathbb E[U_t^g(x)]\le e^{A_0}$ gives vague tightness. At fixed smoothing,~\eqref{eq:ID6} controls logarithm truncation and the expected absolute change of mass between $x,y$ is at most $e^{A_0}\|p_d(x-\cdot)-p_d(y-\cdot)\|_1\le C_d|x-y|$. The mesh argument of~\cite[Sect.~6.8]{PP1} thus gives joint convergence of smoothed logarithms and convergence of their means in local spatial $L^2$. By~\eqref{eq:SL15}, Jensen and~\cite[Theorem 6.1]{PP1}, this proves~\eqref{eq:C} and individual centering for smooth inputs.
\end{proof}

\section{Measurable inputs and individual centering}\label{sec:16}

In this section the multiplier is $\lambda=1$. In the final translated frame let $\Pi_x$ be the backward transition from $(t,x)$ to the initial face for the flat drift in macroscopic coordinates. Write $V^f=a^f-a^0$ at this observation time. For smooth bounded data,
\begin{equation}
\Pi_x f\le V^f(t,x)\le\Lambda^{-1}\log \Pi_x e^{\Lambda f},
 \qquad
 |e^{\mu V^f}-e^{\mu V^h}|
 \le(\Pi_x|e^{\mu f}-e^{\mu h}|^{\Lambda/\mu})^{\mu/\Lambda}. \label{eq:I1}
\end{equation}

This is~\cite[(7.22)]{PP1}. Transport cancels in the Taylor remainder and in the logarithm of a sum. At each fixed cutoff the added drift is a finite deterministic vector, so the kernel domination and approximation of~\cite[Sect.~7.4]{PP1} apply with the original $\mu,\Lambda$ in~\eqref{eq:J2}.

Two displacement measures occur,
\begin{equation}
\nu(E)=\mathbb E[\Pi_0(E)],\qquad
 \widetilde\nu(E)=\mathbb E[U^0(t,0)\Pi_0(E)].
\end{equation}

By stationarity the laws at $x$ are their translates by $x$. The moment bounds of \crefrange{sec:6}{sec:10} concern the mass-weighted law $\widetilde\nu$. The approximation of measurable data also needs the unweighted law $\nu$, and the available bound~\eqref{eq:ID6} on the inverse moments of the weight $U^0$ grows with $\log(1/\varepsilon)$. The tails of $\nu$ are therefore obtained from the removal of smoothing in \cref{res:SL15}.

For $0<d<t/2$ write $\Pi_y^{t-d}$ for the flat transition from $(t-d,y)$ and set
\begin{equation}
\Pi_{d,0} f=\frac{\int p_d(y)U^0(t-d,y)\Pi_y^{t-d} f\,dy}{U_d^0(t,0)},\qquad
\widetilde\nu_d(f)=\mathbb E[U_d^0(t,0)\Pi_{d,0} f].
\end{equation}
At $d=0$ these are $\Pi_0$ and $\widetilde\nu$, respectively.

\result{Lemma}{Endpoint tails}\label{res:I2} (i) For each fixed $j$ the $j$th absolute moment of $\widetilde\nu_d$ is bounded uniformly in $\varepsilon$ and $0\le d<t/2$.

\noindent(ii) For every $l>0$ and $\varrho\ge1$,
\begin{equation}
\nu(|y|>2\varrho)\le C_l \varrho^{-l}.
\end{equation}

\begin{proof}
For (i) take the starting exponent in \cref{sec:6,sec:8} larger than $j$. Together with~\eqref{eq:CR11} this bounds the $j$th absolute moment of $\widetilde\nu$ uniformly, since $\varepsilon\sqrt{t/\varepsilon^2}=\sqrt t$. At smoothing $0<d<t/2$ convolve the weighted law at $t-d$ with $p_d$ to obtain the same bound.

For (ii) take the exterior test $f_\varrho$ of~\eqref{eq:ID8} and put $R_d=\log(U_d^{f_\varrho}/U_d^0)$ at zero. By~\eqref{eq:I1}, $\nu(f_\varrho)\le\mathbb E[R_0]$. Apply Jensen's inequality to the weighted average of $e^{V^{f_\varrho}(t-d,y)}$ defining $e^{R_d}$. Since $\Lambda\ge1$ and $0\le f_\varrho\le1$, the upper bound in~\eqref{eq:I1} gives
\begin{equation}
e^{\Lambda R_d}\le \Pi_{d,0}e^{\Lambda f_\varrho}\le 1+(e^\Lambda-1)\Pi_{d,0}f_\varrho .
\end{equation}
Consequently
\begin{equation}
0\le R_d\le C\Pi_{d,0} f_\varrho,\qquad
 0\le R_d\le1.
\end{equation}

Use $(\Pi_{d,0}f_\varrho)^2\le\Pi_{d,0}f_\varrho$ and apply Cauchy--Schwarz with the weight $U_d^0(t,0)$. By (i) and~\eqref{eq:ID6},
\begin{equation}
\mathbb E[R_d]\le C\sqrt{\widetilde\nu_d(f_\varrho)\,\mathbb E[U_d^0(t,0)^{-1}]}
 \le C_j \varrho^{-j/2}\sqrt{1+\log_+(1/(d\vee\varepsilon^2))}.
\end{equation}

This is also valid at zero smoothing with $\Pi_{0,0}=\Pi_0$. For any $l>0$ choose $\varsigma$ with $\varsigma c_3>l$ in~\eqref{eq:ID8}, then $j>2l+\varsigma$. If $\log\varepsilon^{-2}\le \varrho^{\varsigma}$, take $d=0$. Otherwise compare to $d=e^{-\varrho^{\varsigma}}$ with an error at most $C\varrho^{-\varsigma c_3}$. Thus $\nu(|y|>2\varrho)\le C_l \varrho^{-l}$, allowing a larger constant for bounded $\varrho$. The inverse moment of the flat mass grows logarithmically in the smoothing, which is why the comparison is made at $d=e^{-\varrho^{\varsigma}}$.
\end{proof}

\begin{proof}[Proof of \cref{res:main}]
The frame is~\eqref{eq:MF20} with the velocity~\eqref{eq:MF2}, and the expansion of $v_\varepsilon$ in~\eqref{eq:P2} is~\eqref{eq:CR12} after the normalization $DF(0)=0$. The label in~\eqref{eq:P2} follows from~\eqref{eq:AN29} by the expansion of $b$ at the beginning of \cref{sec:15}. For smooth inputs the convergence~\eqref{eq:C} is \cref{res:SL15}. It remains to pass to measurable inputs.

The argument of~\cite[Sects.~7.4--7.6]{PP1} applies with multiplier one. For clipped mollifications $g_j$ of $g$,~\eqref{eq:J2} makes $|e^{\mu g_\varepsilon}-e^{\mu g_j}|^{\Lambda/\mu}$ vanish locally in $L^1$ in the iterated limit. The two displacement bounds of \cref{res:I2} control its polynomial tails after spatial integration over compact sets. Applied also to $(J_f-H)_+$ as $H\to\infty$, the same argument gives uniform integrability via $|V^f|^2+e^{V^f}\le C\Pi_x J_f$. Consequently~\eqref{eq:I1} gives local mean-square approximation of relative heights and local mean absolute approximation of the masses, using the flat mass as weight for the latter. The limiting approximation on the linear flow is that of~\cite[Sect.~7.6]{PP1}. Passing through the smooth profiles proves~\eqref{eq:C} for every finite list and gives individual centering by Jensen. To prescribe a target label $\theta_0$, use $\vartheta=\theta_0-2\pi\Sigma:D^2\Delta F(0)$ in~\eqref{eq:T}.
\end{proof}

\section{The precision of the frame and the limits of local information}\label{sec:17}

\result{Proposition}{Pressure and frame accuracy}\label{res:pressure} The displacement admits a pressure interpretation at the original cutoff. Let $H^{[a]}$ start on the plane from $a\cdot x$, with no vertical subtraction, and set $P_t^{\rm ann}(a)=t^{-1}\log\mathbb E[\exp H_t^{[a]}(0)]$. Then
\begin{equation}
v_\varepsilon=\nabla P_{N_0}^{\rm ann}(0).
\end{equation}

For a deterministic alternative velocity $w_\varepsilon$, convergence~\eqref{eq:C} to the indicated flow at the original spatial locations holds for every smooth bounded profile if and only if
\begin{equation}
w_\varepsilon-v_\varepsilon=o(\varepsilon).\label{eq:frameaccuracy}
\end{equation}

\begin{figure}[tbp]
\centering
\includegraphics[width=\linewidth]{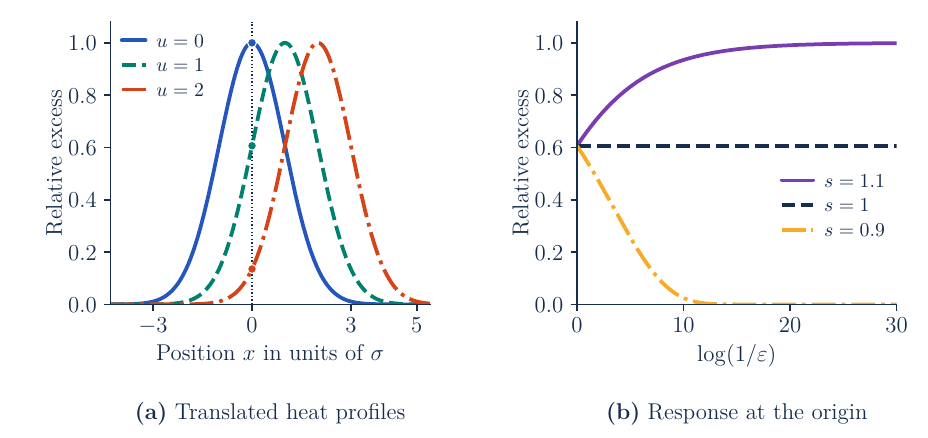}
\caption{A velocity error of order $\varepsilon$ is visible in the limit. In the proof of \cref{res:pressure} put $\sigma^2=a+b+t$ and $u=|z_\varepsilon|/\sigma$. The relative excess is the excess of the tested mass over one, divided by $p_{\sigma^2}(0)$. (a) Its leading profile $\exp[-(x-u)^2/2]$ at the position $x\sigma$ along the translation, for $u=0,1,2$. The dots mark the value at $x=0$. (b) The value $\exp(-u^2/2)$ at $x=0$ for a velocity error of order $\varepsilon^{s}$, for which $u=\varepsilon^{s-1}$. The full peak is recovered as $\varepsilon\downarrow0$ only for $s>1$, in accordance with~\eqref{eq:frameaccuracy}.}
\label{fig:velocitywindow}
\end{figure}

\begin{proof}
After subtracting the plane the law uses the Hamiltonian $F(p+a)$. Its dual is $F^*(u)-a\cdot u$, with uniform quadratic coercivity up to a constant for bounded $a$. The same differentiation as in the shear calculation~\eqref{eq:MF16} gives the first variation $K_{0,t}\mathrm{id}$ in the original variables. The logarithmic derivative with unit multiplier is the quotient in~\eqref{eq:MF2}.

To prove necessity in~\eqref{eq:frameaccuracy}, one nonconstant input suffices. Put $g=\log(1+p_a)$ with $a>0$ and use a test $p_b$ with $b>0$. At fixed $t>0$ let $z_\varepsilon=t(w_\varepsilon-v_\varepsilon)/\varepsilon$. The normalized mass observed with $w_\varepsilon$ at $x$ equals that observed with $v_\varepsilon$ at $x-z_\varepsilon$. In macroscopic variables~\eqref{eq:D7} gives
\begin{equation}
\mathbb E[\int p_b(x) U^g(t,x-z_\varepsilon)\,dx]
   =1+p_{a+b+t}(z_\varepsilon)+o(1)
\end{equation}
uniformly in the translation. If the alternative frame gives~\eqref{eq:C}, the lower limit on the left is at least $1+p_{a+b+t}(0)$ by positivity, convergence on nonnegative compact tests increasing to $p_b$ and the heat-kernel mean of the limiting flow. As illustrated in \cref{fig:velocitywindow}, the Gaussian has a strict maximum at zero and decays at infinity, so $z_\varepsilon\to0$. Conversely an $o(\varepsilon)$ error preserves the limit. Indeed translations are jointly continuous on locally finite positive measures with the vague topology and on $H^{-a}_{\rm loc}$. For the first assertion bound the mass on a common enlarged compact set, and for the second localize with a larger smooth cutoff and use the Fourier multiplier for translations in the global norm.

\end{proof}

\subsection{Higher odd derivatives}

\result{Proposition}{Finite jets}\label{res:jets} Let $j\ge1$ be an integer and suppose, after removing the affine part, that
\begin{equation}
F(p)=|p|^2/2+F_{[2j+1]}(p)+O(|p|^{2j+2}).
\end{equation}

Then, for $X\sim N(0,\Sigma)$,
\begin{equation}
\begin{aligned}
 v_\varepsilon-DF(0)
 &=\beta^{2j}\mathbb E[DF_{[2j+1]}(X)]+o(\beta^{2j})\\
 &=\frac{\beta^{2j}}{2^j j!}
    D^{2j+1}F(0):\Sigma^{\otimes j}+o(\beta^{2j}).
 \end{aligned}
\end{equation}

The contraction leaves the first index free.

\begin{proof}
Apply the transport identity~\eqref{eq:transport} with $t=\beta^{-4j}$ and $DF(0)$ removed. By~\eqref{eq:CR11} the resulting error for velocity is $O_\tau(\beta^{2-\tau+2j})$. Taylor expansion of $DF(p)-p$ has remainder bounded by $C|p|^{2j+1}$ on the whole plane, so the averaged remainder is $O(\beta^{2j+1})$ by~\cite[(3.39)]{PP1}. Use~\eqref{eq:PF2} through this polynomial horizon in its own frame. The selected normalized slope and the unit free Gaussian gradient at the selected point differ in each fixed norm by $O(\beta L_0^C)$. Indeed the simultaneous estimate costs this on the polynomial ball, and its complement costs any power by~\eqref{eq:MF5}, polynomial higher moments and the crude displacement estimate, enlarging the ball for each desired error. For the unit Gaussian gradient at the selected position redraw the noise on $[0,v]$ at each $0\le v\le t$. The order-two estimate of \cref{res:redraw} gives the total variation error $O(\beta\sqrt{\log(2+t)})$, as in~\eqref{eq:CR12}. Uniform higher ordinary moments and the selected moments just established allow truncation. The redrawn law is Gaussian of covariance $\Sigma_v$. The initial fraction $\sqrt t/t$ is negligible, and $\Sigma_v\to\Sigma$ uniformly on the remaining interval. Wick's formula gives the final equality since $(2j-1)!!/(2j)!=1/(2^j j!)$.

\end{proof}

\result{Corollary}{Obstruction at any finite derivative order}\label{res:finiteobstruction} No finite list of derivatives of $F$ at zero, together with the filter, determines a velocity satisfying~\eqref{eq:frameaccuracy} for the entire class, even if $D^3F(0)=0$.

\begin{proof}
Take
\begin{equation}
F_j(p)=|p|^2/2+c\sin(p_1)(1-\cos(p_1))^j,
 \qquad 0<|c|<2^{-j-1}(j+1)^{-2}.
\end{equation}

The trigonometric polynomial multiplying $c$ has degree at most $j+1$ and absolute sum of Fourier coefficients at most $2^j$. Hence the Hessian lies between $I/2$ and $3I/2$. The leading velocity is
\begin{equation}
\beta^{2j} c\,2^{-j}(2j+1)(2j-1)!!\,\Sigma_{11}^j e_1.
\end{equation}

Here $\Sigma_{11}>0$ since $\widehat R$ is continuous and equals one at zero. The quartic tensor vanishes. For any prescribed finite derivative order choose $j\ge2$ with $2j+1$ larger than that order. The two signs of $c$ give identical derivatives through that order and the same critical shift. By \cref{res:jets} their velocities differ by order $\beta^{2j}\gg\varepsilon$, which proves the claim by \cref{res:pressure}.
\end{proof}

\subsection{Laws agreeing on a neighborhood with different frames}

\result{Theorem}{Exterior perturbations}\label{res:exterior} A single smooth law can agree with $Q(p)=|p|^2/2$ on a fixed open neighborhood of zero and have a velocity negligible to every algebraic order in $\beta$ but large on the observation scale. The proof uses the flat tilted estimates, independently of the angular limit.

Let $g$ be smooth with $0\le g\le1$, supported in $(1/2,3/2)$ and equal to one on $[3/4,5/4]$. For small fixed $a>0$ take
\begin{equation}
F(p)=Q(p)+\delta\int_0^{p_1}g(u/a)\,du,\qquad
 \delta=\frac{a}{100(1+\|g'\|_\infty)} .
\end{equation}

One may take $\mu=.99$, $\Lambda=1.01$. All derivatives of orders at least two are bounded for this fixed law. Then
\begin{equation}
0< c\beta^{1/49}e^{-\pi/\beta^2}
      \le v_\varepsilon\cdot e_1\le C_j\beta^j
       \quad\text{for every fixed }j,\qquad
 v_\varepsilon\cdot e_2=0
\end{equation}
for sufficiently small $\varepsilon$. In particular $(v_\varepsilon\cdot e_1)/\varepsilon\to\infty$. Constants in this assertion may depend on $a$.

\begin{proof}
By the transport identity~\eqref{eq:transport}, with $N_0=\varepsilon^{-2}$,
\begin{equation}
v_\varepsilon=\frac{\delta e_1}{N_0}
    \int_0^{N_0}\mathbb E_{Q_{N_0}}[g(p_{s,1}(X_s)/a)]\,ds .
\end{equation}

The upper estimate follows from~\cite[(3.39)]{PP1} at order $j$ with threshold $a/2$. It remains to give a lower estimate uniform in $1\le s<N_0$.

\lead{A local shift.} Write $e_x^\chi=\chi(x-\cdot)$ for the noise evaluation vector in spatial $L^2$, and $\sigma^2=\|\partial_1 e_x^\chi\|_2^2$. This number is positive by continuity of $\widehat R$ and $\widehat R(0)=1$. Set
\begin{equation}
\phi_z(x)=\langle e_x^\chi,\partial_1 e_z^\chi\rangle/\sigma^2 .
\end{equation}

These functions are uniformly bounded through two spatial derivatives, and $\partial_1\phi_z(z)=1$. Fix $0<r_0<1/4$ so that $|\partial_1\phi_z-1|\le1/16$ on $B(z,r_0)$ for all $z$.

We first choose a large $K_*$ independently of $a\le1$. Uniformly in $s$, with $U=U_{N_0}(0)$,
\begin{equation}
\mathbb E\left[U\,\mathbf 1_{\{\sup_{[s-1,s]\times B(0,N_0+4)}|p|>K_*\}}\right]=o(1).
\end{equation}

Indeed~\cite[(3.7)]{PP1} for the unit-cell supremum at order $\lceil\beta^{-2}\rceil$ gives a bound independent of $a$, by \cref{imp:uniform}. The number of cells is at most $C N_0^2$, with $\log N_0=4\pi/\beta^2+O(1)$. Markov's inequality with $K_*$ sufficiently large gives an exponentially small probability. Cauchy--Schwarz with~\eqref{eq:W1} proves the assertion. The constant in~\eqref{eq:W1} can depend on $a$ since it multiplies a polynomial in $\beta^{-1}$ for each fixed $a$.

For a center $z$ within $N_0+1$ of the origin add the deterministic forcing $(a/h)\phi_z$ on $[s-h,s]$ for $0<h<1$. This is a shift of the white noise by $(a/(\beta h))\partial_1 e_z^\chi/\sigma^2$ on that interval, of squared norm $a^2/(\beta^2h\sigma^2)$. Denote shifted quantities by primes. For $D=H'-H$ the maximum principle gives $|D|\le C a$ on the whole plane through the terminal time. We claim that $h$ can be fixed independently of $a$ so that on the preceding good event
\begin{equation}
\sup_{B(z,r_0)}|\nabla D_s-a\nabla\phi_z|\le a/16 .
\end{equation}

To see this, put $\tau=v-(s-h)$ and $E=D_v-a(\tau/h)\phi_z$ for $0\le\tau\le h$. On $B(z,1)$ it has zero initial data, $|E|\le C a$, and satisfies
\begin{equation}
|(\partial_\tau-\Delta/2)E|
    \le C_{K_*}(a+|\nabla E|+|\nabla E|^2).
\end{equation}

The bound follows by Taylor expansion using $|DF(p)|\le\Lambda K_*$ there. For a smooth cutoff $\psi$ between zero and one, zero on $B(z,3/4)$ and one near the lateral boundary, compare to $\pm a(C_0\psi+C_1\tau)$. Choose $C_0$ for the lateral values and then $C_1$ for the differential inequalities, using $a\le1$. This gives $|E|\le C_{K_*} a h$ on the smaller cylinder.

The interior gradient estimate holds with a constant independent of $h$. Let $M$ be the supremum of $d|\nabla E|$ on the smaller cylinder, with $d$ distance to its spatial boundary. At a half-maximizer take a spatial cutoff of radius $r=c\sqrt h\,d/(1+M)$ with $c$ small. Use the gradient heat formula over the last $r^2$ units, truncated at time zero. The value and differentiated cutoff terms cost $C C_{K_*} ah/r$, by writing the first cutoff derivative term in divergence form on the outer annulus, where the time integral of the spatial first norm of the second derivative of heat is bounded. The source costs at most $C_{K_*} r(a+2M/d+4M^2/d^2)$. Multiplying by $d$ yields
\begin{equation}
M\le C_{K_*} a\sqrt h(1+M)/c+C_{K_*} c\sqrt h(a+M).
\end{equation}

For sufficiently small fixed $h$ this gives the claim on $B(z,r_0)$. All choices through $h$ used only the common curvature bounds and the filter.

\lead{Comparison of selected probabilities.} Fix the histories at time $s$ and use the same future noise. Write $K,K'$ for the two transitions from $(N_0,0)$ to time $s$, and put $\rho=\Lambda/\mu$. For every Borel set $E_0$,
\begin{equation}
K'(E_0)\ge e^{-2\Lambda C a} K(E_0)^\rho .
\end{equation}

For this comparison, for $Y_v=K_{s,v}\mathbf 1_{E_0}$ test $e^{-\Lambda D_v}Y_v^\rho$ against the shifted drift. Write $d=\nabla D$, $p'=p+d$ and $J(p)=\Lambda |p|^2/2-F(p)$. Maximizing the relative source in $\nabla\log Y$ gives the upper bound
\begin{equation}
\Lambda\left[J(p')+DJ(p')\cdot(p-p')-J(p)
       +\frac{|DJ(p')-DJ(p)|^2}{2(\Lambda-\mu)}\right]\le0 .
\end{equation}

The inequality follows by taking one gradient descent step of length $1/(\Lambda-\mu)$ for $J(u)-DJ(p')\cdot u$ starting at $p$, since the minimum is attained at $p'$. Approximate the indicator by positive smooth bounded functions and use the transition densities. The bounds on $D$ at the two ends give the claimed comparison. The proof is pathwise, so the set may depend on the original past. The shifted exponential with the original normalizer satisfies $U'\ge e^{-C a}U$.

Partition $B(0,N_0)$ into $n\le C N_0^2$ deterministic cells $C_i\subset B(z_i,r_0)$. Let
\begin{equation}
E_i=C_i\cap\{|p_{s,1}|\le a/16\}
       \quad\text{on the good event, and }E_i=\varnothing
       \text{ otherwise},\quad
 u_i=\mathbb E[U K(E_i)] .
\end{equation}

Then $\sum_i u_i\ge1/2$ for all small $\varepsilon$ by the good-event estimate,~\cite[(3.39)]{PP1} for the slope and $\mathbb E_{Q_{N_0}}[|X_s|]\le C(\sqrt{N_0}+\beta N_0)$. Put
\begin{equation}
X_i^*=U K(C_i\cap\{3a/4\le p_{s,1}\le5a/4\}).
\end{equation}

In each expectation shift using its own $z_i$. On $E_i$ the shifted slope is in the indicated range by the local shift estimate and the derivative of $\phi_{z_i}$. Hence
\begin{equation}
\mathbb E[(X_i^*)']\ge e^{-C'a}\mathbb E[U K(E_i)^\rho]
                       \ge e^{-C'a}u_i^\rho ,
\end{equation}
where $\mathbb E[U]=1$. On the other hand the Gaussian change of variables with Hölder conjugates $100$ and $100/99$ gives, with $\theta=49/50$,
\begin{equation}
\mathbb E[(X_i^*)']\le
  \exp\!\left(\frac{99a^2}{2\beta^2 h\sigma^2}\right)
  (\mathbb E[X_i^*])^\theta\|U\|_2^{1-\theta}.
\end{equation}

Here $99/100=\theta+(1-\theta)/2$ and $X_i^*\le U$. Combining, summing and using $\sum_i u_i^{\rho/\theta}\ge n^{1-\rho/\theta}(\sum_i u_i)^{\rho/\theta}$ proves
\begin{equation}
\mathbb E_{Q_{N_0}}[g(p_{s,1}(X_s)/a)]
 \ge c\beta^{1/49}
 \exp\!\left[-\frac{1}{\beta^2}
   \left(8\pi(\rho/\theta-1)+\frac{99a^2}{2\theta h\sigma^2}\right)\right].
\end{equation}

The first term in parentheses is strictly less than $\pi$ since $\rho=101/99$. Choose $a>0$ sufficiently small for the sum to be below $\pi$, and then let $\varepsilon\downarrow0$ for this fixed law. Integration gives the lower bound. Finally~\eqref{eq:T} implies $\log(1/\varepsilon)=2\pi/\beta^2+O(1)$, so this bound divided by $\varepsilon$ tends to infinity.
\end{proof}

This law and $Q$ agree on a fixed ball and have the same label, with zero increment in~\eqref{eq:P2}. Their velocities differ by much more than $\varepsilon$.

\result{Corollary}{An asymmetric common germ}\label{res:germ} The separation in the first velocity component of \cref{res:exterior} persists when the shared germ has a nonzero cubic term and a nonscalar quartic contraction.

\begin{proof}
Add
\begin{equation}
G(p_2)=\varkappa_3(\sin p_2-p_2)+\varkappa_4(1-\cos p_2)^2
\end{equation}
to both $Q$ and $F$, where $\varkappa_3\varkappa_4\ne0$ and $|\varkappa_3|+4|\varkappa_4|\le.01$. Here $G''(x)=-\varkappa_3\sin x+2\varkappa_4(\cos x-\cos 2x)$. The Hessian is diagonal with the same two bounds. The first component of $DF-p$ is unchanged in each law, so the proof of \cref{res:exterior} applies to this component. It is identically zero for the reference velocity, and it has the same two-sided estimate for the perturbed velocity. No equality of the second velocity components is asserted. For each $\widetilde F\in\{Q+G,F+G\}$,
\begin{equation}
\partial_{222}\widetilde F(0)=-\varkappa_3,\qquad
 \mathsf B=3\varkappa_4\Sigma_{22}e_2e_2^{\mathsf T},\qquad
 \theta'-\vartheta=12\pi\varkappa_4\Sigma_{22}.
\end{equation}

The common asymmetric germ therefore determines no observation frame valid for both laws.
\end{proof}

\section{Identifying the shift from one bounded measurement}\label{sec:18}

Throughout this section use $\lambda=1$. Write $\Delta_F$ for the increment $4\pi\operatorname{tr}\mathsf B$ in~\eqref{eq:P2}. Suppose that in~\eqref{eq:T} the number $\vartheta$ is replaced by a bounded deterministic sequence $\vartheta_\varepsilon$. Fix $t>0$, $0\le\phi\in C_c^\infty$ nonzero and $q>0$. With flat initial height put
\begin{equation}
M_\varepsilon=\int\phi(x)U^0(t,x)\,dx,\qquad
 M_\eta=\int\phi(x)\,\mathscr Z_t^{\eta+\gamma}(1,dx).
\end{equation}

The subscript $\varepsilon$ is the cutoff. The subscript $\eta$ is the spectral parameter of~\cite[(6.1)]{PP1}, and the corresponding label is $\eta+\gamma$.

\result{Theorem}{Single measurement criterion}\label{res:single} For each finite $\eta$ the following three conditions are equivalent.

\begin{enumerate}
\item $\vartheta_\varepsilon\to\eta+\gamma-\Delta_F$.
\item The full convergence~\eqref{eq:C} holds at label $\eta+\gamma$ for the inputs of \cref{res:main}.
\item $\mathbb E[e^{-q M_\varepsilon}]\to\mathbb E[e^{-q M_\eta}]$.
\end{enumerate}

The third condition concerns a single expectation at a single $q$. Changing the common deterministic frame has no effect on this flat observable, by spatial stationarity. The second condition uses the frame of \cref{res:main}. There is no assertion about divergent detuning.

\begin{proof}
The order in the parameter also follows from the martingale coupling in~\cite[Proposition 1.2]{CTGMC}. We give a direct argument to quantify separation. For the linear equation at a fixed cutoff let $M(b)$ be the analogous mass at noise variance $b$. For $b_2>b_1>0$, take the larger Gaussian input to be the sum of the first and an independent input of variance $b_2-b_1$. Conditioning on the first white noise leaves the integral equation at $b_1$. For simple adapted integrands the second stochastic integral has conditional mean zero, and in the first stochastic integral conditioning replaces the integrand by its projection on the first noise up to its time. This extends by the isometry and fixed-cutoff bounded second moments. Uniqueness of the linear mild solution gives the assertion. Thus for $k\ge0$ conditional Jensen orders $\mathbb E[(k-M(b))_+]$ in increasing order of $b$. Choose the two coefficients by~\cite[(6.1)]{PP1} at spectral parameters $\eta_1<\eta_2$. The functions of nonnegative mass being tested are continuous and bounded by $k$, so
\begin{equation}
D(k)=\mathbb E[(k-M_{\eta_2})_+]-\mathbb E[(k-M_{\eta_1})_+]\ge0 .
\end{equation}

To show strict separation, let $G_z$ denote the kernel from zero of $(z-\Delta)^{-1}$ as a function of displacement. For two particles the center has an independent free motion and the difference has generator $\Delta$. In the gap variables $x,y$,~\cite[(6.12)--(6.18)]{PP1} give the free resolvent plus
\begin{equation}
\frac{4\pi G_z(x)G_z(y)}{\log z-\eta}
\end{equation}
for sufficiently large $z$ after removing the center. There is a single collision plane, hence no term switching to a different pair. The two evaluations at gap zero give the two factors of $G_z$ and the scalar contraction equals $\int R=1$. Define
\begin{equation}
j_\eta(s)=\int_0^\infty e^{\eta u}\frac{s^{u-1}}{\Gamma(u)}\,du .
\end{equation}

By Tonelli its Laplace transform at $z>e^\eta$ is $(\log z-\eta)^{-1}$. In particular it is locally integrable at zero. Inverting the product for compact bottom and top tests gives the convolution of two gap heat kernels with $4\pi j_\eta$, times the independent center evolution. This inversion holds at every positive time by continuity. For compact continuous tests one can first integrate the gap kernels against the tests, obtaining bounded integrands continuous for positive lags, and then use local integrability in the time simplex. Increase the compact bottom inputs to one. The bottom heat factor and center kernel integrate to one, by monotone convergence and positivity of the resulting kernels. Since the mean is $\int\phi$, this gives
\begin{equation}
\operatorname{Var}[M_\eta]
 =4\pi\int_{a,s>0,\ a+s<t} j_\eta(s)
     \iint \phi(x)\phi(y)p_{2a}(x-y)\,dx\,dy\, da\,ds . \label{eq:ME1}
\end{equation}

The inner spatial integral is positive and at most $\|\phi\|_2^2$. Thus the variance is finite and strictly increasing in $\eta$.

For a nonnegative random variable $X$, $\mathbb E[(X-k)_+]=\mathbb E[(k-X)_+]+\mathbb E[X]-k$. Equal means therefore give
\begin{equation}
2\int_0^\infty D(k)\,dk
 =\mathbb E[M_{\eta_2}^2]-\mathbb E[M_{\eta_1}^2]>0 .
\end{equation}

The identity follows by integrating the positive parts above $k$ separately. Integrating those below $k$ against the positive weight $q^2 e^{-qk}$ yields
\begin{equation}
\mathbb E[e^{-qM_{\eta_2}}]-\mathbb E[e^{-qM_{\eta_1}}]
   =q^2\int_0^\infty e^{-qk}D(k)\,dk>0
\end{equation}
for every $q>0$. \cref{res:main} gives the first implication in the criterion and bounded continuous testing gives the second. If the third condition holds, pass along any subsequence on which $\vartheta_\varepsilon$ converges to a value $\vartheta_*$. By \cref{res:main} and strict separation, $\vartheta_*+\Delta_F=\eta+\gamma$. Boundedness completes the converse. This uses no moment convergence assumption on $M_\varepsilon$.
\end{proof}

\result{Remark}{Two questions}\label{res:questions} The angular theorem of \cref{sec:14} describes the backward path at a fixed logarithmic gap. Tightness of the height process in physical time requires control as the gap closes. A second question is whether a variational formula for the finite-cutoff velocity captures the exponentially small contributions of exterior slopes in \cref{res:exterior}. A prescription based on the growth law near zero misses them, even when the limiting label is known.

\FloatBarrier
\section*{Statements and Declarations}

\lead{Data availability.} No datasets were generated or analysed. Two figures are schematic time diagrams, and the other three evaluate the explicit formulas stated in their captions. The scripts in the directory \texttt{reproducibility} rebuild all five.

\lead{Use of language models.} Language models (ChatGPT and Claude) assisted with language editing and with the preparation of the figures. The authors verified all statements and proofs and are responsible for the content.
\FloatBarrier
\bibliography{references}
\end{document}